\documentclass[a4paper,11pt,reqno]{amsart}
\usepackage[utf8]{inputenc}
\usepackage[american]{babel}

\usepackage{amsthm,mathtools,amssymb,dsfont}
\let\mathbbm\mathds
\usepackage{mathalpha,mathrsfs}
\usepackage[margin=25mm,footskip=24pt]{geometry}
\usepackage{needspace}
\usepackage{array,longtable}
\usepackage{hyperref}
\hypersetup{
  hidelinks,
  bookmarksdepth=2,
  pdftitle={Equidistribution of Toral Packets on Hilbert--Kuga--Sato Varieties},
  pdfauthor={Ruida Di; Mengyang Wang; Jie Yang}
}

\theoremstyle{plain}
\newtheorem{lem}{Lemma}[section]
\newtheorem{cor}[lem]{Corollary}
\newtheorem{thm}[lem]{Theorem}
\newtheorem{prop}[lem]{Proposition}
\newtheorem{proposition-definition}[lem]{Proposition--Definition}

\theoremstyle{definition}
\newtheorem{definition}[lem]{Definition}

\theoremstyle{remark}
\newtheorem{rem}[lem]{Remark}

\newcommand{\R}{\mathbb{R}}
\DeclareMathOperator{\Pic}{Pic}
\DeclareMathOperator{\Cor}{Cor}
\newcommand{\Q}{\mathbb{Q}}
\newcommand{\Gm}{\mathbb{G}_m}
\newcommand{\Z}{\mathbb{Z}}
\newcommand{\Adele}{\mathbb{A}}
\DeclareMathOperator{\Nm}{Nm}
\newcommand{\SL}{\mathrm{SL}}
\newcommand{\OO}{\mathcal{O}}
\DeclareMathOperator{\RO}{RO}

\title[Equidistribution of toral packets]{Equidistribution of Toral Packets on Hilbert--Kuga--Sato Varieties}

\author{Ruida Di}
\address{\textnormal{Ruida Di}, Morningside Center of Mathematics and Chinese Academy of Sciences, 55 Zhongguancun E Rd, Beijing 100190, China}
\email{drdmath@amss.ac.cn}

\author{Mengyang Wang}
\address{\textnormal{Mengyang Wang}, University of Chinese Academy of Sciences, Beijing 100190, China}
\email{2011698@mail.nankai.edu.cn}

\author{Jie Yang}
\address{\textnormal{Jie Yang}, Qiuzhen College, Tsinghua University, Beijing 100084, China}
\email{yangjie23@mails.tsinghua.edu.cn}


\newcommand{\rad}{\operatorname{rad}}
\newcommand{\proofstep}[1]{\par\medskip\noindent\textit{#1}\enspace}
\newcommand{\hypref}[1]{\hyperlink{hyp:#1}{\textup{(#1)}}}
\newcommand{\notanchor}[1]{\phantomsection\label{not:#1}}
\newcommand{\notloc}[2]{\hyperref[not:#1]{\S\ref*{#2}, p.~\pageref*{not:#1}}}
\allowdisplaybreaks[1]
\makeatletter
\renewcommand{\author@andify}{%
  \nxandlist{\unskip,\space}{\unskip,\space}{\unskip,\space}}
\makeatother

\begin{document}
\begin{abstract}
We prove the equidistribution of toral packets on Hilbert--Kuga--Sato
varieties under local splitting and boundedness hypotheses. To do this, we combine Khayutin's
Fourier-Mellin approach with a postive-sieve method. We also point out a mistake in Khayutin's original argument by giving an explicit counterexample. We repair his Fourier-Mellin approach under an additional
torsion-discriminant growth condition, which yield a quantitative cross-correlation bound over totally real fields. To move this extra assumption, we develop a new positive-seive method over ideals and prove the equidistribution result in generality.
\end{abstract}
\maketitle
\setcounter{tocdepth}{1}
\tableofcontents

\section{Introduction}

\subsection{Background and motivation}
The equidistribution conjecture for special points predicts that the Galois orbits of a strict sequence of special points on a connected
Shimura variety become equidistributed with respect to its canonical
probability measure. Clozel and Ullmo investigated the equidistribution of algebraic measures and its relation to the distribution of CM points \cite{ClozelUllmo05,ClozelUllmo06}. This conjecture implies the
Andr\'e--Oort conjecture \cite[Section~2, Remark~(1) following Conjecture~2.2]{Zhang05}, which originates in
independent questions of Andr\'e and Oort
\cite{Andre89,Oort95,Oort97,Yafaev07} and asserts that every irreducible
component of the Zariski closure of a set of special points is a special
subvariety. Following a series of major advances
\cite{PilaTsimerman13,KlinglerYafaev14,UllmoYafaev14,Tsimerman18}, the
Andr\'e--Oort conjecture was announced to be proved in full generality for pure Shimura
varieties by Pila, Shankar, and Tsimerman \cite[Theorem~1.1]{PST21}. In the parallel
setting of abelian varieties, a foundational result is the
equidistribution theorem for small points of Szpiro, Ullmo, and Zhang
\cite[Theorem~1.2]{SzpiroUllmoZhang97}.

Combining these two settings, the language of mixed Shimura varieties of Kuga type provides a natural framework for studying the distribution of torsion points in families of abelian varieties \cite{PinkMixed,Chen09}. Their
special points are torsion points lying in fibers above special points
of the pure Shimura base, and their distribution connects directly to
the Manin--Mumford conjecture proved by Raynaud \cite[Theorem, p.~327]{Raynaud83}, the mixed Andr\'e--Oort
conjecture studied by Chen and Gao \cite{Chen09,Gao16}, and Pink's conjecture on generalized Hecke
orbits \cite[Conjecture~1.6]{Pink05}.

The ergodic approach to these arithmetic equidistribution problems goes back to
Linnik's work on periodic torus orbits \cite{Lin68}. A related rigidity
phenomenon is Furstenberg's density theorem for the $\times 2,\times 3$
action on the circle \cite[Theorem~IV.1]{Fur67}. In the homogeneous setting, Einsiedler, Katok, and
Lindenstrauss established measure rigidity for higher-rank diagonal actions on spaces of lattices under a positive-entropy hypothesis
\cite[Theorem~1.3]{EKL06}. Einsiedler, Lindenstrauss, Michel, and Venkatesh
subsequently linked some arithmetic estimates with entropy to study periodic torus orbits \cite[Theorem~1.9]{ELMV09}, and combined dynamical and
analytic methods to prove a cubic analogue of Duke's equidistribution theorem \cite[Theorem~1]{Duke88}; see \cite[Theorem~1.4]{ELMV11}. Einsiedler and Lindenstrauss also established joining rigidity for
higher-rank torus actions on $S$-arithmetic quotients of semisimple and perfect algebraic groups, extending measure rigidity to non-reductive settings \cite[Theorem~1.6]{EL19}.

Taking all these dynamical and analytic methods together, Khayutin studied Kuga--Sato varieties. He combined joining rigidity, relative trace
formulas, and subconvexity bounds and proved the equidistribution of genus orbits of torsion points on CM elliptic curves \cite{Khayutin21}. Robinson
later considered the same problem over totally real fields and sketched a proof in his Ph.D. thesis following Khayutin's strategy \cite[Theorem~2.6.4 and Section~8.1]{Robinson24}.

The goal of this paper is to prove the equidistribution of toral packets on
Hilbert--Kuga--Sato varieties over a fixed totally real number field $F$, under local
splitting and boundedness hypotheses (Theorem~\ref{thm:main}). For the case $F=\Q$, our result recovers Khayutin's equidistribution theorem \cite[Theorem~1.5]{Khayutin21}.

The principal-genus index estimate of \cite[Lemma~6.13]{Khayutin21} fails in
the presence of level structure. We exhibit an explicit counterexample
in Appendix~\ref{app:counterexample-principal-genus}. To replace this estimate and generalize Khayutin's result to Hilbert--Kuga--Sato varieties, we combine two approaches.

The first approach follows Khayutin's Fourier--Mellin framework. We consider nonprincipal CM ideals, totally real unit groups, and local Euler factors uniformly and apply Burgess-type subconvexity for Hecke $L$-functions to give the quantitative estimate (Proposition~\ref{prop:shifted-line-bound}). This
establishes equidistribution under the additional torsion-discriminant growth condition \hypref{H5} below. 

Our second approach estimates positive norm counts directly. We count norm
elements in fractional $F$-ideal lattices, use finite Fourier analysis and Poisson summation to control the distribution of the bad-prime weights, and sum the main terms through an
exact local mass identity and a positive sieve. Using the uniform exclusion of Landau--Siegel exceptional
zeros over $F$ \cite[Corollary~1.2]{Banks}, we treat the
remaining range and complete the proof of
Theorem~\ref{thm:main}.

\subsection{Main results}\label{sec:main-results}
\notanchor{field}Throughout the article, $F$ denotes a fixed totally real number field,
and $\Nm$ denotes the absolute ideal norm.

\notanchor{groups}Suppose that $V$ is a two-dimensional $F$-vector space. For $r\geq 1$, let
\[
  G=\SL(V),\qquad P^r=G\ltimes V^{\oplus r}.
\]
\notanchor{adelic}Take
\[
  X_r=P^r(F)\backslash P^r(\Adele_F).
\]
Its Haar probability measure is denoted by $m_r$.

\notanchor{completion}For an $\OO_F$-lattice $L$, write $\widehat L=L\otimes_{\OO_F}\widehat\OO_F$,
where $\widehat\OO_F=\prod_{v<\infty}\OO_{F,v}$.
Fix an $\OO_F$-lattice $\Lambda\subset V$. \notanchor{level}Choose a
neat factorizable compact open subgroup $K_G$ of
$G(\Adele_{F,f})$ preserving $\widehat\Lambda$, and set
\[
  K_f=K_G\ltimes\widehat\Lambda^{\,r},
  \qquad
  K_\infty=\prod_{\sigma:F\hookrightarrow\R}\operatorname{SO}(2),
  \qquad
  K=K_\infty K_f.
\]
Here $\operatorname{SO}(2)$ is taken with respect to a fixed Euclidean structure on each $V\otimes_{F,\sigma}\R$. The Hilbert--Kuga--Sato variety is
\begin{equation}\label{eq:ambient-space}
  Y_{r,K}=X_r/K,
\end{equation}
equipped with the pushforward $m_{r,K}$ of $m_r$.

\notanchor{cm-torus}We now define the toral packets on $X_r$ and $Y_{r,K}$. Let $E/F$ be a
CM quadratic extension and let
\[
  T=\ker\left(
  \operatorname{Res}_{E/F}\Gm
  \xrightarrow{N_{E/F}}\Gm\right)
\]
be its norm-one torus. 

\notanchor{embedding}Fix an $F$-algebra embedding $\iota:E\hookrightarrow\operatorname{End}_F(V)$,
which makes $V$ a one-dimensional $E$-vector space. Since
$\det\iota(a)=N_{E/F}(a)$ for every $a\in E$, it induces an embedding
$T\hookrightarrow G$, still denoted by $\iota$.

\notanchor{g}Choose $g=(g_\infty,g_f)\in G(\Adele_F)$ satisfying
\[
  g_\infty^{-1}\iota(T(F_\infty))g_\infty=K_\infty.
\]
\notanchor{order}The lattice $L_g=V(F)\cap g_f\widehat\Lambda$ determines the
multiplier order
\[
  \OO=\{a\in E:\iota(a)L_g\subseteq L_g\}
     =\OO_F+\mathfrak f\OO_E,
\]
where $\mathfrak f$ is an integral ideal of $\OO_F$ and $\mathfrak f\OO_E$
is the conductor of $\OO$ in $\OO_E$. Writing $\mathfrak d_{E/F}$ for
the relative discriminant ideal, we define the order discriminant by
\begin{equation}\label{eq:order-discriminant}
  \Delta(\OO)=\Nm(\mathfrak d_{E/F}\mathfrak f^2).
\end{equation}

For a torsion point
$\mathbf x=(x_1,\ldots,x_r)\in (V(F)/L_g)^{\oplus r}$, set
\begin{equation}\label{eq:torsion-annihilator}
  \mathfrak n(\mathbf x)=\operatorname{Ann}_{\OO_F}(\mathbf x).
\end{equation}

Choosing representatives of the $x_j$ in $V(F)$, still denoted by $x_j$,
define $q_{\mathbf x,g}\in P^r(\Adele_F)$ by
\begin{equation}\label{eq:packet-representative}
  (q_{\mathbf x,g})_\infty=(g_\infty,0),
  \qquad
  (q_{\mathbf x,g})_f=(g_f,-\mathbf x).
\end{equation}
\notanchor{packet-measures}The associated toral
packet measure $\lambda$ on $X_r$ is the pushforward
of the Haar probability measure on $T(F)\backslash T(\Adele_F)$ under
\[
  [t]\longmapsto[\iota(t)q_{\mathbf x,g}],
\]
following the homogeneous toral set construction of
\cite[Definition~2.1]{Khayutin21}. Denote its pushforward to $Y_{r,K}$ by
$\mu$.

The measure $\mu$ is independent of the choice of representatives.

\medskip

\begin{thm}\label{thm:main}
Let $(\lambda_i)$ be a sequence of toral packet measures as above, with
the associated data indexed by $i$: CM extensions $E_i/F$, discriminants
$\Delta_i=\Delta(\OO_i)$, conductors $\mathfrak f_i$, and torsion points
$\mathbf x_i$. Set
$\mathfrak n_i=\mathfrak n(\mathbf x_i)$, and let $\mu_i$ be the
pushforward of $\lambda_i$ to $Y_{r,K}$. Assume that:
\begin{enumerate}
\item[\hypertarget{hyp:H1}{\textup{(H1)}}]
$\Delta_i\to\infty$.

\item[\hypertarget{hyp:H2}{\textup{(H2)}}]
For every $0\neq\mathbf m=(m_1,\ldots,m_r)\in\OO_F^r$,
\[
  \Nm(\mathfrak n(\mathbf m\cdot\mathbf x_i))\longrightarrow\infty,
\]
where $\mathbf m\cdot\mathbf x_i=\sum_{j=1}^r m_jx_{i,j}$.

\item[\hypertarget{hyp:H3}{\textup{(H3)}}]
There exist two fixed finite places $v_1,v_2$ of $F$ above distinct rational
primes such that both $v_1$ and $v_2$ split in every $E_i/F$.

\item[\hypertarget{hyp:H4}{\textup{(H4)}}]
$\sup_i v_j(\mathfrak f_i\mathfrak n_i)<\infty$ for $j=1,2$.

\end{enumerate}
Then
$\lambda_i$ converges weakly to $m_r$ on $X_r$.
Consequently, $\mu_i$ converges weakly to $m_{r,K}$ on $Y_{r,K}$.
\end{thm}

We also consider the growth hypothesis:
\begin{enumerate}
\item[\hypertarget{hyp:H5}{\textup{(H5)}}]
$\Nm(\mathfrak n_i)\ll\Delta_i^A$ for some $0<A<1/16$.
\end{enumerate}
\begin{rem}
Under the additional hypothesis \hypref{H5}, Theorem~\ref{thm:main}
can be proved by adapting Khayutin's Fourier--Mellin method
\cite[\S\S6--7]{Khayutin21} with the corrected norm-image bound of
Proposition~\ref{prop:packet-mass-and-norm-image} (see
Appendix~\ref{app:counterexample-principal-genus}).
Under the generalized Riemann hypothesis for the relevant Hecke
$L$-functions, the same method gives the result for $0<A<1/4$.
To remove \hypref{H5} altogether, we develop the sieve method in
Part~\ref{part:sieve} and combine the two estimates.
\end{rem}

\subsection{Proof strategy and organization of the paper}

The proof is divided into three parts. Part~\ref{part:common} establishes
the dynamical reduction and cross-correlation formula using the relative trace formula. 
In Section~\ref{sec:limit-measures}, we use the standard base-equidistribution as an
input \eqref{eq:base-input} and the rigidity theorem of Einsiedler and
Lindenstrauss \cite[Theorem~1.6]{EL19} to classify possible limiting components of the limit measure. We also reduce the problem to rank one. Section~\ref{sec:rank-one-correlation}
expands the cross-correlation into relative orbital integrals, establishes
the CM ideal and archimedean norm normalizations, and gives the
zero-orbit removal and Bowen-volume estimates. The crucial part is that, by using the invariant map in Subsection~\ref{sec:invariant-FM}, the nonzero-orbit contribution can be formulated as a sum over invertible CM ideals with level structure. The entropy argument is
encapsulated in an equidistribution criterion
(Proposition~\ref{prop:equidistribution-criterion}).

Part~\ref{part:fourier} develops the Fourier--Mellin approach. Fourier--Mellin inversion expresses the cross-correlation in terms of modified
Hecke $L$-functions, which we estimate using subconvexity and their local correction factors. Section~\ref{sec:cross-correlation-estimates} estimates the residues and
critical-line integrals with the corrected norm-image index bound. This proves Theorem~\ref{thm:main} under the additional hypothesis \hypref{H5}.

Part~\ref{part:sieve} develops the new positive-sieve approach. We establish local norm
counts and their exact average masses in Section~\ref{sec:local-arithmetic},
and collect the Fourier and progression estimates in
Propositions~\ref{prop:global-local-weights} and~\ref{prop:global-progression-majorant}.
The local technical estimates are proved in Appendix~\ref{app:local-counts}.
Section~\ref{sec:completion} proves smooth completion on fractional ideal
lattices uniformly in their archimedean shape. Proposition~\ref{prop:sieve-divisor-distribution} supplies the divisor
distribution and an upper bound for the total weight. Together with the positive
ideal sieve proved in Appendix~\ref{app:sieve} and the near-one comparison
for quadratic Hecke $L$-functions, these estimates yield
Theorem~\ref{thm:positive-count}, an upper bound for positive norm counts
in the complementary parameter range. Section~\ref{sec:geometry}
transfers this bound to the shrinking Bowen neighborhoods. The
Fourier--Mellin estimate treats the range in which the torsion and conductor
parameters are small relative to the discriminant, and the positive-sieve
estimate treats the complementary range. Combining the estimates in these two ranges
yields Proposition~\ref{prop:new-correlation} without \hypref{H5}, and
Proposition~\ref{prop:equidistribution-criterion} then completes the
proof of Theorem~\ref{thm:main}.

\raggedbottom

\begingroup
\renewcommand{\addcontentsline}[3]{}
\subsection*{Acknowledgments}
The first named author acknowledges financial support from the Morningside Center of Mathematics and the Chinese Academy of Sciences. He would like to thank Professor Ye Tian for his support for the research. He would like to also thank Professor Ziyang Gao, who was his Ph.D. advisor, for continuous support over years and comments on this work. The first named author also thanks Professor Xinyi Yuan and Professor Junyi Xie for organizing a regular Arakelov geometry seminar in Peking University, where he benefited a lot in the seminar. The second named author thanks his advisor, Professor Pengyu Yang, for his continued support and guidance throughout this work. The third named author thanks his advisor Professor Hongjie Yu, Professors Yueke Hu, Han Wu, Yitwah Cheung and Max Wenqiang Xu, and his friend Justing Yeh for their guidance and encouragement. He also thanks \emph{Cosmic Princess Kaguya!} for the encouragement it provided during the preparation of the paper.

\subsection*{Use of AI tools}
The authors used ChatGPT (model Astra 6.2) for  preparing the manuscript, editing language, and checking references. During the preparation of the paper, the AI model pointed out a simpler argument using only Burgess's bound for the Fourier-Mellin method. We also used the AI tools to combine several sieve method manuscript writing by us together. The main ideas and techniques using in this paper were already complete in September, 2026. We used ChatGPT (model Sol 5.6 and model Astra 6.1) to carry on some local place especially the dyadic place calculations in the appendix \ref{app:local-counts}. We take full responsibility for the mathematical content, the accuracy of the references, and the final form of the manuscript.
\par
\endgroup

\flushbottom
\part{Dynamics and the relative trace formula}\label{part:common}

\section{Classification of limit measures}
\label{sec:limit-measures}

Throughout this section, let $(\lambda_i)$ be a sequence
of toral packet measures satisfying the hypotheses of
Theorem~\ref{thm:main}. \notanchor{base}Let
\[
    X_G=G(F)\backslash G(\Adele_F)
\]
and denote its Haar probability measure by $m_G$.
Recall that
\[
    X_r=P^r(F)\backslash P^r(\Adele_F)
\]
and $m_r$ is its Haar probability measure.

\notanchor{projection}Let $\pi:X_r\to X_G$ be the canonical projection
induced by the group homomorphism $P^r\to G$.
We use the following standard equidistribution result on the base space:

\medskip
\noindent\textbf{Base equidistribution.}
\textit{Under the hypothesis \hypref{H1}, we have}
\begin{equation}\label{eq:base-input}
    \pi_*\lambda_i\longrightarrow m_G
    \quad\text{weakly on }X_G.
\end{equation}
This is a standard generalization of Duke's equidistribution
theorem, well known to experts. It follows from the methods of \cite{Zhang05,MichelVenkatesh10,ClozelUllmo05}.

\subsection{Bounded split normalization and nondivergence}\label{sec:split-normalization}

\notanchor{local-lattice}For each finite place $v$, put $\Lambda_v=\Lambda\otimes_{\OO_F}\OO_{F,v}$,
so that $\widehat\Lambda=\prod_{v<\infty}\Lambda_v$.
We write $R_k([h])=[hk]$ for right translation on the
adelic quotient and $(R_kf)([h])=f([hk])$ for its action on functions.
Replacing $\mathbf x$ by
$\mathbf x+\mathbf a$ with
$\mathbf a\in L_g^{\oplus r}$
right-translates $q_{\mathbf x,g}$ by
$-g_f^{-1}\mathbf a\in\widehat\Lambda^{\,r}\subset K_f$,
leaving $\mu$ unchanged and preserving weak convergence
to $m_r$ along a sequence.

\notanchor{packet}Consider an element $q=(l,\xi)\in P^r(\Adele_F)$, where
$l\in G(\Adele_F)$ and $\xi\in V(\Adele_F)^{\oplus r}$. \notanchor{packet-lattice}Write $L_l=V(F)\cap l_f\widehat\Lambda$. We define the multiplier order and the denominator ideal associated with $q$ as follows:
\begin{align}
    \OO(q)&=\{a\in E:\iota(a)L_l\subseteq L_l\},\label{eq:multiplier-order}\\
    \mathfrak n(q)&=\{a\in\OO_F:a\,l_f^{-1}\xi_f\in\widehat\Lambda^{\,r}\}.\label{eq:translated-affine-annihilator}
\end{align}
Denote by $q^{(v)}$ the component of $q$ at place $v$. \notanchor{action}For $j=1,2$, fix an $\OO_{F,v_j}$-basis of the lattice $\Lambda_{v_j}$ and let $A_j\subset G(F_{v_j})$ be the determinant-one
diagonal torus in this basis. Let $p_j$ be the rational prime below $v_j$,
and denote by $a_j\in P^r(\Adele_F)$ the element with component
$\operatorname{diag}(p_j,p_j^{-1})\in A_j$ at $v_j$, and take trivial elements at all other places. Set $\mathcal A=\langle a_1,a_2\rangle\simeq\Z^2$.

\begin{lem}\label{lem:bounded-split-normalization}
Under \hypref{H3}--\hypref{H4}, there exist $\eta_i\in P^r(\Adele_F)$,
supported at $v_1,v_2$ and contained in a fixed compact set, such that
$q_i=q_{\mathbf x_i,g_i}\eta_i=(l_i,\xi_i)$ satisfies:
\begin{enumerate}
\item[\rm (i)] For $j=1,2$,
\[
  (q_i^{(v_j)})^{-1}\iota_i(T_i(F_{v_j}))q_i^{(v_j)}=A_j.
\]
\item[\rm (ii)] $\xi_{i,v_1}=\xi_{i,v_2}=0$.
\item[\rm (iii)] We have
\[
  \Delta(\OO(q_i))\asymp\Delta_i
\]
uniformly in $i$.
\item[\rm (iv)] For $\mathfrak n(q_i)$ as in \eqref{eq:translated-affine-annihilator}, we have
\[
  \Nm(\mathfrak n(q_i))\asymp\Nm(\mathfrak n_i)
\]
uniformly in $i$.
\end{enumerate}
\end{lem}
\begin{proof}
We apply the local argument in
\cite[proof of Proposition~3.1, p.~2966]{Khayutin21}
over $F_{v_1}$ and $F_{v_2}$. The bounded conductor exponents in
\hypref{H4} place the conjugating elements of $G(F_{v_j})$ in fixed
compact sets. The bounded torsion exponents then allow the affine
centers to be killed by translations in fixed compact subsets of
$V(F_{v_j})^{\oplus r}$. Outside these two places no change is made,
so the order discriminants and annihilator norms change by bounded
factors.
\end{proof}

\begin{lem}\label{lem:tightness-normalized}
The normalized measures $\widetilde\lambda_i=(R_{\eta_i})_*\lambda_i$
satisfy:
\begin{enumerate}
\item[\rm (i)] The sequence $(\widetilde\lambda_i)$ is tight.
\item[\rm (ii)] Every weak limit of $(\widetilde\lambda_i)$ is an
$\mathcal A$-invariant probability measure projecting to $m_G$.
\item[\rm (iii)] $\widetilde\lambda_i\to m_r$ is equivalent to $\lambda_i\to m_r$.
\end{enumerate}
\end{lem}
\begin{proof}
We first recall that $\pi:X_r\to X_G$ is the natural projection induced by the group homomorphism $P^r\to G$. It is clear that $\pi$ is a proper map. Therefore, the tightness on the base from \eqref{eq:base-input}
implies tightness on $X_r$. The right translations within a fixed
compact set also preserve tightness. This proves (i).

By Lemma~\ref{lem:bounded-split-normalization}, each
$\widetilde\lambda_i$ is $\mathcal A$-invariant. As weak convergence preserves this invariance, we may pass to a subsequence along which
$\eta_i\to\eta$. Write $\eta_i=(h_i,u_i)\to\eta=(h,u)$.
By \eqref{eq:base-input} and the continuity of the right action,
\[
    \pi_*\widetilde\lambda_i
    =(R_{h_i})_*(\pi_*\lambda_i)
    \longrightarrow (R_h)_*m_G=m_G.
\]
This proves (ii).

For (iii), since
\[
    \lambda_i=(R_{\eta_i^{-1}})_*\widetilde\lambda_i,
\]
the same subsequence argument gives $\lambda_i\to m_r$
whenever $\widetilde\lambda_i\to m_r$.
The converse follows by the same argument using
$\widetilde\lambda_i=(R_{\eta_i})_*\lambda_i$.
\end{proof}

\subsection{Rigidity at finite \texorpdfstring{$S$}{S}-arithmetic levels}\label{sec:finite-S-notation}
Let $S$ be any finite set of rational places containing $\infty,p_1,p_2$, and let $S_F$ be the set of places of $F$ above $S$.

We write $\Q_S=\prod_{s\in S}\Q_s$ and $F_S=\prod_{v\in S_F}F_v$. 
\notanchor{finite-S}Denote by
\[
  K_r^S=\prod_{v\notin S_F}
       (\SL(\Lambda_v)\ltimes\Lambda_v^{\oplus r}) \]
and \[
  \Gamma_{r,S}=P^r(F)\cap(P^r(F_S)K_r^S).
\]

By strong approximation for $\SL_2$ and the additive group
\cite[Theorems~7.12 and~1.5]{PlatonovRapinchuk94}, we have
\begin{equation}\label{eq:finite-S-level}
  X_r/K_r^S\simeq\Gamma_{r,S}\backslash P^r(F_S)=:X_{r,S}.
\end{equation}
We note the following fact.
If for every finite set $S$ of rational places containing $\infty$, two probability measures $\lambda$ and $\lambda'$ on
$X_r$ have the same pushforward measure on each subspace $X_{r,S}$, then they must be the same measure.

Indeed, let $(S_n)$ be an increasing exhaustion of
the rational places by such finite sets. Then
\[
    K_r^{S_{n+1}}\subseteq K_r^{S_n},
    \qquad
    \bigcap_{n\geq1}K_r^{S_n}=\{e\}.
\]
For any $f\in C_c(X_r)$, consider the average
\[
    f_n(x)=\int_{K_r^{S_n}}f(xk)\,dk,
\]
where $dk$ is the Haar probability measure on
$K_r^{S_n}$. Since $f_n$ is right $K_r^{S_n}$-invariant, it descends
to a function on $X_{r,S_n}$. As $K_r^{S_n}$ decreases
to $\{e\}$ and $f$ has compact support, $f_n$ converges
uniformly to $f$. By our assumption,
\[
    \int_{X_r}f\,d\lambda
    =\lim_{n\to\infty}\int_{X_r}f_n\,d\lambda
    =\lim_{n\to\infty}\int_{X_r}f_n\,d\lambda'
    =\int_{X_r}f\,d\lambda'.
\]
Since $f\in C_c(X_r)$ is arbitrary, we have
$\lambda=\lambda'$.

Let $K_G^S=\prod_{v\notin S_F}\SL(\Lambda_v)$ and
$X_{G,S}=X_G/K_G^S$. We denote the quotient map from $X_r$ to $X_{r,S}$ by $p_{r,S}$.

\begin{lem}\label{lem:haar-ergodicity}
Let $S$ be a finite set of rational places containing
$\infty,p_1,p_2$. Then the Haar probability measures
on $X_{G,S}$ and $X_{r,S}$ are ergodic under the
right translation by $a_1$.
\end{lem}
\begin{proof}
For an $a_1$-invariant $L^2$ function $f$ and an element $u$ with
$a_1^{-n}ua_1^n\to1$, strong continuity of the right regular
representation gives
\[
  \|R_u f-f\|_2
  =\|R_{a_1^{-n}ua_1^n}f-f\|_2\longrightarrow0.
\]
Applying this argument in both time directions shows that $f$ is
invariant under the stable and unstable horospherical subgroups at
$v_1$, which generate $G(F_{v_1})$ and $P^r(F_{v_1})$, respectively.
Strong approximation away from $v_1$
\cite[Theorems~7.12 and~1.5]{PlatonovRapinchuk94} implies that these local groups act
ergodically on $X_G$ and $X_r$: a function right-invariant under the
local group at $v_1$ descends to the remaining factors and is invariant
under a dense rational subgroup, hence is constant almost everywhere.
Passing to the finite-$S$ quotients completes the proof.
\end{proof}

Write $\mathbb G=\mathrm{Res}_{F/\Q}G$ and
$\mathbb V=\mathrm{Res}_{F/\Q}(V^{\oplus r})$.

\begin{lem}\label{lem:rational-subgroups}
Take $\mathbb H\subset\mathbb G\ltimes\mathbb V$ to be a $\Q$-algebraic subgroup projecting to $\mathbb G$ surjectively. Write $W:=\mathbb H\cap\mathbb V$. Then:
\begin{enumerate}
    \item[\rm (i)]
    $W$ is a $\mathbb G$-invariant $\Q$-linear subspace
    of $\mathbb V$, and there exists
    $u\in\mathbb V(\Q)$ such that
    \[
        \mathbb H=(1,u)(\mathbb G\ltimes W)(1,-u).
    \]

    \item[\rm (ii)]
    There exists an $F$-linear subspace $M\subseteq F^r$
    such that
    \[
        W=\mathrm{Res}_{F/\Q}(V\otimes_F M).
    \]

    \item[\rm (iii)]
    Every finite-index subgroup of $\mathbb H(\Q_S)$
    coincides with $\mathbb H(\Q_S)$.
\end{enumerate}
\end{lem}
\begin{proof}
It is clear that $W$ is a rational
$\mathbb G$-submodule.
The natural projection $\mathbb H\to\mathbb G$
induces an isomorphism
$\mathbb H/W\simeq\mathbb G$.
Hence $\mathbb H/W$, viewed as a subgroup of
$\mathbb G\ltimes(\mathbb V/W)$, is the graph
of an algebraic map $c:\mathbb G\to\mathbb V/W$.
The group law implies that
\[
    c(gh)=c(g)+gc(h).
\]
Thus $c$ is an algebraic cocycle. 

The element $z=-I$ acts as $-1$ on $\mathbb V/W$. By the cocycle condition, we have
\[
  c(z)-c(g)=c(zg)=c(gz)=c(g)+g c(z).
\]
It follows that $c(g)=(1-g)c(z)/2$. Thus $c$ is a coboundary.

Choose a lift $u\in\mathbb V(\Q)$ of
$c(z)/2\in(\mathbb V/W)(\Q)$.
Since $c(g)=(1-g)c(z)/2$ and $\mathbb H/W$
is the graph of $c$, we have
\[
    (g,v)\in\mathbb H
    \quad\Longleftrightarrow\quad
    v-(1-g)u\in W.
\]

On the other hand,
\[
    (1,u)(g,w)(1,-u)=(g,w+(1-g)u).
\]
Hence
\[
    \mathbb H=(1,u)(\mathbb G\ltimes W)(1,-u).
\]
This proves (i).

For (ii), we identify
$\mathbb V(\Q)$ with $F^r\oplus F^r$.
Set
\[
    M=\{\mathbf a\in F^r:
    (\mathbf a,0)\in W(\Q)\}.
\]
It follows that
\[
    W(\Q)=(M\oplus 0)\oplus(0\oplus M)
    \subseteq F^r\oplus F^r,
\] and 
\[
    W=\operatorname{Res}_{F/\Q}(V\otimes_F M).
\]

For (iii), by (i) it suffices to show that
$\mathbb G(\Q_S)\ltimes W(\Q_S)$ has no proper
finite-index subgroup. We have
\[
    \mathbb G(\Q_S)
    \simeq \prod_{v\in S_F}\SL_2(F_v).
\]
For each $v\in S_F$, the group $\SL_2(F_v)$ is
generated by its upper and lower unipotent
subgroups, both isomorphic to the additive
group of $F_v$.

Since $F_v$ has characteristic zero, these
subgroups and the additive group $W(\Q_S)$
are divisible abelian groups. 
Let $H'$ be a finite-index subgroup of
$\mathbb G(\Q_S)\ltimes W(\Q_S)$.
For each of the generating subgroups $U$ mentioned above,
we have
\[
    [U:U\cap H']
    \leq [\mathbb G(\Q_S)\ltimes W(\Q_S):H']
    <\infty.
\]

Using the simple fact that a divisible
abelian group $D$ does not have a proper finite-index subgroup, we have $U\subseteq H'$. It follows that
$H'=\mathbb G(\Q_S)\ltimes W(\Q_S)$ since these $U$ generate the whole group.
This proves (iii).
\end{proof}

\begin{prop}\label{prop:finite-level-rigidity}
Let $\lambda$ be an $\mathcal A$-invariant probability
measure on $X_r$ with $\pi_*\lambda=m_G$.
For every finite set $S$ of rational places containing $\infty, p_1, p_2$, almost every
$\mathcal A$-ergodic component of $(p_{r,S})_*\lambda$
is the Haar probability measure on a closed orbit
\[
    \Gamma_{r,S}\mathbb H(\Q_S)k,
\]
where $k\in P^r(F_S)$ and
\[
    \mathbb H=(1,u)(\mathbb G\ltimes W)(1,-u)
\]
for some $u\in\mathbb V(\Q)$ and
$W=\mathrm{Res}_{F/\Q}(V\otimes_F M)$
with $M$ an $F$-linear subspace of $F^r$.
\end{prop}

\begin{proof}
The result is a consequence of \cite[Theorem~1.6]{EL19}. We apply it to $\mathrm{Res}_{F/\Q}P^r=\mathbb G\ltimes\mathbb V$.

The semisimple quotient of $\mathbb G\ltimes \mathbb V$ is $\mathbb G$ which is $\Q$-almost simple. Hence the product assumption on the projected lattice
preceding \cite[Theorem~1.6, p.~86]{EL19}
is automatically satisfied.

As in the proof of Lemma~\ref{lem:rational-subgroups},
the group
\[
    P^r(F_S)
    =\mathbb G(\Q_S)\ltimes\mathbb V(\Q_S)
\]
is generated by its unipotent subgroups.
Thus $X_{r,S}$ is saturated by unipotents in the sense
of \cite[Definition~1.1]{EL19}.

Consider the homomorphism
\[
    \Z^2\longrightarrow\mathbb G(\Q_S),
    \qquad
    (n_1,n_2)\longmapsto a_1^{n_1}a_2^{n_2}.
\]
It is proper, since boundedness of its image at
$v_1$ and $v_2$ implies boundedness of $n_1$ and $n_2$,
respectively.
Under restriction of scalars of the natural
representation of $G$ on $V$, the elements $a_1$ and
$a_2$ are simultaneously diagonalizable at each
rational place.
Their eigenvalues at $p_j$ are integral powers of $p_j$,
and all eigenvalues at the other places are $1$.
Thus the homomorphism is of class $\mathcal A'$
in the sense of \cite[Definition~1.3]{EL19}.

Let $\pi_S:X_{r,S}\to X_{G,S}$ be the projection
induced by $\pi$, and denote by $m_{G,S}$ the Haar
probability measure on $X_{G,S}$.
Since $\pi_*\lambda=m_G$, we have
\[
    (\pi_S)_*(p_{r,S})_*\lambda=m_{G,S}.
\]
By Lemma~\ref{lem:haar-ergodicity}, $m_{G,S}$ is
$\mathcal A$-ergodic. It follows from the uniqueness
of ergodic decomposition that almost every
$\mathcal A$-ergodic component $\nu$ of
$(p_{r,S})_*\lambda$ satisfies
\[
    (\pi_S)_*\nu=m_{G,S}.
\]

By \cite[Theorem~1.6]{EL19}, such a component $\nu$
is algebraic over $\Q$. In particular, there exist
an algebraic $\Q$-subgroup
$\mathbb H\subseteq\mathbb G\ltimes\mathbb V$,
a finite-index subgroup $H'\subseteq\mathbb H(\Q_S)$,
and $k\in P^r(F_S)$ such that $\nu$ is the
normalized Haar measure on the orbit
$\Gamma_{r,S}H'k$.

Since $(\pi_S)_*\nu=m_{G,S}$, the projection $\mathbb H\to\mathbb G$ is surjective. By Lemma~\ref{lem:rational-subgroups}(i)--(ii),
there exist $u\in\mathbb V(\Q)$ and an $F$-linear
subspace $M\subseteq F^r$ such that
\[
    \mathbb H=(1,u)(\mathbb G\ltimes W)(1,-u),
    \qquad
    W=\mathrm{Res}_{F/\Q}(V\otimes_F M).
\]
Finally, Lemma~\ref{lem:rational-subgroups}(iii)
gives $H'=\mathbb H(\Q_S)$.
This proves the proposition.
\end{proof}

\subsection{Rank-one proper components and their adelic lifts}\label{sec:proper-components}
\notanchor{nu-y}For $y\in V(\Adele_F)$, let $\nu_y$ denote the pushforward of $m_G$
under $[g]\mapsto[(g,gy)]$ on $X_1$.

\begin{lem}\label{lem:proper-component-lift}
Suppose $r=1$ and let $\lambda$ be as in
Proposition~\ref{prop:finite-level-rigidity}. \notanchor{lambda-S}Let
\[
    \lambda^S:=\int_{K_1^S}(R_k)_*\lambda\,dk,
\]
where $dk$ is the normalized Haar measure on $K_1^S$. Then:
\begin{enumerate}
\item[\rm (i)] \notanchor{parameter-S}There exist $c_S\in[0,1]$ and, when $c_S>0$, a Borel
probability measure $\mathsf P_S$ on $V(\Adele_F)$, supported on
$\{y:y_{v_1}=y_{v_2}=0\}$, such that
\begin{equation}\label{eq:finite-level-mixture}
  \lambda^S=(1-c_S)m_1+c_S\int\nu_y\,d\mathsf P_S(y).
\end{equation}
\item[\rm (ii)] If $(p_{1,S})_*\lambda$ is not Haar, then $c_S>0$.
\end{enumerate}
\end{lem}
\begin{proof}
Recall from \eqref{eq:finite-S-level} that
\[
    X_{1,S}=\Gamma_{1,S}\backslash P^1(F_S),
    \qquad
    \Gamma_{1,S}=P^1(F)\cap(P^1(F_S)K_1^S).
\]
By Proposition~\ref{prop:finite-level-rigidity} and
Lemma~\ref{lem:rational-subgroups}, almost every $\mathcal A$-ergodic
component of $(p_{1,S})_*\lambda$ is either Haar or the normalized
homogeneous measure on an orbit
\[
  \Gamma_{1,S}(1,u)G(F_S)(1,y_S),
  \qquad u\in V(F),\quad y_S\in V(F_S).
\]
Fix $j\in\{1,2\}$. Its support is invariant under right translation by $a_j$ because $a_j$ belongs to $\mathcal A$. Thus
\[
    \Gamma_{1,S}(1,u)G(F_S)(1,y_S)a_j
    =\Gamma_{1,S}(1,u)G(F_S)(1,y_S).
\]

It follows that for every
$g\in G(F_S)$, there exist $g'\in G(F_S)$ and
$(\delta,v)\in\Gamma_{1,S}$ such that
\[
  (g,u+gy_S)a_j=(\delta,v)(g',u+g'y_S).
\]
Comparing coordinates gives $ga_j=\delta g'$ and hence
\[
  g(1-a_j)y_S=v+(\delta-1)u.
\]
Since $(\delta,v)\in\Gamma_{1,S}\subseteq P^1(F)$
and $u\in V(F)$, the right-hand side belongs to
$V(F)$, which is countable. If
$(1-a_j)(y_S)_{v_j}\neq 0$, then we can vary $g_{v_j}$ over $G(F_{v_j})$ and produce
uncountably many values. Hence $a_j$ fixes $(y_S)_{v_j}$. Since $a_j=\operatorname{diag}(p_j,p_j^{-1})$ at $v_j$ and has no
eigenvalue $1$, we conclude that $(y_S)_{v_j}=0$.

Extend $y_S$ to $y\in V(\Adele_F)$ by setting $y_v=-u$ outside $S_F$. By strong approximation
\cite[Theorem~7.12]{PlatonovRapinchuk94},
the image of $G(F_S)$ in $X_G$ is dense.
Since
$(p_{1,S})_*\nu_y$ is supported on $\Gamma_{1,S}(1,u)G(F_S)(1,y_S)$
and invariant under
$(1,-y_S)G(F_S)(1,y_S)$,
we conclude that $(p_{1,S})_*\nu_y$ is the homogeneous probability measure
on the above closed orbit.

We have shown that almost every non-Haar
$\mathcal A$-ergodic component of
$(p_{1,S})_*\lambda$ is $(p_{1,S})_*\nu_y$ 
for some $y\in V(\Adele_F)$ satisfying
$y_{v_1}=y_{v_2}=0$.

Choosing these parameters measurably, up to a null set in the
ergodic decomposition, we obtain
\[
    (p_{1,S})_*\lambda
    =(1-c_S)(p_{1,S})_*m_1
    +c_S\int (p_{1,S})_*\nu_y\,d\theta(y),
\]
where $\theta$ is a Borel probability measure on
$\{y\in V(\Adele_F):y_{v_1}=y_{v_2}=0\}$.

Since a right $K_1^S$-invariant measure is uniquely
determined by its pushforward to $X_{1,S}$,
averaging over $K_1^S$ gives
\[
    \lambda^S=(1-c_S)m_1+
    c_S\int\int_{K_1^S}
    (R_k)_*\nu_y\,dk\,d\theta(y).
\]
For $k=(h,w)\in K_1^S$, we have
$(R_k)_*\nu_y=\nu_{h^{-1}(y+w)}$.
Let $\mathsf P_S$ be the pushforward of
$\theta\otimes dk$ under the map
\[
    (y,k)\longmapsto h^{-1}(y+w).
\]
Since $K_1^S$ is trivial at $v_1$ and $v_2$,
$\mathsf P_S$ is supported on
$\{y:y_{v_1}=y_{v_2}=0\}$.
This gives \eqref{eq:finite-level-mixture}.
\end{proof}

\subsection{Reduction to the case \texorpdfstring{$r=1$}{r=1}}
\begin{prop}\label{prop:rank-one-reduction}
If the adelic equidistribution $\lambda_i\to m_1$ holds in rank one
under \hypref{H1}--\hypref{H4}, then $\lambda_i\to m_r$ holds for
every $r\geq 1$. The same implication holds under the additional
hypothesis \hypref{H5}.
\end{prop}
\begin{proof}

For each nonzero $\mathbf m\in\OO_F^r$, define the surjective group
homomorphism by
\[
  \pi_{\mathbf m}(g,w_1,\ldots,w_r)
  =\Bigl(g,\sum_{j=1}^r m_jw_j\Bigr).
\]

Clearly, the homomorphism $\pi_{\mathbf m}$ induces maps
$X_r\to X_1$ and $X_{r,S}\to X_{1,S}$.

The projected packet measure $(\pi_{\mathbf m})_*\lambda_i$
is associated with the data
$(E_i,\iota_i,g_i,\mathbf m\cdot\mathbf x_i)$.
Since the CM extension and multiplier order remain
unchanged, the projected sequence satisfies
\hypref{H1} and \hypref{H3}.
It also satisfies \hypref{H2}, since
$b\mathbf m\neq 0$ for every nonzero $b\in\OO_F$.
Moreover,
\[
    \mathfrak n(\mathbf x_i)
    \subseteq\mathfrak n(\mathbf m\cdot\mathbf x_i),
\]
and hence
\[
    v_j(\mathfrak f_i
    \mathfrak n(\mathbf m\cdot\mathbf x_i))
    \leq v_j(\mathfrak f_i\mathfrak n_i)
    \qquad (j=1,2).
\]
Thus \hypref{H4} holds for the projected sequence.
If $(\lambda_i)$ also satisfies \hypref{H5},
then so does every projected sequence, since
\[
    \Nm(\mathfrak n(\mathbf m\cdot\mathbf x_i))
    \leq\Nm(\mathfrak n_i).
\]

By our rank-one equidistribution assumption, we obtain
\begin{equation}\label{eq:rank-one-projection-limit}
    (\pi_{\mathbf m})_*\lambda_i\longrightarrow m_1.
\end{equation}

Let $\lambda$ be a weak limit of $(\widetilde\lambda_i)$
as in Lemma~\ref{lem:tightness-normalized}.
Passing to a subsequence, we may assume that
$\widetilde\lambda_i\to\lambda$ and $\eta_i\to\eta$.
By equivariance, we have
\[
    (\pi_{\mathbf m})_*\widetilde\lambda_i
    =(R_{\pi_{\mathbf m}(\eta_i)})_*
    (\pi_{\mathbf m})_*\lambda_i.
\]
By \eqref{eq:rank-one-projection-limit},
the continuity of right translation and the invariance
of $m_1$ give
\begin{equation}\label{eq:rank-one-limit-projection}
    (\pi_{\mathbf m})_*\lambda
    =(R_{\pi_{\mathbf m}(\eta)})_*m_1=m_1.
\end{equation}

Fix a level $S$ and denote by
$\pi_{\mathbf m,S}:X_{r,S}\to X_{1,S}$
the map induced by $\pi_{\mathbf m}$. By \eqref{eq:rank-one-limit-projection},
\[
    (\pi_{\mathbf m,S})_*(p_{r,S})_*\lambda
    =(p_{1,S})_*m_1.
\]
By Lemma~\ref{lem:haar-ergodicity},
$(p_{1,S})_*m_1$ is $\mathcal A$-ergodic.
Since $\pi_{\mathbf m,S}$ is $\mathcal A$-equivariant,
the uniqueness of ergodic decomposition implies that
almost every $\mathcal A$-ergodic component of
$(p_{r,S})_*\lambda$ projects to $(p_{1,S})_*m_1$
under $\pi_{\mathbf m,S}$.
By the countability of $\OO_F^r\setminus\{0\}$,
this holds simultaneously for all nonzero
$\mathbf m\in\OO_F^r$.

By Proposition~\ref{prop:finite-level-rigidity},
such a component is supported on a closed orbit
$\Gamma_{r,S}\mathbb H(\Q_S)k$, where
\[
    \mathbb H=(1,u)(\mathbb G\ltimes W)(1,-u),
    \qquad
    W=\operatorname{Res}_{F/\Q}(V\otimes_F M).
\]
If $M\subsetneq F^r$, choose a nonzero
$\mathbf m\in\OO_F^r$ such that
$\mathbf m\cdot\mathbf b=0$ for every $\mathbf b\in M$.
Then $\pi_{\mathbf m}$ annihilates $W(\Q_S)$, and
\[
    \pi_{\mathbf m}(\mathbb H(\Q_S))
    =\pi_{\mathbf m}(1,u)G(F_S)\pi_{\mathbf m}(1,-u).
\]
The projected orbit therefore has Haar measure zero
in $X_{1,S}$, contradicting the fact that the component
projects to Haar measure under $\pi_{\mathbf m,S}$.
Thus $M=F^r$, so $W=\mathbb V$ and the component
is Haar.

Since $(p_{r,S})_*\lambda=(p_{r,S})_*m_r$
for every $S$, we obtain $\lambda=m_r$.
As $\lambda$ was an arbitrary weak limit,
tightness gives $\widetilde\lambda_i\to m_r$,
and Lemma~\ref{lem:tightness-normalized}
then gives $\lambda_i\to m_r$.

\end{proof}

\section{Geometric expansion of the rank-one cross-correlation}
\label{sec:rank-one-correlation}

    We work with $r=1$.  Following
	\cite[\S4]{Khayutin21}, we expand the cross-correlation as a relative trace and
	then describe its non-archimedean support.  The unfolding is unchanged after
	replacing $\Q$ by $F$.  One point that must be retained in the Hilbert case is
	that the lattice in the CM line is a proper $\OO$-ideal which need not be
	principal.
	
	\notanchor{degree}Here \emph{rank one} means one copy of the standard $F$-representation
	$V$ in the unipotent radical.  The norm-one torus $T$ has
	$F$-dimension one and $\mathrm{Res}_{F/\Q}T$ has dimension $d=[F:\Q]$ over $\Q$.
	
	We will first define the cross-correlation. It can be viewed as a relative trace formula over group $T\times G$. So we can expand it as summation of relative orbital integrals.
	
	The geometric expansion of the cross-correlation consists of the zero-orbit term, whose stabilizer is $T(F)$, together with the relative orbital integrals indexed by nonzero $T(F)$-orbits in $V(F)$, whose stabilizers are trivial.
	
	We will prove that each nonzero relative orbital integral is a product of 
	\begin{enumerate}
		\item a volume term about finite-adelic torus
		\item a volume term about finite-adelic subset of $G$
		\item the archimedean orbital integral
		\item a number that counts cosets in $T(\Adele_{F,f})$ modulo a compact open subgroup subject to the support condition in \eqref{eq:finite-RO-count}.
	\end{enumerate}
	
	As for (1), (2), and (3), they are good enough for the next step.
	
	As for (4), it is still complicated and we will define the so-called invariant map to reduce the problem of counting orbit classes to counting ideals, which can be bounded by some standard tricks in analytic number theory.

\subsection{Relative trace and local orbital integrals}\label{sec:relative-trace}
Set $P=P^1=G\ltimes V$ and
\[
  [T]=T(F)\backslash T(\Adele_F),
  \qquad [G]=G(F)\backslash G(\Adele_F).
\]
In rank one write $x$ for the marked torsion datum. \notanchor{depth}Let $\tau\geq 0$
be an integer (the Bowen depth). Let $q^0=q_{x,g}$ be the representative
of a special point, with components
\begin{equation}\label{eq:correlation-q-original}
  (q^0)_\infty=(g_\infty,0),
  \qquad (q^0)_f=(g_f,-x).
\end{equation}
For the Bowen tests with $\tau>0$, we take a representative
$q=q^0\eta=(l,\xi)$ normalized at $v_1$ as in
Lemma~\ref{lem:bounded-split-normalization} (and at both $v_1,v_2$ in
Proposition~\ref{prop:equidistribution-criterion}); for $\tau=0$, we may take $\eta=e$. 

From now on, all
lattices, orders, and stabilizers below are attached to $q$. We write
\begin{equation}\label{eq:normalized-order}
    \OO=\OO(q)=\OO_F+\mathfrak f\OO_E,
\end{equation}
where $\mathfrak f\OO_E$ is the conductor of $\OO$ in $\OO_E$.
\notanchor{local-place}For each finite place $v$, let $\mathfrak p_v$ be the corresponding prime
ideal, $\varpi_v$ a uniformizer, and $q_v=|\OO_{F,v}/\mathfrak p_v\OO_{F,v}|$.
\notanchor{valuation}We normalize $v(\varpi_v)=1$, set $v(0)=+\infty$, and use
$|\varpi_v|_v=q_v^{-1}$. Let $e_v$ be the absolute ramification index
of $F_v$. \notanchor{conductor-depth}For this fixed packet, write $\Delta=\Delta(\OO)$ and
$c_v=v(\mathfrak f)$.

\notanchor{norm}Write $N=N_{E/F}$, $E_v=E\otimes_F F_v$, and $D_E=\operatorname{disc}(E/\Q)$.
We also write $N$ for the induced norm maps on completions, ideles and ideals.
Denote by $E^{(1)}$, $E_v^{(1)}$,
$\Adele_{E,f}^{(1)}$, and $\Adele_E^{(1)}$ the kernels of the corresponding
norm maps on $E^\times$, $E_v^\times$, $\Adele_{E,f}^\times$, and
$\Adele_E^\times$, respectively.
\notanchor{local-order}For each finite place $v$, write $\OO_v=\OO\otimes_{\OO_F}\OO_{F,v}$
and $\OO_{E,v}=\OO_E\otimes_{\OO_F}\OO_{F,v}$.

For $\mathfrak n(q)$ defined in \eqref{eq:translated-affine-annihilator}, when $q=q^0$, we have $\mathfrak n(q)=\mathfrak n(x)$. By
Lemma~\ref{lem:bounded-split-normalization}, along a sequence satisfying
\hypref{H3}--\hypref{H4},
\begin{equation}\label{eq:split-normalization-comparison}
  \Delta(\OO(q))\asymp\Delta(\OO(q^0)),\qquad
  \Nm(\mathfrak n(q))\asymp\Nm(\mathfrak n(x)),
\end{equation}
uniformly along the sequence.

By abuse of notation, we identify $T$ with its image in $G$. Now let $dt$ and $dg$ be Haar measures
on $T(\Adele_F)$ and $G(\Adele_F)$. And we require their induced quotient measures
$d\bar t$ on $[T]$ and $d\bar g$ on $[G]$ have mass one. We use the factorization:
$dt=dt_\infty\,dt_f$ with $T(F_\infty)$ of mass one. And  we fix a
compatible product factorization $dg=dg_\infty\,dg_f$. At each finite
place write $m_{G,v}$ for the Haar measure at place $v$. We use the normalization:
$m_{G,v}(\SL(\Lambda_v))=1$. For a measurable subset $C_T$ ($C_G$, respectively) of
$T(\Adele_{F,f})$ ($G(\Adele_{F,f})$, respectively), write
\[
  m_{T,f}(C_T)=\int_{C_T} dt_f,
  \qquad m_{G,f}(C_G)=\int_{C_G} dg_f.
\]

For $y\in V(\Adele_F)$, recall that $\nu_y$ is the pushforward of
$d\bar g$ under $[g]\mapsto[(g,gy)]=[(g,0)(e,y)]$. \notanchor{lambda-q}Let $\lambda_q$ be
the pushforward of $d\bar t$ under $[t]\mapsto[tq]$. For a nonnegative
compactly supported measurable function $f$ on $P(\Adele_F)$ and
$h_1,h_2\in P(\Adele_F)$, define
\begin{equation}\label{eq:cor-kernel}
  \mathcal K_f(h_1,h_2)=\sum_{\gamma\in P(F)}f(h_1^{-1}\gamma h_2).
\end{equation}
By left $P(F)$-invariance in each variable, $\mathcal K_f$ descends to
$X_1\times X_1$. For probability measures $\alpha_1,\alpha_2$ on $X_1$, put
\begin{equation}\label{eq:cor-definition}
  \Cor(\alpha_1,\alpha_2)[f]
  =\iint\mathcal K_f(h_1,h_2)\,d\alpha_1(h_1)\,d\alpha_2(h_2).
\end{equation}

\begin{prop}\label{prop:hilbert-relative-trace}
The relative trace expansion and its orbital integrals are given by:
\begin{enumerate}
\item[\rm (i)]
\begin{equation}\label{eq:hilbert-relative-trace}
  \Cor(\lambda_q,\nu_y)[f]
  =\RO_f(0)+
  \sum_{[0]\ne[w]\in T(F)\backslash V(F)}\RO_f(w).
\end{equation}
\item[\rm (ii)] For $w\ne 0$,
\begin{equation}\label{eq:RO-nonzero}
  \RO_f(w)
  =\int_{T(\Adele_F)\times G(\Adele_F)}
  f\bigl(g,gy+l^{-1}t^{-1}w-l^{-1}\xi\bigr)\,dt\,dg.
\end{equation}
\item[\rm (iii)] The zero-orbit term is
\begin{equation}\label{eq:RO-zero}
  \RO_f(0)
  =\int_{G(\Adele_F)}f\bigl(g,gy-l^{-1}\xi\bigr)\,dg.
\end{equation}
\end{enumerate}
\end{prop}

\begin{proof}
By \eqref{eq:cor-kernel} and \eqref{eq:cor-definition},
writing $\gamma=(\delta,w)\in G(F)\ltimes V(F)$, we have
\[
  \Cor(\lambda_q,\nu_y)[f]
  =\int_{[T]}\int_{[G]}
  \sum_{w\in V(F)}\sum_{\delta\in G(F)}
  f\bigl(q^{-1}(t^{-1}\delta g,
  t^{-1}w+t^{-1}\delta gy)\bigr)
  \,d\bar g\,d\bar t.
\]
Let $\mathcal D$ be a measurable fundamental domain
for $G(F)$ in $G(\Adele_F)$. Then we have
\begin{align*}
\Cor(\lambda_q,\nu_y)[f]
&=\int_{[T]}\sum_{w\in V(F)}\sum_{\delta\in G(F)}
  \int_{\mathcal D}
  f\bigl(q^{-1}(t^{-1}\delta g,
  t^{-1}w+t^{-1}\delta gy)\bigr)
  \,dg\,d\bar t\\
&=\int_{[T]}\sum_{w\in V(F)}\sum_{\delta\in G(F)}
  \int_{\delta\mathcal D}
  f\bigl(q^{-1}(t^{-1}g,t^{-1}w+t^{-1}gy)\bigr)
  \,dg\,d\bar t\\
&=\int_{[T]}\sum_{w\in V(F)}
  \int_{G(\Adele_F)}
  f\bigl(q^{-1}(t^{-1}g,t^{-1}w+t^{-1}gy)\bigr)
  \,dg\,d\bar t.
\end{align*}
We apply the change of variables $h=l^{-1}t^{-1}g$. Because of $q^{-1}=(l^{-1},-l^{-1}\xi)$, we have
\[
  \Cor(\lambda_q,\nu_y)[f]
  =\int_{[T]}\sum_{w\in V(F)}
  \int_{G(\Adele_F)}
  f\bigl(h,hy+l^{-1}t^{-1}w-l^{-1}\xi\bigr)
  \,dh\,d\bar t.
\]

Since $[T]$ has mass one, the $t$-independent term $w=0$ equals
\eqref{eq:RO-zero}. For $w\ne 0$, identifying $V$ with a one-dimensional
$E$-vector space shows that $(t-1)w=0$ forces $t=1$, so the $T(F)$-orbit
of $w$ has trivial stabilizer. Grouping nonzero vectors into
$T(F)$-orbits and unfolding each orbit against the $[T]$-integral yields
\eqref{eq:RO-nonzero} and proves \eqref{eq:hilbert-relative-trace}.
\end{proof}

For every finite place $v\ne v_1$, we define the Bowen ball test function as:
\[
  B_{G,v}=\SL(\Lambda_v),
  \qquad B_{V,v}=\Lambda_v,
  \qquad B_v=B_{G,v}\ltimes B_{V,v}.
\]
At the distinguished split place $v_1\mid p_1$, write $e_1=e_{v_1}=v_1(p_1)$. And
use the element $a_1$ from Section~\ref{sec:limit-measures};
then one Bowen
step has depth $e_1$ in the $V$-part and depth $2e_1$ in
the $G$-part. Define
\begin{align}
  B_{G,v_1}(\tau)
  &\coloneq\bigcap_{k=-\tau}^{\tau}a_1^k\SL(\Lambda_{v_1})a_1^{-k},
  \label{eq:BG-Bowen}\\
  B_{V,v_1}(\tau)
  &\coloneq\bigcap_{k=-\tau}^{\tau}a_1^k\Lambda_{v_1},
  \label{eq:BV-Bowen}
\end{align}
For fixed $\tau$ we omit the argument in $B_{G,v_1}(\tau)$ and
$B_{V,v_1}(\tau)$, and put $B_{v_1}=B_{G,v_1}\ltimes B_{V,v_1}$. Let $B_f$ be the restricted product of $B_v$, i.e. \[
B_{f}=\prod_v\ 'B_v.
\]
And we define $B_{G,f}$ and $B_{V,f}$ similarly.

At infinity, fix a relatively compact, open, $K_\infty$-invariant
identity neighborhood
\[
  B_\infty
  =\{(g,u):g\in B_{G,\infty},\ u\in B_{V,\infty}\}
  \subset P(F_\infty)
\]
under the coordinate identification $P=G\times V$, and \notanchor{bowen-test}set
\[
  B=B(\tau)=B_\infty B_f,
  \qquad f_\tau=\mathbf 1_{B(\tau)}.
\]
For $w\ne 0$, the relative orbital integral factors as
\begin{equation}\label{eq:orbital-factorization}
  \RO_{f_\tau}(w)=\RO_{f_\tau,\infty}(w)\RO_{f_\tau,f}(w),
\end{equation}
where
\begin{align*}
  \RO_{f_\tau,\infty}(w)&=\int_{T(F_\infty)\times G(F_\infty)}
  \mathbf 1_{B_\infty}\bigl(g,gy_\infty+l_\infty^{-1}t^{-1}w-l_\infty^{-1}\xi_\infty\bigr)\,dt\,dg,\\
  \RO_{f_\tau,f}(w)&=\int_{T(\Adele_{F,f})\times G(\Adele_{F,f})}
  \mathbf 1_{B_f}\bigl(g,gy_f+l_f^{-1}t^{-1}w-l_f^{-1}\xi_f\bigr)\,dt\,dg.
\end{align*}

For $w\ne 0$, the finite-adelic orbital integral $\RO_{f_\tau,f}(w)$
decomposes into two volume factors (for $G$ and $T$) and a counting function.

\begin{lem}\label{lem:exact-local-correlation-support}
Let $v$ be a finite place and $w_v\in V(F_v)$. Set
\[
  \mathscr G_v(w_v)
  =\{g_v\in B_{G,v}:
  g_vy_v+l_v^{-1}w_v-l_v^{-1}\xi_v\in B_{V,v}\}
\]
and
\begin{equation}\label{eq:local-y-stabilizer}
  H_{y,v}=\{h\in B_{G,v}:(h-1)y_v\in B_{V,v}\}.
\end{equation}
Then:
\begin{enumerate}
\item[\rm (i)] $\mathscr G_v(w_v)\ne\varnothing$
if and only if
\begin{equation}\label{eq:finite-additive-support}
  w_v\in\xi_v+l_vB_{V,v}-l_vB_{G,v}y_v.
\end{equation}
\item[\rm (ii)] For any $g_{0,v}\in\mathscr G_v(w_v)$,
we have
\[
  \mathscr G_v(w_v)=g_{0,v}H_{y,v}.
\]
In particular,
\[
  m_{G,v}(\mathscr G_v(w_v))=m_{G,v}(H_{y,v}).
\]
\end{enumerate}
\end{lem}

\begin{proof}
Part (i) follows from the definition of $\mathscr G_v(w_v)$.

For (ii), take any
$g_{0,v}\in\mathscr G_v(w_v)$. Since $B_{G,v}$ preserves $B_{V,v}$,
any $h\in B_{G,v}$ satisfies
\[
  g_{0,v}h\in\mathscr G_v(w_v)
  \quad\Longleftrightarrow\quad
  g_{0,v}(h-1)y_v\in B_{V,v}
  \quad\Longleftrightarrow\quad
  (h-1)y_v\in B_{V,v}.
\]
This proves (ii).
\end{proof}

Set
\[
  G(y_f,\tau)=G(\Adele_{F,f})\cap(e,y_f)B_f(e,y_f)^{-1}
  =\Bigl\{(h_v)_v\in\prod_{v<\infty}B_{G,v}:
    (h_v-1)y_v\in B_{V,v}\text{ for all }v<\infty\Bigr\}.
\]
We write $G(y_f)$ when $\tau$ is fixed. Its finite-adelic Haar measure is
\begin{equation}\label{eq:finite-geometric-factor}
  m_{G,f}(G(y_f))
  =m_{G,f}\!\left(
  G(\Adele_{F,f})\cap(e,y_f)B_f(e,y_f)^{-1}
  \right).
\end{equation}
By Lemma~\ref{lem:exact-local-correlation-support}, the local group fiber
has volume $m_{G,v}(H_{y,v})$. Multiplying the local formulas gives
\begin{equation}\label{H-G volume relation}
  m_{G,f}(G(y_f))=\prod_{v<\infty}m_{G,v}(H_{y,v}).
\end{equation}
For every $w\ne0$, the finite orbital integral is therefore
\begin{equation}\label{eq:finite-orbital-integral}
  \RO_{f_\tau,f}(w)=m_{G,f}(G(y_f))\int_{T(\Adele_{F,f})}
  \mathbf 1_{\xi_f+l_fB_{V,f}-l_fB_{G,f}y_f}(t_f^{-1}w)\,dt.
\end{equation}

\subsection{CM lattices and finite orbital integrals}\label{sec:cm-lattices}
\notanchor{cm-identification}To describe the support of the remaining finite-adelic torus integral
in terms of CM lattices, choose a $T$-equivariant $F$-linear isomorphism
$j_0:V\xrightarrow{\sim}E$. With $L_l$ as in Subsection~\ref{sec:split-normalization}, set
\begin{equation}\label{eq:base-CM-ideal}
  \mathfrak b=j_0(L_l),
  \qquad (\mathfrak b:\mathfrak b)=\OO=\OO(q).
\end{equation}
We use local generators of $\mathfrak b$ at the finite places.

\begin{lem}\label{lem:proper-base-ideal}
The proper $\OO$-ideal $\mathfrak b$ satisfies:
\begin{enumerate}
\item[\rm (i)] $\mathfrak b$ is invertible.
\item[\rm (ii)] There exists $\beta\in\Adele_{E,f}^{\times}$ such that
\begin{equation}\label{eq:beta-normalization}
  \widehat{\mathfrak b}=\beta\widehat\OO.
\end{equation}
\item[\rm (iii)] For $j_v'=\beta_v^{-1}j_{0,v}$, one has
$j_v'(l_v\Lambda_v)=\OO_v$ at every finite place $v$.
\end{enumerate}
\end{lem}

\begin{proof}
We prove this for a discrete valuation ring $R$. Let $J$ be a full lattice in a
quadratic \'etale $R$-algebra with multiplier ring $A=(J:J)$. 
Choose a
primitive non-zero-divisor in $J$; then one can extend it to an $R$-basis; now if a
primitive basis vector is a zero-divisor in the split case, then either the
other basis vector or their sum is a non-zero-divisor.
After scaling by
its inverse, write $J=R+R\theta$ with a primitive quadratic relation
\[
  A_0\theta^2+B_0\theta+C_0=0,
  \qquad (A_0,B_0,C_0)=R.
\]
Direct calculation gives
\[
  (J:J)=R+RA_0\theta,
  \qquad J(A_0\overline J)=R+RA_0\theta,
\]
so $J$ is invertible over its multiplier order.

Applying this at every finite place to \eqref{eq:base-CM-ideal} and
choosing unit generators at almost all places yields
\eqref{eq:beta-normalization}. Part~(iii) follows from the definition of
$L_l$.
\end{proof}

Set
\begin{equation}\label{eq:normalized-affine-centers}
  x_v'\coloneq j_v'(\xi_v),
  \qquad z_v'\coloneq j_v'(l_vy_v),
\end{equation}
with $x'=(x_v')_{v<\infty}$ and $z'=(z_v')_{v<\infty}$.
By \eqref{eq:translated-affine-annihilator} and Lemma~\ref{lem:proper-base-ideal},
\[
 \mathfrak n(q)=\{a\in\OO_F:ax'\in\widehat\OO\}.
\]
Subscripts $x$ below refer to the normalized datum $x'$. Define the integral $\OO_E$-ideal
\begin{equation}\label{eq:maximal-order-denominator}
  \mathfrak J_x=\{z\in\OO_E:zx'\in\widehat\OO_E\},
  \qquad
  \mathfrak J_{x,v}=\{z_v\in\OO_{E,v}:z_vx_v'\in\OO_{E,v}\},
\end{equation}
so that $\Nm(\mathfrak J_x)=\prod_v|\OO_{E,v}/\mathfrak J_{x,v}|$.
The denominator of $x'$ relative to the maximal order is the integral $F$-ideal
\begin{equation}\label{eq:new-denominator}
 \mathfrak m=\mathfrak J_x\cap\OO_F=\{a\in\OO_F:ax'\in\widehat\OO_E\}.
\end{equation}
The inclusions $\mathfrak f\widehat\OO_E\subseteq\widehat\OO\subseteq\widehat\OO_E$ give
\begin{equation}\label{eq:denominator-inclusions}
 \mathfrak f\mathfrak m\subseteq\mathfrak n(q)\subseteq\mathfrak m.
\end{equation}
We define
\begin{align}
  K_{x,v}&=\{u\in\OO_v^\times:(u-1)x_v'\in\OO_v\},
  &K_x&=\prod_{v<\infty}K_{x,v}, \label{eq:Kx}\\
  K_x^{(1)}&=K_x\cap\Adele_{E,f}^{(1)}. \label{eq:Kx-one}
\end{align}

For $v\ne v_1$ (and for $v=v_1$ when $\tau=0$), applying $j_v'$ to
\eqref{eq:finite-additive-support} gives the compact set
\begin{equation}\label{eq:normalized-local-support}
  \mathcal L_v(x,y,\tau)
  =x_v'+\OO_v-\SL_{\OO_{F,v}}(\OO_v)z_v'.
\end{equation}
This set is $K_{x,v}$-stable by the identity
\[
  \operatorname{GL}_{\OO_{F,v}}(M)h+M
  =\SL_{\OO_{F,v}}(M)h+M
\]
for any rank-two $\OO_{F,v}$-lattice $M$ and $h\in M\otimes_{\OO_{F,v}}F_v$,
since after clearing denominators $\SL_2(\OO_{F,v}/\mathfrak p_v^n)$
acts transitively on primitive columns.

\begin{lem}\label{lem:centered-split-support}
Suppose that $q=(l,\xi)\in P(\Adele_F)$ satisfies
\begin{equation}\label{eq:exact-affine-split-form}
  (q^{(v_1)})^{-1}T(F_{v_1})q^{(v_1)}
  =A_1\subset G(F_{v_1})\ltimes\{0\}.
\end{equation}
Then the following statements hold.
\begin{enumerate}
\item[\rm (i)] $\xi_{v_1}=x_{v_1}'=0$ and
$\OO_{v_1}=\OO_{E,v_1}$.

\item[\rm (ii)] For $y\in V(\Adele_F)$, we have
\[
    (R_{a_1})_*\nu_y=\nu_y
    \quad\Longleftrightarrow\quad
    y_{v_1}=0
    \quad\Longleftrightarrow\quad
    z_{v_1}'=0.
\]
\end{enumerate}
\end{lem}

\begin{proof}
For $t\in T(F_{v_1})$, the vector coordinate of
$(q^{(v_1)})^{-1}(t,0)q^{(v_1)}$ is
\[
    (l_{v_1}^{-1}tl_{v_1}-1)
    l_{v_1}^{-1}\xi_{v_1}.
\]
By \eqref{eq:exact-affine-split-form}, this vanishes for every $t\in T(F_{v_1})$.
Since $A_1$ has no nonzero fixed vector in
$V(F_{v_1})$, we obtain $\xi_{v_1}=0$ and hence
$x_{v_1}'=0$.

Since $E_{v_1}$ is commutative and
$l_{v_1}^{-1}\iota(T(F_{v_1}))l_{v_1}=A_1$,
the algebra $l_{v_1}^{-1}\iota(E_{v_1})l_{v_1}$
centralizes $A_1$. Both this algebra and the diagonal
algebra have dimension two over $F_{v_1}$, so they
coincide. By definition,
\[
\OO_{v_1}
=\{a\in E_{v_1}:
l_{v_1}^{-1}\iota(a)l_{v_1}\Lambda_{v_1}
\subseteq\Lambda_{v_1}\}.
\]
For a chosen basis of $\Lambda_{v_1}$, the diagonal matrices preserving $\Lambda_{v_1}$ are precisely those with entries in $\OO_{F,v_1}$. Thus $\OO_{v_1}$
corresponds to the maximal order
$\OO_{F,v_1}\times\OO_{F,v_1}$ of the split algebra
$E_{v_1}$. This gives $\OO_{v_1}=\OO_{E,v_1}$, proving (i).

For (ii), recall that $\nu_y$ is the pushforward of
$m_G$ under the continuous section
$[g]\mapsto[(g,gy)]$ of $\pi$.
Suppose that $(R_{a_1})_*\nu_y=\nu_y$. Since
\[
    (R_{a_1})_*\nu_y=\nu_{a_1^{-1}y},
\]
we have $\nu_y=\nu_{a_1^{-1}y}$.
As $m_G$ has full support, the continuous sections
\[
    [g]\mapsto[(g,gy)],\qquad
    [g]\mapsto[(g,ga_1^{-1}y)]
\]
have the same closed image. Since each section meets
each fiber of $\pi$ at exactly one point, we obtain
\[
    [(1,y)]=[(1,a_1^{-1}y)].
\]

So $a_1^{-1}y-y\in V(F)$.
Since $a_1$ is trivial outside $v_1$, this rational
vector must be zero.
As $a_1$ has no nonzero fixed vector at $v_1$,
we obtain $y_{v_1}=0$.
Conversely, $y_{v_1}=0$ implies $a_1^{-1}y=y$.
Since $z'_{v_1}=j'_{v_1}(l_{v_1}y_{v_1})$
by \eqref{eq:normalized-affine-centers},
and both $j'_{v_1}$ and $l_{v_1}$ are isomorphisms,
we have $y_{v_1}=0$ if and only if $z'_{v_1}=0$.
\end{proof}

Whenever $\tau>0$, we assume \eqref{eq:exact-affine-split-form} and
$y_{v_1}=0$.

Since $a_1$ is supported at $v_1$, the condition $y_{v_1}=0$ implies
$(R_{a_1})_*\nu_y=\nu_y$, and Lemma~\ref{lem:centered-split-support}
yields
$x_{v_1}'=z_{v_1}'=0$ and $\OO_{v_1}=\OO_{E,v_1}$. Under the split
identification $E_{v_1}=F_{v_1}\times F_{v_1}$, the unit part of $p_1$
preserves $\OO_{E,v_1}$. The intersections of the two coordinate lattices
have depth $e_1\tau$, so the local Bowen support at $v_1$ is
\begin{equation}\label{eq:split-Bowen-support}
  \bigcap_{k=-\tau}^{\tau}
  (\varpi_{v_1}^{e_1},\varpi_{v_1}^{-e_1})^k\OO_{E,v_1}
  =\varpi_{v_1}^{e_1\tau}\OO_{E,v_1}.
\end{equation}

\notanchor{finite-support}For $\tau>0$, define $\mathcal L_{v_1}(x,y,\tau)$ to be the set in
\eqref{eq:split-Bowen-support}. For all $\tau\geq 0$, put
$\mathcal L_f(x,y,\tau)=\prod_{v<\infty}\mathcal L_v(x,y,\tau)$,
with the other local supports given by \eqref{eq:normalized-local-support}.

\begin{cor}\label{cor:finite-RO-expansion}
Let $w\in V(F)\setminus\{0\}$ and let $\beta$ be
chosen as in Lemma~\ref{lem:proper-base-ideal}.
For $\tau>0$, assume
\eqref{eq:exact-affine-split-form} and $y_{v_1}=0$.
Then
\begin{equation}\label{eq:finite-RO-count}
  \begin{aligned}
  \RO_{f_\tau,f}(w)
  ={}&m_{G,f}(G(y_f))m_{T,f}(K_x^{(1)})\\
  &\times\#\left\{[t]\in T(\Adele_{F,f})/K_x^{(1)}:
      \beta^{-1}j_0(t^{-1}w)
      \in\mathcal L_f(x,y,\tau)\right\}.
  \end{aligned}
\end{equation}
\end{cor}

\begin{proof}
By \eqref{eq:normalized-local-support} and
\eqref{eq:split-Bowen-support}, we have
\[
    j'_v(\xi_v+l_vB_{V,v}-l_vB_{G,v}y_v)
    =\mathcal L_v(x,y,\tau)
\]
at every finite place $v$. Hence by \eqref{eq:finite-orbital-integral},
\[
    \RO_{f_\tau,f}(w)
    =m_{G,f}(G(y_f))
    \int_{T(\Adele_{F,f})}
    \mathbf 1_{\mathcal L_f(x,y,\tau)}
    \bigl(\beta^{-1}j_0(t_f^{-1}w)\bigr)\,dt_f.
\]

For $u\in K_{x,v}\cap E_v^{(1)}$, multiplication
by $u$ preserves $\OO_v$, has determinant one,
and satisfies $(u-1)x'_v\in\OO_v$.
Thus it preserves the set in
\eqref{eq:normalized-local-support}.
At $v_1$ when $\tau>0$, it also preserves
$\varpi_{v_1}^{e_1\tau}\OO_{E,v_1}$.
Consequently, $\mathcal L_f(x,y,\tau)$ is
$K_x^{(1)}$-stable.

The integrand is therefore constant on each coset
of $K_x^{(1)}$. Since each such coset has measure
$m_{T,f}(K_x^{(1)})$, we obtain
\eqref{eq:finite-RO-count}.
\end{proof}

\subsection{Archimedean norm constraints}\label{sec:arch-norms}

\notanchor{disc-F}Write $D_F=\operatorname{disc}(F/\Q)>0$.
For each real embedding $\sigma$, write $V_\sigma=V\otimes_{F,\sigma}\R$ and
$E_\sigma=E\otimes_{F,\sigma}\R$. We use $\|\cdot\|_\sigma$ for the standard Euclidean norm on $V_\sigma$ and equip $V_\sigma$ with the standard Lebesgue measure.

For a finite idele $a\in\Adele_{E,f}^{\times}$, we also write
\begin{equation}\label{eq:finite-absolute-norm}
  \Nm(a)=\prod_{v<\infty}|N(a_v)|_v^{-1}.
\end{equation}

It is easy to check that the norm is unchanged by multiplication by elements of $K_x$.
Let $F_+^\times$ be the group of totally positive elements of
$F^\times$. Also set $\OO_{F,+}^\times=\OO_F^\times\cap F_+^\times$,
$F_{\infty,+}^\times=\prod_\sigma\R_{>0}$. 

\notanchor{eta}Let
\[
    \eta_{E/F}:F^\times\backslash\Adele_F^\times
    \longrightarrow\{\pm1\}
\]
be the quadratic Hecke character associated with
$E/F$ by Artin reciprocity.
For each finite place $v$, write
\[
    \eta_{E/F}(v)=
    \begin{cases}
        1,& v\text{ splits in }E,\\
        -1,& v\text{ is inert in }E,\\
        0,& v\text{ ramifies in }E.
    \end{cases}
\]
For integral $F$-ideals we extend $\eta_{E/F}$ completely multiplicatively, with
\[
 \eta_{E/F}(\mathfrak p_v)=\eta_{E/F}(v),\qquad \eta_{E/F}(\OO_F)=1.
\]
\begin{lem}\label{lem:archimedean-norm-discriminant}
Let $j_{0,\sigma}:V_\sigma\to E_\sigma$ be the
isomorphism induced by $j_0$. Then:
\begin{enumerate}
\item[\rm (i)] For each real embedding
$\sigma:F\hookrightarrow\R$, there exists
$\rho_\sigma>0$ such that
\begin{equation}\label{eq:coordinate-norm-similitude}
  N(j_{0,\sigma}(w))
  =\rho_\sigma\|l_\sigma^{-1}w\|_\sigma^2
  \qquad(w\in V_\sigma).
\end{equation}

\item[\rm (ii)] We have
\begin{equation}\label{eq:rho-product}
  \prod_\sigma\rho_\sigma
  =c_{F,\Lambda}\Nm(\beta)\Delta^{1/2},
\end{equation}
where
\[
  c_{F,\Lambda}
  =\frac{2^{-d}D_F}
  {\operatorname{covol}_{V(F_\infty)}(\Lambda)}.
\]
\end{enumerate}
\end{lem}

\begin{proof}
Recall that $q=q^0\eta=(l,\xi)$, where $\eta$
is trivial at the archimedean places by
Lemma~\ref{lem:bounded-split-normalization}.
Hence $l_\infty=g_\infty$ and $\xi_\infty=0$.
In particular,
\[
    l_\infty^{-1}T(F_\infty)l_\infty=K_\infty.
\] By the $T$-equivariance of $j_0$, the quadratic form
\[
    v\longmapsto |j_{0,\sigma}l_\sigma(v)|^2
\]
is invariant under $\operatorname{SO}(2)$.
It is therefore a positive scalar multiple of
$\|v\|_\sigma^2$, proving (i).

By (i), we have
\[
    |\det_{\R}(j_{0,\sigma}l_\sigma)|=\rho_\sigma.
\]
Since $j_0l_\infty$ maps $l_\infty^{-1}L_l$ onto
$\mathfrak b$, it follows that
\[
    \prod_\sigma\rho_\sigma
    =\frac{\operatorname{covol}(\mathfrak b)}
    {\operatorname{covol}(l_\infty^{-1}L_l)}.
\]
By \eqref{eq:base-CM-ideal}, we have
$\widehat L_l=l_f\widehat\Lambda$.
Since $l\in G(\Adele_F)$ has determinant one
at every place,
\[
    \operatorname{covol}(l_\infty^{-1}L_l)
    =\operatorname{covol}(L_l)
    =\operatorname{covol}(\Lambda).
\]
Similarly, by \eqref{eq:beta-normalization},
\[
    \operatorname{covol}(\mathfrak b)
    =\Nm(\beta)\operatorname{covol}(\OO).
\]
The discriminant identity
$|\operatorname{disc}_{\Z}(\OO)|
=D_F^2\Delta$ gives
\[
    \operatorname{covol}(\OO)
    =2^{-d}D_F\Delta^{1/2}.
\]
Combining these identities proves (ii).
\end{proof}

For $u\in F_{\infty,+}^\times$, choose $c_u\in (E\otimes_F F_\infty)^\times$
with $N(c_u)=u$. Extending $j_0$ to $F_\infty$, define
\begin{equation}\label{eq:archimedean-weight}
  W_{B,\infty}(u)
  =\int_{T(F_\infty)\times G(F_\infty)}
  \mathbf 1_{B_\infty}\!\left(
  g,gy_\infty+l_\infty^{-1}t^{-1}j_0^{-1}(c_u)
  \right)\,dt_\infty\,dg_\infty.
\end{equation}
The integral is independent of $c_u$ by $T(F_\infty)$-invariance. If
$u=N(c)$ for $c\in E^\times$, we may take $c_u=c_\infty$.

Since $B_\infty$ is relatively compact, for each real
embedding $\sigma$ we may choose $R_{G,\sigma},R_{V,\sigma}>0$
such that\[
e^{-R_{G,\sigma}/2}\|w\|_\sigma
\leq \|g_\sigma w\|_\sigma
\leq e^{R_{G,\sigma}/2}\|w\|_\sigma
\]
for all $g\in B_{G,\infty}$ and $w\in V_\sigma$, and
$\|v_\sigma\|_\sigma\le R_{V,\sigma}$ for every
$v\in B_{V,\infty}$. 

Let
\begin{align}
  X_{\min,\sigma}
  &=\max\{e^{-R_{G,\sigma}/2}\|y_\sigma\|_\sigma
  -R_{V,\sigma},0\}, \label{eq:Xmin}\\
  X_{\max,\sigma}
  &=e^{R_{G,\sigma}/2}\|y_\sigma\|_\sigma
  +R_{V,\sigma}. \label{eq:Xmax}
\end{align}

\begin{lem}\label{lem:archimedean-norm-box}
The following hold.
\begin{enumerate}
\item[\rm (i)] If $w\in V(F)\setminus\{0\}$ satisfies
$\RO_{f_\tau,\infty}(w)>0$, then
\begin{equation}\label{eq:arch-vector-annulus}
  X_{\min,\sigma}
  \leq\|l_\sigma^{-1}w_\sigma\|_\sigma
  \leq X_{\max,\sigma}
  \qquad(\sigma:F\hookrightarrow\R).
\end{equation}
\item[\rm (ii)] The support of $W_{B,\infty}$ is contained in
\begin{equation}\label{eq:arch-norm-box}
  F_{\infty,+}^\times\cap\prod_\sigma
  [\rho_\sigma X_{\min,\sigma}^2,
  \rho_\sigma X_{\max,\sigma}^2].
\end{equation}
\end{enumerate}
\end{lem}

\begin{proof}
Since $\xi_\infty=0$ and
$l_\sigma^{-1}T(F_\sigma)l_\sigma$
preserves the Euclidean norm, a nonzero orbital integral
implies
\[
  \left|\|l_\sigma^{-1}w_\sigma\|_\sigma
  -\|g_\sigma y_\sigma\|_\sigma\right|
  \leq R_{V,\sigma}
\]
for some $g\in B_{G,\infty}$. By our choice of
$R_{G,\sigma}$, we have
\[
  e^{-R_{G,\sigma}/2}\|y_\sigma\|_\sigma
  \leq\|g_\sigma y_\sigma\|_\sigma
  \leq e^{R_{G,\sigma}/2}\|y_\sigma\|_\sigma.
\]
Combining these inequalities gives (i).
For (ii), apply the same inequalities to $w=j_0^{-1}(c_u)\in V(F_\infty)$
when $W_{B,\infty}(u)>0$, and use \eqref{eq:coordinate-norm-similitude}.
\end{proof}

\subsection{Theta averages, Bowen volumes and the zero orbit}\label{sec:theta-averages}
For a nonnegative compactly supported function $\phi$ on $V(\Adele_F)$,
define
\begin{equation}\label{eq:theta-function}
  \Theta_\phi(g_0,v_0)
  =\sum_{w\in V(F)}
  \phi(g_0^{-1}(w-v_0)).
\end{equation}
It is left $P(F)$-invariant. For $f\ge0$ on $P(\Adele_F)$ put
\begin{equation}\label{eq:theta-test-function}
 \psi_{f,y}(w)=\int_{G(\Adele_F)}f(g,gy+w)\,dg.
\end{equation}
\begin{prop}\label{prop:theta-correlation}
For every nonnegative compactly supported test function $f$ and every
probability measure $\alpha_1$ on $X_1$, one has
\begin{equation}\label{eq:theta-correlation}
 \Cor(\alpha_1,\nu_y)[f]=\alpha_1(\Theta_{\psi_{f,y}}),
\end{equation}
where the equality is understood in $[0,+\infty]$.
\end{prop}

\begin{proof}
Tonelli's theorem justifies the unfolding. For $h_1=(g_0,v_0)$ and $\gamma=(\gamma_0,w)$,
\[
 h_1^{-1}\gamma(g,gy)=
 \bigl(g_0^{-1}\gamma_0g,\
       (g_0^{-1}\gamma_0g)y+g_0^{-1}(w-v_0)\bigr).
\]
Unfolding the sum over $\gamma_0\in G(F)$ and changing the $G$-variable
proves \eqref{eq:theta-correlation}.
\end{proof}

For the group factor of the Bowen test at $v_1$, set
\begin{equation}\label{eq:G-Bowen-volume}
  b(\tau)=m_{G,v_1}(B_{G,v_1}(\tau)).
\end{equation}
With $m_{G,v_1}(\SL_2(\OO_{F,v_1}))=1$, we have $b(0)=1$, since the
group factor is $\SL_2(\OO_{F,v_1})$ at $\tau=0$. For $\tau>0$, reduction
modulo $\mathfrak p_{v_1}^{2e_1\tau}$ gives
\begin{equation}\label{eq:G-Bowen-volume-explicit}
  b(\tau)=\frac{q_{v_1}^{1-4e_1\tau}}{q_{v_1}+1}
  <q_{v_1}^{-4e_1\tau}.
\end{equation}

\begin{prop}\label{prop:zero-orbit-removal}
Along a rank-one sequence satisfying \hypref{H2}--\hypref{H4}, we have
$\RO_{f_\tau}(0)=0$ for all sufficiently large $i$, uniformly for $y$ in any
fixed compact subset of $V(\Adele_F)$ and for all $\tau\in\Z_{\ge 0}$.
\end{prop}

\begin{proof}
By \eqref{eq:RO-zero}, a nonzero value of $\RO_{f_\tau}(0)$ forces
\[
  l_f^{-1}\xi_f\in -B_{V,f}+B_{G,f}y_f.
\]
The right-hand side is contained in a fixed compact subset of
$V(\Adele_{F,f})$, as increasing $\tau$ only shrinks its $v_1$-component.
Any compact subset of $V(\Adele_{F,f})$ has a common nonzero denominator
ideal; if $l_f^{-1}\xi_f$ remained in this set, that fixed ideal would
lie in $\mathfrak n(q_i)$, contradicting the divergence of
$\Nm(\mathfrak n(q_i))$ guaranteed by \hypref{H2} and
\eqref{eq:split-normalization-comparison}.
\end{proof}

\subsection{Class groups and the base packet mass}\label{sec:class-groups}
\notanchor{pic}For any multiplier order $\OO$, we define its ordinary ideal class group and
norm-one subgroup by
\[
 \Pic(\OO)=E^\times\backslash\Adele_{E,f}^\times/\widehat\OO^\times,
 \qquad
 \Pic^1(\OO)=\operatorname{im}(\Adele_{E,f}^{(1)}\to\Pic(\OO)).
\]
Write $h(\OO)=|\Pic(\OO)|$ and let $\jmath$ be the CM involution i.e. the nontrivial element in $\mathrm{Gal}(E/F)$.
Set
\begin{equation}\label{eq:packet-unit-indices}
  K_{\OO}^{(1)}=\widehat\OO^{\times}\cap\Adele_{E,f}^{(1)}.
\end{equation}

Set $\Gamma_{\OO}=F_+^\times\cap N(\widehat\OO^\times)$.

\begin{lem}\label{lem:base-genus-and-mass}
With $\Gamma_{\OO}$ as above, we have:
\begin{enumerate}
\item[\rm (i)] $\Pic^1(\OO)=(1-\jmath)\Pic(\OO)$.
\item[\rm (ii)] The packet mass satisfies
\begin{equation}
 m_{T,f}(K_{\OO}^{(1)})
  =\frac{|\OO^\times\cap E^{(1)}|}
  {[\Gamma_{\OO}:N(\OO^\times)]|\Pic^1(\OO)|}
 \leq\frac{|\OO^\times\cap E^{(1)}|}{h(\OO)}
  [\Pic(\OO):\Pic^1(\OO)].
  \label{eq:base-packet-mass-class}
\end{equation}
\end{enumerate}
\end{lem}

\begin{proof}
By Hilbert's Theorem~90
\cite[Chapter~II, Corollary~1.23; Chapter~III, Proposition~1.1]{MilneCFT},
$\Pic^1(\OO)=(1-\jmath)\Pic(\OO)$: every
element $a/\bar a$ has norm one, and conversely every
$\alpha\in\Adele_{E,f}^{(1)}$ can be written locally as
$\alpha_v=b_v/\bar b_v$, with $b_v\in\OO_{E,v}^\times$ at almost all
finite places.

The Hasse norm theorem
\cite[Chapter~VIII, Theorem~3.1]{MilneCFT} yields an exact sequence
\[
  1\longrightarrow\Gamma_{\OO}/N(\OO^\times)
  \longrightarrow E^{(1)}\backslash\Adele_{E,f}^{(1)}/K_{\OO}^{(1)}
  \longrightarrow\Pic^1(\OO)\longrightarrow 1,
\]
where the first arrow sends $\gamma\in\Gamma_{\OO}$ to the class of
$c_f^{-1}k$ for $k\in\widehat\OO^\times$ and $c\in E^\times$ with
$N(k)=N(c)=\gamma$. Since every double coset has stabilizer $\OO^\times\cap E^{(1)}$, probability normalization gives \eqref{eq:base-packet-mass-class}.
\end{proof}

\subsection{The invariant map and ideal sums}\label{sec:invariant-FM}
To express the orbit count in terms of ideals, define
\begin{align}
  J(\OO,x)&=\Adele_{E,f}^{\times}/K_x, \label{eq:level-ideals}\\
  \Pic(\OO,x)&=E^\times\backslash\Adele_{E,f}^{\times}/K_x, \label{eq:level-pic}\\
  \Pic^1(\OO,x)&=\operatorname{im}\!\left(
  \Adele_{E,f}^{(1)}\longrightarrow\Pic(\OO,x)\right). \label{eq:norm-one-pic}
\end{align}
As in \cite[Definition~5.1]{Khayutin21}, $J(\OO,x)$ is the group of
invertible fractional $\OO$-ideals with the level structure determined
by $x'$. Write $[a]$ for the image of $aK_x\in J(\OO,x)$ in
$\Pic(\OO,x)$. Following \cite[Definition~2.14(2)--(3)]{Khayutin21},
$\Pic^1(\OO,x)$ is the image of the norm-one finite ideles, coinciding
with the principal genus subgroup in the rank-one maximal-order case.
For $x'=0$ these are the ordinary class groups defined above.

\notanchor{ideal-support}For the fixed datum and test function, put
\[
  \mathcal S=\{aK_x\in J(\OO,x):
  a\in\mathcal L_f(x,y,\tau)\cap\Adele_{E,f}^\times\}.
\]
Following \cite[Definition~5.2]{Khayutin21}, every
$w_f\in T(\Adele_{F,f})V(F)\setminus\{0\}$ can be written as
$w_f=t_f^{-1}w$ with $t_f\in\Adele_{E,f}^{(1)}$ and $0\ne w\in V(F)$.
Define
\begin{equation}\label{eq:base-ideal-invariant}
  \operatorname{inv}(w_f)
  =\beta^{-1}j_0(w_f)K_x\in J(\OO,x),
\end{equation}
and set
\begin{equation}\label{eq:unit-lattice}
  U_x=N(K_x),
  \qquad
  \Gamma_x=F_+^\times\cap U_x\subseteq\OO_{F,+}^\times,
\end{equation}
using the diagonal embedding into $\Adele_{F,f}^\times$.

\begin{prop}\label{prop:invariant-parametrization}
The invariant map has the following properties:
\begin{enumerate}
\item[\rm (i)] Its image consists precisely of the classes
$aK_x\in J(\OO,x)$ satisfying
\begin{equation}\label{eq:accessible-class-condition}
  [\beta a]\in\Pic^1(\OO,x).
\end{equation}
\item[\rm (ii)] For every $aK_x$ satisfying
\eqref{eq:accessible-class-condition}, the intersection
$F_+^\times\cap N(\beta a)U_x$ is nonempty; for any element $u_a$
in this intersection,
\begin{equation}\label{eq:unit-coset}
  F_+^\times\cap N(\beta a)U_x=u_a\Gamma_x.
\end{equation}
\item[\rm (iii)] Choose $u_a$ for each such $aK_x$. The cosets $u_a\Gamma_x$ parametrize
the $K_x^{(1)}$-orbits in the accessible support via the bijection
\begin{equation}\label{eq:invariant-orbit-parametrization}
  K_x^{(1)}\backslash
  \bigl((\beta^{-1}E^\times\Adele_{E,f}^{(1)})
  \cap\mathcal L_f(x,y,\tau)\bigr)
  \ \xrightarrow{\ \sim\ }\
  \coprod_{\substack{aK_x\in\mathcal S\\
      [\beta a]\in\Pic^1(\OO,x)}}u_a\Gamma_x,
\end{equation}
sending the class of $z=\beta^{-1}c\alpha$, with $c\in E^\times$ and
$\alpha\in\Adele_{E,f}^{(1)}$, to $(zK_x,N(c))$.
\item[\rm (iv)] The group $\Gamma_x$ has finite index in
$\OO_{F,+}^\times$ and hence maps to a full lattice of rank $d-1$ under
the logarithmic embedding.
\end{enumerate}
\end{prop}

\begin{proof}
We write $c=j_0(w)\in E^\times$; then
$\beta^{-1}c_ft_f^{-1}$ lies in $\beta^{-1}E^\times\Adele_{E,f}^{(1)}$. It follows that its ideal class satisfies \eqref{eq:accessible-class-condition}.

Conversely, \eqref{eq:accessible-class-condition} means that $\beta a=c_f\alpha k$
for some $c\in E^\times$, $\alpha\in\Adele_{E,f}^{(1)}$,
and $k\in K_x$. Taking $w=j_0^{-1}(c)$ and
$t_f=\alpha^{-1}$, we have
\[
  \beta^{-1}j_0(t_f^{-1}w)=ak^{-1}.
\]
Hence $\operatorname{inv}(t_f^{-1}w)=aK_x$.

Taking norms in $\beta a=c_f\alpha k$ gives
\[
N(c)=N(\beta a)N(k)^{-1}
\in F_+^\times\cap N(\beta a)U_x.
\]
Thus the intersection is nonempty. Fix an element
$u_a$ in this intersection. For $u\in F_+^\times$,
we have
\[
u\in N(\beta a)U_x
\quad\Longleftrightarrow\quad
u/u_a\in F_+^\times\cap U_x=\Gamma_x.
\]
This proves \eqref{eq:unit-coset}.

To prove~\eqref{eq:invariant-orbit-parametrization}, we note the map is well defined. Indeed, if $\beta^{-1}c\alpha=\beta^{-1}c'\alpha'$, then
$c'/c=\alpha(\alpha')^{-1}\in E^{(1)}$, so $N(c')=N(c)$. For
injectivity, if $z_1,z_2$ yield the same class in $J(\OO,x)$ and the
same norm generator, then $z_2=z_1k$ for some $k\in K_x$ with
$N(k)=N(z_2/z_1)=1$, so $k\in K_x^{(1)}$.

To prove surjectivity, take $u\in F_+^\times\cap N(\beta a)U_x$
and choose $k\in K_x$ with $u=N(\beta a)N(k)$ in
$\Adele_{F,f}^\times$. Because $u$ is a local norm at every finite place
and is totally positive, it is a local norm everywhere. By the Hasse
norm theorem for the cyclic extension $E/F$
\cite[Chapter~VIII, Theorem~3.1]{MilneCFT}, there exists $c\in E^\times$
with $N(c)=u$. Setting
$t_f=c_f(\beta ak)^{-1}\in\Adele_{E,f}^{(1)}$ constructs an accessible
vector mapping to $(aK_x,u)$.

For (iv), notice that $K_x\subset\widehat\OO^\times$. This implies
$U_x\subset\widehat\OO_F^\times$ and hence
$\Gamma_x\subset\OO_{F,+}^\times$. The scalar units in
$\OO_{F,+}^\times$ congruent to $1$ modulo $\mathfrak n(q)$ form a
finite-index subgroup lying in $K_x$, by
\eqref{eq:translated-affine-annihilator} and
Lemma~\ref{lem:proper-base-ideal}. Their squares lie in $\Gamma_x$, since $N(\varepsilon)=\varepsilon^2$. Dirichlet's unit theorem \cite[Chapter~I, Theorem~7.3]{NeukirchANT} shows that $\Gamma_x$ has finite index and rank $d-1$.
\end{proof}

For each $aK_x$ satisfying
\eqref{eq:accessible-class-condition} and each
$u\in u_a\Gamma_x$, since
$U_x\subseteq\widehat\OO_F^\times$,
the product formula gives
\begin{equation}\label{eq:norm-generator-product}
  \prod_\sigma\sigma(u)=\Nm(\beta a).
\end{equation}

Combining the invariant map with \eqref{eq:archimedean-weight} yields
the following identity.

\begin{prop}\label{prop:correlation-invariant-sum}
With $u_a$ chosen as in
Proposition~\ref{prop:invariant-parametrization},
we have
\begin{equation}
 \Cor(\lambda_q,\nu_y)[f_\tau]-\RO_{f_\tau}(0)
  ={}m_{T,f}(K_x^{(1)})m_{G,f}(G(y_f))
 \times
  \sum_{\substack{aK_x\in\mathcal S\\
  [\beta a]\in\Pic^1(\OO,x)}}
  \sum_{\gamma\in\Gamma_x}W_{B,\infty}(u_a\gamma).
  \label{eq:correlation-invariant-sum}
\end{equation}
\end{prop}

\begin{proof}
By \eqref{eq:hilbert-relative-trace}, \eqref{eq:orbital-factorization}, and
Corollary~\ref{cor:finite-RO-expansion}, we sum
$\RO_{f_\tau,\infty}(w)$ over the nonzero $T(F)$-orbits
and the corresponding cosets in
\eqref{eq:finite-RO-count}.
Choosing a representative $w$ of each orbit, the map
\[
  (w,t_f)\longmapsto\beta^{-1}j_0(t_f^{-1}w)
\]
identifies the summation set with the left-hand side
of \eqref{eq:invariant-orbit-parametrization}.
By \eqref{eq:archimedean-weight}, the corresponding
archimedean weights are $W_{B,\infty}(u_a\gamma)$.
This gives \eqref{eq:correlation-invariant-sum}.
\end{proof}

\subsection{A criterion for equidistribution}\label{sec:equidistribution-criterion}
We assume $r=1$. The following equidistribution criterion is a consequence of an entropy argument.

For an $a_1$-invariant probability
measure $\nu$, denote by $h_\nu(a_1)$ the
Kolmogorov--Sinai entropy of the right translation
by $a_1$. \notanchor{parameter-measure}For a probability measure $Q$ supported on a compact subset $C\subset V(\Adele_F)$, put
\notanchor{mixture-measure}$\nu_Q=\int_C\nu_y\,dQ(y)$.

\begin{prop}\label{prop:equidistribution-criterion}
Let $(\lambda_i)$ be a sequence of
toral packet measures satisfying \hypref{H1}--\hypref{H4}, and $\widetilde\lambda_i=(R_{\eta_i})_*\lambda_i$,
where $\eta_i$ is chosen as in
Lemma~\ref{lem:bounded-split-normalization}.

Assume the following property holds. For every relatively compact, open,
$K_\infty$-invariant identity neighborhood
$B_\infty=B_{G,\infty}\times B_{V,\infty}$,
every compact subset \(
C\subset\{y\in V(\Adele_F):y_{v_1}=y_{v_2}=0\},
\)
and every probability measure $Q$ supported on $C$,
we have
\begin{equation}\label{eq:equidistribution-criterion}
\limsup_{i\to\infty}
\Cor(\widetilde\lambda_i,\nu_Q)[f_\tau]
\ll_{F,\Lambda,C,B_\infty,v_1}
b(\tau)q_{v_1}^{-2e_1\tau}
\end{equation}
for all $\tau\in\Z_{\geq0}$.

Then $(\lambda_i)$ converges weakly to $m_1$ on $X_1$.
\end{prop}
\begin{proof}
By Lemma~\ref{lem:tightness-normalized}, the sequence
$(\widetilde\lambda_i)$ is tight. Let $\lambda$ be any subsequential
weak limit of $(\widetilde\lambda_i)$. It suffices to show that $\lambda=m_1$.

Fix $S$ as in Proposition~\ref{prop:finite-level-rigidity}
and suppose that $(p_{1,S})_*\lambda$ is not Haar.
By Lemma~\ref{lem:proper-component-lift}(ii),
we have $c_S>0$ in \eqref{eq:finite-level-mixture}.
Choose a compact subset
\[
  C\subseteq\{y\in V(\Adele_F):y_{v_1}=y_{v_2}=0\}
\]
such that $\mathsf P_S(C)>0$. Set
\[
  Q=\frac{\mathsf P_S|_C}{\mathsf P_S(C)},\qquad
  c_Q=c_S\mathsf P_S(C)>0.
\]
By \eqref{eq:finite-level-mixture}, we have
\begin{equation}\label{eq:criterion-measure-domination}
  \lambda^S
  \geq c_S\int_C\nu_y\,d\mathsf P_S(y)
  =c_Q\nu_Q.
\end{equation}

Fix $B_\infty$. By the Portmanteau theorem
\cite[Theorem~2.1]{Billingsley99}, the weak convergence
along the chosen subsequence gives
\begin{equation}\label{eq:criterion-portmanteau}
  \Cor(\lambda,\nu_Q)[f_\tau]
  \leq\liminf_{i\to\infty}
  \Cor(\widetilde\lambda_i,\nu_Q)[f_\tau].
\end{equation}
On the other hand, since $f_\tau$ is bi-$K_1^S$-invariant
and \eqref{eq:criterion-measure-domination} holds, we have
\begin{equation}\label{eq:criterion-self-correlation}
  c_Q\Cor(\nu_Q,\nu_Q)[f_\tau]
  \leq\Cor(\lambda^S,\nu_Q)[f_\tau]
  =\Cor(\lambda,\nu_Q)[f_\tau].
\end{equation}
Combining \eqref{eq:criterion-portmanteau}, \eqref{eq:criterion-self-correlation},
\eqref{eq:equidistribution-criterion} and \eqref{eq:G-Bowen-volume-explicit}, we obtain that
\[
  \Cor(\nu_Q,\nu_Q)[f_\tau]
  \ll_{C,S,c_Q}q_{v_1}^{-6e_1\tau}.
\]
Recall that $S_F$ is the set of places of $F$ above $S$.
Let $\nu_{Q,S}=(p_{1,S})_*\nu_Q$ and denote by
$B_S(\tau)$ the $S_F$-factor of $B(\tau)$.
Since $B(\tau)=B_S(\tau)K_1^S$, we have
\[
  (\nu_{Q,S}\otimes\nu_{Q,S})
  \bigl\{(x,z):z\in xB_S(\tau)\bigr\}
  \ll_{C,S,c_Q}q_{v_1}^{-6e_1\tau}.
\]
Using the same argument as in \cite[proof of Theorem~1.5,
(15)--(17), p.~2991]{Khayutin21}, we obtain
\begin{equation}\label{eq:criterion-entropy-lower}
  h_{\nu_{Q,S}}(a_1)\geq 3e_1\log q_{v_1}.
\end{equation}

On the other hand, every $y\in C$ satisfies $y_{v_1}=0$, so $\nu_y$ is
$a_1$-invariant and its dynamical system is isomorphic to the Haar
system on $G(F)\backslash G(\Adele_F)$. By the Haar entropy formula
\cite[\S7.2, Theorem~7.6(ii), and \S7.8]{EL10}, we have
$h_{\nu_y}(a_1)=2e_1\log q_{v_1}$. 

The entropy
decomposition formula \cite[\S3.5, (3.5a)]{EL10}, together with the
fact that entropy does not increase under factors, gives
\[
  h_{\nu_{Q,S}}(a_1)
  =\int_C h_{(p_{1,S})_*\nu_y}(a_1)\,dQ(y)
  \leq\int_C h_{\nu_y}(a_1)\,dQ(y)
  =2e_1\log q_{v_1},
\]
contradicting \eqref{eq:criterion-entropy-lower}.

Thus $(p_{1,S})_*\lambda$ is Haar for every $S$, whence $\lambda=m_1$. By
Lemma~\ref{lem:tightness-normalized}, we have $\lambda_i\to m_1$.
\end{proof}

We summarize what we did in Part I.

By Proposition~\ref{prop:rank-one-reduction} and Lemma~\ref{lem:bounded-split-normalization}, the problem reduces to the case $r=1$. Proposition~\ref{prop:equidistribution-criterion} reduces the proof of Theorem~\ref{thm:main} to establishing
\eqref{eq:equidistribution-criterion}. 

In Part~\ref{part:fourier}, we use the ideal sum in \eqref{eq:correlation-invariant-sum} to establish this bound under the additional hypothesis \hypref{H5}, whereas in Part~\ref{part:sieve} we use the theta average in \eqref{eq:theta-correlation}. Combining the Fourier--Mellin estimate with a positive-sieve argument removes the restriction \hypref{H5}. It follows that $\mu_i\to m_{r,K}$ by pushforward to $Y_{r,K}$.

\part{The Fourier--Mellin method}\label{part:fourier}

\section{Fourier--Mellin expansion and contour shift}

Using Khayutin's Fourier--Mellin method and the invariant parametrization
of Part~\ref{part:common}, we reduce the ideal sum
\eqref{eq:correlation-invariant-sum} via Perron's formula to a residue term
and critical-line integrals of modified Hecke $L$-functions. Write
$\mathcal L_f$ and $\mathcal L_v$ for $\mathcal L_f(x,y,\tau)$ and
$\mathcal L_v(x,y,\tau)$ throughout Part~\ref{part:fourier}.
The critical-line estimate uses the corrected norm-image bound of
Proposition~\ref{prop:packet-mass-and-norm-image}; see
Appendix~\ref{app:counterexample-principal-genus}.

\subsection{Norm characters}\label{sec:norm-characters}
Set
\[
  \Adele_F^1=\{a\in\Adele_F^\times:|a|_{\Adele_F}=1\},
  \qquad
  \Adele_E^1=\{a\in\Adele_E^\times:|a|_{\Adele_E}=1\},
\]
and\notanchor{idele-class-groups}
\[
  C_F=F^\times\backslash\Adele_F^\times,
  \qquad C_E=E^\times\backslash\Adele_E^\times,
  \qquad
  C_F^1=F^\times\backslash\Adele_F^1,
  \qquad C_E^1=E^\times\backslash\Adele_E^1.
\]
Denote by $N(C_E)$ and $N(C_E^1)$ the images of the idelic norm in $C_F$
and $C_F^1$, respectively. We also write $U_x$ from \eqref{eq:unit-lattice}
for its image in $C_F^1$ under $u\mapsto[(1_\infty,u)]$, and \notanchor{Cx}set
\[
  F_{\infty,+}^1
  =\Bigl\{(y_\sigma)_\sigma\in F_{\infty,+}^\times:
  \prod_\sigma y_\sigma=1\Bigr\},
  \qquad
  \mathcal C_x=N(C_E^1)/U_x,
  \qquad
  Q_x=\Pic(\OO,x)/\Pic^1(\OO,x).
\]

\notanchor{log-lattice}Set
\[
  H_0=\{h\in\R^d:\sum_\sigma h_\sigma=0\},
  \qquad \Lambda_x=\log\Gamma_x.
\]
\notanchor{dual-unit-lattice}Write
$\Lambda_x^\vee=\{\vartheta\in H_0^\vee:\langle\vartheta,\Lambda_x\rangle\subset\Z\}$
for the dual lattice.
We equip $H_0$ with its Euclidean measure $dh$
and write
$\operatorname{Reg}(\Gamma_x)
=\operatorname{covol}_{H_0}(\Lambda_x)$.
\begin{prop}\label{prop:norm-Arakelov-exact}
The group $\mathcal C_x$ satisfies the following properties:
\begin{enumerate}
\item[\rm (i)] There is an exact sequence of compact abelian groups
\begin{equation}\label{eq:norm-Arakelov-exact}
  1\longrightarrow F_{\infty,+}^1/\Gamma_x
  \longrightarrow \mathcal C_x
  \longrightarrow Q_x
  \longrightarrow 1.
\end{equation}
\item[\rm (ii)]
With the Haar measure induced by $dh$ on $H_0/\Lambda_x$ and counting measure on $Q_x$, we have
\[
  \operatorname{vol}(\mathcal C_x)
  =|Q_x|\operatorname{Reg}(\Gamma_x).
\]
\item[\rm (iii)] Pontryagin duality yields the exact sequence
\begin{equation}\label{eq:dual-Arakelov-exact}
  1\longrightarrow\widehat{Q_x}
  \longrightarrow\widehat{\mathcal C_x}
  \longrightarrow \Lambda_x^\vee
  \longrightarrow 1.
\end{equation}
\item[\rm (iv)] Every $\vartheta\in\Lambda_x^\vee$ has exactly $|Q_x|$ lifts
to $\widehat{\mathcal C_x}$.
\end{enumerate}
\end{prop}

\begin{proof}
Define a map $\mathcal C_x\to Q_x$ sending the class of $N(a)$,
for $a\in\Adele_E^1$, to the class of $a_f$. If $N(a')$ and $N(a)$
define the same class in $\mathcal C_x$, then after modifying $a'$ by an
element of $K_x$ there exists $b\in F^\times$ with
$N(a'a^{-1})=b$. Because $b$ is a local norm at every place and
$E/F$ is cyclic, the Hasse norm theorem
\cite[Chapter~VIII, Theorem~3.1]{MilneCFT} produces $c\in E^\times$ with
$N(c)=b$. Then $a'a^{-1}c^{-1}\in\Adele_E^{(1)}$, so $a'_f$ and
$a_f$ represent the same class in $Q_x$; hence the map is well defined.
Surjectivity holds because every finite idele extends at infinity to an
element of $\Adele_E^1$.

If $N(a)$ lies in the kernel, then $a_f=c\alpha k$ for some
$c\in E^\times$, $\alpha\in\Adele_{E,f}^{(1)}$, and $k\in K_x$. Dividing
by $N(c)$ and $N(k)$ shows that the class of $N(a)$ is represented by an
element of $F_{\infty,+}^1$, unique modulo $\Gamma_x$ of \eqref{eq:unit-lattice}.
This establishes \eqref{eq:norm-Arakelov-exact}.

The logarithm map induces an isomorphism
\[
  F_{\infty,+}^1/\Gamma_x\simeq H_0/\Lambda_x.
\]
By \eqref{eq:norm-Arakelov-exact}, we have
\[
  \operatorname{vol}(\mathcal C_x)
  =|Q_x|\operatorname{Reg}(\Gamma_x).
\]
This proves (ii).
Pontryagin duality \cite[Theorem~4.39]{Folland95}
gives \eqref{eq:dual-Arakelov-exact} and (iv).
\end{proof}

The homomorphism
\[
  t\longmapsto[((t^{1/d})_\sigma,1_f)],
  \qquad t>0,
\]
splits the absolute norm map on $N(C_E)$.
Hence
\[
  N(C_E)/U_x
  \simeq \mathcal C_x\times\R_{>0}.
\]
We extend each $\omega\in\widehat{\mathcal C_x}$
to $N(C_E)/U_x$ by setting
$\omega(c,t)=\omega(c)$.

\begin{proposition-definition}\label{prop:compatible-Hecke-character}
For each $\omega\in\widehat{\mathcal C_x}$:
\begin{enumerate}
\item[\rm (i)] The formula
\begin{equation}\label{eq:Xi-omega}
  \chi_\omega(z)=\omega\!\left(N(z)\right),
  \qquad z\in\Adele_E^\times,
\end{equation}
defines a unitary Hecke character of $E^\times\backslash\Adele_E^\times$,
trivial on $K_x$.
\item[\rm (ii)] Define $\vartheta_\omega\in\Lambda_x^\vee$ by
\begin{equation}\label{eq:infinity-frequency-sign}
  \omega([(e^h,1_f)])
  =e^{-2\pi i\langle\vartheta_\omega,h\rangle},
  \qquad h\in H_0.
\end{equation}
\item[\rm (iii)] The character $\omega$ extends from $N(C_E)$ to a
unitary Hecke character $\psi_\omega$ of $C_F$; there are precisely two
such extensions, differing by the quadratic character $\eta_{E/F}$.
\item[\rm (iv)] Either extension satisfies
\begin{equation}\label{eq:Artin-factorization}
  L_E(s,\chi_\omega)
  =L_F(s,\psi_\omega)L_F(s,\psi_\omega\eta_{E/F}).
\end{equation}
\end{enumerate}
\end{proposition-definition}

\begin{proof}
Pulling $\omega$ back along $N$ yields a unitary Hecke character
of $C_E$ trivial on $K_x$. By global Artin reciprocity
\cite[Chapter~V, Theorem~5.3(b)]{MilneCFT},
$C_F/N(C_E)\simeq\operatorname{Gal}(E/F)$. The character-extension
theorem and Pontryagin duality
\cite[Theorem~4.39 and Corollary~4.41]{Folland95} show that
restriction $\widehat C_F\to\widehat{N(C_E)}$ is surjective with kernel
$\{1,\eta_{E/F}\}$, giving exactly two extensions $\psi_\omega$ and
$\psi_\omega\eta_{E/F}$. For either extension,
$\chi_\omega=\psi_\omega\circ N$, and comparing local Euler
factors yields \eqref{eq:Artin-factorization}.
\end{proof}

\subsection{Modified Hecke \texorpdfstring{$L$}{L}-functions}\label{sec:modified-L}
\begin{definition}
For a unitary Hecke character $\chi$ of $E$ trivial on $K_x$ and
$\Re(s)>1$, define the modified Hecke $L$-function by
\begin{equation}\label{eq:level-Dirichlet-series}
  Z_{\beta\mathcal L_f}(s,\chi)
  =\sum_{aK_x\in\mathcal S}\chi_f(\beta a)\Nm(\beta a)^{-s},
\end{equation}
which is independent of representatives since $\chi_f$ is trivial on
$K_x$.
\end{definition}

Define $L_{\mathcal L_f}(s,\chi)$ by
\begin{equation}\label{eq:beta-factorization}
  Z_{\beta\mathcal L_f}(s,\chi)
  =\chi_f(\beta)\Nm(\beta)^{-s}L_{\mathcal L_f}(s,\chi).
\end{equation}
For each finite place $v$, put
\[
  Z_v(s,\chi_v)
  =\sum_{a_vK_{x,v}\subset\mathcal L_v\cap E_v^\times}
  \chi_v(a_v)|N(a_v)|_v^s.
\]
So we have $L_{\mathcal L_f}(s,\chi)=\prod_v Z_v(s,\chi_v)$ for $\Re(s)>1$.

Write $L_v(s,\chi_v)$ for the product of the Euler factors of $L_E(s,\chi)$
at places above $v$.
\notanchor{Sigma}Let $\Sigma$ consist of $v_1$, all dyadic places, and the finite places
where $\OO_v\ne\OO_{E,v}$, $K_{x,v}\ne\OO_{E,v}^\times$,
$x_v'\notin\OO_v$, $z_v'\notin\OO_v$, or $\mathcal L_v\ne\OO_{E,v}$.

\begin{prop}\label{prop:modified-standard-L}
The modified Euler factors satisfy:
\begin{enumerate}
\item[\rm (i)] For every $v\notin\Sigma$,
$Z_v(s,\chi_v)=L_v(s,\chi_v)$. Hence
\begin{equation}\label{eq:modified-standard-L}
  L_{\mathcal L_f}(s,\chi)
  =L_E(s,\chi)\prod_{v\in\Sigma}\mathscr E_v(s,\chi_v),
  \qquad
  \mathscr E_v(s,\chi_v)=\frac{Z_v(s,\chi_v)}{L_v(s,\chi_v)}.
\end{equation}

\item[\rm (ii)] Each $\mathscr E_v(s,\chi_v)$ is a rational function
of $q_v^{-s}$ and is holomorphic for $\Re(s)>0$.

\item[\rm (iii)] If $\tau>0$, \eqref{eq:exact-affine-split-form} holds,
and $y_{v_1}=0$, then
\begin{equation}\label{eq:Bowen-local-factor}
  Z_{v_1}(s,\chi_{v_1})
  =\chi_{v_1}(\varpi_{v_1}^{e_1\tau},\varpi_{v_1}^{e_1\tau})
  q_{v_1}^{-2e_1\tau s}L_{v_1}(s,\chi_{v_1}).
\end{equation}
\end{enumerate}
\end{prop}

\begin{proof}
For (i), take an arbitrary $v\notin\Sigma$. We have
$K_{x,v}=\OO_{E,v}^\times$ and
$\mathcal L_v=\OO_{E,v}$. It follows that $Z_v(s,\chi_v)=L_v(s,\chi_v)$. 

For (ii), we take a multiplicative Haar measure $d^\times a$
on $E_v^\times$ such that $\operatorname{vol}(K_{x,v})=1$.
Then
\[
  Z_v(s,\chi_v)
  =\int_{\mathcal L_v\cap E_v^\times}
  \chi_v(a)|N(a)|_v^s\,d^\times a.
\]
There are two cases. We first suppose that $E_v$ is a field. Let $\varpi_E$
be its uniformizer. Since $\mathcal L_v$ is compact and open, it can be written as a finite disjoint union of balls. 

For each ball not containing zero, the valuation is constant, and its contribution is a monomial in $q_v^{-s}$. 

For a ball containing zero, we use the decomposition
\[
  \varpi_E^n\OO_{E,v}\setminus\{0\}
  =\coprod_{m\geq n}\varpi_E^m\OO_{E,v}^\times.
\]
By the substitution $a=\varpi_E^m u$, we have
\[
  \int_{\varpi_E^n\OO_{E,v}\setminus\{0\}}
  \chi_v(a)|N(a)|_v^s\,d^\times a
  =
  \sum_{m\geq n}
  \chi_v(\varpi_E)^m|N(\varpi_E)|_v^{ms}
  \int_{\OO_{E,v}^\times}\chi_v(u)\,d^\times u.
\]
If $\chi_v$ is ramified, the integral over
$\OO_{E,v}^\times$ vanishes by character orthogonality. Otherwise, summing the
geometric series gives
\[
  \int_{\varpi_E^n\OO_{E,v}\setminus\{0\}}
  \chi_v(a)|N(a)|_v^s\,d^\times a
  =
  [\OO_{E,v}^\times:K_{x,v}]
  \chi_v(\varpi_E)^n|N(\varpi_E)|_v^{ns}
  L_v(s,\chi_v).
\]
Thus $Z_v(s,\chi_v)/L_v(s,\chi_v)$ is a Laurent
polynomial in $q_v^{-s}$.

If $E_v=F_v\times F_v$, decompose $\mathcal L_v$
into finitely many disjoint products of balls and apply
the same calculation to each coordinate.
Since $L_v(s,\chi_v)$ is the product of the two
corresponding Euler factors, the conclusion follows.
This proves (ii).

For (iii), we have
$K_{x,v_1}=\OO_{E,v_1}^\times$ and
\[
  \mathcal L_{v_1}
  =\varpi_{v_1}^{e_1\tau}\OO_{E,v_1}
\]
by Lemma~\ref{lem:centered-split-support}
and \eqref{eq:split-Bowen-support}.
Substituting $a=\varpi_{v_1}^{e_1\tau}b$, we obtain
\[
Z_{v_1}(s,\chi_{v_1})
=\chi_{v_1}(\varpi_{v_1}^{e_1\tau},
             \varpi_{v_1}^{e_1\tau})
  q_{v_1}^{-2e_1\tau s}
 \times
  \int_{\OO_{E,v_1}\cap E_{v_1}^\times}
  \chi_{v_1}(b)|N(b)|_{v_1}^{s}\,d^\times b.
\]
The remaining
integral is precisely $L_{v_1}(s,\chi_{v_1})$.
This proves \eqref{eq:Bowen-local-factor}.
\end{proof}

\subsection{Fourier--Mellin inversion and contour shift}\label{sec:Mellin-inversion}
For $u\in F_{\infty,+}^\times$, write
\[
  R(u)=\prod_\sigma u_\sigma,
  \qquad
  h(u)=\left(\log u_\sigma-\frac1d\log R(u)\right)_\sigma\in H_0.
\]
Let $W$ be the restriction to $F_{\infty,+}^\times\simeq(0,\infty)^d$ of
a function in $C_c^\infty([0,\infty)^d)$.
For $\vartheta\in H_0^\vee$ and $\Re(s)>0$, define its Fourier--Mellin transform by
\begin{equation}\label{eq:fourier-mellin-transform}
  \widehat W(\vartheta,s)
  =\int_0^\infty\int_{H_0}
  W\bigl((R^{1/d}e^{h_\sigma})_\sigma\bigr)
  e^{-2\pi i\langle\vartheta,h\rangle}R^s\,dh\,\frac{dR}{R}.
\end{equation}

Write $\rho=(\rho_\sigma)_\sigma$. For a weight
$W_0\in C_c^\infty([0,\infty)^d)$, define
$W_\rho(u)=W_0((u_\sigma/\rho_\sigma)_\sigma)$.

\Needspace{5\baselineskip}
\begin{lem}\label{lem:anisotropic-Mellin-scaling}
The following statements hold.
\begin{enumerate}
\item[\rm (i)] For every $\vartheta\in H_0^\vee$ and
$\Re(s)>0$, we have
\begin{equation}\label{eq:anisotropic-Mellin-scaling}
  \widehat W_\rho(\vartheta,s)
  =R(\rho)^s e^{-2\pi i\langle\vartheta,h(\rho)\rangle}
  \widehat W_0(\vartheta,s).
\end{equation}
In particular, for every $u\in\R$,
\begin{equation}\label{eq:critical-Mellin-scaling}
  |\widehat W_\rho(\vartheta,\tfrac12+iu)|
  =R(\rho)^{1/2}|\widehat W_0(\vartheta,\tfrac12+iu)|.
\end{equation}

\item[\rm (ii)] Suppose that $y$ ranges over a fixed
compact subset of $V(\Adele_F)$ and $B_\infty$
is contained in a fixed compact subset of $P(F_\infty)$.
Then there exists a nonnegative function
$W_0\in C_c^\infty([0,\infty)^d)$, independent of
$q$, $y$ and $B_\infty$, such that
\begin{equation}\label{eq:smooth-arch-majorant}
  W_{B,\infty}\leq W_\rho.
\end{equation}
\end{enumerate}
\end{lem}

\begin{proof}
We substitute
$R=R(\rho) R'$ and $h=h'+h(\rho)$ in \eqref{eq:fourier-mellin-transform}. It follows that
\eqref{eq:anisotropic-Mellin-scaling} holds.

For (ii), by \eqref{eq:arch-norm-box}, every
$u$ in the support of $W_{B,\infty}$ satisfies
\[
  0<\frac{u_\sigma}{\rho_\sigma}
  \leq X_{\max,\sigma}^2
\]
for every $\sigma$.
Since $y$ and $B_\infty$ range as in the assumptions in (ii), we can find $M>0$ such that
$X_{\max,\sigma}^2\leq M$ uniformly.
Moreover, by \eqref{eq:archimedean-weight},
\[
  W_{B,\infty}(u)
  \leq\int_{B_{G,\infty}}dg_\infty.
\]
Choose a nonnegative
$W_0\in C_c^\infty([0,\infty)^d)$
which dominates this uniform bound on $[0,M]^d$.
Then
\[
  W_{B,\infty}(u)
  \leq W_0((u_\sigma/\rho_\sigma)_\sigma)
  =W_\rho(u).
\]
\end{proof}

\begin{prop}\label{prop:Fourier-Mellin-ideal-count}
For every $W\in C_c^\infty([0,\infty)^d)$
and every $c>1$, writing $\int_{(c)}$ for integration along $\Re(s)=c$, we have
\begin{equation}
 \sum_{\substack{aK_x\in\mathcal S\\
      [\beta a]\in\Pic^1(\OO,x)}}
  \sum_{\gamma\in\Gamma_x}W(u_a\gamma)
  ={}\frac{1}{\operatorname{Reg}(\Gamma_x)|Q_x|}
  \sum_{\omega\in\widehat{\mathcal C_x}}
  \frac{1}{2\pi i}\int_{(c)}
  \widehat W(\vartheta_\omega,s)
 \times Z_{\beta\mathcal L_f}(s,\chi_\omega)\,ds.
  \label{eq:Fourier-Mellin-ideal-count}
\end{equation}
\end{prop}

\begin{proof}
For $aK_x\in\mathcal S$, set $R_a=\Nm(\beta a)$ and
\[
  c_a=\left[\bigl((R_a^{1/d})_\sigma,N(\beta a)\bigr)\right]
  \in\mathcal C_x.
\]
Its image under \eqref{eq:norm-Arakelov-exact} is the class of $\beta a$
in $Q_x$, and by definition of the extension of $\omega$,
\begin{equation}\label{eq:ca-Xi}
  \omega(c_a)=\chi_{\omega,f}(\beta a).
\end{equation}
If $[\beta a]\in\Pic^1(\OO,x)$ and
$u_a\in F_+^\times\cap N(\beta a)U_x$, then
$\prod_\sigma u_{a,\sigma}=R_a$ implies
\[
  c_a=\left[\bigl((R_a^{1/d}/u_{a,\sigma})_\sigma,1_f\bigr)\right],
\]
and hence
\begin{equation}\label{eq:ca-frequency}
  \omega(c_a)=e^{2\pi i\langle\vartheta_\omega,h(u_a)\rangle}.
\end{equation}

For each $\vartheta\in\Lambda_x^\vee$, the fiber of
$\widehat{\mathcal C_x}\to\Lambda_x^\vee$ is a torsor under
$\widehat{Q_x}$. Character orthogonality and \eqref{eq:ca-frequency}
therefore give
\begin{equation}\label{eq:FM-character-orthogonality}
  \frac{1}{|Q_x|}\sum_{\substack{\omega\in\widehat{\mathcal C_x}\\
      \vartheta_\omega=\vartheta}}\omega(c_a)
  =
  \begin{cases}
    e^{2\pi i\langle\vartheta,h(u_a)\rangle}, & [\beta a]\in\Pic^1(\OO,x),\\
    0, & [\beta a]\notin\Pic^1(\OO,x).
  \end{cases}
\end{equation}

For an accessible class $[\beta a]\in\Pic^1(\OO,x)$, Poisson summation
on $H_0/\Lambda_x$ followed by Mellin inversion in $R_a$
\cite[Theorem~4.5; Appendix~4.A, (4.97) and (4.106)]{IK04} yields
\[
  \sum_{\gamma\in\Gamma_x}W(u_a\gamma)
  =\frac{1}{\operatorname{Reg}(\Gamma_x)}
  \sum_{\vartheta\in\Lambda_x^\vee}
  \frac{1}{2\pi i}\int_{(c)}
  \widehat W(\vartheta,s)e^{2\pi i\langle\vartheta,h(u_a)\rangle}R_a^{-s}\,ds.
\]
Inserting \eqref{eq:FM-character-orthogonality} extends the outer sum to all
$aK_x\in\mathcal S$. Using \eqref{eq:ca-Xi}, we obtain
\begin{align*}
  \sum_{\substack{aK_x\in\mathcal S\\
      [\beta a]\in\Pic^1(\OO,x)}}
  \sum_{\gamma\in\Gamma_x}W(u_a\gamma)
  &=\sum_{aK_x\in\mathcal S}\frac{1}{\operatorname{Reg}(\Gamma_x)}
  \sum_{\vartheta\in\Lambda_x^\vee}\frac{1}{2\pi i}\int_{(c)}
  \widehat W(\vartheta,s)\frac{1}{|Q_x|}
  \sum_{\substack{\omega\in\widehat{\mathcal C_x}\\
      \vartheta_\omega=\vartheta}}\omega(c_a)R_a^{-s}\,ds\\
  &=\frac{1}{\operatorname{Reg}(\Gamma_x)|Q_x|}
  \sum_{\omega\in\widehat{\mathcal C_x}}
  \frac{1}{2\pi i}\int_{(c)}
  \sum_{aK_x\in\mathcal S}
  \widehat W(\vartheta_\omega,s)\chi_{\omega,f}(\beta a)R_a^{-s}\,ds\\
  &=\frac{1}{\operatorname{Reg}(\Gamma_x)|Q_x|}
  \sum_{\omega\in\widehat{\mathcal C_x}}
  \frac{1}{2\pi i}\int_{(c)}
  \widehat W(\vartheta_\omega,s)Z_{\beta\mathcal L_f}(s,\chi_\omega)\,ds.
\end{align*}
\end{proof}

The next proposition is to shift the contour in
\eqref{eq:Fourier-Mellin-ideal-count} to the vertical line $\Re(s)=1/2$ and estimate the resulting integral using the Burgess bound.

We recall some notation first. For a unitary Hecke character $\chi$ of $F$, let
$\mathfrak q_F(\chi)$ denote its finite conductor ideal
and $a_v(\chi_v)=v(\mathfrak q_F(\chi))$
the conductor exponent of its local component $\chi_v$.
At each real place $\sigma$, write
\[
  \chi_\sigma(x)
  =\operatorname{sgn}(x)^{\epsilon_\sigma}|x|^{it_\sigma},
  \qquad \epsilon_\sigma\in\{0,1\},\quad t_\sigma\in\R.
\]
\notanchor{analytic-conductor}We set
\[
  C_f(\chi)=\Nm(\mathfrak q_F(\chi)),\qquad
  C_\infty(\chi)=\prod_\sigma(1+|t_\sigma|),\qquad
  \mathcal C_F(\chi)=C_f(\chi)C_\infty(\chi).
\]
We identify $H_0^\vee$ with $H_0$ via the Euclidean pairing.

Define the residue term
\begin{equation}\label{eq:main-residue}
  \mathcal M(W)
  =\frac{\widehat W(0,1)}{\operatorname{Reg}(\Gamma_x)|Q_x|}
  \Nm(\beta)^{-1}
  \operatorname{Res}_{s=1}\zeta_E(s)
  \prod_{v\in\Sigma}\mathscr E_v(1,1).
\end{equation}

\begin{prop}\label{prop:contour-shift}
For every $W\in C_c^\infty([0,\infty)^d)$, we have
\begin{equation}\label{eq:shifted-line}
\begin{aligned}
&\sum_{\substack{aK_x\in\mathcal S\\
    [\beta a]\in\Pic^1(\OO,x)}}
 \sum_{\gamma\in\Gamma_x}W(u_a\gamma)\\
&\quad=\mathcal M(W)
 +\frac{1}{2\pi\operatorname{Reg}(\Gamma_x)|Q_x|}
 \sum_{\omega\in\widehat{\mathcal C_x}}
 \int_\R
 \widehat W(\vartheta_\omega,\tfrac12+iu)
 Z_{\beta\mathcal L_f}(\tfrac12+iu,\chi_\omega)\,du.
\end{aligned}
\end{equation}
\end{prop}

\begin{proof}
Fix $c>1$ as the initial line of integration in \eqref{eq:Fourier-Mellin-ideal-count}.
By Tate's analytic continuation theorem
\cite[Main Theorem~4.4.1 and Section~4.5]{Tate67}
and Proposition~\ref{prop:modified-standard-L},
the only possible pole of
$Z_{\beta\mathcal L_f}(s,\chi_\omega)$ in
$\Re(s)\geq 1/2$ occurs at $s=1$ when $\omega=1$.

Since $\psi_\omega$ is trivial on $U_x$, the finite
conductors of $\psi_\omega$ and
$\psi_\omega\eta_{E/F}$ are bounded for fixed
$E$ and $K_x$. For $\chi=\psi_\omega$, by \eqref{eq:infinity-frequency-sign},
we have
\begin{equation}\label{eq:infinity-type-parameters}
  t_\sigma=-2\pi\vartheta_{\omega,\sigma},
  \qquad \sum_\sigma t_\sigma=0.
\end{equation}
By \eqref{eq:Artin-factorization} and \eqref{eq:infinity-type-parameters},
the convexity bound
\cite[Section~5.2, (5.20)--(5.21)]{IK04}
implies that
\[
  |L_E(s,\chi_\omega)|
  \ll (1+|\Im(s)|+\|\vartheta_\omega\|)^B
\]
uniformly for $1/2\le \Re(s)\le c$ and $|\Im(s)|\ge 1$.
Now \eqref{eq:beta-factorization} and
\eqref{eq:modified-standard-L} show that
$Z_{\beta\mathcal L_f}(s,\chi_\omega)$ differs from
$L_E(s,\chi_\omega)$ by finitely many rational local
factors, which are also bounded by
$(1+|\Im(s)|+\|\vartheta_\omega\|)^B$ after enlarging $B$.
Hence
\begin{equation}\label{eq:modified-series-polynomial-bound}
  |Z_{\beta\mathcal L_f}(s,\chi_\omega)|
  \ll (1+|\Im(s)|+\|\vartheta_\omega\|)^B
\end{equation}
uniformly for $1/2\le \Re(s)\le c$ and $|\Im(s)|\ge 1$.

The integral in \eqref{eq:fourier-mellin-transform}
converges locally uniformly for $\Re(s)>0$ and
defines a holomorphic function of $s$.
Integration by parts shows that $\widehat W(\vartheta,s)$
is rapidly decreasing in $(\Im(s),\vartheta)$, uniformly for $1/2\leq\Re(s)\leq c$.
The polynomial bound \eqref{eq:modified-series-polynomial-bound}
and the rapid decay of $\widehat W(\vartheta_\omega,s)$
imply that the horizontal integrals tend to zero.
By the residue theorem, we can shift the contour in
\eqref{eq:Fourier-Mellin-ideal-count} to $\Re(s)=1/2$. This proves \eqref{eq:shifted-line}.
\end{proof}

\begin{prop}\label{prop:hybrid-Burgess-input}
For every $\epsilon>0$, $\omega\in\widehat{\mathcal C_x}$
and $u\in\R$, we have
\begin{equation}\label{eq:hybrid-Burgess-E}
  \left|L_E(\tfrac12+iu,\chi_\omega)\right|
  \ll_{F,\epsilon}
  \left(
  \mathcal C_F(\psi_\omega|\cdot|^{iu})
  \mathcal C_F(\psi_\omega\eta_{E/F}|\cdot|^{iu})
  \right)^{3/16+\epsilon}.
\end{equation}
\end{prop}

\begin{proof}
By \eqref{eq:Artin-factorization} and the Burgess bound
\cite[Corollary~1.2, (1.3)]{Yang26}, we have
\begin{align*}
  |L_E(\tfrac12+iu,\chi_\omega)|
  &=|L_F(\tfrac12+iu,\psi_\omega)|
    |L_F(\tfrac12+iu,\psi_\omega\eta_{E/F})|\\
  &\ll_{F,\epsilon}
  \left(
    \mathcal C_F(\psi_\omega|\cdot|^{iu})
    \mathcal C_F(\psi_\omega\eta_{E/F}|\cdot|^{iu})
  \right)^{3/16+\epsilon}.
\end{align*}
\end{proof}

\begin{prop}\label{prop:subconvexity-expansion}
The weighted sum admits the decomposition
\begin{equation}\label{eq:main-secondary-decomposition}
  m_{T,f}(K_x^{(1)})m_{G,f}(G(y_f))
  \sum_{\substack{aK_x\in\mathcal S\\
      [\beta a]\in\Pic^1(\OO,x)}}
  \ \sum_{\gamma\in\Gamma_x}W(u_a\gamma)
  =\mathbf{MT}(W)+\mathbf{ST}(W),
\end{equation}
where:
\begin{enumerate}
\item[\rm (i)] The main term is
\begin{equation}\label{eq:main-term-definition}
  \mathbf{MT}(W)=m_{T,f}(K_x^{(1)})m_{G,f}(G(y_f))\mathcal M(W),
\end{equation}
with $\mathcal M(W)$ as in \eqref{eq:main-residue}.
\item[\rm (ii)] For every $\epsilon>0$, we have
\begin{equation}\label{eq:secondary-term-integral-bound}
\begin{aligned}
  |\mathbf{ST}(W)|
  \ll_{F,\epsilon}{}&\frac{
    m_{T,f}(K_x^{(1)})m_{G,f}(G(y_f))\Nm(\beta)^{-1/2}
  }{2\pi\operatorname{Reg}(\Gamma_x)|Q_x|}
  \sum_{\omega\in\widehat{\mathcal C_x}}
  \int_{\R}\left|\widehat W(\vartheta_\omega,\tfrac12+iu)\right|\\
  &\times\left(
    \mathcal C_F(\psi_\omega|\cdot|^{iu})
    \mathcal C_F(\psi_\omega\eta_{E/F}|\cdot|^{iu})
  \right)^{3/16+\epsilon}
  \prod_{v\in\Sigma}
  \left|\mathscr E_v(\tfrac12+iu,\chi_{\omega,v})\right|\,du.
\end{aligned}
\end{equation}
\end{enumerate}
\end{prop}

\begin{proof}
Multiplying \eqref{eq:shifted-line} by
$m_{T,f}(K_x^{(1)})m_{G,f}(G(y_f))$ gives \eqref{eq:main-secondary-decomposition} and \eqref{eq:main-term-definition}. On $\Re(s)=1/2$, combining
\eqref{eq:beta-factorization}, \eqref{eq:modified-standard-L}, and
Proposition~\ref{prop:hybrid-Burgess-input} yields \eqref{eq:secondary-term-integral-bound}.
\end{proof}

\section{Cross-correlation estimates}
\label{sec:cross-correlation-estimates}

\subsection{Finite conductors and packet volumes}\label{sec:finite-conductors}
\notanchor{omega}For a nonzero integral $F$-ideal $\mathfrak a$, let $\omega_F(\mathfrak a)$
be the number of its distinct prime ideal divisors.
We use the denominator ideal $\mathfrak J_x$ in \eqref{eq:maximal-order-denominator}.

\begin{lem}\label{lem:local-extension-conductor}
Let $\mathfrak q_E(\chi_\omega)$ denote the finite conductor of
$\chi_\omega$, and put $\mathfrak q_{E,v}(\chi_\omega)=\mathfrak q_E(\chi_\omega)\OO_{E,v}$
for each finite place $v$. Then:
\begin{enumerate}
\item[\rm (i)]
\begin{equation}\label{eq:Xi-conductor-denominator}
  \mathfrak q_E(\chi_\omega)\mid\mathfrak f\OO_E\,\mathfrak J_x.
\end{equation}
\item[\rm (ii)] For either extension $\psi_\omega$ in
Proposition~\ref{prop:compatible-Hecke-character},
\begin{equation}\label{eq:finite-conductor-product}
  C_f(\psi_\omega)C_f(\psi_\omega\eta_{E/F})
  =\Nm(\mathfrak d_{E/F})
  \Nm(\mathfrak q_E(\chi_\omega)).
\end{equation}
\item[\rm (iii)] Consequently,
\begin{equation}\label{eq:finite-conductor-bound}
  C_f(\psi_\omega)C_f(\psi_\omega\eta_{E/F})
  \leq\Delta\Nm(\mathfrak J_x).
\end{equation}
\end{enumerate}
\end{lem}

\begin{proof}
At every finite place $v$,
\[
  (1+(\mathfrak f\OO_E)_v\mathfrak J_{x,v})
  \cap\OO_{E,v}^\times\subseteq K_{x,v}.
\]
Indeed, if $a\in(\mathfrak f\OO_E)_v\mathfrak J_{x,v}$, then
$a\in(\mathfrak f\OO_E)_v\subseteq\OO_v$ and
$ax_v'\in(\mathfrak f\OO_E)_v\subseteq\OO_v$; moreover, any element of
$\OO_v$ that is a unit in $\OO_{E,v}$ is a unit in $\OO_v$, so
$1+a\in K_{x,v}$. Since $\chi_\omega$ is trivial on $K_x$, this proves
\eqref{eq:Xi-conductor-denominator}.

If $v$ splits in $E$, then
$E_v=F_v\times F_v$, $\eta_{E/F,v}=1$, and
$\chi_{\omega,v}(z_1,z_2)=\psi_{\omega,v}(z_1)\psi_{\omega,v}(z_2)$.
Both components of $\mathfrak q_{E,v}(\chi_\omega)$ therefore have
conductor exponent $a_v(\psi_{\omega,v})$, so
\[
  a_v(\psi_{\omega,v})+a_v(\psi_{\omega,v}\eta_{E/F,v})
  =v\!\left(N\mathfrak q_{E,v}(\chi_\omega)\right).
\]

If instead $E_v/F_v$ is a quadratic field extension, then by the norm compatibility of local reciprocity
\cite[Chapter~XIII, \S4, Proposition~10(a)]{SerreLF},
$\chi_{\omega,v}=\psi_{\omega,v}\circ N$
corresponds to $\psi_{\omega,v}|_{W_{E_v}}$, and
\[
  \operatorname{Ind}_{W_{E_v}}^{W_{F_v}}(\psi_{\omega,v}|_{W_{E_v}})
  \simeq\psi_{\omega,v}\oplus\psi_{\omega,v}\eta_{E/F,v}.
\]
After an unramified twist, which does not change the conductors,
the characters have finite image. The Artin-conductor induction formula
\cite[Chapter~VI, \S2, Corollary to Proposition~4]{SerreLF} gives
\[
  a_v(\psi_{\omega,v})+a_v(\psi_{\omega,v}\eta_{E/F,v})
  =v(\mathfrak d_{E/F})+v\!\left(N\mathfrak q_{E,v}(\chi_\omega)\right).
\]
Multiplying over all finite places proves
\eqref{eq:finite-conductor-product}, and combining it with
\eqref{eq:Xi-conductor-denominator} yields
\eqref{eq:finite-conductor-bound}.
\end{proof}

Next we bound the packet mass and norm-image index. For a finite-index
subgroup $\mathcal U\subset\OO^\times$, write
\[
  \operatorname{Reg}(N(\mathcal U))
  =\operatorname{covol}_{H_0}\bigl(\log N(\mathcal U)\bigr)
  =[N(\OO^\times):N(\mathcal U)]
  \operatorname{Reg}(N(\OO^\times)),
\]
with respect to the fixed measure $dh$ on $H_0$.

\begin{lem}\label{lem:norm-one-genus-quotient}
For $\OO=\OO_F+\mathfrak f\OO_E$ and every $\epsilon>0$,
\[
  [\Pic(\OO):\Pic^1(\OO)]\ll_{F,\epsilon}\Delta(\OO)^\epsilon.
\]
\end{lem}

\begin{proof}
By Lemma~\ref{lem:base-genus-and-mass},
$\Pic^1(\OO)=(1-\jmath)\Pic(\OO)$.
Since $\Pic(\OO)$ is finite, we have
\[
  [\Pic(\OO):\Pic^1(\OO)]
  =|\Pic(\OO)^\jmath|.
\]
Consider the exact sequence (see \cite[Chapter~I, Proposition~12.9]{NeukirchANT}):
\[
  1\longrightarrow R(\mathfrak f)
  \longrightarrow\Pic(\OO)
  \longrightarrow\Pic(\OO_E)
  \longrightarrow 1,
\]
where
\[
  R(\mathfrak f)
  =\widehat\OO_E^\times/
  (\OO_E^\times\widehat\OO^\times),
\]

Taking $\jmath$-invariants implies that
\[
  |\Pic(\OO)^\jmath|
  \leq |R(\mathfrak f)^\jmath|
        |\Pic(\OO_E)^\jmath|.
\]

We first estimate $|R(\mathfrak f)^\jmath|$.
Recall that $R(\mathfrak f)$ is a quotient of
\[
  \prod_{v\mid\mathfrak f}
  \OO_{E,v}^\times/\OO_v^\times.
\]
For every $u\in\OO_{E,v}^\times$, we have
$u\jmath(u)\in\OO_{F,v}^\times\subseteq\OO_v^\times$.
It means that $\jmath$ acts as inversion on these quotients
and hence on $R(\mathfrak f)$. So we have
\[
  |R(\mathfrak f)^\jmath|
  =|R(\mathfrak f)[2]|
  \leq\prod_{v\mid\mathfrak f}
  |\OO_{E,v}^\times/(\OO_{E,v}^\times)^2|.
\]
At a nondyadic place, each factor is at most $4$.
At dyadic places, the factors are bounded in terms
of $F$ by the finiteness of local square classes.
Consequently,
\[
  |R(\mathfrak f)^\jmath|
  \ll_F 4^{\omega_F(\mathfrak f)}.
\]

On the other hand, Chevalley's ambiguous class
number formula \cite[Theorem~1.1]{Yu} gives
\[
  |\Pic(\OO_E)^\jmath|
  \ll_F 2^{\omega_F(\mathfrak d_{E/F})}.
\]
Combining these estimates, we obtain
\[
  [\Pic(\OO):\Pic^1(\OO)]
  \ll_F 4^{\omega_F(\mathfrak f)}
         2^{\omega_F(\mathfrak d_{E/F})}
  \ll_{F,\epsilon}\Delta(\OO)^\epsilon.
\]
\end{proof}

\Needspace{5\baselineskip}
\begin{prop}\label{prop:packet-mass-and-norm-image}
For every $\epsilon>0$:
\begin{enumerate}
\item[\rm (i)] The packet mass satisfies
\begin{equation}\label{eq:packet-mass-bound}
  m_{T,f}(K_x^{(1)})
  =\frac{m_{T,f}(K_{\OO}^{(1)})}{[K_{\OO}^{(1)}:K_x^{(1)}]}
  \ll_{F,\epsilon}
  \frac{\Delta^{-1/2+\epsilon}}{[K_{\OO}^{(1)}:K_x^{(1)}]}.
\end{equation}
\item[\rm (ii)] The norm-image index satisfies
\begin{equation}\label{eq:norm-image-bound}
  [N(\widehat\OO^\times):N(K_x)]
  \ll_F\Nm(\mathfrak n(q)).
\end{equation}
\end{enumerate}
\end{prop}

\begin{proof}
By Lemma~\ref{lem:base-genus-and-mass}, the base mass satisfies \eqref{eq:base-packet-mass-class}.

Let
\begin{equation}\label{eq:order-zeta}
  \zeta_{\OO}(s)
  =\sum_{\substack{0\ne\mathfrak a\subseteq\OO\\
                   \mathfrak a\text{ invertible}}}
  [\OO:\mathfrak a]^{-s}
\end{equation}
be the zeta function associated with $\OO$.

It is a standard result that
\begin{equation}\label{eq:order-zeta-residue}
  \operatorname{Res}_{s=1}\zeta_{\OO}(s)
  =\operatorname{Res}_{s=1}\zeta_E(s)
  \prod_{v\mid\mathfrak f}
  \left(1-\frac{\eta_{E/F}(v)}{q_v}\right).
\end{equation}
Indeed, for each finite place $v$, fix an additive Haar
measure $\operatorname{vol}$ on $E_v$. Since
\[
  \operatorname{vol}(a\OO_v^\times)
  =|N(a)|_v\operatorname{vol}(\OO_v^\times),
\]
the local Euler factor of $\zeta_{\OO}(s)$ at $s=1$
is given by
\begin{equation}\label{eq:order-local-mass}
  \sum_{a\OO_v^\times\subseteq\OO_v\cap E_v^\times}
  |N(a)|_v
  =\frac{\operatorname{vol}(\OO_v)}
  {\operatorname{vol}(\OO_v^\times)}.
\end{equation}

For $v\mid\mathfrak f$, write $c=v(\mathfrak f)$.
Since $\OO_v=\OO_{F,v}+\varpi_v^c\OO_{E,v}$, we have
\[
  [\OO_{E,v}:\OO_v]=q_v^c.
\]
Reducing the unit groups modulo $\varpi_v^c\OO_{E,v}$,
we obtain
\[
[\OO_{E,v}^\times:\OO_v^\times]
  =
  \frac{|(\OO_{E,v}/\varpi_v^c\OO_{E,v})^\times|}
       {|(\OO_{F,v}/\varpi_v^c\OO_{F,v})^\times|}
 =q_v^c\left(1-\frac{\eta_{E/F}(v)}{q_v}\right).
\]
Thus the ratio of the local Euler factors of
$\zeta_{\OO}(s)$ and $\zeta_E(s)$ at $s=1$ is
\[
  \frac{[\OO_{E,v}^\times:\OO_v^\times]}
       {[\OO_{E,v}:\OO_v]}
  =1-\frac{\eta_{E/F}(v)}{q_v}.
\]
For $v\nmid\mathfrak f$, their local Euler factors coincide.
This gives \eqref{eq:order-zeta-residue} by the standard residue formula for $\zeta_E(s)$.

Since $E/F$ is CM, the logarithmic map on $\OO_E^\times$
is given by $u\mapsto\log N(u)$, whose kernel is
$\OO_E^\times\cap E^{(1)}$.
Applying the analytic class-number formula
\cite[Chapter~VII, Corollary~5.11(ii)]{NeukirchANT}, we see that
\[
  \operatorname{Res}_{s=1}\zeta_E(s)
  =\kappa_{F,dh}
  \frac{h(\OO_E)\operatorname{Reg}(N(\OO_E^\times))}
  {|\OO_E^\times\cap E^{(1)}|
  \,D_F\Delta(\OO_E)^{1/2}},
\]
where $\kappa_{F,dh}>0$ depends only on $F$ and the fixed measure $dh$.

By the class-number formula for orders
\cite[Chapter~I, Theorem~12.12]{NeukirchANT}
and the norm map on unit groups, we have
\[
  \frac{h(\OO)\operatorname{Reg}(N(\OO^\times))}
       {|\OO^\times\cap E^{(1)}|}
  =
  \frac{h(\OO_E)\operatorname{Reg}(N(\OO_E^\times))}
       {|\OO_E^\times\cap E^{(1)}|}
  [\widehat\OO_E^\times:\widehat\OO^\times].
\]
Since $[\widehat\OO_E^\times:\widehat\OO^\times]
=\Nm(\mathfrak f)\prod_{v\mid\mathfrak f}
(1-\eta_{E/F}(v)/q_v)$ and
$\Delta^{1/2}
=\Nm(\mathfrak f)\Delta(\OO_E)^{1/2}$,
we obtain
\begin{equation}\label{eq:order-class-number-formula}
  \operatorname{Res}_{s=1}\zeta_{\OO}(s)
  =\kappa_{F,dh}
  \frac{h(\OO)\operatorname{Reg}(N(\OO^\times))}
  {|\OO^\times\cap E^{(1)}|\,D_F\Delta^{1/2}}.
\end{equation}

For fixed $F$, the Siegel bound
$L_F(1,\eta_{E/F})\gg_{F,\epsilon}\Nm(\mathfrak d_{E/F})^{-\epsilon}$
follows from \cite[p.~309, Satz and (8)]{Fogels63} and
\cite[Lemma~5, (14), with $\sigma_1=2$]{Stark74}.
Together with the elementary estimate for the finite Euler product,
this gives
\[
  \operatorname{Res}_{s=1}\zeta_{\OO}(s)
  \gg_{F,\epsilon}\Delta^{-\epsilon}.
\]
Because scalar units satisfy
$2\log|\OO_F^\times|\subseteq\log N(\OO^\times)$, we have
$\operatorname{Reg}(N(\OO^\times))\ll_F 1$. Inserting
Lemma~\ref{lem:norm-one-genus-quotient} into
\eqref{eq:base-packet-mass-class} and
\eqref{eq:order-class-number-formula} yields
\begin{align*}
  m_{T,f}(K_\OO^{(1)})
  &\leq\frac{|\OO^\times\cap E^{(1)}|}{h(\OO)}[\Pic(\OO):\Pic^1(\OO)]\\
  &\ll_{F,\epsilon_0}\frac{|\OO^\times\cap E^{(1)}|}{h(\OO)}\Delta^{\epsilon_0}\\
  &=\Delta^{\epsilon_0}
  \frac{\kappa_{F,dh}\operatorname{Reg}(N(\OO^\times))}
  {D_F\Delta^{1/2}}
  \left(\operatorname{Res}_{s=1}\zeta_\OO(s)\right)^{-1}\\
  &\ll_{F,\epsilon_0}\Delta^{-1/2+2\epsilon_0}.
\end{align*}
Taking $\epsilon_0=\epsilon/2$ establishes \eqref{eq:packet-mass-bound}.

The norm map yields the exact sequence of finite groups
\[
  1\longrightarrow K_{\OO}^{(1)}/K_x^{(1)}
  \longrightarrow\widehat\OO^\times/K_x
  \longrightarrow N(\widehat\OO^\times)/N(K_x)
  \longrightarrow 1,
\]
and therefore
\begin{equation}\label{eq:norm-image-index-identity}
  \frac{[\widehat\OO^\times:K_x]}{[K_{\OO}^{(1)}:K_x^{(1)}]}
  =[N(\widehat\OO^\times):N(K_x)].
\end{equation}

For each finite place $v$, write $n=v(\mathfrak n(q))$.
If $n=0$, then $K_{x,v}=\OO_v^\times$.
If $n>0$, by the definition of $K_{x,v}$
and Hensel's lemma, we have
\[
  1+\mathfrak p_v^{n+2v(2)}
  \subseteq (1+\mathfrak p_v^{n})^2
  \subseteq N(K_{x,v}).
\]
Hence
\[
  [N(\OO_v^\times):N(K_{x,v})]
  \le q_v^{n+2v(2)}.
\]
Multiplying over $v\mid\mathfrak n(q)$ gives
\eqref{eq:norm-image-bound}, since
$\prod_{v\mid 2}q_v^{2v(2)}=2^{2d}$.
\end{proof}

\subsection{Main-term estimate}
Define the level ideal zeta function
\begin{equation}\label{eq:level-order-zeta}
  \zeta_{\OO,x}(s)
  =\sum_{\substack{aK_x\in J(\OO,x)\\a\widehat\OO\subseteq\widehat\OO}}
  \Nm(a)^{-s}.
\end{equation}

\begin{prop}\label{prop:packet-residue-cancellation}
With the constant $\kappa_{F,dh}>0$ from
\eqref{eq:order-class-number-formula}, the following hold:
\begin{enumerate}
\item[\rm (i)]
\begin{equation}\label{eq:exact-packet-residue}
  \frac{m_{T,f}(K_x^{(1)})}{|Q_x|\operatorname{Reg}(\Gamma_x)}
  \operatorname{Res}_{s=1}\zeta_{\OO,x}(s)
  =\frac{\kappa_{F,dh}}{D_F\Delta^{1/2}}.
\end{equation}
\item[\rm (ii)] When $\tau>0$, assume
\eqref{eq:exact-affine-split-form} and $y_{v_1}=0$.
Then
\begin{equation}\label{eq:local-residue-comparison}
  m_{G,f}(G(y_f))\operatorname{Res}_{s=1}
  L_{\mathcal L_f}(s,1)
  =b(\tau)q_{v_1}^{-2e_1\tau}
  \operatorname{Res}_{s=1}\zeta_{\OO,x}(s).
\end{equation}
\end{enumerate}
\end{prop}

\begin{proof}
First, we have the exact sequences
\[
  1\longrightarrow\Gamma_x/N(E^\times\cap K_x)
  \longrightarrow E^{(1)}\backslash\Adele_{E,f}^{(1)}/K_x^{(1)}
  \longrightarrow\Pic^1(\OO,x)\longrightarrow 1
\]
and
\begin{equation}\label{eq:level-class-exact}
  1\longrightarrow\OO^\times/(E^\times\cap K_x)
  \longrightarrow\widehat\OO^\times/K_x
  \longrightarrow\Pic(\OO,x)
  \longrightarrow\Pic(\OO)\longrightarrow 1.
\end{equation}
Let $U=E^\times\cap K_x$, $I=[\widehat\OO^\times:K_x]$,
$w=|\OO^\times\cap E^{(1)}|$, and $w_U=|U\cap E^{(1)}|$. 

Then we see that
\begin{equation}\label{eq:level-packet-mass-regulator}
  \begin{aligned}
  m_{T,f}(K_x^{(1)})
  &=\frac{w_U}{|\Pic^1(\OO,x)|\,[\Gamma_x:N(U)]},\\
  \operatorname{Reg}(N(U))
  &=[\Gamma_x:N(U)]\operatorname{Reg}(\Gamma_x).
  \end{aligned}
\end{equation}

By \eqref{eq:order-zeta} and \eqref{eq:level-order-zeta}, since each
$\widehat\OO^\times$-coset consists of exactly
$I$ cosets of $K_x$ of the same norm, we have
\[
  \zeta_{\OO,x}(s)=I\zeta_{\OO}(s).
\]
The exact sequence \eqref{eq:level-class-exact} gives
\[
  |\Pic(\OO,x)|
  =\frac{Ih(\OO)}{[\OO^\times:U]}.
\]
The norm map induces an exact sequence
\[
  1\longrightarrow
  \frac{\OO^\times\cap E^{(1)}}{U\cap E^{(1)}}
  \longrightarrow\frac{\OO^\times}{U}
  \longrightarrow\frac{N(\OO^\times)}{N(U)}
  \longrightarrow 1.
\]
Thus
\[
  [\OO^\times:U]
  =\frac{w}{w_U}[N(\OO^\times):N(U)].
\]
Applying \eqref{eq:order-class-number-formula}, we obtain
\[
\operatorname{Res}_{s=1}\zeta_{\OO,x}(s)
  =I\operatorname{Res}_{s=1}\zeta_{\OO}(s)
 =\kappa_{F,dh}
  \frac{Ih(\OO)\operatorname{Reg}(N(\OO^\times))}
       {wD_F\Delta^{1/2}}
 =\kappa_{F,dh}
  \frac{|\Pic(\OO,x)|\operatorname{Reg}(N(U))}
       {w_UD_F\Delta^{1/2}}.
\]
Since $|\Pic(\OO,x)|=|Q_x||\Pic^1(\OO,x)|$,
\eqref{eq:level-packet-mass-regulator}
gives \eqref{eq:exact-packet-residue}.

For (ii), write $Z_v^0(s)$ for the local Euler factor
of $\zeta_{\OO,x}(s)$ at $v$, and fix an additive
Haar measure $\lambda_v$ on $E_v$.
Since
\[
  \lambda_v(aK_{x,v})=|N(a)|_v\lambda_v(K_{x,v}),
\]
the same volume computation as in \eqref{eq:order-local-mass} gives
\[
  \frac{Z_v(1,1)}{Z_v^0(1)}
  =\frac{\lambda_v(\mathcal L_v)}
        {\lambda_v(\OO_v)}.
\]

For $v\ne v_1$ or $\tau=0$, by
\eqref{eq:normalized-local-support}, the $\OO_v$-cosets
in $\mathcal L_v$ correspond to the
$B_{G,v}$-orbit of $y_v+\Lambda_v$ in
$V(F_v)/\Lambda_v$.
Since $H_{y,v}$ in \eqref{eq:local-y-stabilizer} is the stabilizer of $y_v+\Lambda_v$,
we have
\begin{equation}\label{eq:ordinary-local-residue}
  \frac{Z_v(1,1)}{Z_v^0(1)}
  =[B_{G,v}:H_{y,v}]
  =m_{G,v}(H_{y,v})^{-1}.
\end{equation}

For $v=v_1$ and $\tau>0$, by
\eqref{eq:split-Bowen-support}, we have
\begin{equation}\label{eq:split-local-residue}
  \frac{Z_{v_1}(1,1)}{Z_{v_1}^0(1)}
  =\frac{\lambda_{v_1}
    (\varpi_{v_1}^{e_1\tau}\OO_{E,v_1})}
    {\lambda_{v_1}(\OO_{E,v_1})}
  =q_{v_1}^{-2e_1\tau}.
\end{equation}
Since $y_{v_1}=0$, we have $H_{y,v_1}=B_{G,v_1}$
and hence $m_{G,v_1}(H_{y,v_1})=b(\tau)$.

Since the Euler factors of $L_{\mathcal L_f}(s,1)$ and
$\zeta_{\OO,x}(s)$ coincide at almost all places, we have
\[
  \frac{\operatorname{Res}_{s=1}L_{\mathcal L_f}(s,1)}
       {\operatorname{Res}_{s=1}\zeta_{\OO,x}(s)}
  =\prod_{v<\infty}\frac{Z_v(1,1)}{Z_v^0(1)}.
\]
Using \eqref{eq:ordinary-local-residue}, \eqref{eq:split-local-residue}
and \eqref{H-G volume relation}, we obtain
\eqref{eq:local-residue-comparison}.
\end{proof}

\begin{prop}\label{prop:main-term-estimate}
Fix $B_\infty$ and a compact set $C\subset V(\Adele_F)$.
Let $W=W_\rho$ be chosen as in
Lemma~\ref{lem:anisotropic-Mellin-scaling}(ii), choosing $W_0$ once
in terms of the fixed data $F,\Lambda,B_\infty,C$. For $\tau>0$, we assume \eqref{eq:exact-affine-split-form}
and $y_{v_1}=0$. Then
\begin{equation}\label{eq:residue-bound}
  |\mathbf{MT}(W)|
  \ll_{F,\Lambda,B_\infty,C} b(\tau)q_{v_1}^{-2e_1\tau},
\end{equation}
uniformly in $\tau\in\Z_{\geq 0}$ and $y\in C$.
\end{prop}

\begin{proof}
Combining \eqref{eq:main-term-definition}, \eqref{eq:main-residue},
\eqref{eq:exact-packet-residue} and \eqref{eq:local-residue-comparison} yields
\[
  |\mathbf{MT}(W)|
  \ll_{F,\Lambda,B_\infty,C}
  \frac{\Nm(\beta)^{-1}\widehat W(0,1)}{\Delta^{1/2}}
  b(\tau)q_{v_1}^{-2e_1\tau}.
\]
By Lemma~\ref{lem:anisotropic-Mellin-scaling} and
\eqref{eq:rho-product},
\[
  \Nm(\beta)^{-1}\widehat W_\rho(0,1)
  =c_{F,\Lambda}\Delta^{1/2}\widehat W_0(0,1).
\]
Since $\widehat W_0(0,1)$ is bounded in terms of the fixed data,
\eqref{eq:residue-bound} follows.
\end{proof}

\subsection{Critical-line estimate}
We first prove a general estimate that works for all quadratic \'etale algebras.

Let $K$ be a nonarchimedean local field with ring of
integers $R$, with uniformizer $\varpi$, and residue cardinality $q_K$. We normalize $|\varpi|_K=q_K^{-1}$. Let $L/K$ be a quadratic \'etale algebra with maximal
order $S$. Let $A=R+\varpi^\ell S$ for some $\ell\in\Z_{\geq0}$. Take an  additive Haar measure $m_L$ on $L$ with $m_L(S)=1$.

For $w\in L$, put
\[
  \mathfrak j_w=\{a\in S:aw\in S\},
  \qquad \Nm(\mathfrak j_w)=[S:\mathfrak j_w].
\]
For $x,z\in L$ and a compact subgroup
$H\subseteq\operatorname{GL}_R(A)$, acting on $L=A\otimes_R K$, set
\[
  H_x=\{u\in A^\times:(u-1)x\in A\},
  \qquad I_x=[A^\times:H_x].
\]
Set
\[
  \mathcal C(x,z)=x+A-Hz,\qquad
  k(z)=\min\{k\in\Z_{\geq0}:\varpi^k z\in A\}.
\]
For each unitary character $\chi$ of $L^\times$
trivial on $H_x$, define
\[
  Z_{\mathcal C}(s,\chi)
  =\frac{1}{m_L(H_x)}
  \int_{\mathcal C(x,z)\cap L^\times}
  \chi(w)|N_{L/K}(w)|_K^{s-1}\,dw,
  \qquad \Re(s)>0.
\]
We write $L(s,\chi,L/K)$ for the standard local
$L$-factor attached to $\chi$.

\begin{lem}\label{lem:local-euler-factor-estimate} Assume $\mathcal C(x,z)$ is $H_x$-stable. Then for every unitary character $\chi$ of $L^\times$ trivial on $H_x$ and every $t\in\R$, we have
\begin{equation}\label{eq:local-critical-line}
  \left|
    \frac{Z_{\mathcal C}(\frac12+it,\chi)}
         {L(\frac12+it,\chi,L/K)}
  \right|
  \ll q_K^{2k(z)}(\ell+1)I_x\Nm(\mathfrak j_x)^{-1/2}.
\end{equation}
\end{lem}

\begin{proof}
In the split case write $w=(w_1,w_2)$ and set $|w|_i=|w_i|_K$
for $i=1,2$. In the field case set
$|w|_1=|w|_2=|N_{L/K}(w)|_K^{1/2}$.
Both $|\cdot|_i$ restrict to $|\cdot|_K$ on the scalar copy of $K$, and
$|N_{L/K}(w)|_K=|w|_1|w|_2$.

We first claim that
\begin{equation}\label{eq:correct-half-line}
  q_K^{-\ell}\sum_{a\in R/\varpi^\ell R}
  \max\{|w+a|_i,q_K^{-\ell}\}^{-1}
  \ll (\ell+1)\min\{1,|w|_i^{-1}\}.
\end{equation}
If $|w|_i>1$, every summand equals $|w|_i^{-1}$.

Now suppose that $|w|_i\leq 1$. For $0\leq\lambda\leq\ell$,
if $|w+a|_i,|w+b|_i\leq q_K^{-\lambda}$, then
\[
  |a-b|_K\leq q_K^{-\lambda}.
\]
Hence all such $a$ belong to the same residue class
modulo $\varpi^{\lceil\lambda\rceil}R$, and
\[
  \#\{a\in R/\varpi^\ell R:
  |w+a|_i\leq q_K^{-\lambda}\}
  \leq q_K^{\ell-\lceil\lambda\rceil}.
\]
Since the nonzero values of $|\cdot|_i$ are integral
or half-integral powers of $q_K$, we have
\[
 q_K^{-\ell}\sum_{a\in R/\varpi^\ell R}
  \max\{|w+a|_i,q_K^{-\ell}\}^{-1}
 \leq q_K^{-\ell}
  \sum_{\substack{\lambda\in\frac12\Z\\
                  0\leq\lambda\leq\ell}}
  q_K^\lambda q_K^{\ell-\lceil\lambda\rceil}
 \leq 2\ell+1.
\]
This proves \eqref{eq:correct-half-line}.

Decompose
\[
  A=\coprod_{a\in R/\varpi^\ell R}
  (a+\varpi^\ell S).
\]
For any $c\in L$, we claim that
\begin{equation}\label{eq:local-ball-integral}
  \int_{c+\varpi^\ell S}|N_{L/K}(w)|_K^{-1/2}\,dw
  \ll q_K^{-2\ell}
  \prod_{i=1}^2\max\{|c|_i,q_K^{-\ell}\}^{-1/2}.
\end{equation}
In the split case, the integral factors as
\[
  \prod_{i=1}^2
  \int_{c_i+\varpi^\ell R}|w_i|_K^{-1/2}\,dw_i.
\]
If $|c_i|_K>q_K^{-\ell}$, the corresponding integral
equals $q_K^{-\ell}|c_i|_K^{-1/2}$.
Otherwise, we have
\[
  \int_{\varpi^\ell R}|w_i|_K^{-1/2}\,dw_i
  =q_K^{-\ell/2}\int_R|w_i|_K^{-1/2}\,dw_i
  \ll q_K^{-\ell/2}.
\]
This proves \eqref{eq:local-ball-integral} in the
split case.

If $L$ is a field and $|c|_1>q_K^{-\ell}$, then
$|N_{L/K}(w)|_K=|N_{L/K}(c)|_K$ throughout the ball.
Otherwise, the substitution $w=\varpi^\ell w'$ gives
\[
  \int_{\varpi^\ell S}|N_{L/K}(w)|_K^{-1/2}\,dw
  =q_K^{-\ell}\int_S|N_{L/K}(w')|_K^{-1/2}\,dw'
  \ll q_K^{-\ell}.
\]
Thus \eqref{eq:local-ball-integral} holds in both cases.

For $\ell>0$, we have
\[
  m_L(A^\times)
  =(q_K^\ell-q_K^{\ell-1})q_K^{-2\ell}
  =q_K^{-\ell}(1-q_K^{-1}).
\]
For $\ell=0$, we have $m_L(S^\times)\asymp 1$.
Hence $m_L(A^\times)\asymp q_K^{-\ell}$.

Summing \eqref{eq:local-ball-integral} over
$a\in R/\varpi^\ell R$ and applying
Cauchy--Schwarz, we obtain
\begin{align}
 &\frac{1}{m_L(A^\times)}
  \int_{x+A}|N_{L/K}(w)|_K^{-1/2}\,dw 
 \ll
  \prod_{i=1}^2
  \left(
    q_K^{-\ell}\sum_{a\in R/\varpi^\ell R}
    \max\{|x+a|_i,q_K^{-\ell}\}^{-1}
  \right)^{1/2} \notag\\
 &\quad\ll
  (\ell+1)\prod_{i=1}^2
  \max\{1,|x|_i\}^{-1/2}
  =(\ell+1)\Nm(\mathfrak j_x)^{-1/2},
  \label{eq:centered-local-integral}
\end{align}
where the last inequality follows from
\eqref{eq:correct-half-line}.

Now set $k=k(z)$. Since $H$ preserves $A$, we have
$\varpi^k\mathcal C(x,z)\subseteq\varpi^k x+A$. On $\Re(s)=1/2$, the
substitution $w=\varpi^{-k}w'$ has additive Jacobian $q_K^{2k}$ and norm
weight $q_K^{-k}$, so
\[
 |Z_{\mathcal C}(\tfrac12+it,\chi)|
  \leq\frac{q_K^k}{m_L(H_x)}
  \int_{\varpi^k x+A}|N_{L/K}(w)|_K^{-1/2}\,dw
 \ll q_K^k(\ell+1)I_x \Nm(\mathfrak j_{\varpi^k x})^{-1/2}.
\]
Since $\chi$ is unitary,
$|L(\tfrac12+it,\chi,L/K)^{-1}|\leq(1+q_K^{-1/2})^2$. Finally,
$\Nm(\mathfrak j_x)/\Nm(\mathfrak j_{\varpi^k x})\leq|S/\varpi^kS|=q_K^{2k}$, completing the proof.
\end{proof}

\begin{cor}\label{cor:local-modified-factor}
Let $y_f$ lie in a fixed compact set $C\subset V(\Adele_{F,f})$. When
$\tau>0$, assume \eqref{eq:exact-affine-split-form} and $y_{v_1}=0$.
Then, uniformly in $\chi_\omega$, $u\in\R$, $\tau\in\Z_{\ge 0}$, and
$y_f$, for every $\epsilon>0$,
\begin{align}
  &m_{G,f}(G(y_f))
  \left|\prod_{v\in\Sigma}
  \mathscr E_v(\tfrac12+iu,\chi_{\omega,v})\right| \notag\\
  &\qquad\ll_{F,\Lambda,v_1,C,\epsilon}
  b(\tau)q_{v_1}^{-e_1\tau}
  \bigl(\Delta\Nm(\mathfrak n(q))\bigr)^\epsilon
  [\widehat\OO^\times:K_x]\,\Nm(\mathfrak J_x)^{-1/2}.
  \label{eq:local-modified-factor-bound}
\end{align}
\end{cor}

\begin{proof}
With $H_{y,v}$ as in Lemma~\ref{lem:exact-local-correlation-support}
(using its Bowen version at $v_1$), we have
$G(F_v)\cap(e,y_v)B_v(e,y_v)^{-1}=H_{y,v}$ and therefore
\begin{equation}\label{eq:MBf-reductive-bound}
  m_{G,f}(G(y_f))=\prod_{v<\infty}m_{G,v}(H_{y,v})\leq b(\tau).
\end{equation}

Recall that $\OO_v=\OO_{F,v}+\varpi_v^{c_v}\OO_{E,v}$ with $c_v=v(\mathfrak f)$, and set
\[
  k(z_v')=\min\{k\geq 0:\varpi_v^k z_v'\in\OO_v\}.
\]
For every bad place $v\ne v_1$, Lemma~\ref{lem:local-euler-factor-estimate}
applied with $A=\OO_v$, $H=\SL_{\OO_{F,v}}(\OO_v)$, $x=x_v'$, and
$z=z_v'$, with $H_x=K_{x,v}$, gives
\begin{equation}\label{eq:local-half-line-calculation}
  |\mathscr E_v(\tfrac12+iu,\chi_{\omega,v})|
  \ll q_v^{2k(z_v')}(c_v+1)[\OO_v^\times:K_{x,v}]
  |\OO_{E,v}/\mathfrak J_{x,v}|^{-1/2}.
\end{equation}

When $\tau>0$, the centered split hypothesis at $v_1$ gives
$x_{v_1}'=z_{v_1}'=0$, $\OO_{v_1}=\OO_{E,v_1}$, and
$K_{x,v_1}=\OO_{E,v_1}^\times$, so \eqref{eq:Bowen-local-factor} yields
\begin{equation}\label{eq:critical-Bowen-factor}
  |\mathscr E_{v_1}(\tfrac12+iu,\chi_{\omega,v_1})|=q_{v_1}^{-e_1\tau}.
\end{equation}
When $\tau=0$, we have $B_{G,v_1}=\SL(\Lambda_{v_1})$ and
$B_{V,v_1}=\Lambda_{v_1}$, so \eqref{eq:local-half-line-calculation}
applies at $v_1$ as well, while $b(0)=q_{v_1}^{0}=1$.

Since $y_f$ varies in a fixed compact set, there is a fixed nonzero
ideal $\mathfrak d\subset\OO_F$ with
$\mathfrak d y_f\subseteq\widehat\Lambda$, hence
$\mathfrak d z'\subseteq\widehat\OO$ and $\prod_v q_v^{2k(z_v')}\ll_{F,\Lambda,C}1$.
Moreover, $\prod_v[\OO_v^\times:K_{x,v}]=[\widehat\OO^\times:K_x]$ and
$\prod_v|\OO_{E,v}/\mathfrak J_{x,v}|=\Nm(\mathfrak J_x)$.

Outside a fixed finite set of places, every $v\in\Sigma$ divides
$\mathfrak f\mathfrak n(q)$. The divisor bound therefore gives, for
every fixed $C_1>1$,
\[
  C_1^{|\Sigma|}\prod_{v\mid\mathfrak f}(c_v+1)
  \ll_{F,\Lambda,v_1,C,C_1,\epsilon}\bigl(\Delta\Nm(\mathfrak n(q))\bigr)^\epsilon.
\]
Multiplying \eqref{eq:local-half-line-calculation} over $v\in\Sigma$
and inserting \eqref{eq:MBf-reductive-bound} and
\eqref{eq:critical-Bowen-factor} yields
\eqref{eq:local-modified-factor-bound}.
\end{proof}

By \eqref{eq:infinity-type-parameters}, the infinity type of $\psi_\omega$ is
$\prod_\sigma\operatorname{sgn}(x_\sigma)^{\epsilon_\sigma}|x_\sigma|^{-2\pi i\vartheta_{\omega,\sigma}}$.
Since $E/F$ is CM we have $\eta_{E/F,\sigma}=\operatorname{sgn}$ at
every real place, and hence
\begin{equation}\label{eq:arch-conductor-product}
  C_\infty(\psi_\omega|\cdot|^{iu})
  C_\infty(\psi_\omega\eta_{E/F}|\cdot|^{iu})
  \asymp_F\prod_\sigma(1+|u-2\pi\vartheta_{\omega,\sigma}|)^2.
\end{equation}

\begin{lem}\label{lem:no-regulator-loss}
For every $A>d-1$,
\begin{equation}\label{eq:no-regulator-loss}
  \frac{1}{\operatorname{Reg}(\Gamma_x)}
  \sum_{\vartheta\in\Lambda_x^\vee}(1+\|\vartheta\|)^{-A}
  \ll_{F,A}1.
\end{equation}
\end{lem}

\begin{proof}
Let $\Lambda_F=\log\OO_{F,+}^\times$. Then
\[
  \operatorname{Reg}(\Gamma_x)
  =[\Lambda_F:\Lambda_x]\operatorname{covol}_{H_0}(\Lambda_F),
  \qquad
  [\Lambda_x^\vee:\Lambda_F^\vee]=[\Lambda_F:\Lambda_x].
\]
Since $A>d-1$, the sum
\[
  \sum_{\vartheta\in\Lambda_F^\vee}
  (1+\|\vartheta+a\|)^{-A}
\]
converges uniformly for $a$ in a bounded fundamental
domain of $\Lambda_F^\vee$.
Summing over the $[\Lambda_x^\vee:\Lambda_F^\vee]$ cosets of $\Lambda_F^\vee$
in $\Lambda_x^\vee$, we obtain
\[
  \sum_{\vartheta\in\Lambda_x^\vee}(1+\|\vartheta\|)^{-A}
  \ll_{F,A}[\Lambda_x^\vee:\Lambda_F^\vee].
\]
Dividing by $\operatorname{Reg}(\Gamma_x)$ gives
\eqref{eq:no-regulator-loss}.
\end{proof}

\begin{cor}\label{cor:uniform-Fourier-Mellin-summability}
For every $B\geq 0$ and every bounded family of weights $W$ in
$C_c^\infty([0,\infty)^d)$,
\begin{equation}\label{eq:uniform-Fourier-Mellin-summability}
  \frac{1}{\operatorname{Reg}(\Gamma_x)}
  \sum_{\vartheta\in\Lambda_x^\vee}\int_\R
  |\widehat W(\vartheta,\tfrac12+iu)|(1+|u|+\|\vartheta\|)^B\,du
  \ll_{F,W,B}1.
\end{equation}
\end{cor}

\begin{proof}
By the rapid decay of the Fourier--Mellin transform
\cite[Appendix~4.A, pp.~89--90]{IK04}, we have
\[
 \int_\R|\widehat W(\vartheta,\tfrac12+iu)|
  (1+|u|+\|\vartheta\|)^B\,du
 \ll_{W,B,d}
  \int_\R(1+|u|+\|\vartheta\|)^{-d-1}\,du
 \ll_{W,B,d}(1+\|\vartheta\|)^{-d},
\]
uniformly for $W$ in the given bounded family.
Applying Lemma~\ref{lem:no-regulator-loss} with $A=d$
gives \eqref{eq:uniform-Fourier-Mellin-summability}.
\end{proof}

\begin{cor}\label{cor:archimedean-discriminant-factor}
Let $W_0$ and $W_\rho$ be as in
Lemma~\ref{lem:anisotropic-Mellin-scaling}(ii). For every $B\geq 0$,
\begin{equation}
 \frac{\Nm(\beta)^{-1/2}}{\operatorname{Reg}(\Gamma_x)|Q_x|}
  \sum_{\omega\in\widehat{\mathcal C_x}}\int_\R
  |\widehat W_\rho(\vartheta_\omega,\tfrac12+iu)|
  (1+|u|+\|\vartheta_\omega\|)^B\,du
 \ll_{F,\Lambda,W_0,B}\Delta^{1/4}.
  \label{eq:archimedean-discriminant-factor}
\end{equation}
\end{cor}

\begin{proof}
Each $\vartheta\in\Lambda_x^\vee$ has exactly $|Q_x|$ lifts to
$\widehat{\mathcal C_x}$, while \eqref{eq:critical-Mellin-scaling} and
\eqref{eq:rho-product} give
\[
  \Nm(\beta)^{-1/2}R(\rho)^{1/2}=c_{F,\Lambda}^{1/2}\Delta^{1/4}.
\]
Canceling $|Q_x|$ and applying
Corollary~\ref{cor:uniform-Fourier-Mellin-summability} to $W_0$ yields
\eqref{eq:archimedean-discriminant-factor}.
\end{proof}
Fix $B_\infty$ and a compact set $C\subset V(\Adele_F)$.
\begin{prop}\label{prop:critical-line-estimate}
Let $W=W_\rho$ be a smooth majorant as in
Lemma~\ref{lem:anisotropic-Mellin-scaling}(ii), choosing $W_0$ once
in terms of the fixed data $F,\Lambda,B_\infty,C$.
When $\tau>0$, assume
\eqref{eq:exact-affine-split-form} and $y_{v_1}=0$.
Then, for every $\epsilon>0$, we have
\begin{equation}\label{eq:critical-line-bound}
  |\mathbf{ST}(W)|
  \ll_{F,\Lambda,v_1,B_\infty,C,\epsilon}
  b(\tau)q_{v_1}^{-e_1\tau}
  \Delta^{-1/16+\epsilon}
  \Nm(\mathfrak n(q))^{1+\epsilon},
\end{equation}
uniformly in $\tau\in\Z_{\geq0}$ and $y\in C$.
\end{prop}

\begin{proof}
Set $\delta=\min\{\epsilon/4,1/64\}$.
By Lemma~\ref{lem:local-extension-conductor}, we have
\begin{equation}\label{eq:finite-critical-conductor}
  \bigl(C_f(\psi_\omega)
  C_f(\psi_\omega\eta_{E/F})\bigr)^{3/16+\delta}
  \leq
  \bigl(\Delta\Nm(\mathfrak J_x)\bigr)^{3/16+\delta}.
\end{equation}
By \eqref{eq:arch-conductor-product}, we also have
\begin{equation}\label{eq:arch-critical-conductor}
  \bigl(C_\infty(\psi_\omega|\cdot|^{iu})
  C_\infty(\psi_\omega\eta_{E/F}|\cdot|^{iu})\bigr)^{3/16+\delta}
  \ll_F (1+|u|+\|\vartheta_\omega\|)^d.
\end{equation}
Combining \eqref{eq:packet-mass-bound} and
\eqref{eq:local-modified-factor-bound}, the latter with the finite-adelic
projection of $C$, each with exponent $\epsilon/4$, and using
\eqref{eq:norm-image-index-identity}, we obtain
\begin{equation}\label{eq:weighted-local-critical-bound}
\begin{aligned}
&m_{T,f}(K_x^{(1)})m_{G,f}(G(y_f))
 \prod_{v\in\Sigma}
 \left|\mathscr E_v(\tfrac12+iu,\chi_{\omega,v})\right|\\
&\qquad\ll_{F,\Lambda,v_1,B_\infty,C,\epsilon}
 b(\tau)q_{v_1}^{-e_1\tau}
 \Delta^{-1/2+\epsilon/2}
 [N(\widehat\OO^\times):N(K_x)]\\
&\qquad\quad\times
 \Nm(\mathfrak J_x)^{-1/2}
 \Nm(\mathfrak n(q))^{\epsilon/4}.
\end{aligned}
\end{equation}
Substituting \eqref{eq:weighted-local-critical-bound}, \eqref{eq:finite-critical-conductor} and
\eqref{eq:arch-critical-conductor} into \eqref{eq:secondary-term-integral-bound}
with $\epsilon$ replaced by $\delta$, and applying
Corollary~\ref{cor:archimedean-discriminant-factor}
with $B=d$ to the sum and integral, we obtain
\begin{align*}
|\mathbf{ST}(W)|
&\ll_{F,\Lambda,v_1,B_\infty,C,\epsilon}
 b(\tau)q_{v_1}^{-e_1\tau}
 \Delta^{-1/16+\epsilon/2+\delta}
 [N(\widehat\OO^\times):N(K_x)]\\
&\quad\times
 \Nm(\mathfrak J_x)^{-5/16+\delta}
 \Nm(\mathfrak n(q))^{\epsilon/4}.
\end{align*}
Because $\delta\leq 1/64$, the factor
$\Nm(\mathfrak J_x)^{-5/16+\delta}$ is at most one.
Proposition~\ref{prop:packet-mass-and-norm-image} gives
$[N(\widehat\OO^\times):N(K_x)]\ll_F\Nm(\mathfrak n(q))$. This proves \eqref{eq:critical-line-bound}.
\end{proof}

\subsection{Cross-correlation bound}

\begin{prop}\label{prop:shifted-line-bound}
Fix $B_\infty$ and a compact set $C\subset V(\Adele_F)$.
For $\tau\in\Z_{\geq 0}$, let $B=B(\tau)$ be the
Bowen test neighborhood and let $y\in C$.
When $\tau>0$, assume \eqref{eq:exact-affine-split-form}
and $y_{v_1}=0$.
Then, for every $\epsilon>0$, uniformly in $\tau$ and $y$,
\begin{align}
  \Cor(\lambda_q,\nu_y)[f_\tau]
  \ll_{F,\Lambda,v_1,B_\infty,C,\epsilon}{}&
  \RO_{f_\tau}(0)+b(\tau)q_{v_1}^{-2e_1\tau}\notag\\
  &+b(\tau)q_{v_1}^{-e_1\tau}
  \Delta^{-1/16+\epsilon}
  \Nm(\mathfrak n(q))^{1+\epsilon}.
  \label{eq:correlation-bound}
\end{align}
\end{prop}

\begin{proof}
By Lemma~\ref{lem:anisotropic-Mellin-scaling},
we can choose a smooth weight $W_\rho$ satisfying \eqref{eq:smooth-arch-majorant}.
By Propositions~\ref{prop:correlation-invariant-sum}
and~\ref{prop:subconvexity-expansion}, we have
\[
  \Cor(\lambda_q,\nu_y)[f_\tau]-\RO_{f_\tau}(0)
  \leq \mathbf{MT}(W_\rho)+\mathbf{ST}(W_\rho).
\]
By \eqref{eq:residue-bound} and \eqref{eq:critical-line-bound}, we obtain \eqref{eq:correlation-bound}.
\end{proof}

\subsection{Equidistribution in the restricted torsion range}
\begin{proof}[Proof of Theorem~\ref{thm:main} under \hypref{H5}]
By Proposition~\ref{prop:rank-one-reduction},
we may assume $r=1$.
Let $q_i=q_{x_i,g_i}\eta_i$, where $\eta_i$
is chosen as in Lemma~\ref{lem:bounded-split-normalization}.
By \eqref{eq:split-normalization-comparison}, we have
\[
  \Delta(\OO(q_i))\to\infty,\qquad
  \Nm(\mathfrak n(q_i))\ll\Delta(\OO(q_i))^A.
\]
Since $A<1/16$, we may choose $\epsilon>0$ such that
$-1/16+A+(1+A)\epsilon<0$. Hence
\[
  \Delta(\OO(q_i))^{-1/16+\epsilon}
  \Nm(\mathfrak n(q_i))^{1+\epsilon}
  \ll
  \Delta(\OO(q_i))^{-1/16+A+(1+A)\epsilon}
  =o(1).
\]

Let $C$ and $Q$ be as in
Proposition~\ref{prop:equidistribution-criterion}.
By Proposition~\ref{prop:zero-orbit-removal},
the zero-orbit term vanishes for all sufficiently
large $i$, uniformly in $y\in C$.
Applying \eqref{eq:correlation-bound} and integrating
over $C$, we obtain
\[
 \Cor(\widetilde\lambda_i,\nu_Q)[f_\tau]
  =\int_C
    \Cor(\widetilde\lambda_i,\nu_y)[f_\tau]\,dQ(y)
 \ll b(\tau)q_{v_1}^{-2e_1\tau}
    +b(\tau)q_{v_1}^{-e_1\tau}o(1).
\]
It follows that
\[
  \limsup_{i\to\infty}
  \Cor(\widetilde\lambda_i,\nu_Q)[f_\tau]
  \ll b(\tau)q_{v_1}^{-2e_1\tau}.
\]
Now the criterion by
Proposition~\ref{prop:equidistribution-criterion}
shows that $\lambda_i\to m_1$.
The general case follows from
Proposition~\ref{prop:rank-one-reduction}.
Pushing forward to $Y_{r,K}$ gives
$\mu_i\to m_{r,K}$.
\end{proof}

\part{The positive-sieve method}\label{part:sieve}

\section{Introduction to the sieve method}
We now treat the range in which the torsion-dependent error in Part~\ref{part:fourier} need not tend to zero. Our positive-sieve method is inspired by Khayutin's proof of the Michel--Venkatesh mixing conjecture \cite{Khayutin19}.

We bound the cross-correlation by a theta average. Proposition~\ref{prop:theta-positive-count}(i) expresses its nonzero-orbit contribution as a positive norm count divided by the inverse volume of the refined stabilizer. We group the norm count according to the part of each ideal supported on the primes dividing the denominator, conductor or relative discriminant, and its coprime part (Proposition~\ref{prop:sieve-grouping}). The local counts at the former primes give nonnegative weights, which need not be multiplicative, while the contribution from the remaining primes is multiplicative and has value at most two at each prime.

The sieve of Lemma~\ref{lem:ideal-sieve} bounds the resulting sums using divisor-sum estimates for the nonnegative weights. Section~\ref{sec:local-arithmetic} computes the local average masses and establishes the Fourier and progression estimates, using Appendix~\ref{app:local-counts}. The constant Fourier modes determine the average masses, and the nonzero Fourier modes control the errors. Section~\ref{sec:completion} applies Poisson summation to smooth weights on fractional ideal lattices; Proposition~\ref{prop:sieve-divisor-distribution} gives the required divisor-distribution estimates. The exact mass identity \eqref{eq:sieve-exact-average-mass} and the volume comparison \eqref{eq:sieve-mass-volume} normalize the sieve main term.

In Section~\ref{sec:positive-count}, the positive ideal sieve and the near-one comparison for quadratic Hecke $L$-functions give the upper bound in Theorem~\ref{thm:positive-count}, under the growth hypothesis \eqref{eq:large-hypothesis}. Section~\ref{sec:geometry} transfers this bound to the shrinking Bowen neighborhoods. Combining it with the estimate in Part~\ref{part:fourier}, we remove \hypref{H5}.

\section{Local norm counts and global estimates}\label{sec:local-arithmetic}
We work directly with the nonnegative norm counts. Finally, their local masses will determine the normalization of the global sieve estimate.

Throughout this part we use the notation of Section~\ref{sec:rank-one-correlation}.
Recall that $q=(l,\xi)\in P(\Adele_F)$ and
$\OO=\OO(q)$ is its multiplier order given by
\eqref{eq:normalized-order}. We use $x'$ from \eqref{eq:normalized-affine-centers} and the denominator ideals $\mathfrak n(q)$ and $\mathfrak m$ from \eqref{eq:translated-affine-annihilator} and \eqref{eq:new-denominator}.

\subsection{Denominators and refined stabilizers}\label{subsection deno}
Set
\begin{equation}\label{eq:scales}
 \begin{gathered}
 M=\Nm\mathfrak m,\qquad f_0=\Nm\mathfrak f,\qquad
 D=\Nm\mathfrak d_{E/F},\\
 X_0=M^2\sqrt\Delta,\qquad Z=M\sqrt\Delta.
 \end{gathered}
\end{equation}
Recall that $\Delta=f_0^2D$ by \eqref{eq:order-discriminant}.
By \eqref{eq:denominator-inclusions}, we have
\begin{equation}\label{eq:denominator-sandwich}
 M\le \Nm(\mathfrak n(q))\le Mf_0.
\end{equation}

\notanchor{local-depth}For every finite place $v$, let $\mu_v=v(\mathfrak m)$ and $\ell_v=\mu_v+c_v$, with $c_v=v(\mathfrak f)$ as above.
In the local arguments at a fixed finite place $v$, write $R=\OO_{F,v}$, $S=\OO_{E,v}$,
$\pi=\varpi_v$, and $N=N_{E_v/F_v}$, with $v(\pi)=1$ and $v(0)=+\infty$.
We set $S^1=\ker(N:S^\times\to R^\times)$.
For each $a\in\Z_{\geq0}$, define
\begin{equation}\label{eq:local-depth-index}
 K_v^*(a)=S^1\cap(1+\pi^aS)
 \qquad I_v(a)=[S^1:K_v^*(a)].
\end{equation}
We set
\begin{equation}\label{eq:refined-local-support}
 C_v=\varpi_v^{\mu_v}x'_v+\varpi_v^{\mu_v}\OO_{F,v}+\varpi_v^{\ell_v}\OO_{E,v},
 \qquad K_v^*=K_v^*(\ell_v).
\end{equation}
By minimality of $\mu_v$, we know $\pi^{\mu_v}x'_v$ is in $S$. And if $\mu_v>0$, it is in $S\setminus\pi S$.

\notanchor{bad-primes}Let $\mathcal P$ be the set of finite places dividing
$\mathfrak m\mathfrak f\mathfrak d_{E/F}$, identified with their prime ideals. Write $(\mathfrak a,\mathcal P)=1$ if no prime in $\mathcal P$ divides $\mathfrak a$.

\begin{lem}\label{lem:refined-stabilizer}
At every finite place $v$, the following hold:
\begin{enumerate}
\item[\rm (i)] The subgroup $K_v^*$ defined in \eqref{eq:refined-local-support} is contained in $K_{x,v}\cap E_v^{(1)}$, where $K_{x,v}$ is given by \eqref{eq:Kx}.
\item[\rm (ii)] Multiplication by $K_v^*$ preserves the set $C_v$ in \eqref{eq:refined-local-support}.
\end{enumerate}
\end{lem}

\begin{proof}
(1) We suppose first that $\ell_v>0$. Let $u\in K_v^*$. When $c_v>0$, the inclusion
$1+\pi^{\ell_v}S\subseteq1+\pi^{c_v}S\subseteq\OO_v^\times$ 
gives that $u\in\OO_v^\times$. When $c_v=0$, the same conclusion holds since $\OO_v^\times=S^\times$.

Notice that $(u-1)x'_v\in\pi^{c_v}S\subseteq\OO_v$, since $\ell_v=\mu_v+c_v$.
As $C_v\subseteq S$ is a union of classes modulo $\pi^{\ell_v}S$,
it is preserved by $u$. 

(2) If $\ell_v=0$, then $x'_v\in S=\OO_v$,
$C_v=S$, and both assertions follow from $K_v^*=S^1$.
\end{proof}

\subsection{Local disintegration and average masses}\label{subsection kv counting}
In this subsection we define the counting functions at every finite place and compute their average.

For $s\in R\setminus\{0\}$ put
\begin{equation}\label{eq:refined-local-count}
 r_v^*(s)=\#\bigl(K_v^*\backslash\{z\in C_v:N(z)=s\}\bigr),
\end{equation}
and set $r_v^*(0)=0$.

\begin{lem}\label{lem:finite-local-norm-count}
For $s\in R\setminus\{0\}$, write $j=v(s)$. The integral principal $S$-ideals generated by elements $z\in S$ of norm $s$ are described as follows:
\begin{enumerate}
\item[\rm (i)] If $S=R\times R$, they are $(\pi^i R,\pi^{j-i}R)$ for $0\le i\le j$.
\item[\rm (ii)] If $E_v/F_v$ is an unramified quadratic field, there are no such ideals for odd $j$. For even $j$, the unique ideal is $\pi^{j/2}S$.
\item[\rm (iii)] If $E_v/F_v$ is ramified, the only possible ideal is $\varpi_E^j S$, where $\varpi_E$ is a uniformizer of $S$. It occurs if and only if $s/N(\varpi_E)^j\in N(S^\times)$.
\item[\rm (iv)] The generators of each such ideal having norm $s$ form a single $S^1$-orbit. In particular, there are at most $j+1$ such ideals and $r_v^*(s)$ is finite.
\end{enumerate}
\end{lem}

\begin{proof}
For any $s\in R\setminus\{0\}$ and $z\in S$ with $N(z)=s$, consider the principal ideal $(z)\subseteq S$. Since $N((z))=(s)$ and $S$ is either a Dedekind domain or $R\times R$, we prove that there are only finitely many possible principal $S$-ideals:
\begin{enumerate}
    \item In the split case, $S\cong R\times R$. If $s=\pi^j\alpha$ with $\alpha\in R^\times$, then the possible principal ideals are
    \[
(\pi^i,\pi^{j-i})\quad(i=0,1,2,\ldots,j).
\]
    There are only finitely many choices.
    \item In the unramified quadratic field case:
    $(\pi)S$ is a prime ideal. If $v(s)=j$, then: 
    \begin{enumerate}
        \item If $j$ is odd, there is no such $(z)$.
        \item If $j$ is even, then there is only one possible ideal $(\pi^{j/2})$.
    \end{enumerate}
    There are only finitely many choices.
    \item In the ramified quadratic field case:
    Choose a uniformizer $\varpi_E$ of $S$. Since the residue degree is one, $v(N(z))=j$ implies $(z)=\varpi_E^j S$. Its generators have the form $\varpi_E^j u$ with $u\in S^\times$, and one of them has norm $s$ if and only if $s/N(\varpi_E)^j\in N(S^\times)$.
\end{enumerate}

In the split case, $(\pi^i,\pi^{j-i}\alpha)$ has norm $s=\pi^j\alpha$ and generates the indicated ideal. In the unramified case with even $j$, the norm on $S^\times$ is surjective onto $R^\times$, so there is a generator of norm $s$. If two generators $z,z'$ of one of these ideals have norm $s$, then $z'/z\in S^\times$ and $N(z'/z)=1$. Conversely, multiplication by $S^1$ preserves both the ideal and the norm.

Since $K_v^*$ has finite index in $S^1$, each such $S^1$-orbit contains finitely many $K_v^*$-orbits. Hence the counting set is finite.
\end{proof}

We normalize the additive Haar measures by $\operatorname{vol}(R)=
\operatorname{vol}(S)=1$. Put
\[
 \alpha_v=\begin{cases}1-\eta_{E/F}(v)/q_v,&E_v/F_v\text{ unramified or split},\\
 2,&E_v/F_v\text{ ramified}\end{cases}.
\]

Write $m_v$ for the average of $r_v^*$ with respect to the normalized additive Haar measure on $R$.

\Needspace{5\baselineskip}
\begin{lem}\label{lem:sieve-local-mass}
Let $r_v^*$ be the local orbit count in \eqref{eq:refined-local-count}, and let $ds$ and $dz$ be the additive Haar measures on $R$ and $S$ with $\operatorname{vol}(R)=\operatorname{vol}(S)=1$. The following identities hold:
\begin{enumerate}
\item[\rm (i)] For every nonnegative measurable function $\phi$ on $R$,
\begin{equation}\label{eq:sieve-local-mass}
 \int_R r_v^*(s)\phi(s)\,ds
 =\frac{I_v(\ell_v)}{\alpha_v}\int_{C_v}\phi(N(z))\,dz.
\end{equation}
\item[\rm (ii)] We can calculate the average of $r_v^*(s)$:
\begin{equation}\label{eq:local-average-mass}
 m_v=\int_Rr_v^*(s)\,ds
 =\frac{I_v(\ell_v)}{\alpha_v}q_v^{-2\mu_v-c_v}.
\end{equation}
\end{enumerate}
\end{lem}

\begin{proof}
As for (i), we first consider a principal $S$-ideal $\mathfrak b=z_0S$ with $N(z_0)\ne0$. Fix an $s\ne0$; then the generators that satisfy
\[
(z)=\mathfrak b,\ \ \ N(z)=s
\]
form an $S^1$-orbit if they exist. Since
\[
[S^1:K_v^*]=I_v(\ell_v),
\]
such an $S^1$-orbit decomposes into $I_v(\ell_v)$ $K_v^*$-orbits. Since $K_v^*$ keeps $C_v$, each coset has the same probability Haar measure $1/I_v(\ell_v)$ in the fiber. Write $r_{\mathfrak b}(s)$ for the number of these cosets in $C_v$.

The normalized Haar measure on $S^\times$ pushes forward under the norm to the normalized Haar measure on $N(S^\times)$. Since multiplication by $z_0$ and by $N(z_0)$ have the same additive Jacobian, for the norm map $N$ the local measure satisfies:

\[
\int_{z_0S^\times}\phi(N(z))d z=\int_{N(z_0)N(S^\times)}\alpha_v\phi(s)d s.
\]
To calculate this, we only need to prove:
\[
\int_{S^\times}d z = \int_{N(S^\times)}\alpha_vd s.
\]
\begin{enumerate}
    \item in the split case, the norm map is surjective. We know $\int_{S^\times}d z=(\int_{R^\times }d s)^2=(1-q_v^{-1})^2$ and $\int_{R^\times}d s=1-q_v^{-1}$. So it is correct. 
    \item In the unramified non-split case, $\int_{S^\times} dz=1-q_v^{-2}$ and $\int_{R^\times}d s=1-q_v^{-1}$. So the quotient is $1+q_v^{-1}$.
    \item In the ramified case, local Artin reciprocity
\cite[Chapter~III, Theorem~3.4(b)]{MilneCFT} gives
$[R^\times:N(S^\times)]=2$, since the residue degree is one. As $\operatorname{vol}(S^\times)=1-q_v^{-1}$ and $\operatorname{vol}(N(S^\times))=(1-q_v^{-1})/2$, the quotient is $2$. This finishes the proof of this case.
\end{enumerate}

Disintegration of the additive measure over the norm map therefore gives
\[
\int_{C_v\cap z_0S^\times}\phi(N(z))\,dz
=\frac{\alpha_v}{I_v(\ell_v)}\int_R r_{\mathfrak b}(s)\phi(s)\,ds.
\]
Summing over the principal ideals with nonzero norm gives \eqref{eq:sieve-local-mass}, since $r_v^*(s)=\sum_{\mathfrak b}r_{\mathfrak b}(s)$ and the set of norm zero has additive measure zero.

Taking $\phi=1$, we get:
\[
\int_{R}r_v^*(s)d s=\frac{I_v(\ell_v)}{\alpha_v}\int_{C_v}d z.
\]
Now we use an
$R$-basis $1,\omega$ of $S$. By \eqref{eq:refined-local-support}, $C_v$ is a translate of
$\pi^{\mu_v}R+\pi^{\ell_v}R\omega$. To calculate the integral in \eqref{eq:local-average-mass}, we have 
\[
\int_{C_v}d z=\int_{\pi^{\mu_v}(R+\pi^{c_v}S)}d z=q_v^{-2\mu_v-c_v}.
\]
\end{proof}

\notanchor{trace-depth}Put $\delta_v=v(\operatorname{Tr}_{E_v/F_v}\OO_{E,v})$. We have $0\leq \delta_v\leq v(2)$, and $\delta_v=0$ for an unramified or split algebra. At a dyadic place, $e_v=v(2)$.

\begin{lem}\label{lem:local-norm-images}
\begin{enumerate}
\item[\rm (i)] At a nondyadic place, for every integer $a>0$,
\begin{equation}\label{eq:nondyadic-norm-image}
 N(1+\pi^a S)=1+\pi^a R.
\end{equation}

\item[\rm (ii)] At a dyadic place, for $a\ge e_v+1$,
\begin{equation}\label{eq:dyadic-norm-image}
 N(1+\pi^a S)=1+\pi^{a+\delta_v}R.
\end{equation}
\end{enumerate}
\end{lem}

\begin{proof}
By standard Class Field Theory, we know that at a nondyadic place
$N(1+\pi^a S)=1+\pi^a R$ for $a>0$.
At a dyadic place with $a\ge e_v+1$, using the identity
$\log N(u)=\operatorname{Tr}_{E_v/F_v}\log u$ on principal units
and the logarithm isomorphism
\cite[Chapter~II, Proposition~5.5]{NeukirchANT}, we have
\[
 \log N(1+\pi^a S)=\operatorname{Tr}_{E_v/F_v}(\pi^a S)
 =\pi^{a+\delta_v}R.
\]
Applying the exponential map gives \eqref{eq:dyadic-norm-image}.
\end{proof}

\begin{lem}\label{lem:sieve-local-indices}
Let $I_v(a)$ be the index in \eqref{eq:local-depth-index}. We have $I_v(0)=1$, and for every integer $a>0$:
\begin{enumerate}
\item[\rm (i)] At a nondyadic place,
\begin{equation}\label{eq:nondyadic-index}
 I_v(a)=q_v^a\alpha_v.
\end{equation}
\item[\rm (ii)] At a dyadic place, for $a\ge e_v+1$,
\begin{equation}\label{eq:sieve-dyadic-index}
 I_v(a)=\begin{cases}
 q_v^a(1-\eta_{E/F}(v)/q_v),&E_v/F_v\text{ unramified or split},\\
 2q_v^{a-\delta_v},&E_v/F_v\text{ ramified}.
 \end{cases}
\end{equation}
\item[\rm (iii)] At a dyadic place, for every $a>0$,
\begin{equation}\label{eq:dyadic-index-bound}
 I_v(a)\asymp_{F_v}q_v^a\alpha_v.
\end{equation}
\end{enumerate}
\end{lem}

\begin{proof}
As for (i): for $a>0$ the norm map on the unit quotient has kernel $S^1/K_v^*(a)$. Thus
\begin{equation}\label{eq:local-index-quotient}
 I_v(a)=\frac{[S^\times:1+\pi^a S]}
 {[N(S^\times):N(1+\pi^a S)]}.
\end{equation}
By \eqref{eq:nondyadic-norm-image}, at a nondyadic place the denominator is $[N(S^\times):1+\pi^a R]$. The numerator is $(q_v-1)^2q_v^{2a-2}$ in the split case, $(q_v^2-1)q_v^{2a-2}$ in the unramified field case, and $(q_v-1)q_v^{2a-1}$ in the ramified field case. The denominator is $(q_v-1)q_v^{a-1}$ in the first two cases and $(q_v-1)q_v^{a-1}/2$ in the ramified case, by the unit norm calculation in the proof of Lemma~\ref{lem:sieve-local-mass}. Dividing gives \eqref{eq:nondyadic-index}.

As for (ii): at a dyadic place with $a\ge e_v+1$, we use \eqref{eq:dyadic-norm-image}.

For an unramified or split algebra the trace
ideal is $R$, so $N(1+\pi^a S)=1+\pi^a R$. Using the numerator and denominator of \eqref{eq:local-index-quotient} as in (i) gives $I_v(a)=q_v^a(1-\eta_{E/F}(v)/q_v)$. 

For a ramified quadratic
field the unit quotient has cardinality $(q_v-1)q_v^{2a-1}$, and its norm
image modulo $1+\pi^{a+\delta_v}R$ has cardinality $(q_v-1)q_v^{a+\delta_v-1}/2$.
Their quotient is
\[
 [S^1:S^1\cap(1+\pi^a S)]=2q_v^{a-\delta_v}.
\]
This proves \eqref{eq:sieve-dyadic-index}.
Since $0\le \delta_v\le e_v$, these formulas give \eqref{eq:dyadic-index-bound} for $a\ge e_v+1$.

For $0<a<e_v+1$, for each of the finitely many dyadic places of $F$, there are only
finitely many quadratic \'etale $F_v$-algebras.

The assertion \eqref{eq:dyadic-index-bound} for these levels follows from the finiteness of
$F_v^\times/F_v^{\times2}$ \cite[Chapter~II, Corollary~5.8]{NeukirchANT}
and the fact that there are only finitely many positive levels $a<e_v+1$.

And for $a=0$, we have $K_v^*(0)=S^1$ and $I_v(0)=1$ by \eqref{eq:local-depth-index}.
\end{proof}

\subsection{The refined packet volume}\label{sec:refined-packet-volume}
Put
\begin{equation}\label{eq:sieve-normalization-factors}
 \mathcal G=2^{\#\{v\nmid2:v\mid\mathfrak d_{E/F},\ v\nmid\mathfrak m\mathfrak f\}},
 \quad \mathcal J=\prod_{v\mid\mathfrak m\mathfrak f}(1-\eta_{E/F}(v)/q_v).
\end{equation}
\notanchor{mass-product}Write $m=\prod_{v\in\mathcal P}m_v$.

In this subsection, we define and calculate the volume term used in the final upper bound.

\notanchor{refined-stabilizer-product}Set $K^*=\prod_vK_v^*$ and use $K_{\OO_E}^{(1)}$ as in \eqref{eq:packet-unit-indices}.
With the normalization of Section~\ref{sec:rank-one-correlation}, we define:
\begin{equation}\label{eq:refined-volume-identity}
 \mathcal V^*=m_{T,f}(K^*)^{-1}
 =[K_x^{(1)}:K^*]m_{T,f}(K_x^{(1)})^{-1}.
\end{equation}
\begin{prop}\label{prop:sieve-volume}
With $m=\prod_{v\in\mathcal P}m_v$, $\mathcal G,\mathcal J$ as in \eqref{eq:sieve-normalization-factors}, and $\mathcal V^*$ as in \eqref{eq:refined-volume-identity}, we have:
\begin{enumerate}
\item[\rm (i)]
\begin{equation}\label{eq:sieve-mass-product}
 m=\prod_{v\in\mathcal P}m_v\asymp_F\frac1{M\mathcal G}.
\end{equation}
\item[\rm (ii)]
\begin{equation}\label{eq:sieve-volume-scale}
 \mathcal V^*\asymp_F \frac{Z L_F(1,\eta_{E/F})\mathcal J}{\mathcal G}.
\end{equation}
\item[\rm (iii)]
\begin{equation}\label{eq:sieve-mass-volume}
 X_0mL_F(1,\eta_{E/F})\mathcal J\asymp_F\mathcal V^*.
\end{equation}
\end{enumerate}
\end{prop}

\begin{proof}
As for (i), equations \eqref{eq:local-average-mass} and \eqref{eq:nondyadic-index} give
$m_v=q_v^{-\mu_v}$ at nondyadic places of positive depth and $m_v=1/2$
at nondyadic ramified places of depth zero.

At dyadic places,
$m_v\asymp_{F_v}q_v^{-\mu_v}$ by \eqref{eq:local-average-mass} and \eqref{eq:dyadic-index-bound} when $\ell_v>0$, and by $I_v(0)=1$ when $\ell_v=0$.

Multiplying over $\mathcal P$ gives \eqref{eq:sieve-mass-product}.

As for (ii), to compute the volume, first consider the maximal order.
Write $r_f$ for the number of finite ramified places of $E/F$ and
$\mathrm{Reg}_E$ for the regulator of $E$. Here $w_E=|\OO_E^\times\cap E^{(1)}|$.

By Lemma~\ref{lem:base-genus-and-mass}, we know: $\Pic^1(\OO_E)=(1-\jmath)\Pic(\OO_E)$
has index $|\Pic(\OO_E)^\jmath|$ in the class group of $E$. 

Chevalley's ambiguous class formula \cite[Theorem~1.1 and the paragraph following it, p.~2]{Yu} gives
\[
 |\Pic(\OO_E)^\jmath|
 =\frac{|\Pic(\OO_F)|2^{r_f+d-1}}
 {[\OO_F^\times:\OO_F^\times\cap N(E^\times)]}
 \asymp_F2^{r_f}.
\]
The denominator is
bounded by $|\OO_F^\times/\OO_F^{\times2}|=2^d$.
Since
\[
 (\OO_F^\times)^2\subseteq N(\OO_E^\times)\subseteq\Gamma_{\OO_E}\subseteq\OO_F^\times,
\]
we have $[\Gamma_{\OO_E}:N(\OO_E^\times)]\le 2^d$. The maximal-order case of \eqref{eq:base-packet-mass-class} gives
\[
 m_{T,f}(K_{\OO_E}^{(1)})=
 \frac{|\OO_E^\times\cap E^{(1)}|}{[\Gamma_{\OO_E}:N(\OO_E^\times)]\,
 |\Pic^1(\OO_E)|}\asymp_F\frac{w_E}{|\Pic^1(\OO_E)|}\asymp_F \frac{w_E 2^{r_f}}{h(\OO_E)}.
\]
Since $E$ is CM of degree $2d$, the class number formula gives:
\[
\mathrm{Res}_{s=1}\zeta_E(s)=\frac{(2\pi)^dh(\OO_E)\mathrm{Reg}_E}{w_E\sqrt{|D_E|}}.
\]

Since $\zeta_E(s)=\zeta_F(s)L_F(s,\eta_{E/F})$ and $|D_E|=D_F^2D$, we know \[
L_F(1,\eta_{E/F})\asymp_F \frac{h(\OO_E)\mathrm{Reg}_E}{w_E\sqrt D}.
\]
Hence,
\[
 m_{T,f}(K_{\OO_E}^{(1)})^{-1}\asymp_F\frac{h(\OO_E)}{w_E 2^{r_f}}\asymp_F
 \frac{\sqrt D\,L_F(1,\eta_{E/F})}{\mathrm{Reg}_E2^{r_f}}.
\]
Since $\OO_F^{\times 2}\subseteq N(\OO_E^\times)\subseteq \OO_F^\times$, we know $\mathrm{Reg}_E\asymp_F 1$ and hence
\begin{equation}\label{eq:maximal-packet-inverse-volume}
m_{T,f}(K_{\OO_E}^{(1)})^{-1}\asymp_F
 \frac{\sqrt D\,L_F(1,\eta_{E/F})}{2^{r_f}}.
\end{equation}
To calculate $\mathcal V^*$ in \eqref{eq:refined-volume-identity}, we use $\mathcal V^*=[K_{\OO_E}^{(1)}:K^*]m_{T,f}(K_{\OO_E}^{(1)})^{-1}$. The remaining factor is $[K_{\OO_E}^{(1)}:K^*]=\prod_{\ell_v>0}I_v(\ell_v)$.

By \eqref{eq:nondyadic-index}, its nondyadic factors are
$q_v^{\ell_v}(1-\eta_{E/F}(v)/q_v)$, with an extra factor $2$ at each
ramified place of positive depth. 

At dyadic places of positive
depth we have $I_v(\ell_v)\asymp_{F_v}q_v^{\ell_v}(1-\eta_{E/F}(v)/q_v)$.

Since there are only finitely many dyadic places of $F$, we obtain
\begin{equation}\label{eq:refined-index-product}
 [K_{\OO_E}^{(1)}:K^*]\asymp_F
 (Mf_0)\mathcal J\cdot
 2^{\#\{v\nmid 2:\,v\mid\mathfrak d_{E/F},\,\ell_v>0\}}.
\end{equation}
Multiplying \eqref{eq:refined-index-product} and \eqref{eq:maximal-packet-inverse-volume} cancels the powers of $2$ at nondyadic
ramified places of positive depth against $2^{r_f}$. The remaining
dyadic powers of $2$ are bounded in terms of $F$. Hence $\mathcal G$ in \eqref{eq:sieve-normalization-factors} is the only left thing
in the denominator. Hence \eqref{eq:sieve-volume-scale} follows.

As for (iii), $X_0=MZ$ by \eqref{eq:scales}. Combining \eqref{eq:sieve-mass-product} and \eqref{eq:sieve-volume-scale} gives \eqref{eq:sieve-mass-volume}.
\end{proof}

\subsection{Fourier analysis and product weights}\label{sec:local-fourier}
\notanchor{radical}For a nonzero integral $F$-ideal $\mathfrak a$, write
$\rad(\mathfrak a)=\prod_{\mathfrak p\mid\mathfrak a}\mathfrak p$, and let
$\tau_F(\mathfrak a)$ be the number of its integral ideal divisors.
Define the fractional $F$-ideal $\mathfrak I$ by its localizations
\begin{equation}\label{eq:norm-lattice}
 \mathfrak I_v=\varpi_v^{-2\mu_v}N(\beta_v)\OO_{F,v}, \quad \Nm\mathfrak I=\Nm(\beta)M^{-2}, \quad \gamma_v=\varpi_v^{2\mu_v}N(\beta_v)^{-1}.
\end{equation}
Thus $\gamma_v\mathfrak I_v=\OO_{F,v}$. 

\notanchor{scale-X}For $\mathbf A=(A_\sigma)_\sigma\in\R_{>0}^d$, write
\[
 X=\frac{\prod_\sigma A_\sigma}{\Nm\mathfrak I},
\]
and define
\begin{equation}\label{eq:positive-count-def}
 A^*(\mathbf A)=
 \sum_{\substack{u\in\mathfrak I\\0<\sigma(u)\le A_\sigma\ \forall\sigma}}
       \prod_{v<\infty}r_v^*(\gamma_v u).
\end{equation}
This will be the main object that we need to estimate using the sieve.

At a fixed finite place $v$, we use the local notation of Subsection~\ref{subsection deno}.

For a periodic function $h:R/\pi^aR\to\mathbb C$, where $a\ge0$ is an
integer, fix a primitive additive character $\psi_a$ modulo $\pi^a$
and use the unnormalized Fourier transform
\begin{equation}\label{eq:local-finite-fourier}
 \widehat h_a(\vartheta)=\sum_{n\bmod\pi^a}h(n)\psi_a(\vartheta n),
 \qquad \vartheta\in R/\pi^aR.
\end{equation}
For $a=0$, the quotient $R/\pi^aR$ consists of one element and $\psi_0=1$.

For $h:R/\pi^aR\to\mathbb C$, define its \emph{Fourier bound} by
\begin{equation}\label{eq:local-fourier-bound}
 \mathrm{FB}_a(h)=\max_{\vartheta\in R/\pi^aR}
   q_v^{-\min(v(\vartheta),a)/2}|\widehat h_a(\vartheta)|.
\end{equation}
Here $\min(v(\vartheta),a)$ is computed using any representative of $\vartheta$.
For a nonnegative $h$, the zero Fourier coefficient is the sum of the
coefficients in its expansion into congruence indicators:
\begin{equation}\label{eq:local-coefficient-sum}
 \widehat h_a(0)=\sum_{n\bmod\pi^a}h(n),\qquad
 h(u)=\sum_{n\bmod\pi^a}h(n)\mathbbm 1_{\{u\equiv n\bmod\pi^a\}}.
\end{equation}
\begin{lem}\label{lem:local-fourier-moduli}
Let $h$ be a function modulo $\pi^a$.
\begin{enumerate}
\item[\rm (i)] If $b\ge a$ and we regard $h$ as a function modulo $\pi^b$ by reduction modulo $\pi^a$, then
\begin{equation}\label{eq:local-modulus-change}
 \widehat h_b(0)=q_v^{b-a}\widehat h_a(0),\qquad
 \mathrm{FB}_b(h)=q_v^{(b-a)/2}\mathrm{FB}_a(h).
\end{equation}
\item[\rm (ii)] For $u\in R$ and $g(n)=\mathbbm 1_{\{n\equiv u\bmod\pi^a\}}$, we have
\begin{equation}\label{eq:local-indicator-bounds}
 \widehat g_a(0)=\mathrm{FB}_a(g)=1.
\end{equation}
\item[\rm (iii)] The Fourier bound is independent of the choice of primitive additive character. For $u\in R^\times$, the function $h_u(n)=h(un)$ satisfies
\begin{equation}\label{eq:local-unit-invariance}
 \mathrm{FB}_a(h_u)=\mathrm{FB}_a(h),\qquad
 \widehat{(h_u)}_a(0)=\widehat h_a(0).
\end{equation}
\end{enumerate}
\end{lem}

\begin{proof}
For (i), each residue class modulo $\pi^a$ has $q_v^{b-a}$ lifts modulo $\pi^b$, which gives the first identity in \eqref{eq:local-modulus-change}.
For the second identity, by (iii) we may choose the characters compatibly, so that $\psi_a(n)=\psi_b(\pi^{b-a}n)$. Summing over the lifts of $n$ modulo $\pi^a$ gives
\[
 \widehat h_b(\vartheta)=
 \begin{cases}
 q_v^{b-a}\widehat h_a(\vartheta'),&\vartheta=\pi^{b-a}\vartheta',\quad \vartheta'\in R/\pi^aR,\\
 0,&\vartheta\notin\pi^{b-a}R/\pi^bR.
 \end{cases}
\]
For $\vartheta=\pi^{b-a}\vartheta'$ we have $\min(v(\vartheta),b)=b-a+\min(v(\vartheta'),a)$, which gives \eqref{eq:local-modulus-change} by \eqref{eq:local-fourier-bound}. 

For (ii), $\widehat g_a(\vartheta)=\psi_a(\vartheta u)$, and $\widehat g_a(0)=1$. By \eqref{eq:local-fourier-bound}, the maximum is one (also for $a=0$).

For (iii), the choice of a primitive character does not affect $\mathrm{FB}_a(h)$, since changing the character permutes the frequencies by multiplication by a unit. Substituting $n'=un$ in \eqref{eq:local-finite-fourier} gives $\widehat{(h_u)}_a(\vartheta)=\widehat h_a(u^{-1}\vartheta)$. Since $\min(v(u^{-1}\vartheta),a)=\min(v(\vartheta),a)$, we obtain the first identity of \eqref{eq:local-unit-invariance}. Multiplication by $u$ permutes the residue classes, which gives the second identity.
\end{proof}

For counts on $R^\times$, we either extend the function by zero on non-units or write it on $R^\times$ as a sum of congruence indicators. In the latter case the modulus of each indicator before multiplication by $\mathbbm 1_{R^\times}$ is specified separately. An indicator modulo $1$ is constant.

Fix an integral ideal $\mathfrak a$ supported on
$\mathcal P$ and put $j_v=v(\mathfrak a)$.
For $\mathbf n=(n_v)_{v\in\mathcal P}\in
\prod_{v\in\mathcal P}\OO_{F,v}$, define
\begin{equation}\label{eq:bad-weight-local-factor}
  h_v(n_v)=\mathbbm 1_{\OO_{F,v}^\times}(n_v)
  r_v^*(\varpi_v^{j_v}n_v),
\end{equation}
and set
\begin{equation}\label{eq:bad-weight-product}
  H_{\mathfrak a}(\mathbf n)=\prod_{v\in\mathcal P}h_v(n_v).
\end{equation}
Its average with respect to the normalized additive
Haar measure is
\begin{equation}\label{eq:bad-weight-average}
  \rho_{\mathfrak a}=
  \prod_{v\in\mathcal P}
  \int_{\OO_{F,v}^\times}
  r_v^*(\varpi_v^{j_v}s)\,ds.
\end{equation}
Set
\begin{equation}\label{eq:excess-ideal-norm}
 U(\mathfrak a)=\Nm(\mathfrak a/\gcd(\mathfrak a,\mathfrak m)).
\end{equation}

By \eqref{eq:local-unit-invariance}, multiplication of the argument by any unit of $\OO_{F,v}^\times$ preserves the Fourier bound and the coefficient sum at every modulus $\varpi_v^a$. It also preserves the additive Haar measure and carries congruence classes to congruence classes of the same modulus. Thus all decompositions, majorants and estimates below apply also to arbitrary unit multiples of the arguments of the local factors.

For the Fourier and progression estimates in the next subsection and Appendix~\ref{app:local-counts}, we fix $C,c_0>0$ and $\epsilon>0$, assume $X=c_0X_0$, and let
$\mathfrak a$ be an integral ideal supported on $\mathcal P$ with $\Nm\mathfrak a\le CX$.
The estimates hold uniformly under local unit changes of coordinates and in the affine centers $x_v'$.

For each $v\in\mathcal P$, set
\begin{equation}\label{eq:local-period-exponents}
 a_v^*=
 \begin{cases}
 \ell_v+1,&v\nmid 2,\\
 \max\{\ell_v,e_v+1\}+\delta_v,&v\mid 2.
 \end{cases}
\end{equation}
\begin{lem}\label{lem:global-period-divisor-bounds}
Under the above assumptions, we have:
\begin{enumerate}
\item[\rm (i)]
\begin{equation}\label{eq:bad-weight-period-bound}
 \prod_{v\in\mathcal P}q_v^{a_v^*}\ll_F X_0^4.
\end{equation}
\item[\rm (ii)] For every fixed $C_1>1$,
\begin{equation}\label{eq:local-decomposition-divisor-bound}
 C_1^{|\mathcal P|}\tau_F(\mathfrak a)\ll_{F,C,c_0,\epsilon} X^\epsilon,
\end{equation}
where the implied constant may also depend on $C_1$.
\end{enumerate}
\end{lem}
\begin{proof}
For (i), the dyadic factors $q_v^{a_v^*-\ell_v}$ are bounded in terms of $F$. By \eqref{eq:scales}, we have
\[
  \prod_{v\in\mathcal P}q_v^{a_v^*}
  \ll_F Mf_0\Nm\rad(\mathfrak m\mathfrak f\mathfrak d_{E/F})
  \le M^2f_0^2D\le X_0^4.
\]
For (ii), since $\Nm\mathfrak a\le CX$ and $\Nm\rad(\mathfrak m\mathfrak f\mathfrak d_{E/F})\le Mf_0D\le X_0^2$, the divisor bound gives \eqref{eq:local-decomposition-divisor-bound}.
\end{proof}
Lemma~\ref{lem:global-periodic-decomposition} gives the periodic decomposition of $h_v$ with these period exponents. We prove this and the local Fourier and progression estimates in Appendix~\ref{app:local-counts}.

\subsection{Global Fourier and progression bounds}\label{sec:global-fourier-bounds}
For a decomposition of $H_{\mathfrak a}$ of the form
\begin{equation}\label{eq:bad-weight-decomposition}
 H_{\mathfrak a}(\mathbf n)=\sum_i c_i\prod_{v\in\mathcal P}h_{i,v}(n_v),
\end{equation}
where each $h_{i,v}$ is a function on $\OO_{F,v}/\mathfrak p_v^{a_{i,v}}$ for a specified exponent $a_{i,v}\ge0$, we take $\mathrm{FB}_{a_{i,v}}$ with respect to the residue cardinality $q_v$ and the local Fourier transform modulo $\mathfrak p_v^{a_{i,v}}$. We use the modulus of each factor in the decomposition, not a common larger modulus.

\begin{prop}\label{prop:global-local-weights}
There is a signed decomposition \eqref{eq:bad-weight-decomposition} of $H_{\mathfrak a}$, with $a_{i,v}\le a_v^*$ for every $i,v$, satisfying the following:
\begin{enumerate}
\item[\rm (i)] The moduli satisfy
\[
 \prod_{v\in\mathcal P}q_v^{a_{i,v}}\ll_F X_0^4\qquad\text{for each }i.
\]
\item[\rm (ii)] For the same decomposition,
\begin{equation}\label{eq:bad-weight-fourier}
  \sum_i|c_i|\prod_{v\in\mathcal P}\mathrm{FB}_{a_{i,v}}(h_{i,v})
  \ll_{F,C,c_0,\epsilon}
  X^\epsilon\sqrt{Mf_0D}\,
  U(\mathfrak a)^{1/4}.
\end{equation}
\end{enumerate}
\end{prop}

\begin{proof}
For each $v\in\mathcal P$, take the decomposition \eqref{eq:local-signed-fourier-decomposition} of Lemma~\ref{lem:local-signed-fourier}. Multiplying these decompositions gives \eqref{eq:bad-weight-decomposition}, with coefficients $c_i\in\{1,-1\}$ indexed by tuples of local indices. Write $a_{i,v}$ and $k_{i,v}$ for the modulus exponent and the layer index of the factor at $v$ in a fixed product term. By \eqref{eq:local-period-exponents} and \eqref{eq:bad-weight-period-bound}, its product of moduli is at most $O_F(X_0^4)$.

By \eqref{eq:local-signed-fourier-bound} and \eqref{eq:scales}, we obtain
\[
 \prod_{v\in\mathcal P}\mathrm{FB}_{a_{i,v}}(h_{i,v})
  \ll_F C_1^{|\mathcal P|}\sqrt{Mf_0}
  \prod_{v\mid\mathfrak d_{E/F}}q_v^{1/2}
  \prod_{\substack{v\in\mathcal P\\\mu_v=0}}q_v^{k_{i,v}/2}
 \le C_1^{|\mathcal P|}\sqrt{Mf_0D}
  \prod_{\substack{v\in\mathcal P\\\mu_v=0}}q_v^{k_{i,v}/2},
\]
for some constant $C_1>1$.
Since $2k_{i,v}\le j_v$ for $\mu_v=0$, we have
\[
  \prod_{\substack{v\in\mathcal P\\\mu_v=0}}q_v^{k_{i,v}/2}
  \le \prod_{\substack{v\in\mathcal P\\\mu_v=0}}q_v^{j_v/4}
  \le U(\mathfrak a)^{1/4},
\]
where the last inequality follows from
\[
  U(\mathfrak a)
  =\prod_{v\in\mathcal P}
  q_v^{\max(j_v-\mu_v,0)}.
\]
By Lemma~\ref{lem:local-signed-fourier}, the number of product terms is at most $C_1^{|\mathcal P|}\tau_F(\mathfrak a)$ after enlarging $C_1$. Using \eqref{eq:local-decomposition-divisor-bound}, we obtain
\[
 \sum_i|c_i|\prod_{v\in\mathcal P}\mathrm{FB}_{a_{i,v}}(h_{i,v})
 \ll_F C_1^{|\mathcal P|}\tau_F(\mathfrak a)
  \sqrt{Mf_0D}\,U(\mathfrak a)^{1/4}
 \ll_{F,C,c_0,\epsilon}
  X^\epsilon\sqrt{Mf_0D}\,U(\mathfrak a)^{1/4}.
\]
This proves \eqref{eq:bad-weight-fourier}.
\end{proof}

\begin{prop}\label{prop:global-progression-majorant}
There exists a majorant of $H_{\mathfrak a}$
of the form
\begin{equation}\label{eq:bad-weight-progression-majorant}
  \sum_i d_i\prod_{v\in\mathcal P}
  \mathbbm 1_{\{n_v\equiv b_{i,v}
  \bmod\mathfrak p_v^{a_{i,v}}\}},
  \qquad d_i\ge0,
\end{equation}
satisfying the following:
\begin{enumerate}
\item[\rm (i)] We have $\prod_{v\in\mathcal P}q_v^{a_{i,v}}\ll_F X_0^4$ for each $i$, as in \eqref{eq:bad-weight-period-bound}.
\item[\rm (ii)] Its average with respect to the product of normalized additive Haar measures is bounded by
\begin{equation}\label{eq:progression-majorant-average}
 \sum_i d_i\prod_{v\in\mathcal P}q_v^{-a_{i,v}}
 \ll_{F,C,c_0,\epsilon}X^\epsilon\rho_{\mathfrak a},
\end{equation}
where $\rho_{\mathfrak a}$ is given by \eqref{eq:bad-weight-average}. 
\item[\rm (iii)] We have
\begin{equation}\label{eq:bad-weight-progression}
  \sum_i d_i
  \ll_{F,C,c_0,\epsilon}
  X^\epsilon f_0\Nm\gcd(\mathfrak m,\mathfrak d_{E/F})\le X^\epsilon\min(Mf_0,f_0D).
\end{equation}
\end{enumerate}
\end{prop}

\begin{proof}
For each $v\in\mathcal P$, choose the majorant in \eqref{eq:local-progression-majorant} of Lemma~\ref{lem:local-progression-majorant}. Since $h_v\le\widetilde h_v$, we have
\[
  H_{\mathfrak a}(\mathbf n)
  \le\prod_{v\in\mathcal P}\widetilde h_v(n_v)
  =\sum_i d_i\prod_{v\in\mathcal P}
  \mathbbm 1_{\{n_v\equiv b_{i,v}
  \bmod\mathfrak p_v^{a_{i,v}}\}}.
\]
The period bound follows from \eqref{eq:local-period-exponents} and \eqref{eq:bad-weight-period-bound}. By \eqref{eq:local-progression-coefficients}, \eqref{eq:local-decomposition-divisor-bound} and the definition of $f_0$ in \eqref{eq:scales}, we have
\[
 \sum_i d_i
  =\prod_{v\in\mathcal P}\sum_r d_{r,v}
 \ll_{F,C,c_0,\epsilon}
  X^\epsilon f_0
  \prod_{\substack{v\mid\mathfrak d_{E/F}\\\mu_v>0}}
  q_v
 \le C_{F,C,c_0,\epsilon}X^\epsilon f_0
  \Nm\gcd(\mathfrak m,\mathfrak d_{E/F}).
\]
Since
$\Nm\gcd(\mathfrak m,\mathfrak d_{E/F})
\le\min(M,D)$, this proves
\eqref{eq:bad-weight-progression}.

By \eqref{eq:local-progression-average} and \eqref{eq:bad-weight-average},
\[
 \sum_i d_i\prod_{v\in\mathcal P}q_v^{-a_{i,v}}
  =\prod_{v\in\mathcal P}
    \int_{\OO_{F,v}}\widetilde h_v(n)\,dn
 \le\rho_{\mathfrak a}
    \prod_{v\in\mathcal P}\frac{2q_v}{q_v-1}
 \ll_{F,C,c_0,\epsilon}
    X^\epsilon\rho_{\mathfrak a},
\]
where the last inequality follows from \eqref{eq:local-decomposition-divisor-bound}. This proves \eqref{eq:progression-majorant-average}.
\end{proof}

\subsection{Exact average mass and its tail moment}
We now consider all integral ideals $\mathfrak a$ supported on $\mathcal P$, without the restriction $\Nm\mathfrak a\le CX$ of the previous subsection. We use $\rho_{\mathfrak a}$ from \eqref{eq:bad-weight-average}, $U(\mathfrak a)$ from \eqref{eq:excess-ideal-norm}, and $m=\prod_{v\in\mathcal P}m_v$ from \eqref{eq:sieve-mass-product}.
\begin{lem}\label{lem:sieve-exact-average-mass}
The averages $\rho_{\mathfrak a}$ of $H_{\mathfrak a}$ in \eqref{eq:bad-weight-average} and the local masses $m_v$ in \eqref{eq:local-average-mass} satisfy:
\begin{equation}\label{eq:sieve-exact-average-mass}
 \sum_{\mathfrak a\text{ supported on }\mathcal P}
 \frac{\rho_{\mathfrak a}}{\Nm\mathfrak a}
 =\prod_{v\in\mathcal P}m_v.
\end{equation}
\end{lem}

\begin{proof}
At each $v\in\mathcal P$, decompose $\OO_{F,v}\setminus\{0\}$ into the sets $\varpi_v^j\OO_{F,v}^\times$,
where $\OO_{F,v}^\times$ has additive measure $1-q_v^{-1}$. Then the substitution
$s=\varpi_v^j t$ gives
\[
 m_v=\sum_{j\ge0}q_v^{-j}\int_{\OO_{F,v}^\times}r_v^*(\varpi_v^j t)\,dt.
\]
Multiplying over $v\in\mathcal P$, we observe:

\[
\sum\limits_{\mathfrak a\ \text{supported on }\ \mathcal P}\frac{\rho_\mathfrak a}{\Nm \mathfrak a}=\prod\limits_{v\in \mathcal P}\left(\sum\limits_{j\ge 0}q_v^{-j}\int_{\OO_{F,v}^\times}r_v^*(\varpi_v^j t)dt\right)=\prod_{v\in\mathcal P}\int_{\OO_{F,v}}r_v^*(s)\,ds=\prod_{v\in\mathcal P}m_v.
\]
\end{proof}

\begin{lem}\label{lem:sieve-mass-moment}
For every $0<s<1/2$ and $\epsilon>0$,
\begin{equation}\label{eq:sieve-mass-moment}
 \sum_{\mathfrak a\text{ supported on }\mathcal P}
 \frac{\rho_{\mathfrak a}}{\Nm\mathfrak a}
 U(\mathfrak a)^s
 \ll_{F,s,\epsilon}X_0^\epsilon m.
\end{equation}
\end{lem}

\begin{proof}
Divide the sum by $m$. By \eqref{eq:sieve-exact-average-mass}, we define a probability measure $\mathbb P$ on the integral ideals supported on $\mathcal P$ by its point masses
\[
 \mathbb P(\mathfrak a)=\frac{\rho_{\mathfrak a}}{m\Nm\mathfrak a}.
\]
We write\[
\sum_{\mathfrak a}
 \frac{\rho_{\mathfrak a}}{m\Nm\mathfrak a}
 U(\mathfrak a)^s=\mathbb E\left[U(\mathfrak{a})^s\right].
\]
This measure has a natural product structure:
\[
\mathbb P(\mathfrak a)=\prod_{v\in \mathcal P}\mathbb P_v(\mathfrak p_v^{v(\mathfrak a)}).
\]
Here $\mathbb P_v$ denotes the marginal distribution at $v$, given by
\[
\mathbb P_v(\mathfrak p_v^j)=\frac{q_v^{-j}}{m_v}\int_{\OO_{F,v}^\times}r_v^*(\varpi_v^j t)\,dt.
\]
By \eqref{eq:sieve-local-mass} applied to the indicator of $\varpi_v^j\OO_{F,v}^\times$ and by \eqref{eq:local-average-mass}, we have
\begin{equation}\label{eq:local-valuation-distribution}
 \mathbb P_v(\mathfrak p_v^j)=
 \frac{\operatorname{vol}\{z\in C_v:v(N(z))=j\}}{\operatorname{vol}(C_v)}.
\end{equation}
Write $\mathbb P_{C_v}$ for the normalized additive measure on $C_v$ and $\mathbb E_{C_v}$ for its expectation. Equation \eqref{eq:local-valuation-distribution} identifies the marginal distribution of the ideal exponent with the distribution of $v(N(z))$ under $\mathbb P_{C_v}$.
Since $U(\mathfrak a)=\prod_{v\in\mathcal P}q_v^{\max(v(\mathfrak a)-\mu_v,0)}$ by \eqref{eq:excess-ideal-norm}, the product structure of $\mathbb P$ and \eqref{eq:local-valuation-distribution} give
\[
\mathbb E\left[U(\mathfrak{a})^s\right]=\prod_{v\in\mathcal P}\mathbb E_{C_v}\left[q_v^{s\cdot \max\left\{v(N(z))-\mu_v,0\right\}}\right].
\]

For the local expectations we fix $v\in\mathcal P$ and use the notation of Subsection~\ref{subsection deno}.
When $\mu_v=0$, choose an integral basis $1,\omega$ of $S$. Now \[
C_v=x_v'+\OO_{F,v}+\varpi_v^{c_v}\OO_{E,v}.
\]
Write $z=a+b\omega$ with $a,b\in R$. Fix the actual value of $b$ in its congruence class, so that $a$ varies uniformly in $R$. Hence the norm is a monic polynomial of degree 2 in $a$:
\[
N(a+b\omega)=a^2+\operatorname{Tr}(\omega)ba+N(\omega)b^2=P_b(a).
\]
So
\[
\mathbb E_{C_v}[q_v^{sv(N(z))}]-1\le \sum\limits_{r\ge 1}q_v^{sr}\mathbb P_{C_v}(v(N(z))\ge r).
\]
We claim that for every monic quadratic polynomial $P_b$,
\[
P_b(a)\equiv 0(\mathrm{mod}\ \varpi_v^r)
\]
has at most $2q_v^{\lfloor r/2\rfloor}$ solutions modulo $\varpi_v^r$. Indeed, write $P_b(a)=(a-\alpha)(a-\beta)$ in a splitting field, with the extended valuation normalized by $v(\varpi_v)=1$. If $v(P_b(a))\ge r$, then one of $v(a-\alpha)$ and $v(a-\beta)$ is at least $r/2$. Each such ball intersects $R$ in at most one class modulo $\varpi_v^{\lceil r/2\rceil}$. Hence the claim holds for every $b$, also at dyadic places. Averaging over $b$, we have $\mathbb P_{C_v}(v(N(z))\ge r)\le 2q_v^{-\lceil r/2\rceil}$ and hence
\[
\mathbb E_{C_v}[q_v^{sv(N(z))}]-1\le \sum\limits_{r\ge 1}2q_v^{sr-\lceil r/2\rceil}\ll_s q_v^{2s-1}.
\]

When $\mu_v>0$, by the minimality of $\mu_v$ and \eqref{eq:refined-local-support}, we have
\[
 C_v\subseteq\pi^{\mu_v}x_v'+\pi S\subseteq S\setminus\pi S.
\]
Hence all elements of $C_v$ are primitive. In an unramified quadratic field, a primitive element is a unit, so its norm has valuation zero. In a ramified quadratic field, $\pi S$ is the square of the maximal ideal, so primitivity forces norm valuation $0$ or $1$.

Hence $\max(v(N(z))-\mu_v,0)=0$ in
both field cases. In these two cases
\[
\mathbb E_{C_v}\left[q_v^{s\max\{v(N(z))-\mu_v,0\}}\right]=1.
\]

In the split case, the primitive condition forces at least one coordinate to be a unit.
Again we compute $\mathbb P_{C_v}(v(N(z))\ge r+\mu_v)$. We claim that $\mathbb P_{C_v}(v(N(z))\ge\mu_v+r)\le q_v^{-r}$ for $r\ge1$. This is because the coordinates have fixed residues modulo $\varpi_v^{\mu_v}$ and each coordinate is uniformly distributed in its corresponding coset modulo $\varpi_v^{\mu_v}R$. The unit coordinate has valuation zero, so requiring the other coordinate to belong to $\varpi_v^{\mu_v+r}R$ has probability at most $q_v^{-r}$. Using the bound $\mathbb P_{C_v}(v(N(z))\ge\mu_v+r)\le q_v^{-r}$ in the tail sum for the moment, we obtain:
\[
\mathbb E_{C_v}\left[q_v^{s\max\{v(N(z))-\mu_v,0\}}\right]-1\le \sum\limits_{r\ge 1}q_v^{sr}\mathbb P_{C_v}(v(N(z))\ge \mu_v+r)\ll_s q_v^{-(1-s)}.
\]

Hence there exists an absolute constant $C_s$ only depending on $s$, s.t.
\[
\mathbb E\left[U(\mathfrak a)^s\right]\ll_{F,s} \prod_{v \in \mathcal P}\left(1+C_sq_v^{2s-1}\right)\le \exp\left(C_s\sum\limits_{v\in\mathcal P}q_v^{-(1-2s)}\right).
\]

Since $\Nm(\mathfrak m\mathfrak f\mathfrak d_{E/F})\le X_0^2$, we have $|\mathcal P|\le 2\log X_0/\log 2$. For any fixed $B\ge2$, the contribution of the places with $q_v\le B$ to $\sum_{v\in\mathcal P}q_v^{-(1-2s)}$ is $O_{F,B}(1)$, while that of the remaining places is at most $2B^{-(1-2s)}\log X_0/\log 2$. Letting first $X_0\to\infty$ and then $B\to\infty$, we obtain $\sum_{v\in\mathcal P}q_v^{-(1-2s)}=o(\log X_0)$ uniformly in $\mathcal P$. Hence

\[
\mathbb E\left[U(\mathfrak a)^s\right]\ll_{F,s}\exp\left(C_s\sum\limits_{v\in\mathcal P}q_v^{-(1-2s)}\right)\ll_{F,s,\epsilon} X_0^\epsilon.
\]
\end{proof}

\section{Smooth completion on fractional ideal lattices}
\label{sec:completion}
\notanchor{different}Write $\mathfrak d_F$ for the different of $F/\Q$.
Let $\mathfrak L$ be a nonzero fractional ideal, with trace dual
$\mathfrak L^\vee=\mathfrak d_F^{-1}\mathfrak L^{-1}$, and let $\mathfrak q$
be a nonzero integral ideal. For a function $h$ on
$\mathfrak L/\mathfrak q\mathfrak L$, define its unnormalized Fourier transform by
\[
 \widehat h(\vartheta)=\sum_{u\in\mathfrak L/\mathfrak q\mathfrak L}
       h(u)e^{2\pi i\operatorname{Tr}_{F/\Q}(u\vartheta)},
 \qquad \vartheta\in\mathfrak q^{-1}\mathfrak L^\vee/\mathfrak L^\vee.
\]
We also write $h$ for its pullback to $\mathfrak L$.
\notanchor{frequency-gcd}For such a character put
\[
 \mathfrak g(\vartheta)=
 \gcd\bigl((\vartheta)\mathfrak q(\mathfrak L^\vee)^{-1},\mathfrak q\bigr).
\]
This is well defined modulo $\mathfrak L^\vee$, with $\mathfrak g(0)=\mathfrak q$.
And we use the convention that for $\Phi\in C_c^\infty(\R^d)$
\[
\widehat{\Phi}(y)=\int_{\R^d}\Phi(t)e^{-2\pi i\langle t,y\rangle}\mathrm{d} t.
\]
We have:
\begin{lem}\label{lem:completion}
Assume that there is a constant $C_h\geq 0$ such that for every
$\vartheta\in\mathfrak q^{-1}\mathfrak L^\vee/\mathfrak L^\vee$,
\begin{equation}\label{eq:sieve-fourier-hyp}
 |\widehat h(\vartheta)|\le C_h\,\Nm\mathfrak g(\vartheta)^{1/2}.
\end{equation}
Fix $\Phi\in C_c^\infty(\R^d)$. And we let $A_\sigma>0$ be arbitrary.

Put $Y=(\prod_\sigma A_\sigma)/\Nm\mathfrak L$ and
$\overline h=\frac{\widehat h(0)}{\Nm\mathfrak q}$. Then, for every $\epsilon>0$,
\begin{equation}\label{eq:sieve-ideal-completion}
 \sum_{u\in\mathfrak L}h(u)\Phi\bigl((\sigma(u)/A_\sigma)_\sigma\bigr)
 =\overline h\frac{Y}{\sqrt{D_F}}\int\Phi
   +O_{F,\Phi,\epsilon}(C_h(\Nm\mathfrak q)^\epsilon).
\end{equation}
The constant is uniform in $\mathfrak L$, $\mathfrak q$, and all positive scales $A_\sigma$.
\end{lem}

\begin{proof}
Applying finite Fourier inversion to $h$, we know 
\[
h(u)=\frac{1}{\Nm\mathfrak q}\sum\limits_{\vartheta\in \mathfrak q^{-1}\mathfrak{L}^\vee /\mathfrak{L}^\vee}\widehat{h}(\vartheta)e^{-2\pi i \mathrm{Tr}(u\vartheta)}.
\]
So
\[
\sum_{u\in\mathfrak L}h(u)\Phi\bigl((\sigma(u)/A_\sigma)_\sigma\bigr)=\sum_{u\in\mathfrak L}\frac{1}{\Nm\mathfrak q}\sum\limits_{\vartheta\in \mathfrak q^{-1}\mathfrak{L}^\vee /\mathfrak{L}^\vee}\widehat{h}(\vartheta)e^{-2\pi i \mathrm{Tr}(u\vartheta)}\Phi\bigl((\sigma(u)/A_\sigma)_\sigma\bigr).
\]
Then we apply Poisson summation \cite[Theorem~4.5]{IK04} on the fractional ideal lattice to the sum over $u$. 
The sum on the left of
\eqref{eq:sieve-ideal-completion} becomes
\[
 \frac{Y}{(\Nm\mathfrak q)\sqrt{D_F}}
 \sum_{\vartheta\in\mathfrak q^{-1}\mathfrak L^\vee}
     \widehat h(\vartheta\bmod\mathfrak L^\vee)
     \widehat\Phi((A_\sigma\sigma(\vartheta))_\sigma).
\]

When $\vartheta=0$, we know 
\[
\widehat{h}(0)=(\Nm\mathfrak q)\overline{h}, \ \ \ \ \ \ \  \ \widehat{\Phi}(0)=\int_{\R^d}\Phi.
\]

So the zero frequency
gives the term

\[
\frac{Y}{\sqrt{D_F}}\overline{h}\int_{\R^d} \Phi.
\]

The problem is reduced to proving that the other terms are error terms.

To bound the other frequencies, we group them by the divisor
$\mathfrak b=\mathfrak g(\vartheta)$ of $\mathfrak q$. Such frequencies lie in
$\mathfrak b\mathfrak q^{-1}\mathfrak L^\vee$.

Notice that every nonzero vector in $\mathfrak b\mathfrak q^{-1}\mathfrak L^\vee$ satisfies
\[
 \begin{aligned}
     \prod_{\sigma}\left|A_\sigma \sigma(\vartheta)\right|&=\left(\prod_\sigma A_\sigma\right)|N_{F/\Q}(\vartheta)|\\
  (\text{since $(\vartheta)\subseteq\mathfrak b\mathfrak q^{-1}\mathfrak L^\vee$})   &\ge\left(\prod_\sigma A_\sigma\right)\Nm(\mathfrak b\mathfrak q^{-1}\mathfrak L^\vee)\\
 &=\frac{Y\,\Nm\mathfrak b}{(\Nm\mathfrak q)D_F}.
 \end{aligned}
\] 

So by the
arithmetic--geometric mean inequality, we know 
\[
\prod_{\sigma}|x_{\sigma}|\le d^{-d/2}\|x\|_2^d.
\]
For every nonzero $\vartheta\in\mathfrak b\mathfrak q^{-1}\mathfrak L^\vee$, there exists a constant $c(F)$ depending only on $F$ s.t.
\[
\|(A_\sigma\sigma(\vartheta))_\sigma\|_2\ge c(F)(Y\Nm\mathfrak b/(\Nm\mathfrak q))^{1/d}.
\]

A standard result in Fourier analysis states: Let $\Lambda'\subset\R^d$ be a lattice such that its shortest nonzero vector has length at
least $\delta$.
For a Schwartz function $\widehat{\Phi}$, we have:
\[
 \sum_{0\ne v\in\Lambda'}|\widehat\Phi(v)|
 \ll_{d,\Phi}\delta^{-d}.
\]

\Needspace{4\baselineskip}
The proof is as follows: 

Disjoint balls of radius $\delta/2$ centered at lattice points show that the number of points in a ball of radius $T$ is $O_d((1+T/\delta)^d)$. For $\delta\le1$, partition into the unit ball and dyadic annuli and use the Schwartz decay of order $2d$.

And for $\delta>1$, we use dyadic annuli $2^k\delta\le\|v\|_2<2^{k+1}\delta$ and decay of order $2d$. The upper bound follows directly by
\[
\sum_{k\ge0}O_{d,\Phi}(2^{kd}(2^k\delta)^{-2d})\ll_{d,\Phi}\delta^{-d}.
\]

Applying this estimate to the scaled lattice $\{(A_\sigma\sigma(\vartheta))_\sigma:\vartheta\in\mathfrak b\mathfrak q^{-1}\mathfrak L^\vee\}$, we know:
\[
\sum\limits_{\substack{\vartheta\in \mathfrak b\mathfrak q^{-1}\mathfrak L^\vee\\ \vartheta\ne 0}}|\widehat{\Phi}((A_\sigma\sigma(\vartheta))_\sigma)|\ll_{F,\Phi}\frac{\Nm\mathfrak q}{Y\,\Nm\mathfrak b}.
\]
By \eqref{eq:sieve-fourier-hyp}, the contribution of the frequencies with $\mathfrak g(\vartheta)=\mathfrak b$ to the error is therefore
\[
\ll_{F,\Phi} \frac{C_hY}{\Nm\mathfrak q}\,(\Nm\mathfrak b)^{1/2}
       \frac{\Nm\mathfrak q}{Y\,\Nm\mathfrak b}
 \ll_{F,\Phi} C_h\,(\Nm\mathfrak b)^{-1/2}.
\]
Then summing over $\mathfrak b\mid\mathfrak q$ (where $\mathfrak b=\mathfrak q$
accounts for the nonzero frequencies in $\mathfrak L^\vee$) and using
$\sum_{\mathfrak b\mid\mathfrak q}(\Nm\mathfrak b)^{-1/2}
 \ll_{F,\epsilon}(\Nm\mathfrak q)^\epsilon$ proves the lemma.
\end{proof}

\begin{cor}\label{cor:completion-variants}
Let $\Phi$, $A_\sigma$ and $Y$ be as in Lemma~\ref{lem:completion}.
For (i) and (ii), assume the hypotheses of that lemma. All estimates below hold for every $\epsilon>0$.
\begin{enumerate}
\item[\rm (i)] Formula \eqref{eq:sieve-ideal-completion} is correct
with the zero element omitted, i.e.
\[
\sum_{u\in\mathfrak L\backslash\{0\}}h(u)\Phi\bigl((\sigma(u)/A_\sigma)_\sigma\bigr)
 =\overline h\frac{Y}{\sqrt{D_F}}\int\Phi
   +O_{F,\Phi,\epsilon}(C_h(\Nm\mathfrak q)^\epsilon).
\]
\item[\rm (ii)] If $\mathfrak c$ is an integral ideal with $(\mathfrak c,\mathfrak q)=1$, then
\[
\sum_{u\in\mathfrak L\mathfrak c}h(u)\Phi\bigl((\sigma(u)/A_\sigma)_\sigma\bigr)
 =\overline h\frac{Y}{\sqrt{D_F}\Nm\mathfrak c}\int\Phi
   +O_{F,\Phi,\epsilon}(C_h(\Nm\mathfrak q)^\epsilon).
\]
\item[\rm (iii)] Suppose $h=\sum_j c_jh_j$ is a finite signed decomposition
on $\mathfrak L$, where each $h_j$ is periodic modulo $\mathfrak q_j\mathfrak L$
and satisfies \eqref{eq:sieve-fourier-hyp} for $\mathfrak q=\mathfrak q_j$
and $C_h=C_{h_j}$. Then
\[\sum_{u\in\mathfrak {L}}h(u)\Phi\bigl((\sigma(u)/A_\sigma)_\sigma\bigr)
 =\overline h\frac{Y}{\sqrt{D_F}}\int\Phi
 +O_{F,\Phi,\epsilon}\left(\sum_j|c_j|C_{h_j}(\Nm\mathfrak q_j)^\epsilon\right).
\]
Here $\overline h=\sum_j c_j\overline h_j$ is the average over any
common period. The same estimate holds with the origin omitted.
\end{enumerate}
\end{cor}

\begin{proof}
Omitting the origin costs at most $|h(0)\Phi(0)|$. To bound $h(0)$,
we use Fourier inversion and \eqref{eq:sieve-fourier-hyp}. Since there are
$\Nm\mathfrak q/\Nm\mathfrak b$ character classes with $\mathfrak b\mid\mathfrak g(\vartheta)$,
\[
 \frac{1}{\Nm\mathfrak q}\sum_\vartheta\Nm\mathfrak g(\vartheta)^{1/2}
 \le\sum_{\mathfrak b\mid\mathfrak q}(\Nm\mathfrak b)^{-1/2}.
\]
This gives $|h(0)|\ll_{F,\epsilon}C_h(\Nm\mathfrak q)^\epsilon$ and proves (i).

For (ii), the coprime condition gives the identification
\[
\mathfrak L\mathfrak c/\mathfrak q\mathfrak L\mathfrak c\simeq\mathfrak L/\mathfrak q\mathfrak L.
\]
The average and Fourier bounds are preserved. Then it follows directly from applying Lemma~\ref{lem:completion} to this smaller lattice with $Y$ replaced by $Y/\Nm\mathfrak c$.

For (iii), apply Lemma~\ref{lem:completion} to each $h_j$ at its own
modulus and sum the main terms and error terms. For the sum with the origin
omitted, apply (i) to each $h_j$.
\end{proof}

For the positive-box count, fix a nonnegative smooth majorant
$\Phi$ of the indicator of $[0,1]^d$, supported in $[-1,2]^d$ and
chosen only in terms of $d$.

\section{Positive-sieve estimates for norm elements}\label{sec:positive-count}
\subsection{Uniform zero exclusion and the near-one comparison}\label{sec:zero}
Let $X_0$ be as in \eqref{eq:scales} and set $s_*=1+1/\log(3X_0)$.
In this subsection, we prove a comparison result for $L_F(s_*,\eta_{E/F})$ and $L_F(1,\eta_{E/F})$. This is based on the proof of uniform exclusion of Landau-Siegel zeros. To be more precise, Banks \cite[Corollary~1.2]{Banks} proves that there is $c(F)>0$ such that
for every quadratic extension $E/F$ and every real zero $\beta_0\in(0,1)$
of $L_F(s,\eta_{E/F})$, with $D_E$ as in Section~\ref{sec:rank-one-correlation},
\begin{equation}\label{eq:zero-input}
 (1-\beta_0)\log|D_E|\ge c(F).
\end{equation}

The main comparison result is:

\begin{lem}\label{lem:near-one}
With $s_*$ as above, we have:
\begin{enumerate}
\item[\rm (i)] \begin{equation}\label{eq:near-one}
 L_F(s_*,\eta_{E/F})\asymp_F L_F(1,\eta_{E/F}).
\end{equation}
\item[\rm (ii)] $L_F(1,\eta_{E/F})\gg_F1/\log(3X_0)$.
\end{enumerate}
\end{lem}

\begin{proof}
Write $\ell_E=\log(3|D_E|)$.
By Stark's zero-free region \cite[Lemma~3, p.~139]{Stark74}, the
square near $1$ of width and height a fixed multiple of
$1/\log|D_E|$ contains at most one zero of $\zeta_E$. And the possible zero is necessarily real
and simple. 
Since $\zeta_E(s)=\zeta_F(s)L_F(s,\eta_{E/F})$,
we can choose $c(F)>0$ sufficiently small to account for the possible zeros of $\zeta_F$ and the finitely many extensions of bounded discriminant. So we
know by \eqref{eq:zero-input} that for every nontrivial zero $\rho$ of $\zeta_E$,
\[
 |1-\rho|\ge c(F)/\ell_E.
\]

Write $\rho=b_\rho+i\gamma_\rho$ for a nontrivial zero. To compare
the two $L$-values it suffices to bound the logarithmic derivative near
$1$. For real $s>1$, the Hadamard formula
\cite[(9), p.~139]{Stark74} gives
\[
 \frac{\zeta_E'}{\zeta_E}(s)
 =-\frac1{s-1}
   +\sum_{\rho=b_\rho+i\gamma_\rho}
       \frac{s-b_\rho}{(s-b_\rho)^2+\gamma_\rho^2}
   -\frac12\log|D_E|+O_F(1)
\]
on a fixed bounded interval near $1$, where the sum runs over nontrivial
zeros with multiplicity. Its summands are nonnegative.

For a rational prime $p$, assume
$p\OO_E=\prod_{i=1}^g \mathfrak{P}_i^{e_i}$

with 
\[
\Nm \mathfrak P_i= p^{f_i},\ \ \ \ \ \ \ \ \ \ \ \ \ \sum\limits_{i=1}^{g}e_if_i=2d.
\]
So
\[
\sum\limits_{i}f_i\log p\le 2d\log p.
\]

Direct calculation gives:

\[
\begin{aligned}
-\frac{\zeta_E'}{\zeta_E}(s)&=\sum\limits_{\mathfrak{P}}\frac{\log (\Nm\mathfrak P)}{(\Nm\mathfrak P)^s-1}
=\sum\limits_{\mathfrak{P}}\sum\limits_{k\ge 1}\frac{\log (\Nm\mathfrak P)}{(\Nm\mathfrak P)^{ks}}\\
 &\le 2d\sum\limits_{p}\sum\limits_{k\ge 1}\frac{\log p}{p^{ks}}=2d \left(-\frac{\zeta'}{\zeta}(s)\right).
\end{aligned}
\]

We take
$s_0=1+1/\ell_E$ to obtain
\[
\sum_{\rho=b_\rho+i\gamma_\rho}
       \frac{s_0-b_\rho}{(s_0-b_\rho)^2+\gamma_\rho^2}
   \ll_F \ell_E.
\]

For $1\le s\le s_0$, put $a=s-b_\rho$ and
$h=s_0-s$. The ratio of the corresponding sums contributed by the zero is
at most
\[
 \frac{a}{a+h}
 \frac{(a+h)^2+\gamma_\rho^2}{a^2+\gamma_\rho^2}
 \le 1+\frac{2h}{c(F)/\ell_E}
          +\frac{h^2}{(c(F)/\ell_E)^2}\ll_F1.
\]
For any fixed $A\ge1$ and $s_0\le s\le1+A/\ell_E$, the corresponding upper bound is $O_A(1)$. 

Therefore throughout the interval $1\le s\le1+A/\ell_E$, we have:
\[
\sum_{\rho=b_\rho+i\gamma_\rho}
       \frac{s-b_\rho}{(s-b_\rho)^2+\gamma_\rho^2}\ll_{F,A}\ell_E.
\] 
Subtracting the Hadamard formula for $\zeta_F$ from that for $\zeta_E$, using $\zeta_E=\zeta_F L_F(\cdot,\eta_{E/F})$, gives:
\[
 \left|\frac{L_F'}{L_F}(s,\eta_{E/F})\right|
 \ll_{F,A}\ell_E
 \quad(1\le s\le1+A/\ell_E).
\]
As $X_0\ge\sqrt D$, one has
$1/\log(3X_0)\le A_F/\ell_E$ for a fixed $A_F$.
So (i) follows directly from integrating from $1$ to $s_*$.

For real $s>1$, one can know easily by comparison of Euler factors that
\[
 L_F(s,\eta_{E/F})\ge\frac{\zeta_F(2s)}{\zeta_F(s)}.
\]
At $s=s_*$ the right-hand side is $\gg_F1/\log(3X_0)$. Part (i) gives the same lower bound
at $s=1$. We finish the proof.
\end{proof}

\subsection{Norm elements and ideal weights}\label{sec:norm-weights}
We introduce the setting of the sieve needed in the final proof:

We use the norm lattice $\mathfrak I$, the local scalars $\gamma_v$, and the positive count $A^*(\mathbf A)$ defined in \eqref{eq:norm-lattice} and \eqref{eq:positive-count-def}.

We now give some definitions to describe this sum. The idea is to divide the product $\prod_{v<\infty}r_v^*(\gamma_v u)$ into 2 parts. One consists of the places $v\notin \mathcal P$ and the other consists of the places $v\in\mathcal P$.

Keeping this in mind, we give the following definitions:
\begin{enumerate}
    \item For $u\in\mathfrak I\setminus\{0\}$ and $v\notin\mathcal P$, we have:
\[
 r_v^*(\gamma_v u)=
 \begin{cases}
  j+1,&\eta_{E/F}(v)=1,\\
  \mathbf 1_{2\mid j},&\eta_{E/F}(v)=-1,
 \end{cases}
 \qquad j=v((u)\mathfrak I^{-1}).
\]
Define a nonnegative multiplicative function on integral $F$-ideals by
\begin{equation}\label{eq:good-multiplicative}
 \mathcal N(\mathfrak k)=\mathbf 1_{(\mathfrak k,\mathcal P)=1}
              \sum_{\mathfrak l\mid\mathfrak k}\eta_{E/F}(\mathfrak l).
\end{equation}
Then $\mathcal N(\mathfrak k)\le\tau_F(\mathfrak k)$ and
$\mathcal N(\mathfrak p)=1+\eta_{E/F}(\mathfrak p)$ at good prime ideals.
    \item We fix the smooth majorant $\Phi$ of Section~\ref{sec:completion} and a
constant $C_\Phi\ge1$ such that
$\prod_\sigma |t_\sigma|\le C_\Phi$ on $\operatorname{supp}\Phi$.

For an ideal $\mathfrak a$ supported on $\mathcal P$, set
$j_v=v(\mathfrak a)$.
On $\mathfrak I\mathfrak a$ define the periodic nonnegative function
\begin{equation}\label{eq:sieve-weight-pullback}
\begin{aligned}
 h_{\mathfrak a}(u)&=H_{\mathfrak a}\bigl((\varpi_v^{-j_v}\gamma_v u)_{v\in\mathcal P}\bigr)\\
 &=\prod_{v\in\mathcal P}\mathbf 1_{v(\gamma_v u)=j_v}\,r_v^*(\gamma_v u).
\end{aligned}
\end{equation}
The unit conditions in the definition are expressed in local coordinates
on $(\mathfrak I\mathfrak a)_v$ by requiring
$\varpi_v^{-j_v}\gamma_v u\in\OO_{F,v}^\times$.

In these coordinates the
complete average of $h_{\mathfrak a}$ is precisely $\rho_{\mathfrak a}$
in \eqref{eq:bad-weight-average}.

We always use the convention as follows:
\begin{enumerate}
    \item If $\mathcal P\ne\varnothing$,
then $h_{\mathfrak a}(0)=0$.
\item For $\mathcal P=\varnothing$ we take the empty
product and omit the origin in the sums, as in
Corollary~\ref{cor:completion-variants}.
\end{enumerate}
For an integral ideal $\mathfrak k$ put
\begin{equation}\label{eq:ideal-sieve-weight}
 w_{\mathfrak a}(\mathfrak k)=
 \sum_{\substack{0\ne u\in\mathfrak I\mathfrak a\\
                  (u)=\mathfrak I\mathfrak a\mathfrak k}}
 h_{\mathfrak a}(u)
 \Phi((\sigma(u)/A_\sigma)_\sigma).
\end{equation}
\end{enumerate}
As a result, after these definitions, we have:
\begin{prop}\label{prop:sieve-grouping}
The weights in \eqref{eq:ideal-sieve-weight} have the following support
and majorization properties.
\begin{enumerate}
\item[\rm (i)] The weight $w_{\mathfrak a}$ is supported on $(\mathfrak k,\mathcal P)=1$ and
\[
 \Nm\mathfrak k\le Y_{\mathfrak a}
       :=\frac{C_\Phi X}{\Nm\mathfrak a}.
\]

\item[\rm (ii)] One has
\begin{equation}\label{eq:count-majorant}
 A^*(\mathbf A)
 \le\sum_{\substack{\mathfrak a\text{ supported on }\mathcal P\\
                    \Nm\mathfrak a\le C_\Phi X}}
       \sum_{\mathfrak k}w_{\mathfrak a}(\mathfrak k)\mathcal N(\mathfrak k).
\end{equation}
\end{enumerate}
\end{prop}

\begin{proof}
As for (i), for a nonzero summand of $w_{\mathfrak a}(\mathfrak k)$, by definition we have: $(\mathfrak k,\mathcal P)=1$.

Also $(u)=\mathfrak I\mathfrak a\mathfrak k$ and the support of $\Phi$ imply $\Nm\mathfrak k\le C_\Phi X/\Nm\mathfrak a$.

For (ii), factor the integral ideal $(u)\mathfrak I^{-1}$ of each nonzero
$u\in\mathfrak I$ into its part $\mathfrak a$ supported on $\mathcal P$
and its coprime part $\mathfrak k$, i.e.,
\[
A^*(\mathbf{A})=\sum_{\substack{u\in\mathfrak I\\0<\sigma(u)\le A_\sigma\ \forall\sigma}}
       \prod_{v<\infty}r_v^*(\gamma_v u)=\sum_{\substack{u\in\mathfrak I\\0<\sigma(u)\le A_\sigma\ \forall\sigma}}
       \left(\prod_{v\notin \mathcal P}r_v^*(\gamma_v u)\right)\left(\prod_{v\in \mathcal P}r_v^*(\gamma_v u)\right).
\]
By \eqref{eq:good-multiplicative} the factors at places outside $\mathcal{P}$ multiply to $\mathcal N(\mathfrak k)$ and the factors at places in $\mathcal P$ give $h_{\mathfrak a}(u)$. Group the summands according to this unique factorization. By the choice of $\Phi$:
\[
\mathbbm{1}_{\{0< \sigma(u)\le A_\sigma,\forall \sigma\}}\le \Phi\left(\left(\frac{\sigma(u)}{A_\sigma}\right)_{\sigma}\right).
\]
Hence
\[
\begin{aligned}
    A^*(\mathbf{A})&=\sum\limits_{\mathfrak a}\sum\limits_{\mathfrak k}\mathcal N(\mathfrak k)\sum\limits_{\substack{0\ne u\in \mathfrak{Ia}\\ (u)=\mathfrak{Iak}\\ 0<\sigma(u)\le A_\sigma}}h_{\mathfrak a}(u)\\
    &\le \sum\limits_{\mathfrak a}\sum\limits_{\mathfrak k}\mathcal N(\mathfrak k)\sum\limits_{\substack{0\ne u\in \mathfrak{Ia}\\ (u)=\mathfrak{Iak}}}h_{\mathfrak a}(u)\Phi\left(\left(\frac{\sigma(u)}{A_\sigma}\right)_{\sigma}\right)\\
    &=\sum\limits_{\mathfrak a}\sum\limits_{\mathfrak k}\mathcal N(\mathfrak k)w_{\mathfrak a}(\mathfrak k).
\end{aligned}
\]
This is exactly \eqref{eq:count-majorant}.
\end{proof}

\subsection{Divisor distribution and ideal counts}
The following proposition gives the required divisor-distribution estimates.

\needspace{5\baselineskip}
\begin{prop}\label{prop:sieve-divisor-distribution}
Fix $c_0>0$ and suppose that $X=c_0X_0$. Let $\mathfrak a$ be an integral
ideal supported on $\mathcal P$ with
$\Nm\mathfrak a\le C_\Phi X$.
For every $\epsilon>0$, the following hold.

\begin{enumerate}
\item[\rm (i)]
There is a nonnegative quantity $\mathcal E_{\mathfrak a}$, independent of $\mathfrak c$, such that for every integral ideal $\mathfrak c$ with
$(\mathfrak c,\mathcal P)=1$, we have
\begin{equation}\label{eq:new-UD1}
  \sum_{\mathfrak c\mid\mathfrak k}
  w_{\mathfrak a}(\mathfrak k)
  =
  \frac{\rho_{\mathfrak a}X}
  {\sqrt{D_F}\Nm\mathfrak a\Nm\mathfrak c}
  \int\Phi+O(\mathcal E_{\mathfrak a}),
\end{equation}
where
\begin{equation}\label{eq:new-Ea}
  \mathcal E_{\mathfrak a}\ll_{F,\Phi,c_0,\epsilon}
  ZX^\epsilon
  \frac{U(\mathfrak a)^{1/4}}{\sqrt{Mf_0}}.
\end{equation}

\item[\rm (ii)]
We have
\begin{equation}\label{eq:new-UD2}
  \sum_{\mathfrak k}w_{\mathfrak a}(\mathfrak k)
  \ll_{F,\Phi,c_0,\epsilon}
  X^\epsilon
  \left(
    \frac{\rho_{\mathfrak a}X}{\Nm\mathfrak a}
    +ZX^{-1/10}
  \right).
\end{equation}
\end{enumerate}
\end{prop}
The strategy is to apply the Fourier expansion and the calculation in the previous section.
\begin{proof}
For (i), by \eqref{eq:ideal-sieve-weight}, we have
\[
  \sum_{\mathfrak c\mid\mathfrak k}
  w_{\mathfrak a}(\mathfrak k)
  =
  \sum_{0\ne u\in\mathfrak I\mathfrak a\mathfrak c}
  h_{\mathfrak a}(u)
  \Phi((\sigma(u)/A_\sigma)_\sigma).
\]
In the local coordinates
$n_v=\varpi_v^{-j_v}\gamma_v u$ at $v\in\mathcal P$,
the function $h_{\mathfrak a}$ is given by
$H_{\mathfrak a}$ in \eqref{eq:bad-weight-product}.

Since $(\mathfrak c,\mathcal P)=1$, the restriction
to $\mathfrak L=\mathfrak I\mathfrak a\mathfrak c$ keeps its average and Fourier bounds.
More precisely, for each product term in \eqref{eq:bad-weight-decomposition}, put
$\mathfrak q_i=\prod_{v\in\mathcal P}\mathfrak p_v^{a_{i,v}}$ and
$h_i(u)=\prod_{v\in\mathcal P}h_{i,v}(n_v)$.
By the Chinese remainder theorem, the local coordinates $n_v$ give the identification
\[
 \mathfrak L/\mathfrak q_i\mathfrak L
 \simeq\prod_{v\in\mathcal P}\OO_{F,v}/\mathfrak p_v^{a_{i,v}}.
\]
For a character $\vartheta$ of this quotient, write $\vartheta_v$ for its local frequency in the convention of \eqref{eq:local-finite-fourier}. The Fourier transform of $h_i$ is the product of the local Fourier transforms, and the ideal $\mathfrak g(\vartheta)$ of Section~\ref{sec:completion}, taken with $\mathfrak q=\mathfrak q_i$, satisfies
\[
 \Nm\mathfrak g(\vartheta)=\prod_{v\in\mathcal P}q_v^{\min(v(\vartheta_v),a_{i,v})}.
\]
Thus \eqref{eq:sieve-fourier-hyp} holds for $h_i$ with Fourier bound
$\prod_{v\in\mathcal P}\mathrm{FB}_{a_{i,v}}(h_{i,v})$, by \eqref{eq:local-fourier-bound}.

We apply Corollary~\ref{cor:completion-variants}(iii)
to the lattice $\mathfrak L$ using the decomposition
\eqref{eq:bad-weight-decomposition}, the period bound
\eqref{eq:bad-weight-period-bound} and the Fourier bound
\eqref{eq:bad-weight-fourier} in Proposition~\ref{prop:global-local-weights}. Taking $\epsilon/5$ in the completion error and in \eqref{eq:bad-weight-fourier}, we obtain:
\[
 \sum_{\mathfrak c\mid\mathfrak k}
  w_{\mathfrak a}(\mathfrak k)
  =
  \frac{\rho_{\mathfrak a}X}
  {\sqrt{D_F}\Nm\mathfrak a\Nm\mathfrak c}
  \int\Phi
 +
  O_{F,\Phi,c_0,\epsilon}
  \left(
    X^\epsilon\sqrt{Mf_0D}\,
    U(\mathfrak a)^{1/4}
  \right).
\]
Since $Z=Mf_0\sqrt D$ by \eqref{eq:scales}, this proves (i).

For (ii), applying (i) with $\mathfrak c=\OO_F$
and using $U(\mathfrak a)\le C_\Phi X$, we obtain
\[
  \sum_{\mathfrak k}w_{\mathfrak a}(\mathfrak k)
  \ll_{F,\Phi,c_0,\epsilon}
  X^\epsilon\left(
    \frac{\rho_{\mathfrak a}X}{\Nm\mathfrak a}
    +\sqrt{Mf_0D}\,X^{1/4}
  \right).
\]
On the other hand, applying
Corollary~\ref{cor:completion-variants}(iii)
to the progression majorant \eqref{eq:bad-weight-progression-majorant}
in Proposition~\ref{prop:global-progression-majorant} and using
\eqref{eq:progression-majorant-average} and \eqref{eq:bad-weight-progression}, we obtain the following estimate. Here each congruence indicator has Fourier bound one at its own modulus by \eqref{eq:local-indicator-bounds}; the same product-modulus argument as in (i) applies, with $\epsilon/5$ in the completion error and the estimates of Proposition~\ref{prop:global-progression-majorant}:
\[
  \sum_{\mathfrak k}w_{\mathfrak a}(\mathfrak k)
  \ll_{F,\Phi,c_0,\epsilon}
  X^\epsilon\left(
    \frac{\rho_{\mathfrak a}X}{\Nm\mathfrak a}
    +\min(Mf_0,f_0D)
  \right).
\]
Combining these two estimates, we have
\[
 \sum_{\mathfrak k}w_{\mathfrak a}(\mathfrak k)
  \ll_{F,\Phi,c_0,\epsilon}
  X^\epsilon\bigg(
    \frac{\rho_{\mathfrak a}X}{\Nm\mathfrak a}
 +\min\{Mf_0,f_0D,\sqrt{Mf_0D}\,X^{1/4}\}
  \bigg).
\]
By \eqref{eq:scales} and $X=c_0X_0$, we have
\begin{align*}
 &Z^{-1}\min\{Mf_0,f_0D,\sqrt{Mf_0D}\,X^{1/4}\}
 \ll_{c_0}
  \min\{D^{-1/2},D^{1/2}M^{-1},
                   D^{1/8}f_0^{-1/4}\}\\
 &\qquad\le
  (D^{-1/2})^{2/5}
  (D^{1/2}M^{-1})^{1/5}
  (D^{1/8}f_0^{-1/4})^{2/5}
 =X_0^{-1/10}.
\end{align*}
This proves (ii).
\end{proof}

For the remainder of this section, fix $c_0>0$ and assume that $X=c_0X_0$.
Fix
\begin{equation}\label{eq:retained-ideals}
 \kappa=10^{-4},\qquad
 \mathscr R=\{\mathfrak a\text{ supported on }\mathcal P:
                         U(\mathfrak a)\le X^\kappa\}.
\end{equation}

\begin{lem}\label{lem:retained-ideal-counts}
For every $\epsilon>0$, the following estimates hold as $X_0\to\infty$.
\begin{enumerate}
\item[\rm (i)] Every $\mathfrak a\in\mathscr R$ satisfies
$X^{2/5}\le Y_{\mathfrak a}\le C_\Phi X$ for sufficiently large $X_0$,
and
$\#\mathscr R\ll_{F,\epsilon}X^{\kappa+\epsilon}$.
\item[\rm (ii)] For any fixed $\alpha,\epsilon>0$,
\begin{equation}\label{eq:number-of-bad-ideals}
 \#\{\mathfrak a\text{ supported on }\mathcal P:\Nm\mathfrak a\le C_\Phi X\}
 \ll_{F,\alpha,\epsilon,c_0}X^{\alpha+\epsilon}.
\end{equation}
\item[\rm (iii)] The following estimate holds:
\begin{equation}\label{eq:discarded-mass-bound}
 \sum_{\substack{\mathfrak a\text{ supported on }\mathcal P\\ U(\mathfrak a)>X^\kappa}}
 \frac{\rho_{\mathfrak a}}{\Nm\mathfrak a}
 \ll_{F,\epsilon}mX^{-\kappa/8+\epsilon}.
\end{equation}
\end{enumerate}
\end{lem}

\begin{proof}
As for (i), we know 
that for $\mathfrak a\in\mathscr R$ one has $\Nm\mathfrak a\le M U(\mathfrak a)$ by \eqref{eq:excess-ideal-norm},
where $M\le X_0^{1/2}$ by \eqref{eq:scales} and $U(\mathfrak a)\le X^\kappa$ by \eqref{eq:retained-ideals}. Hence
$Y_{\mathfrak a}\ge X^{2/5}$ for sufficiently large $X_0$. 

To count
these ideals, write
\[
 \mathfrak a=\gcd(\mathfrak a,\mathfrak m)\,
       (\mathfrak a/\gcd(\mathfrak a,\mathfrak m)).
\]
The first factor divides $\mathfrak m$ and the second has norm at most
$X^\kappa$. So
\[
\#\mathscr R\ll_F\tau_F(\mathfrak m)X^\kappa.
\]

As for (ii), the inequality $\Nm(\mathfrak m\mathfrak f\mathfrak d_{E/F})\le X_0^2$ gives  the estimate
\[
\prod_{v\in\mathcal P}(1-q_v^{-\alpha})^{-1}\ll_{F,\alpha,\epsilon}X^\epsilon.
\]
So we know 
\[
\begin{aligned}
 \#\{\mathfrak a\text{ supported on }\mathcal P:\Nm\mathfrak a\le C_\Phi X\}
 &\ll_{F,\alpha,\epsilon,c_0}(C_\Phi X)^{\alpha}\sum\limits_{\mathrm{support}(\mathfrak a)\subseteq \mathcal{P}}(\Nm\mathfrak a)^{-\alpha}\\
 &=(C_\Phi X)^\alpha\prod_{v\in \mathcal P}\left(1-q_v^{-\alpha}\right)^{-1}
 \ll (C_\Phi X)^{\alpha}X^\epsilon\ll X^{\alpha+\epsilon}.
\end{aligned}
\]

As for (iii), we apply Markov's inequality to \eqref{eq:sieve-mass-moment} with $s=1/8$ and exponent $\epsilon/2$. Since $X=c_0X_0$ with $c_0$ fixed, we have $X_0^{\epsilon/2}\le X^\epsilon$ for sufficiently large $X_0$. This gives the wanted estimate.
\end{proof}

\subsection{The sieve bound}
\begin{lem}\label{lem:sieve-euler-comparison}
If $X^{2/5}\le Y\le C_\Phi X$, then the following holds for all sufficiently large $X_0$:
\begin{equation}\label{eq:sieve-euler-comparison}
 \frac{1}{\log Y}\prod_{v\in\mathcal P}(1-q_v^{-1})^{-1}
 \exp\left(\sum_{\Nm\mathfrak p\le Y}
             \frac{\mathcal N(\mathfrak p)}{\Nm\mathfrak p}\right)
 \ll_F L_F(s_*,\eta_{E/F})\mathcal J,
\end{equation}
with an implied constant depending only on $F$.
\end{lem}

\begin{proof}
Set $s_Y=1+1/\log Y$. For $\Re(s)>1$, the Euler product formula gives:
\begin{equation}\label{eq:good-weight-dirichlet-series}
 \sum_{\mathfrak k}\frac{\mathcal N(\mathfrak k)}{(\Nm\mathfrak k)^s}
 =\zeta_F(s)L_F(s,\eta_{E/F})
       \prod_{v\in\mathcal P}(1-q_v^{-s})(1-\eta_{E/F}(v)q_v^{-s}).
\end{equation}
We know 
\begin{equation}\label{equation Chebyshev lemma}
    \begin{aligned}
 \sum\limits_{\Nm\mathfrak p\le Y}\frac{\mathcal N(\mathfrak p)}{\Nm \mathfrak p}-\sum\limits_{\Nm\mathfrak p\le Y}\frac{\mathcal N(\mathfrak{p})}{(\Nm \mathfrak p)^{s_Y}}&=\sum\limits_{\Nm\mathfrak p\le Y}\frac{\mathcal N(\mathfrak p)}{\Nm \mathfrak p}\left(1-(\Nm\mathfrak p)^{-1/\log Y}\right)\\
 &\ll \sum\limits_{\Nm\mathfrak p\le Y}\frac{\mathcal N(\mathfrak p)}{\Nm \mathfrak p}\frac{\log (\Nm \mathfrak{p})}{\log Y}
 \ll 1.
\end{aligned}
\end{equation}
Then we know by the class number formula of Dedekind $\zeta_F$-function and \eqref{eq:good-weight-dirichlet-series} that:
\[
 \begin{aligned}
     \frac1{\log Y}
 \exp\!\left(\sum_{\Nm\mathfrak p\le Y}
                  \frac{\mathcal N(\mathfrak p)}{\Nm\mathfrak p}\right)
 &\ll_F \zeta_F(s_Y)^{-1}\exp\!\left(\sum_{\Nm\mathfrak p\le Y}
                  \frac{\mathcal N(\mathfrak p)}{\Nm\mathfrak p}\right)\\
 (\text{by \eqref{equation Chebyshev lemma}})&\ll_F      \zeta_F(s_Y)^{-1}\exp\!\left(\sum_{\Nm\mathfrak p\le Y}
                  \frac{\mathcal N(\mathfrak p)}{(\Nm\mathfrak p)^{s_Y}}\right)          \\
                  &\ll_F \zeta_F(s_Y)^{-1}\exp\!\left(\sum_{\mathfrak p}
                  \frac{\mathcal N(\mathfrak p)}{(\Nm\mathfrak p)^{s_Y}}\right) \\
                  &\leq \zeta_F(s_Y)^{-1}
\sum_{\mathfrak k}\frac{\mathcal N(\mathfrak k)}{(\Nm\mathfrak k)^{s_Y}}\\
&= L_F(s_Y,\eta_{E/F})
\prod_{v\in\mathcal P}(1-q_v^{-s_Y})(1-\eta_{E/F}(v)q_v^{-s_Y}).
 \end{aligned}
\]
Once $X_0$ is large enough in terms of $c_0$, the comparison
$\log Y\asymp\log(3X_0)$ holds (and the implied constants are absolute). Since $|L_F'(s,\eta_{E/F})/L_F(s,\eta_{E/F})|\le-\zeta_F'(s)/\zeta_F(s)$ for all $s$ between $s_Y$ and $s_*$, we integrate between $s_Y$ and $s_*$ to obtain:
 \[
L_F(s_Y,\eta_{E/F})\ll_F L_F(s_*,\eta_{E/F}).
\]
And we claim that the finite Euler products can be evaluated similarly at $s=1$ (and the implied constant depends only on $F$).
The bound for the norm is guaranteed by the following
\[
 \Nm(\rad(\mathfrak m\mathfrak f\mathfrak d_{E/F}))\le X_0^2,\qquad
 \frac1{\log(3X_0)}\sum_{v\in\mathcal P}\frac{\log q_v}{q_v-1}\ll1.
\]
So the first part of the product at $s=s_Y$, i.e.
\[
\prod_{v\in\mathcal P}(1-q_v^{-s_Y})
\]
cancels the factor
$\prod_{v\in\mathcal P}(1-q_v^{-1})^{-1}$ up to an absolute constant. 

And the second part of the product contributes $\mathcal J$ up to a bounded factor. Hence it's correct.
\end{proof}

\begin{cor}\label{cor:sieved-pieces}
For $\mathfrak a\in\mathscr R$, one has
\begin{equation}\label{eq:sieved-piece}
 \sum_{\mathfrak k}w_{\mathfrak a}(\mathfrak k)\mathcal N(\mathfrak k)
 \ll_F \frac{\rho_{\mathfrak a}X}{\Nm\mathfrak a}
                   L_F(s_*,\eta_{E/F})\mathcal J
       +\mathcal E_{\mathfrak a}X^{10^{-4}}.
\end{equation}
\end{cor}

\begin{proof}
In Lemma~\ref{lem:ideal-sieve}, take the main-term parameter
\[
  A=\frac{\rho_{\mathfrak a}X}
  {\sqrt{D_F}\Nm\mathfrak a}\int\Phi
\]
and let $\mathcal E$ be a fixed multiple of $\mathcal E_{\mathfrak a}$
as in \eqref{eq:new-UD1}. Applying the lemma to the sums of
Proposition~\ref{prop:sieve-divisor-distribution}(i) with $\delta=1$,
$\epsilon=10^{-4}$ and $y=Y_{\mathfrak a}$, we obtain
\[
 \sum_{\mathfrak k}w_{\mathfrak a}(\mathfrak k)
  \mathcal N(\mathfrak k)
  \ll_F \frac{A}{\log Y_{\mathfrak a}}
  \prod_{\mathfrak p\in\mathcal P}
  \left(1-(\Nm\mathfrak p)^{-1}\right)^{-1}
 \times\exp\left(
  \sum_{\Nm\mathfrak p\le Y_{\mathfrak a}}
  \frac{\mathcal N(\mathfrak p)}{\Nm\mathfrak p}\right)
  +\mathcal E Y_{\mathfrak a}^{10^{-4}}.
\]

For $\mathfrak a\in\mathscr R$ the range in
Lemma~\ref{lem:retained-ideal-counts}(i) permits
the main-term comparison \eqref{eq:sieve-euler-comparison}.
Notice that $Y_{\mathfrak a}\le C_\Phi X$,
so the sieve error has the stated bound.
\end{proof}

\begin{thm}\label{thm:positive-count}
Fix $c_*,c_0>0$, suppose that
\begin{equation}\label{eq:large-hypothesis}
 Mf_0\ge c_*X_0^{1/18},
\end{equation}
and let $\mathbf A=(A_\sigma)_\sigma$ be positive scales with $X=c_0X_0$.
As $X_0\to\infty$,
\begin{equation}\label{eq:positive-count-result}
 A^*(\mathbf A)
 \le C(F)c_0\,\mathcal V^*+o_{F,c_0,c_*}(\mathcal V^*),
\end{equation}
where $C(F)>0$ depends only on $F$. The estimate is uniform in
$\mathfrak I$, the local unit factors and affine centers $x_v'$
in the refined supports \eqref{eq:refined-local-support}, and all positive
$A_\sigma$ with the specified product.
\end{thm}

\begin{proof}
Split the sum in \eqref{eq:count-majorant} into the ideals in $\mathscr R$ from \eqref{eq:retained-ideals} and its complement:
\[
\begin{aligned}
 A^*(\mathbf A)&\le\sum_{\substack{\mathfrak a\text{ supported on }\mathcal P\\ \Nm\mathfrak a\le C_\Phi X}}\sum_{\mathfrak k}w_{\mathfrak a}(\mathfrak k)\mathcal N(\mathfrak k)\\
 &=\left(\sum\limits_{\mathfrak a\in \mathscr{R}}\sum_{\mathfrak k}w_{\mathfrak a}(\mathfrak k)\mathcal N(\mathfrak k)\right)
 +\left(\sum\limits_{\substack{\mathfrak a\text{ supported on }\mathcal P\\\Nm\mathfrak a\le C_\Phi X,\ \mathfrak a\notin\mathscr{R}}}\sum_{\mathfrak k}w_{\mathfrak a}(\mathfrak k)\mathcal N(\mathfrak k)\right).
\end{aligned}
\]
\proofstep{(i) The main term.}
Then we apply \eqref{eq:sieved-piece} to the first sum. We get:
\[
\begin{aligned}
 \sum_{\mathfrak a\in\mathscr R}\sum_{\mathfrak k}w_{\mathfrak a}(\mathfrak k)\mathcal N(\mathfrak k)
 &\ll_F \sum_{\mathfrak a\in\mathscr R}\left(\frac{\rho_{\mathfrak a}X}{\Nm\mathfrak a}L_F(s_*,\eta_{E/F})\mathcal J
       +\mathcal E_{\mathfrak a}X^{10^{-4}}\right)\\
 &=XL_F(s_*,\eta_{E/F})\mathcal J\sum_{\mathfrak a\in\mathscr R}\frac{\rho_{\mathfrak a}}{\Nm\mathfrak a}
 +X^{10^{-4}}\sum_{\mathfrak a\in\mathscr R}\mathcal E_{\mathfrak a}.
\end{aligned}
\]
Its main term is controlled by \eqref{eq:sieve-exact-average-mass}, \eqref{eq:near-one} and \eqref{eq:sieve-mass-volume}:
\begin{align}
 \sum_{\mathfrak a\in\mathscr R}
 \frac{\rho_{\mathfrak a}X}{\Nm\mathfrak a}
          L_F(s_*,\eta_{E/F})\mathcal J
 &\le XL_F(s_*,\eta_{E/F})\mathcal{J}\sum\limits_{\mathfrak a\ \text{supported on}\ \mathcal{P} }\frac{\rho_\mathfrak a}{\Nm\mathfrak a}\\
 (\text{by \eqref{eq:sieve-exact-average-mass}})&= X m\,L_F(s_*,\eta_{E/F})\mathcal J\notag\\
 (\text{by \eqref{eq:near-one}})&\ll_F Xm L_F(1,\eta_{E/F})\mathcal J
 \\
 (\text{by \eqref{eq:sieve-mass-volume}})&\asymp_F c_0\mathcal V^*.
 \label{eq:sum-main}
\end{align}
\proofstep{(ii) The error from retained ideals.}
On $\mathscr R$, \eqref{eq:large-hypothesis} and \eqref{eq:new-Ea} give:
\[
 \mathcal E_{\mathfrak a}\ll_{F,\Phi,c_0,c_*,\epsilon}
 Z X^{-1/36+\kappa/4+\epsilon}\qquad(\mathfrak a\in\mathscr R).
\]
Since $\#\mathscr R\ll_{F,\epsilon}X^{\kappa+\epsilon}$ by
Lemma~\ref{lem:retained-ideal-counts}(i), choosing $\epsilon$ sufficiently
small, we find:
\begin{equation}\label{eq:retained-error}
 X^{10^{-4}}\sum_{\mathfrak a\in\mathscr R}\mathcal E_{\mathfrak a}
 \ll_{F,c_0,c_*}
 Z X^{-1/36+\kappa/4+\kappa+10^{-4}+2\epsilon}
 \ll_{F,c_0,c_*} Z X^{-1/40}.
\end{equation}
\proofstep{(iii) The contribution of discarded ideals.}
On the complement of $\mathscr {R}$, recall that
$\mathcal N(\mathfrak k)\ll_{F,\epsilon}X^\epsilon$ on the support of the weights. We know:
\[
\sum\limits_{\mathfrak k}w_\mathfrak a(\mathfrak k)\mathcal N(\mathfrak k)\ll_{F,\epsilon}X^{\epsilon}\sum\limits_{\mathfrak k}w_\mathfrak a(\mathfrak k).
\]
By \eqref{eq:new-UD2},
\[
\sum\limits_{\mathfrak k}w_\mathfrak a(\mathfrak k)\mathcal N(\mathfrak k)\ll X^{2\epsilon}\left(\frac{\rho_\mathfrak a}{\Nm\mathfrak a}X+Z X^{-1/10}\right).
\]
Summing them up, we get
\[
\begin{aligned}
 &\sum_{\substack{\mathfrak a\text{ supported on }\mathcal P\\ \Nm\mathfrak a\le C_\Phi X,\ U(\mathfrak a)>X^\kappa}}\sum_{\mathfrak k}w_{\mathfrak a}(\mathfrak k)\mathcal N(\mathfrak k)\\
 &\qquad\ll X^{2\epsilon}\left(\sum_{\substack{\mathfrak a\text{ supported on }\mathcal P\\ U(\mathfrak a)>X^\kappa}}\frac{\rho_{\mathfrak a}}{\Nm\mathfrak a}X
 +ZX^{-1/10}\#\{\mathfrak a\text{ supported on }\mathcal P:\Nm\mathfrak a\le C_\Phi X\}\right).
\end{aligned}
\]
Now, by \eqref{eq:number-of-bad-ideals} (with $\alpha=1/100$) and \eqref{eq:discarded-mass-bound}, we find:
\[
X\sum\limits_{\substack{\mathfrak a\text{ supported on }\mathcal P\\ U(\mathfrak a)>X^\kappa}}\frac{\rho_\mathfrak a}{\Nm\mathfrak a}\ll XmX^{-\kappa/8+\epsilon}\ll_{F,c_0,\epsilon}ZX^{-\kappa/8+\epsilon}
\]
and 
\[
Z X^{-1/10}\cdot \#\{\mathfrak a\text{ supported on }\mathcal P:\Nm\mathfrak a\le C_\Phi X\}\ll Z X^{-9/100+\epsilon}.
\]
Hence
\[
 \sum_{\substack{\mathfrak a\text{ supported on }\mathcal P\\ \Nm\mathfrak a\le C_\Phi X,\ U(\mathfrak a)>X^\kappa}}\sum_{\mathfrak k}w_{\mathfrak a}(\mathfrak k)\mathcal N(\mathfrak k)\ll_{F,c_0,\epsilon} Z\left(X^{-\kappa/8+3\epsilon}
                         +X^{-9/100+3\epsilon}\right),
\]
where we used $Xm\ll_F c_0Z$ by \eqref{eq:sieve-mass-product} and \eqref{eq:scales}. Taking $\epsilon>0$ small enough yields, for all sufficiently large $X_0$,
\begin{equation}\label{eq:tail-error}
 \sum_{\substack{\mathfrak a\text{ supported on }\mathcal P\\
                  \Nm\mathfrak a\le C_\Phi X,\ U(\mathfrak a)>X^\kappa}}
 \sum_{\mathfrak k}w_{\mathfrak a}(\mathfrak k)\mathcal N(\mathfrak k)
 \ll_{F,c_0} ZX^{-\kappa/16}.
\end{equation}

\proofstep{(iv) Comparison with the inverse volume.}
Now we compare the two errors with the inverse volume $\mathcal{V}^{*}$. We use
$\mathcal G^{\pm1},\mathcal J^{\pm1}\ll_{F,\epsilon}X_0^\epsilon$
for every fixed $\epsilon>0$. Lemma~\ref{lem:near-one}(ii) and \eqref{eq:sieve-volume-scale}
then imply
\[
 \frac{Z}{\mathcal V^*}\ll_{F,\epsilon}X_0^\epsilon.
\]
So both \eqref{eq:retained-error} and \eqref{eq:tail-error} are consequently
$o_{F,c_0,c_*}(\mathcal V^*)$.

The main term \eqref{eq:sum-main} now proves the wanted
\eqref{eq:positive-count-result}.

The uniformity in the archimedean
scales follows from Lemma~\ref{lem:completion}. We finish the proof.
\end{proof}

\section{Cross-correlations without a torsion-growth restriction}
In this section, we finish the proof for the unconditional results by the previous results. The strategy is to apply Theorem~\ref{thm:positive-count} and check that the $\mathbf{A}$ in our setting will give an upper bound of the form $q_{v_1}^{-2e_1\tau}b(\tau)$ for the cross-correlation.
\label{sec:geometry}
\subsection{The positive count and the theta average}
For a tuple of positive radii
$\mathbf R=(R_\sigma)_\sigma$, define
$\phi_{\mathbf R}:V(\Adele_F)\to\{0,1\}$ by
\[
  \phi_{\mathbf R}(w)
  =\mathbf 1_{\widehat\Lambda}(w_f)
  \prod_{\sigma:F\hookrightarrow\R}
  \mathbf 1_{\{\|w_\sigma\|_\sigma\le R_\sigma\}}.
\]
Recall the compact open subgroup $K^*=\prod_v K_v^*$
with $K_v^*$ given by \eqref{eq:refined-local-support} and the fractional ideal
$\mathfrak I$ from \eqref{eq:norm-lattice}.
For $\mathbf A=(A_\sigma)_\sigma$, we use $A^*(\mathbf A)$ as defined in \eqref{eq:positive-count-def}.
We also recall the constants $\rho_\sigma$ and
$c_{F,\Lambda}$ from
Lemma~\ref{lem:archimedean-norm-discriminant},
and the parameter $X_0=M^2\sqrt{\Delta}$
from \eqref{eq:scales}.
We use the function $\Theta_\phi$ defined in
\eqref{eq:theta-function}.
\begin{prop}\label{prop:theta-positive-count}
Let $q=(l,\xi)$ be a packet representative satisfying
\[
  \xi_\infty=0,\qquad
  l_\infty^{-1}T(F_\infty)l_\infty=K_\infty.
\]
Let $\phi_{\mathbf R}$ be as above. Then:
\begin{enumerate}
\item[\rm (i)] We have
\begin{equation}\label{eq:exact-theta-count}
  \lambda_q(\Theta_{\phi_{\mathbf R}})
  -\phi_{\mathbf R}(-l^{-1}\xi)
  =m_{T,f}(K^*)\,A^*((\rho_\sigma R_\sigma^2)_\sigma).
\end{equation}
\item[\rm (ii)] We have
\begin{equation}\label{eq:arch-volume}
  \frac{\prod_\sigma(\rho_\sigma R_\sigma^2)}
       {\Nm\mathfrak I}
  =c_{F,\Lambda}X_0\prod_\sigma R_\sigma^2.
\end{equation}
\item[\rm (iii)] Under the hypothesis \eqref{eq:large-hypothesis},
for fixed $c_*>0$ and $\prod_\sigma R_\sigma^2>0$,
as $X_0\to\infty$,
\begin{equation}\label{eq:theta-bound}
 \lambda_q(\Theta_{\phi_{\mathbf R}})
 \le\phi_{\mathbf R}(-l^{-1}\xi)
       +C_{F,\Lambda}\prod_\sigma R_\sigma^2+o_{F,\Lambda,c_*,\prod_\sigma R_\sigma^2}(1),
\end{equation}
where $C_{F,\Lambda}>0$ depends only on $F$ and $\Lambda$.
\end{enumerate}
\end{prop}

\begin{proof}
By \eqref{eq:theta-function} and the definition of
$\lambda_q$ in Section~\ref{sec:rank-one-correlation},
we have 
\[
  \lambda_q(\Theta_{\phi_{\mathbf R}})
  -\phi_{\mathbf R}(-l^{-1}\xi)
  =
  \sum_{[w]\in T(F)\backslash(V(F)\setminus\{0\})}
  \int_{T(\Adele_F)}
  \phi_{\mathbf R}(l^{-1}(t^{-1}w-\xi))\,dt.
\]
Since $j_0$ is $T$-equivariant, two nonzero vectors
$w_1,w_2\in V(F)$ belong to the same $T(F)$-orbit
if and only if
\[
  N(j_0(w_1))=N(j_0(w_2)).
\]
The sum over $T(F)$-orbits can be parametrized
by their norms $u\in N(E^\times)$.

For each finite place $v$, we take
\[
  z_v=\varpi_v^{\mu_v}\beta_v^{-1}j_{0,v}((t^{-1}w)_v).
\]
By the definitions of $C_v$ in \eqref{eq:refined-local-support} and $\gamma_v$ in \eqref{eq:norm-lattice}, we have
\[
  l_v^{-1}(t_v^{-1}w-\xi_v)\in\Lambda_v
  \quad\Longleftrightarrow\quad z_v\in C_v,
\]
and
\[
  N(z_v)=\gamma_v u.
\]
If the local norm fibers are all nonempty, then $\gamma_v u\in\OO_{F,v}$
at every finite place $v$, so by \eqref{eq:norm-lattice}
we have $u\in\mathfrak I$.

Conversely, if the local norm fibers are all nonempty
and $u$ is totally positive, by the Hasse norm theorem
\cite[Chapter~VIII, Theorem~3.1]{MilneCFT},
there exists $w\in V(F)\setminus\{0\}$ such that
$N(j_0(w))=u$.

The integral
\[
  \int_{T(\Adele_F)}
  \phi_{\mathbf R}(l^{-1}(t^{-1}w-\xi))\,dt
\]
factors into a finite and an archimedean integral.
By \eqref{eq:refined-local-count} and Lemma~\ref{lem:refined-stabilizer}, the finite integral is
\[
  m_{T,f}(K^*)\prod_{v<\infty}r_v^*(\gamma_v u),
\]
since each coset of $K^*$ has measure $m_{T,f}(K^*)$.

At infinity, by \eqref{eq:coordinate-norm-similitude} and the
normalization of $dt_\infty$, the archimedean integral is
\[
  \mathbf 1_{\{0<\sigma(u)\le
  \rho_\sigma R_\sigma^2\ \forall\sigma\}}.
\]
Multiplying these two factors and summing over $u$
gives \eqref{eq:exact-theta-count} by
\eqref{eq:positive-count-def}.

For (ii), by \eqref{eq:rho-product},
\eqref{eq:norm-lattice} and \eqref{eq:scales}, we have
\[
  \frac{\prod_\sigma(\rho_\sigma R_\sigma^2)}
       {\Nm\mathfrak I}
  =
  c_{F,\Lambda}M^2\sqrt{\Delta}
  \prod_\sigma R_\sigma^2
  =
  c_{F,\Lambda}X_0\prod_\sigma R_\sigma^2.
\]

For (iii), apply Theorem~\ref{thm:positive-count}
with $c_0=c_{F,\Lambda}\prod_\sigma R_\sigma^2$.
By (i) and \eqref{eq:refined-volume-identity},
we obtain
\[
  \lambda_q(\Theta_{\phi_{\mathbf R}})
  -\phi_{\mathbf R}(-l^{-1}\xi)
  \le C(F)c_0+o_{F,c_0,c_*}(1).
\]
Substituting the value of $c_0$ proves (iii).
\end{proof}

\subsection{Scaling the one-place Bowen condition over the base field}\label{sec:Bowen-scaling}
Recall that $C\subset V(\Adele_F)$ is a compact subset with $y_{v_1}=0$ for all $y\in C$.
Also $B_G(\tau)=B_{G,\infty}B_{G,f}$ and $B_V(\tau)=B_{V,\infty}B_{V,f}$.

Let $h$ be the order of the ideal class of
$\mathfrak p_{v_1}$ and choose $\pi_1\in F^\times$
such that $(\pi_1)=\mathfrak p_{v_1}^h$.
\notanchor{u0}Choose $u_0\in\OO_F\setminus\{0\}$ with
$v_1(u_0)=0$ such that
$u_0y_f\in\widehat\Lambda$ for every $y\in C$.

Choose positive radii $R_\sigma(C)$ such that
\[
  \|w_\sigma-g_\sigma y_\sigma\|_\sigma
  \le R_\sigma(C)
\]
for all $w\in B_{V,\infty}$,
$g\in B_{G,\infty}$ and $y\in C$.

For $\tau\in h\Z_{\geq0}$, set
\begin{equation}\label{eq:Bowen-scalar}
  u_\tau:=u_0\pi_1^{-e_1\tau/h},
\end{equation}
and set
\[
  q_\tau=(l,u_\tau\xi),\qquad
  \mathbf R_\tau=(|\sigma(u_\tau)|R_\sigma(C))_\sigma.
\]
All arithmetic data associated with $q_\tau$ are defined by the same constructions with $\xi$ replaced by $u_\tau\xi$.

\begin{lem}\label{lem:one-place-scaling}
Assume that $q$ is split-normalized at $v_1$.
For $\tau\in h\Z_{\geq0}$, the following hold:
\begin{enumerate}
\item[\rm (i)] Uniformly for $y\in C$,
\begin{equation}\label{eq:one-place-correlation-scaling}
  \Cor(\lambda_q,\nu_y)[f_\tau]
  \ll_{F,\Lambda,C,B_\infty,v_1}
  b(\tau)\lambda_{q_\tau}
  (\Theta_{\phi_{\mathbf R_\tau}}).
\end{equation}

\item[\rm (ii)] We have
\begin{equation}\label{eq:scalar-norm}
  |N_{F/\Q}(u_\tau)|
  =|N_{F/\Q}(u_0)|q_{v_1}^{-e_1\tau}.
\end{equation}
The order and $\Delta$ remain unchanged, and
the norm $M_\tau$ of the maximal-order denominator
of $q_\tau$ satisfies
\begin{equation}\label{eq:scaled-M}
  M/|N_{F/\Q}(u_0)|\le M_\tau\le M.
\end{equation}

\item[\rm (iii)] If $Mf_0>\Delta^{1/32}$ for $q$,
then \eqref{eq:large-hypothesis} holds for $q_\tau$
with $c_*=|N_{F/\Q}(u_0)|^{-1}$.
\end{enumerate}
\end{lem}

\begin{proof}
For (i), by \eqref{eq:theta-test-function},
\[
  0\le\psi_{f_\tau,y}(w)
  \le
  \int_{B_G(\tau)}dg\,
  \mathbf 1_{B_V(\tau)-B_G(\tau)y}(w).
\]
Since $m_{G,v}(B_{G,v})=1$ for every finite
place $v\ne v_1$, we have
\[
  \int_{B_G(\tau)}dg
  =b(\tau)\int_{B_{G,\infty}}dg_\infty.
\]
Suppose that $\psi_{f_\tau,y}(w)\ne 0$.
Since $y_{v_1}=0$, we have
\[
  w_{v_1}\in\varpi_{v_1}^{e_1\tau}\Lambda_{v_1}.
\]
By \eqref{eq:Bowen-scalar}, we have
$v_1(u_\tau)=-e_1\tau$, and hence
$u_\tau w_{v_1}\in\Lambda_{v_1}$.
For $v\ne v_1$, we have
$w_v\in\Lambda_v-B_{G,v}y_v$.
Since $u_0y_v\in\Lambda_v$ and $B_{G,v}$ preserves
$\Lambda_v$, we obtain $u_0w_v\in\Lambda_v$.
As $u_\tau/u_0$ is a unit at $v\ne v_1$, we have
$u_\tau w_f\in\widehat\Lambda$.
By our choice of $R_\sigma(C)$,
\[
  \|u_\tau w_\sigma\|_\sigma
  \leq |\sigma(u_\tau)|R_\sigma(C).
\]
Thus $\phi_{\mathbf R_\tau}(u_\tau w)=1$.
It follows that, uniformly for $y\in C$,
\[
  \psi_{f_\tau,y}(w)
  \ll_{F,\Lambda,C,B_\infty,v_1}
  b(\tau)\phi_{\mathbf R_\tau}(u_\tau w).
\]
By the definition \eqref{eq:theta-function},
we have
\[
 \Theta_{\psi_{f_\tau,y}}(tl,t\xi)
\ll_{F,\Lambda,C,B_\infty,v_1}
b(\tau)\sum_{w\in V(F)}
\phi_{\mathbf R_\tau}
(l^{-1}(t^{-1}u_\tau w-u_\tau\xi))
 =b(\tau)\Theta_{\phi_{\mathbf R_\tau}}
(tl,tu_\tau\xi),
\]
where the equality follows from $u_\tau V(F)=V(F)$.
Integrating over $[T]$ and using
\eqref{eq:theta-correlation} proves (i).

For (ii), by the product formula, we have
\[
  |N_{F/\Q}(u_\tau)|
  =|N_{F/\Q}(u_0)|q_{v_1}^{-e_1\tau}.
\]
Since $q_\tau=(l,u_\tau\xi)$ and the multiplier
order depends only on $l_f$, $\Delta$ and $f_0$ in \eqref{eq:scales} are the same for $q$ and $q_\tau$.

Let $\mathfrak m_\tau$ be the denominator ideal
associated with $q_\tau$ in \eqref{eq:new-denominator}. Since $x'_{v_1}=0$, $v_1(u_0)=0$, and
$v(u_\tau)=v(u_0)$ for $v\ne v_1$, we have
\[
  v(\mathfrak m_\tau)=\max\{v(\mathfrak m)-v(u_0),0\}
\]
at every finite place $v$. Thus
\[
  \mathfrak m_\tau
  =\frac{\mathfrak m}{\gcd(\mathfrak m,(u_0))}.
\]
Taking absolute ideal norms, we obtain
\[
  M_\tau
  =\frac{M}{\Nm(\gcd(\mathfrak m,(u_0)))}.
\]
Since $\gcd(\mathfrak m,(u_0))$ divides $(u_0)$,
we obtain \eqref{eq:scaled-M}.

For (iii), suppose that $Mf_0>\Delta^{1/32}$.
By \eqref{eq:scaled-M} and \eqref{eq:scales}, we have
\[
  X_{0,\tau}=M_\tau^2\sqrt\Delta
  \le X_0=M^2\sqrt\Delta
  <(Mf_0)^{18}
  \le |N_{F/\Q}(u_0)|^{18}(M_\tau f_0)^{18}.
\]
Hence
\[
  M_\tau f_0
  \ge |N_{F/\Q}(u_0)|^{-1}X_{0,\tau}^{1/18}.
\]
This proves (iii).
\end{proof}

\begin{prop}\label{prop:new-correlation}
Let $(\widetilde\lambda_i)$ be a split-normalized rank-one
sequence of toral packet measures satisfying
\hypref{H1}--\hypref{H4}, with representatives $q_i$.
Fix a compact subset $C\subset V(\Adele_F)$ with
$y_{v_1}=0$ for all $y\in C$.
For every $\tau\in\Z_{\geq0}$, we have:
\begin{enumerate}
\item[\rm (i)]
\begin{equation}\label{eq:uniform-final-bound}
  \limsup_{i\to\infty}\sup_{y\in C}
  \Cor(\widetilde\lambda_i,\nu_y)[f_\tau]
  \ll_{F,\Lambda,C,B_\infty,v_1}
  b(\tau)q_{v_1}^{-2e_1\tau}.
\end{equation}

\item[\rm (ii)]
For every probability measure $Q$ supported on $C$,
\[
  \limsup_{i\to\infty}
  \Cor(\widetilde\lambda_i,\nu_Q)[f_\tau]
  \ll_{F,\Lambda,C,B_\infty,v_1}
  b(\tau)q_{v_1}^{-2e_1\tau}.
\]
\end{enumerate}
\end{prop}

\begin{proof}
In this proof, the parameters $M,f_0,\Delta$ and $X_0$ are attached to the normalized representative $q_i$, unless otherwise specified.
Consider first the indices for which
$Mf_0\le\Delta^{1/32}$.
By \eqref{eq:denominator-sandwich}, we have
\[
  \Delta^{-1/16+\epsilon}
  \Nm(\mathfrak n(q_i))^{1+\epsilon}
  \le \Delta^{-1/32+33\epsilon/32}
  =o(1)
\]
for sufficiently small $\epsilon>0$.
Hence the Fourier--Mellin estimate
\eqref{eq:correlation-bound} gives (i) in this range,
with the zero term removed uniformly on $C$ by
Proposition~\ref{prop:zero-orbit-removal}.

For the remaining indices, assume first that
$\tau\in h\Z_{\geq0}$. By
\eqref{eq:one-place-correlation-scaling}, we have
\[
  \Cor(\widetilde\lambda_i,\nu_y)[f_\tau]
  \ll_{F,\Lambda,C,B_\infty,v_1}
  b(\tau)\lambda_{q_{i,\tau}}
  (\Theta_{\phi_{\mathbf R_\tau}}).
\]
By Lemma~\ref{lem:one-place-scaling}(iii),
the scaled datum satisfies \eqref{eq:large-hypothesis}.
Moreover,
\[
  X_{0,\tau}=M_\tau^2\sqrt{\Delta}
  \ge\sqrt{\Delta}\longrightarrow\infty.
\]
Hence Proposition~\ref{prop:theta-positive-count}(iii)
gives
\[
  \lambda_{q_{i,\tau}}(\Theta_{\phi_{\mathbf R_\tau}})
  \le
  \phi_{\mathbf R_\tau}(-u_\tau l_i^{-1}\xi_i)
  +C_{F,\Lambda}\prod_\sigma
  |\sigma(u_\tau)|^2R_\sigma(C)^2+o(1).
\]
The zero term also vanishes for all sufficiently large
$i$. Indeed, since $\xi_{i,v_1}=0$ and
$u_\tau/u_0$ is a unit at every other finite place,
a nonzero zero term implies $u_0\in\mathfrak n(q_i)$,
contradicting \hypref{H2} and
\eqref{eq:split-normalization-comparison}.
By \eqref{eq:scalar-norm}, we have
\[
  \prod_\sigma|\sigma(u_\tau)|^2R_\sigma(C)^2
  =
  |N_{F/\Q}(u_0)|^2q_{v_1}^{-2e_1\tau}
  \prod_\sigma R_\sigma(C)^2.
\]
For each fixed $\tau$, taking $\limsup_{i\to\infty}$
gives \eqref{eq:uniform-final-bound} in this range.
Combining the two ranges gives (i) for
$\tau\in h\Z_{\geq0}$.

For an arbitrary integer $\tau\geq0$, let
$\tau'=h\lfloor\tau/h\rfloor$.
Since $B(\tau)\subseteq B(\tau')$, we have
\[
  \Cor(\widetilde\lambda_i,\nu_y)[f_\tau]
  \leq \Cor(\widetilde\lambda_i,\nu_y)[f_{\tau'}].
\]
By \eqref{eq:G-Bowen-volume-explicit}, $b(0)=1$,
and $\tau-\tau'<h$, we have
\[
  b(\tau')q_{v_1}^{-2e_1\tau'}
  \ll_{h,e_1,q_{v_1}}
  b(\tau)q_{v_1}^{-2e_1\tau}.
\]
Applying the estimate already proved for $\tau'$
proves (i).

For (ii), since $Q$ is a probability measure on $C$,
we have
\[
 \Cor(\widetilde\lambda_i,\nu_Q)[f_\tau]
=\int_C\Cor(\widetilde\lambda_i,\nu_y)[f_\tau]\,dQ(y)
 \leq\sup_{y\in C}\Cor(\widetilde\lambda_i,\nu_y)[f_\tau].
\]
Taking the superior limit proves (ii).
\end{proof}

We have the desired correlation bound, so our main theorem follows directly. We summarize the logic below.

\begin{proof}[Completion of the proof of Theorem~\ref{thm:main}]
By Proposition~\ref{prop:rank-one-reduction},
we reduce the problem to the case $r=1$.

Let $\widetilde\lambda_i$ be the normalized measures given by Lemma~\ref{lem:bounded-split-normalization}.

Applying Proposition~\ref{prop:new-correlation}(ii), we get
\eqref{eq:equidistribution-criterion} for
$(\widetilde\lambda_i)$.
Hence Proposition~\ref{prop:equidistribution-criterion}
gives $\lambda_i\to m_1$. The general case follows from Proposition~\ref{prop:rank-one-reduction}. Pushing forward to $Y_{r,K}$ gives $\mu_i\to m_{r,K}$.
\end{proof}

\appendix
\section{A counterexample to Khayutin's principal-genus index estimate}
\label{app:counterexample-principal-genus}\label{sec:counterexample-principal-genus}
Following the notation of \cite[Definitions~2.14 and~5.1]{Khayutin21}, let $E$ be an imaginary
quadratic field, $\Lambda\subset E$ an order, and $x\in E$ a torsion
datum. Write $\Lambda_f=\Lambda\otimes_\Z\widehat\Z$ and
$\Lambda_f^\times(x)=\{u\in\Lambda_f^\times:(u-1)x\in\Lambda_f\}$, with
$\Adele_{E,f}^{(1)}$ taken with respect to $N_{E/\Q}$. Set
\[
  \Pic(\Lambda,x)=E^\times\backslash\Adele_{E,f}^\times/\Lambda_f^\times(x),
  \qquad
  \Pic^{pg}(\Lambda,x)=\operatorname{im}\!\left(
  \Adele_{E,f}^{(1)}\longrightarrow\Pic(\Lambda,x)\right).
\]

Lemma~6.13 of \cite{Khayutin21} asserts that
$[\Pic(\Lambda,x):\Pic^{pg}(\Lambda,x)]\ll 4^{\omega(f\,\mathrm{ord}_{\mathcal H}(x))}$,
where $f$ is the conductor of $\Lambda$, $\omega$ counts distinct prime
factors, and $\mathrm{ord}_{\mathcal H}(x)$ is Khayutin's notation for
the order of $x+\Lambda$ in $E/\Lambda$.

Let $p>3$ be a prime satisfying $p\equiv 3\pmod{4}$, and put
$E=\Q(\sqrt{-p})$, $\Lambda=\OO_E$, and $\Pi=\sqrt{-p}$. Because $-p$ is
a fundamental discriminant, the conductor is $f=1$. Choose the torsion
datum $x=\Pi^{-1}\in E$. Then $x+\OO_E$ has order $p$, since
$\Pi^{-1}\notin\OO_E$ while $p\Pi^{-1}=-\Pi\in\OO_E$.

For each rational prime $\ell$, write the local stabilizer of $x$ in
$\Lambda_\ell^\times$ as
\[
  U_\ell=\Lambda_\ell^\times(x)
  =\{u\in\OO_{E,\ell}^\times:(u-1)\Pi^{-1}\in\OO_{E,\ell}\}.
\]
At $\ell=p$ we have $U_p=1+\Pi\OO_{E,p}$, whereas for $\ell\ne p$ the
element $\Pi^{-1}$ is integral and $U_\ell=\OO_{E,\ell}^\times$.

The images of the local norm maps are
\begin{equation}\label{eq:counterexample-local-norms}
 N_{E_p/\Q_p}(U_p)=1+p\Z_p,\qquad
 N_{E_\ell/\Q_\ell}(U_\ell)=\Z_\ell^\times\quad(\ell\ne p).
\end{equation}
At $p$, the inclusion $N_{E_p/\Q_p}(U_p)\subseteq 1+p\Z_p$ follows from
\cite[Proposition~1.5(2)]{PR2023}. Since $p$ is odd,
$N_{E_p/\Q_p}(1+p\Z_p)=(1+p\Z_p)^2=1+p\Z_p$, which gives equality.
For $\ell\ne p$, the local algebra is split or unramified. The norm on
units is surjective by multiplication of the two coordinates in the split
case and by
\cite[Proposition~1.3]{PR2023} in the unramified case.

\begin{prop}\label{prop:principal-genus-counterexample}
In the case above, one has
\begin{equation}\label{eq:counterexample-genus-index}
 [\Pic(\Lambda,x):\Pic^{pg}(\Lambda,x)]=\frac{p-1}{2}.
\end{equation}
As a consequence, the bound of \cite[Lemma~6.13]{Khayutin21} does not hold.
\end{prop}

\begin{proof}
Set
\[
  B_x=\Q^\times\backslash\Adele_\Q^\times
  \Big/\Bigl(\R_{>0}^\times\prod_{v<\infty}N_{E_v/\Q_v}(U_v)\Bigr).
\]
By \eqref{eq:counterexample-local-norms}, we have
$B_x\simeq\Z_p^{\times}/(1+p\Z_p) \simeq(\Z/p\Z)^\times$.

Suppose that the class of $a_f\in\Adele_{E,f}^\times$ has trivial image in $B_x$.
Then $N_{E/\Q}(a_f)=rN_{E/\Q}(u_f)$ for some $r\in\Q_{>0}^\times$
and $u_f\in\prod_{\ell<\infty}U_\ell$.
Since $r$ is a local norm at every finite place and is positive, the Hasse
norm theorem \cite[Chapter~VIII, Theorem~3.1]{MilneCFT} gives
$\alpha\in E^\times$ with $N_{E/\Q}(\alpha)=r$.
Thus $a_f(\alpha u_f)^{-1}\in\Adele_{E,f}^{(1)}$ and the kernel of the
norm map is $\Pic^{pg}(\OO_E,x)$.
Since the archimedean norms are positive, global Artin reciprocity
\cite[Chapter~V, Theorem~5.3(b)]{MilneCFT} identifies the image of the norm
map with the kernel of $\chi_E$ on $B_x$. We obtain the exact sequence
\[
  1\longrightarrow\Pic^{pg}(\OO_E,x)
  \longrightarrow\Pic(\OO_E,x)
  \xrightarrow{\ N_{E/\Q}\ }B_x
  \xrightarrow{\ \chi_E\ }\{\pm 1\}\longrightarrow 1,
\]
where $\chi_E$ is the quadratic Hecke character associated with $E/\Q$.
Since $p\equiv 3\pmod{4}$, we have
$\chi_E(a)=\left(\frac{-p}{a}\right)=\left(\frac{a}{p}\right)$ for
$a\in(\Z/p\Z)^\times$, and hence
\[
  [\Pic(\Lambda,x):\Pic^{pg}(\Lambda,x)]=\frac{p-1}{2}.
\]
Letting $p\to\infty$ in \eqref{eq:counterexample-genus-index} contradicts the bound in
\cite[Lemma~6.13]{Khayutin21}.
\end{proof}

The gap in the proof of \cite[Lemma~6.13]{Khayutin21} arises because
Hilbert's Theorem~90 does not imply that a character of
$\Pic(\Lambda,x)/\Pic^{pg}(\Lambda,x)$ is real-valued once nontrivial
level structure is present.

\section{A positive sieve for ideal weights}
\label{app:sieve}

\begin{lem}\label{lem:ideal-sieve}
Let $\delta,\epsilon>0$ and let $y$ be sufficiently large in terms of
$F,\delta,\epsilon$.
Let $\mathcal P$ be a finite set of prime ideals of $F$,
and let $w$ be a nonnegative function supported on
integral ideals of norm at most $y$.

Suppose that there exist $A,\mathcal E\geq0$ such that
\begin{equation}\label{eq:sieve-ideal-divisor-sums}
  \left|
    \sum_{\mathfrak c\mid\mathfrak a}w(\mathfrak a)
    -\frac{A}{\Nm\mathfrak c}
  \right|\leq \mathcal E
\end{equation}
for every $(\mathfrak c,\mathcal P)=1$ with
$\Nm\mathfrak c\leq y^\delta$.

Let $g$ be a nonnegative multiplicative function on
integral ideals satisfying $g(\mathfrak a)\leq\tau_F(\mathfrak a)$
and $g(\mathfrak a)=0$ whenever $(\mathfrak a,\mathcal P)\ne1$.
Then
\begin{equation}\label{eq:sieve-ideal-sieve}
  \sum_{\mathfrak a}w(\mathfrak a)g(\mathfrak a)
  \ll_{F,\delta,\epsilon}
  \frac{A}{\log y}
  \prod_{\mathfrak p\in\mathcal P}
  \left(1-(\Nm\mathfrak p)^{-1}\right)^{-1}
  \exp\left(
    \sum_{\Nm\mathfrak p\leq y}
    \frac{g(\mathfrak p)}{\Nm\mathfrak p}
  \right)
  +\mathcal E y^\epsilon.
\end{equation}
\end{lem}

\begin{proof}
Choose $0<\theta<1/10$ and set $\gamma=10\theta$
such that
\begin{equation}\label{eq:sieve-parameter-constraints}
  2\theta+2\gamma\leq\delta,
  \qquad 6\gamma+3\theta<\epsilon.
\end{equation}

\proofstep{Preliminary estimates.}
By \cite[Chapter~VI, Proposition~2.8]{MilneCFT},
summing over all ideal classes gives
\begin{equation}\label{eq:sieve-ideal-counting}
  \#\{\mathfrak a:\Nm\mathfrak a\leq t\}\ll_F t.
\end{equation}
We also have the standard divisor bound
\begin{equation}\label{eq:sieve-divisor-bound}
  \tau_F(\mathfrak a)
  \ll_{F,\eta}(\Nm\mathfrak a)^\eta
\end{equation}
for every $\eta>0$.
The Chebyshev bound over $\Q$
\cite[Section~2.2, (2.12)]{IK04} gives
\begin{equation}\label{eq:sieve-chebyshev}
  \sum_{\Nm\mathfrak p\leq t}
  \frac{\log\Nm\mathfrak p}{\Nm\mathfrak p}
  \ll_F\log(2t).
\end{equation}
For $t\ge2$, set $s=1+1/\log t$. By \eqref{eq:sieve-chebyshev},
\[
 \sum_{\Nm\mathfrak p<t}\frac{1-(\Nm\mathfrak p)^{1-s}}{\Nm\mathfrak p}
 \le (s-1)\sum_{\Nm\mathfrak p<t}\frac{\log\Nm\mathfrak p}{\Nm\mathfrak p}
 \ll_F1.
\]
For each integer $m\ge1$, the same estimate gives
$\sum_{t^m\le\Nm\mathfrak p<t^{m+1}}(\Nm\mathfrak p)^{-1}\ll_F(m+1)/m$.
Since $(\Nm\mathfrak p)^{1-s}\le e^{-m}$ on this range, summing gives
$\sum_{\Nm\mathfrak p\ge t}(\Nm\mathfrak p)^{-s}\ll_F1$.
The terms of order at least two in the logarithms of the Euler products
are bounded by \eqref{eq:sieve-ideal-counting}. Hence the logarithm of
the truncated Euler product differs from $\log\zeta_F(s)$
by $O_F(1)$. Since $\zeta_F$ has a simple pole at $1$, we obtain
\begin{equation}\label{eq:sieve-mertens}
  \prod_{\Nm\mathfrak p<t}
  \left(1-(\Nm\mathfrak p)^{-1}\right)^{-1}
  \asymp_F\log(2t)
\end{equation}
for $t\geq2$.

\proofstep{(i) Rough-tail estimates.}
Let $P^-$ and $P^+$ denote the least and greatest
norms of prime ideal factors, respectively, with
$P^-(\OO_F)=+\infty$ and $P^+(\OO_F)=1$.
Write $\Omega(\mathfrak a)$ for the number of prime
ideal factors counted with multiplicity.
Let $\varphi_F$ and $\mu_F$ denote the ideal Euler
and M\"obius functions, respectively.

Set
\[
  R=y^\gamma,\qquad Z=y^\theta,\qquad
  B(\mathcal P)=
  \prod_{\mathfrak p\in\mathcal P}
  (1-(\Nm\mathfrak p)^{-1})^{-1}.
\]
Fix $(\mathfrak b,\mathcal P)=1$ with
$\Nm\mathfrak b\le y^{2\theta}$ and let $2\le z\le Z$.
We aim to estimate
\[
  \sum_{P^-(\mathfrak v)>z}w(\mathfrak b\mathfrak v).
\]

Choose a sufficiently large constant $K_0=K_0(F)$
and set $z_0=\min(z,R^{1/K_0})$.
We use the Selberg sieve weights
\cite[Section~6.5, (6.63)--(6.74)]{IK04}.
Put
\[
  j(\mathfrak d)=\varphi_F(\mathfrak d)^{-1}
\]
if $\mathfrak d$ is squarefree and all its prime
factors satisfy $\Nm\mathfrak p<z_0$ and
$\mathfrak p\notin\mathcal P$, and put
$j(\mathfrak d)=0$ otherwise. Define
\[
  G_R=\sum_{\Nm\mathfrak d\le R}j(\mathfrak d)
\]
and
\[
  \lambda_{\mathfrak d}=
  \frac{\mu_F(\mathfrak d)\Nm\mathfrak d\,
        j(\mathfrak d)}{G_R}
  \sum_{\substack{\Nm\mathfrak k\le R/\Nm\mathfrak d\\
                  (\mathfrak k,\mathfrak d)=1}}
  j(\mathfrak k).
\]
In particular, $\lambda_{\OO_F}=1$.

By M\"obius inversion, for every integral ideal
$\mathfrak r$ with $\Nm\mathfrak r\le R$, we have
\[
  \sum_{\mathfrak r\mid\mathfrak d}
  \frac{\lambda_{\mathfrak d}}{\Nm\mathfrak d}
  =\frac{\mu_F(\mathfrak r)j(\mathfrak r)}{G_R}.
\]
Since
\[
  \Nm\gcd(\mathfrak d,\mathfrak e)
  =\sum_{\mathfrak r\mid\gcd(\mathfrak d,\mathfrak e)}
  \varphi_F(\mathfrak r),
\]
we obtain
\[
 \sum_{\mathfrak d,\mathfrak e}
  \frac{\lambda_{\mathfrak d}\lambda_{\mathfrak e}}
       {\Nm[\mathfrak d,\mathfrak e]}
  =
  \sum_{\Nm\mathfrak r\le R}
  \varphi_F(\mathfrak r)
  \left(
    \sum_{\mathfrak r\mid\mathfrak d}
    \frac{\lambda_{\mathfrak d}}{\Nm\mathfrak d}
  \right)^2
 =\frac{1}{G_R^2}
  \sum_{\Nm\mathfrak r\le R}j(\mathfrak r)
  =G_R^{-1},
\]
where $[\mathfrak d,\mathfrak e]$ denotes the least
common multiple.

We next estimate $G_R$ from below. By the definition
of $j$, we have
\[
  \sum_{\mathfrak d}j(\mathfrak d)
  =\prod_{\mathfrak p}(1+j(\mathfrak p)).
\]
Moreover,
\[
 \sum_{\mathfrak d}j(\mathfrak d)\log\Nm\mathfrak d
  =
  \prod_{\mathfrak p}(1+j(\mathfrak p))
  \sum_{\substack{\Nm\mathfrak p<z_0\\
                  \mathfrak p\notin\mathcal P}}
  \frac{\log\Nm\mathfrak p}{\Nm\mathfrak p}
 \ll_F
  \log(2z_0)\prod_{\mathfrak p}(1+j(\mathfrak p)).
\]
It follows that
\[
  \sum_{\Nm\mathfrak d>R}j(\mathfrak d)
  \ll_F
  \frac{\log(2z_0)}{\log R}
  \prod_{\mathfrak p}(1+j(\mathfrak p)).
\]
Since $z_0\le R^{1/K_0}$, choosing $K_0$ sufficiently
large gives, for sufficiently large $y$,
\[
  G_R\ge\frac12\prod_{\mathfrak p}(1+j(\mathfrak p)).
\]
By \eqref{eq:sieve-mertens},
\begin{equation}\label{eq:selberg-normalization-bound}
  G_R^{-1}
  \ll_F\frac{B(\mathcal P)}{\log z_0}
  \ll_F\frac{B(\mathcal P)}{\log z},
\end{equation}
where the last inequality follows from
$\log R=10\log Z$.

Since $\lambda_{\OO_F}=1$, we have
\[
  \mathbf 1_{P^-(\mathfrak v)>z}
  \le
  \left(\sum_{\mathfrak d\mid\mathfrak v}
  \lambda_{\mathfrak d}\right)^2.
\]
Hence
\[
 \sum_{P^-(\mathfrak v)>z}w(\mathfrak b\mathfrak v)
  \le
  \sum_{\mathfrak v}w(\mathfrak b\mathfrak v)
  \left(\sum_{\mathfrak d\mid\mathfrak v}
  \lambda_{\mathfrak d}\right)^2
 =
  \sum_{\mathfrak d,\mathfrak e}
  \lambda_{\mathfrak d}\lambda_{\mathfrak e}
  \sum_{[\mathfrak d,\mathfrak e]\mid\mathfrak v}
  w(\mathfrak b\mathfrak v).
\]
Since
\[
  \Nm(\mathfrak b[\mathfrak d,\mathfrak e])
  \le y^{2\theta}R^2
  =y^{2\theta+2\gamma}\le y^\delta,
\]
we may apply \eqref{eq:sieve-ideal-divisor-sums}
to $\mathfrak c=\mathfrak b[\mathfrak d,\mathfrak e]$.
We thus obtain
\[
 \sum_{P^-(\mathfrak v)>z}w(\mathfrak b\mathfrak v)
 \le
  \frac{A}{\Nm\mathfrak b}
  \sum_{\mathfrak d,\mathfrak e}
  \frac{\lambda_{\mathfrak d}\lambda_{\mathfrak e}}
       {\Nm[\mathfrak d,\mathfrak e]}
  +\mathcal E\left(\sum_{\mathfrak d}
          |\lambda_{\mathfrak d}|\right)^2
 =
  \frac{A}{\Nm\mathfrak b\,G_R}
  +\mathcal E\left(\sum_{\mathfrak d}
          |\lambda_{\mathfrak d}|\right)^2.
\]
Since $|\lambda_{\mathfrak d}|\le(\Nm\mathfrak d)^2$
and $\lambda_{\mathfrak d}=0$ for $\Nm\mathfrak d>R$,
\eqref{eq:sieve-ideal-counting} gives
\begin{equation}\label{eq:selberg-weight-l1}
  \sum_{\mathfrak d}|\lambda_{\mathfrak d}|
  \ll_F R^3.
\end{equation}
Consequently, by \eqref{eq:selberg-normalization-bound} and \eqref{eq:selberg-weight-l1},
\begin{equation}\label{eq:sieve-rough-tail}
  \sum_{P^-(\mathfrak v)>z}w(\mathfrak b\mathfrak v)
  \ll_F
  \frac{A B(\mathcal P)}{\Nm\mathfrak b\log z}
  +\mathcal E R^6.
\end{equation}

\proofstep{(ii) Exceptional divisors.}
Let $\mathscr D$ consist of the integral ideals
coprime to $\mathcal P$ of the following two types:
\begin{enumerate}
\item[\rm (a)] Prime powers $\mathfrak p^e$ with
$e\geq2$ and
$Z^{1/2}<\Nm\mathfrak p^e\leq Z$.

\item[\rm (b)] Ideals $\mathfrak d$ with
$Z^{1/2}<\Nm\mathfrak d\leq Z$ and
$P^+(\mathfrak d)\leq\log Z$.
\end{enumerate}
We first estimate the sum of their reciprocal norms.

For type (a), we divide the sum according to
whether $\Nm\mathfrak p$ is greater than $Z^{1/4}$.
For the primes with $\Nm\mathfrak p>Z^{1/4}$,
we have
\[
  \sum_{\Nm\mathfrak p>Z^{1/4}}
  \sum_{e\geq2}\frac{1}{(\Nm\mathfrak p)^e}
  \ll
  \sum_{\Nm\mathfrak p>Z^{1/4}}
  \frac{1}{(\Nm\mathfrak p)^2}
  \ll_F Z^{-1/4}.
\]
For each prime with $\Nm\mathfrak p\leq Z^{1/4}$,
we have
\[
  \sum_{\substack{e\geq2\\
        (\Nm\mathfrak p)^e>Z^{1/2}}}
  \frac{1}{(\Nm\mathfrak p)^e}
  \ll Z^{-1/2}.
\]
Since there are $O_F(Z^{1/4})$ such primes,
the sum of reciprocal norms of ideals of type (a)
is $O_F(Z^{-1/4})$.

For type (b), by Rankin's inequality, for every
$0<\alpha<1$, we have
\begin{align*}
 &\#\{\mathfrak d:\Nm\mathfrak d\leq Z,\,
          P^+(\mathfrak d)\leq\log Z\}
 \leq
  Z^\alpha
  \prod_{\Nm\mathfrak p\leq\log Z}
  (1-(\Nm\mathfrak p)^{-\alpha})^{-1}\\
 &\qquad\leq
  Z^\alpha
  \exp\left(O_{F,\alpha}
       ((\log Z)^{1-\alpha})\right)
  =Z^{\alpha+o(1)}.
\end{align*}
Since $\alpha>0$ is arbitrary, the number of ideals
of type (b) is $Z^{o(1)}$. Their reciprocal norms
therefore have sum $O(Z^{-1/2+o(1)})$.

Combining the two estimates gives
\begin{equation}\label{eq:sieve-exceptional-divisors}
  \#\mathscr D\ll_F Z,\qquad
  \sum_{\mathfrak d\in\mathscr D}
  \frac{1}{\Nm\mathfrak d}
  \ll_F Z^{-1/4}.
\end{equation}

Since $g(\mathfrak a)\leq\tau_F(\mathfrak a)$,
the contribution of ideals divisible by some
$\mathfrak d\in\mathscr D$ is bounded by
\begin{equation}\label{eq:sieve-exceptional-contribution}
\begin{aligned}
 \sum_{\mathfrak d\in\mathscr D}
  \sum_{\mathfrak d\mid\mathfrak a}
  w(\mathfrak a)g(\mathfrak a)
  &\ll_{F,\eta}
  y^\eta\sum_{\mathfrak d\in\mathscr D}
  \left(\frac{A}{\Nm\mathfrak d}+\mathcal E\right)\\
 &\ll_{F,\eta}
  y^\eta(AZ^{-1/4}+\mathcal E Z)
 \ll_{F,\eta}
  Ay^{-\theta/8}+\mathcal E y^{\theta+\eta},
\end{aligned}
\end{equation}
where the first inequality follows from \eqref{eq:sieve-ideal-divisor-sums},
the second from \eqref{eq:sieve-exceptional-divisors}, and the last
holds for $0<\eta<\theta/16$.

\proofstep{(iii) Complete prime-power prefixes.}
Fix $0<\eta<\theta/16$.
We now consider the ideals $\mathfrak a$ coprime to
$\mathcal P$ which are not divisible by any ideal
in $\mathscr D$.

Write
\[
  \mathfrak a=\prod_{j=1}^k\mathfrak p_j^{e_j},
  \qquad
  \Nm\mathfrak p_1\leq\cdots\leq\Nm\mathfrak p_k,
\]
breaking ties by a fixed ordering.
Let $m$ be the largest integer such that
\[
  \mathfrak b=\prod_{j=1}^m\mathfrak p_j^{e_j},
  \qquad \Nm\mathfrak b\leq Z.
\]
Put $\mathfrak v=\mathfrak a/\mathfrak b$.
Since $(\mathfrak b,\mathfrak v)=1$, we have
\[
  g(\mathfrak a)=g(\mathfrak b)g(\mathfrak v).
\]
We distinguish two cases.

\medskip
\noindent\textit{Case 1.}
Suppose that $\Omega(\mathfrak v)\leq 2/\theta$.
Set $z=y^{\theta^2/2}$ and put
\[
  \mathfrak b'
  =\mathfrak b
  \prod_{\substack{\mathfrak p^e\parallel\mathfrak v\\
                   \Nm\mathfrak p\leq z}}
  \mathfrak p^e,
  \qquad
  \mathfrak v'=\mathfrak a/\mathfrak b'.
\]
Then $P^-(\mathfrak v')>z$ and
\[
  \Nm\mathfrak b'
  \leq Zz^{\Omega(\mathfrak v)}
  \leq y^\theta y^{\theta^2(2/\theta)/2}
  =y^{2\theta}.
\]
Since $(\mathfrak b',\mathfrak v')=1$, we have
\[
  g(\mathfrak a)
  =g(\mathfrak b')g(\mathfrak v')
  \leq 2^{2/\theta}g(\mathfrak b').
\]
Applying \eqref{eq:sieve-rough-tail}, the contribution
of this case is bounded by
\[
 2^{2/\theta}
  \sum_{\Nm\mathfrak b'\leq y^{2\theta}}
  g(\mathfrak b')
  \sum_{P^-(\mathfrak v')>z}
  w(\mathfrak b'\mathfrak v')
 \ll_{F,\theta}
  \frac{AB(\mathcal P)}{\log z}
  \sum_{\Nm\mathfrak b'\leq y^{2\theta}}
  \frac{g(\mathfrak b')}{\Nm\mathfrak b'}
  +\mathcal E R^6
  \sum_{\Nm\mathfrak b'\leq y^{2\theta}}
  g(\mathfrak b').
\]
Since $g(\mathfrak p^j)\leq j+1$, we have
\[
 \sum_{\Nm\mathfrak b'\leq y^{2\theta}}
  \frac{g(\mathfrak b')}{\Nm\mathfrak b'}
  \leq
  \prod_{\Nm\mathfrak p\leq y}
  \left(1+\sum_{j\geq1}
  \frac{g(\mathfrak p^j)}{(\Nm\mathfrak p)^j}\right)
 \ll_F
  \exp\left(
    \sum_{\Nm\mathfrak p\leq y}
    \frac{g(\mathfrak p)}{\Nm\mathfrak p}
  \right).
\]
Using the divisor bound and $\log z=(\theta^2/2)\log y$,
we obtain
\[
  \ll_{F,\theta,\eta}
  \frac{AB(\mathcal P)}{\log y}
  \exp\left(
    \sum_{\Nm\mathfrak p\leq y}
    \frac{g(\mathfrak p)}{\Nm\mathfrak p}
  \right)
  +\mathcal E R^6y^{2\theta+\eta}
\]
as an upper bound for the contribution of this case.

\medskip
\noindent\textit{Case 2.}
Suppose that $\Omega(\mathfrak v)>2/\theta$.
Put $p=P^-(\mathfrak v)$. Since
$p^{\Omega(\mathfrak v)}\leq\Nm\mathfrak v\leq y$,
we have
\[
  p<y^{\theta/2}=Z^{1/2}.
\]
The first prime-power factor
$\mathfrak p_{m+1}^{e_{m+1}}$ of $\mathfrak v$
has norm at most $Z^{1/2}$.
Indeed, otherwise there would exist
$2\leq j\leq e_{m+1}$ such that
\[
  Z^{1/2}<(\Nm\mathfrak p_{m+1})^j\leq Z,
\]
contradicting the exclusion of divisors of type (a).

By the maximality of $m$, we have
\[
  Z<\Nm\mathfrak b\,
  \Nm(\mathfrak p_{m+1}^{e_{m+1}}).
\]
Consequently,
\[
  Z^{1/2}<\Nm\mathfrak b\leq Z.
\]
Since $P^+(\mathfrak b)\leq p$, the exclusion of
divisors of type (b) implies that $p>\log Z$.

Choose an integer $r\geq2$ such that
\[
  Z^{1/(r+1)}<p\leq Z^{1/r}.
\]
Then
\[
  P^+(\mathfrak b)\leq Z^{1/r},
  \qquad
  r<\frac{\log Z}{\log\log Z}.
\]
Moreover,
\[
  \Omega(\mathfrak v)
  \leq\frac{\log y}{\log p}
  <\frac{r+1}{\theta}.
\]
It follows that
\[
  g(\mathfrak a)
  \leq 2^{\Omega(\mathfrak v)}g(\mathfrak b)
  \leq e^{C_\theta r}g(\mathfrak b).
\]
Set
\[
  \alpha=\frac{r\log r}{4\log Z}\leq\frac14,
  \qquad x=Z^{1/r}.
\]
By Rankin's inequality, we have
\begin{align*}
 &\sum_{\substack{\Nm\mathfrak b>Z^{1/2}\\
                   P^+(\mathfrak b)\leq x}}
  \frac{g(\mathfrak b)}{\Nm\mathfrak b}
 \leq
  Z^{-\alpha/2}
  \prod_{\Nm\mathfrak p\leq x}
  \left(
    1+\sum_{j\geq1}
    \frac{g(\mathfrak p^j)}
         {(\Nm\mathfrak p)^{j(1-\alpha)}}
  \right)\\
 &\quad\ll_F
  Z^{-\alpha/2}
  \exp\left(
    \sum_{\Nm\mathfrak p\leq x}
    \frac{g(\mathfrak p)}
         {(\Nm\mathfrak p)^{1-\alpha}}
  \right),
\end{align*}
where the last inequality follows from
$g(\mathfrak p^j)\leq j+1$ and $\alpha\leq1/4$.

Since $(t^\alpha-1)/\log t$ is increasing for $t>1$,
we have
\[
 \sum_{\Nm\mathfrak p\leq x}
  \frac{(\Nm\mathfrak p)^\alpha-1}{\Nm\mathfrak p}
  \leq
  \frac{x^\alpha-1}{\log x}
  \sum_{\Nm\mathfrak p\leq x}
  \frac{\log\Nm\mathfrak p}{\Nm\mathfrak p}
 \ll_F x^\alpha=r^{1/4}.
\]
Since $g(\mathfrak p)\leq2$ and
$Z^{-\alpha/2}=\exp(-r\log r/8)$, we obtain
\[
  \sum_{\substack{\Nm\mathfrak b>Z^{1/2}\\
                   P^+(\mathfrak b)\leq Z^{1/r}}}
  \frac{g(\mathfrak b)}{\Nm\mathfrak b}
  \ll_F
  \exp\left(
    \sum_{\Nm\mathfrak p\leq Z}
    \frac{g(\mathfrak p)}{\Nm\mathfrak p}
    -\frac18r\log r+C(F)r^{1/4}
  \right).
\]
For each $r$, applying \eqref{eq:sieve-rough-tail}
with $z=Z^{1/(r+1)}$, we bound the contribution
of this case by
\[
  \ll_F
  \sum_{2\leq r<\log Z/\log\log Z}
  e^{C_\theta r}
  \sum_{\substack{Z^{1/2}<\Nm\mathfrak b\leq Z\\
                   P^+(\mathfrak b)\leq Z^{1/r}}}
  g(\mathfrak b)
  \left(
    \frac{AB(\mathcal P)(r+1)}
         {\theta\Nm\mathfrak b\log y}
    +\mathcal E R^6
  \right).
\]
Since
\[
  \sum_{r\geq2}(r+1)
  \exp\left(C_\theta r-\frac18r\log r
  +C(F)r^{1/4}\right)
  <\infty,
\]
the main term is bounded by
\[
  \ll_{F,\theta}
  \frac{AB(\mathcal P)}{\log y}
  \exp\left(
    \sum_{\Nm\mathfrak p\leq y}
    \frac{g(\mathfrak p)}{\Nm\mathfrak p}
  \right).
\]
For the error term, we have
\[
  \sum_{2\leq r<\log Z/\log\log Z}
  e^{C_\theta r}\ll_{\theta,\eta}y^{\eta/2}.
\]
By \eqref{eq:sieve-divisor-bound} and \eqref{eq:sieve-ideal-counting},
\[
  \sum_{\Nm\mathfrak b\leq Z}g(\mathfrak b)
  \ll_{F,\eta} Z^{1+\eta}
  \leq y^{\theta+\eta/2}.
\]
Hence the error term is
$O_{F,\theta,\eta}(\mathcal E R^6y^{\theta+\eta})$.
\proofstep{(iv) Summation of errors.}
Combining \eqref{eq:sieve-exceptional-contribution} and (iii), we obtain
\[
 \sum_{\mathfrak a}w(\mathfrak a)g(\mathfrak a)
  \ll_{F,\theta,\eta}
  \frac{AB(\mathcal P)}{\log y}
  \exp\left(
    \sum_{\Nm\mathfrak p\leq y}
    \frac{g(\mathfrak p)}{\Nm\mathfrak p}
  \right)
 +Ay^{-\theta/8}
  +\mathcal E R^6y^{2\theta+\eta}.
\]
By \eqref{eq:sieve-parameter-constraints}, we have
\[
  R^6y^{2\theta+\eta}
  =y^{6\gamma+2\theta+\eta}
  \leq y^\epsilon.
\]
Since $Ay^{-\theta/8}\ll_\theta A/\log y$,
this term is absorbed into the main term.
This proves \eqref{eq:sieve-ideal-sieve}.
\end{proof}

\Needspace{9\baselineskip}
\section{Local norm counts and Fourier estimates}\label{app:local-counts}
We use the notation of Section~\ref{sec:local-arithmetic}. We prove the local estimates used in Propositions~\ref{prop:global-local-weights} and~\ref{prop:global-progression-majorant}.

\subsection{Local coordinates and quadratic exponential sums}\label{sec:local-count-coordinates}
Throughout Subsections~\ref{sec:local-count-coordinates}--\ref{sec:content-layers}, fix a finite place $v$ and use the local notation $R,S,\pi,N$ of Subsection~\ref{subsection deno}, and put $q=q_v$. Write
\[
 \mu=\mu_v,\qquad c=c_v,\qquad \ell=\mu+c,\qquad e=e_v,
\]
where $e_v$ is defined in Subsection~\ref{sec:relative-trace} and $\delta_v$ before Lemma~\ref{lem:local-norm-images}. Fix an integer $j\ge0$ and write $s=\pi^j n$ with $n\in R^\times$.
For an integral $R$-basis $1,\omega$ of $S$, write $\pi^\mu x'_v=A+B\omega$ with $A,B\in R$. By \eqref{eq:refined-local-support},
\begin{equation}\label{eq:local-coordinate-support}
 C_v=\{x+y\omega:x\equiv A\pmod{\pi^\mu},\ y\equiv B\pmod{\pi^\ell}\}.
\end{equation}
An element of $S\setminus\pi S$ is called \textbf{primitive}. Primitivity is preserved by multiplication by $K_v^*$.
For $s\in R\setminus\{0\}$, we write
\begin{equation}\label{eq:primitive-local-count}
 r_{v,1}(s)=\#\bigl(K_v^*\backslash\{z\in C_v\setminus\pi S:N(z)=s\}\bigr)
\end{equation}
for the number of primitive $K_v^*$-orbits in the count \eqref{eq:refined-local-count}.
In the primitive-count lemmas of Subsections~\ref{sec:nondyadic-primitive-counts} and~\ref{sec:dyadic-primitive-counts}, write
\[
 h(n)=\begin{cases}
 r_{v,1}(\pi^j n),&n\in R^\times,\\
 0,&n\in\pi R.
 \end{cases}
\]

\begin{lem}\label{lem:restricted-quadratic-sum}
Let $R$ be a discrete valuation ring with uniformizer $\pi$, normalized valuation $v(\pi)=1$ and residue field of cardinality $q$. Put $v(0)=+\infty$. Fix integers $0\le b\le\ell$ and a primitive additive character $\psi$ modulo $\pi^\ell$ (the trivial character if $\ell=0$). For $A,B,C,h,x_0\in R$, we have
\begin{equation}\label{eq:restricted-quadratic-bound}
 \left|\sum_{\substack{x\bmod\pi^\ell\\ x\equiv x_0\pmod{\pi^b}}}
 \psi(h(Ax^2+Bx+C))\right|^2
 \leq q^{\ell-b+\min(v(2Ah)+b,\ell-b)}\leq q^\ell q^{\min(v(2Ah),\ell)}.
\end{equation}
\end{lem}

\begin{proof}
Substituting $x=x_0+\pi^b z$ and expanding the square gives
\[
\begin{aligned}
 &\left|\sum_{\substack{x\bmod\pi^\ell\\x\equiv x_0\pmod{\pi^b}}}
 \psi(h(Ax^2+Bx+C))\right|^2\\
 &\quad=\sum_{z,z'\bmod\pi^{\ell-b}}
 \psi\bigl(h\pi^b(z-z')(A(2x_0+(z+z')\pi^b)+B)\bigr).
\end{aligned}
\]
Fixing $d=z-z'$, the sum over $z'$ vanishes unless $\pi^{\ell-b}\mid 2Ah\pi^b d$, in which case its absolute value is $q^{\ell-b}$. There are $q^{\min(v(2Ah)+b,\ell-b)}$ such classes $d$ modulo $\pi^{\ell-b}$. Thus the squared absolute value is at most
\[
 q^{\ell-b+\min(v(2Ah)+b,\ell-b)}\le q^{\ell+\min(v(2Ah),\ell)}.
\]
\end{proof}

\subsection{Primitive counts at nondyadic places}\label{sec:nondyadic-primitive-counts}
At a nondyadic place with $S\ncong R\times R$, choose an integral basis $1,\omega$ of $S$ with $\omega^2=\delta$ and $v(\delta)\in\{0,1\}$. In the split case, take $\omega=(1,-1)$ and $\delta=1$. In either case,
\[
 N(x+y\omega)=x^2-\delta y^2.
\]
Use the coordinates $A,B$ of $\pi^\mu x'_v$ in this basis in \eqref{eq:local-coordinate-support}. In an unramified quadratic field, every primitive element is a unit, so $r_{v,1}(\pi^j n)=0$ for $j>0$.

\begin{lem}\label{lem:nondyadic-local-counts}
Suppose that the residue characteristic is odd, $\ell>0$ and $j=0$.
\begin{enumerate}
\item[\rm (i)] For $n\in R^\times$,
\begin{equation}\label{eq:nondyadic-unit-count}
 r_{v,1}(n)=r_v^*(n)=\#\{x\bmod\pi^\ell:x\equiv A\pmod{\pi^\mu},\
x^2-\delta B^2\equiv n\pmod{\pi^\ell}\}.
\end{equation}

\item[\rm (ii)] The function $h$ is periodic modulo $\pi^\ell$, and
\begin{equation}\label{eq:nondyadic-unit-bounds}
 \widehat h_\ell(0)\le q^c,\qquad
 \mathrm{FB}_\ell(h)\ll q^{\ell/2}.
\end{equation}
\end{enumerate}
\end{lem}

\begin{proof}
For $n\in R^\times$, all elements of norm $n$ are units in $S$. Two such elements $z_i=x_i+y_i\omega\in C_v$ ($i=1,2$) lie in the same $K_v^*$-orbit if and only if $z_2z_1^{-1}\in 1+\pi^\ell S$, or equivalently $z_1\equiv z_2\pmod{\pi^\ell S}$. Since $y_i\equiv B\pmod{\pi^\ell}$, this is equivalent to $x_1\equiv x_2\pmod{\pi^\ell}$.

For a scalar class $x$ satisfying the congruences in \eqref{eq:nondyadic-unit-count}, set $z_0=x+B\omega$. Then $z_0\in S^\times$ and $n/N(z_0)\in1+\pi^\ell R$. By \eqref{eq:nondyadic-norm-image}, there exists $u\in1+\pi^\ell S$ with $N(u)=n/N(z_0)$. The element $uz_0\in C_v$ has norm $n$ and the prescribed residue class modulo $\pi^\ell S$. This proves (i).

For the coefficient sum, we have
\[
\begin{aligned}
 \widehat h_\ell(0)&=\#\{x\bmod\pi^\ell:x\equiv A\pmod{\pi^\mu},\ x^2-\delta B^2\in R^\times\}\\
 &\le q^{\ell-\mu}=q^c.
\end{aligned}
\]
For $\vartheta\in R/\pi^\ell R$, put $P(x)=x^2-\delta B^2$. Then
\[
 \widehat h_\ell(\vartheta)=\sum_{\substack{x\bmod\pi^\ell\\x\equiv A\pmod{\pi^\mu}\\P(x)\in R^\times}}\psi_\ell(\vartheta P(x)).
\]
The unit condition excludes at most two residue classes modulo $\pi$. Applying \eqref{eq:restricted-quadratic-bound} to the unrestricted sum with $x\equiv A\pmod{\pi^\mu}$ and to each excluded class intersected with this congruence gives
\[
 |\widehat h_\ell(\vartheta)|\ll q^{\ell/2}q^{\min(v(\vartheta),\ell)/2},
\]
which proves (ii).
\end{proof}

\Needspace{5\baselineskip}
\begin{lem}\label{lem:nondyadic-split-counts}
Suppose that the residue characteristic is odd, $\ell>0$, the algebra is split, and $j>0$.
\begin{enumerate}
\item[\rm (i)] For $n\in R^\times$,
\begin{equation}\label{eq:odd-split-count}
 r_{v,1}(\pi^j n)=\begin{cases}
 0,&B\notin R^\times,\\
 2,&B\in R^\times,\ \mu=0,\\
 \mathbbm 1_{\{\pi^j n\equiv A^2-B^2\bmod\pi^\mu\}},&B\in R^\times,\ \mu>0.
 \end{cases}
\end{equation}

\item[\rm (ii)] There is a function $g$ with $h=\mathbbm 1_{R^\times}g$. If $\mu>0$ and $h\not\equiv0$, then $g$ is the indicator of a residue class modulo $\pi^a$, where $a=\max(\mu-j,0)$, and
\[
 \widehat g_a(0)=\mathrm{FB}_a(g)=1.
\]
If $\mu=0$ and $B\in R^\times$, then $g=2$ modulo $1$ and $\widehat g_0(0)=\mathrm{FB}_0(g)=2$. If $h\equiv0$, then $g=0$ modulo $1$.
\end{enumerate}
\end{lem}

\begin{proof}
Write $z=x+y\omega=(x+y,x-y)$. For $j>0$, primitivity implies that exactly one coordinate is a unit. Hence $2y\in R^\times$, and $B\in R^\times$ since $\ell>0$. If $u$ is the unit coordinate, the other coordinate is $\pi^jn/u$. The condition on $y$ becomes
\begin{equation}\label{eq:odd-split-unit-congruence}
 u-\pi^jn/u\equiv\pm 2B\pmod{\pi^\ell},
\end{equation}
where the sign is positive if $x+y$ is the unit coordinate and negative otherwise. The derivative of $u-\pi^jn/u$ is $1+\pi^jn/u^2\in R^\times$. By Hensel's lemma \cite[Chapter~II, \S4, Proposition~7]{SerreLF}, for each sign there is exactly one solution modulo $\pi^\ell$ with $u$ a unit.

The two branches have $x\equiv B$ and $x\equiv-B\pmod\pi$. For $\mu>0$, the condition $x\equiv A\pmod{\pi^\mu}$ selects at most one branch. On the selected branch it is equivalent to $\pi^jn\equiv A^2-B^2\pmod{\pi^\mu}$, since $2A$ is a unit and $x^2-B^2\equiv\pi^jn\pmod{\pi^\mu}$. Conversely, the norm congruence implies $A\equiv\pm B\pmod\pi$, so it selects one of these branches. As a congruence in $n$, it either has no unit solution or defines one residue class modulo $\pi^{\max(\mu-j,0)}$.

Lift the unit coordinate of each admissible branch to $u\in R^\times$ and set the other coordinate equal to $\pi^jn/u$. Both congruences in \eqref{eq:local-coordinate-support} are preserved. Two elements on the same branch lie in the same $K_v^*$-orbit if and only if their unit coordinates are congruent modulo $\pi^\ell$, since their ratio on that coordinate determines the inverse ratio on the other. Thus each admissible branch contributes one orbit. For $\mu=0$, both branches are admissible when $B$ is a unit, proving (i).

The congruence description and (i) give the decomposition in (ii). Its bounds follow from \eqref{eq:local-indicator-bounds}.
\end{proof}

\Needspace{5\baselineskip}
\begin{lem}\label{lem:nondyadic-ramified-counts}
Suppose that the residue characteristic is odd, $\ell>0$, the algebra is ramified and $j>0$.
\begin{enumerate}
\item[\rm (i)] The count $r_{v,1}(\pi^jn)$ vanishes unless $j=1$ and $B\in R^\times$. For $j=1$ and $B\in R^\times$, we have
\begin{equation}\label{eq:nondyadic-ramified-root-count}
 r_{v,1}(\pi n)=\#\{u\bmod\pi^\ell:\pi u\equiv A\pmod{\pi^\mu},\
 \pi u^2-(\delta/\pi)B^2\equiv n\pmod{\pi^\ell}\}.
\end{equation}

\item[\rm (ii)] For $j=1$, the function $h$ is periodic modulo $\pi^\ell$, and
\begin{equation}\label{eq:nondyadic-ramified-bounds}
 \widehat h_\ell(0)\le q^{c+\min(\mu,1)},\qquad
 \mathrm{FB}_\ell(h)\ll q^{(\ell+1)/2}.
\end{equation}
\end{enumerate}
\end{lem}

\begin{proof}
A primitive element of nonunit norm in the ramified case has valuation one in $S$, normalized by the uniformizer $\omega$. Consequently $j=1$, $x\in\pi R$ and $y\in R^\times$, so $B\in R^\times$. We may assume these conditions. Write $\delta=\pi\delta_0$ with $\delta_0\in R^\times$ and set $x=\pi u$. Then
\[
 N(\pi u+B\omega)=\pi(\pi u^2-\delta_0 B^2).
\]
Two elements of norm $\pi n$ are in the same $K_v^*$-orbit if and only if their difference belongs to $\pi^\ell\omega S$. As $\omega S=\pi R+R\omega$ and $y\equiv B\pmod{\pi^\ell}$, this is equivalent to congruence of their $u$ coordinates modulo $\pi^\ell$.

A class $u$ satisfying \eqref{eq:nondyadic-ramified-root-count} gives $z_0=\pi u+B\omega$ with $\pi n/N(z_0)\in1+\pi^\ell R$. By \eqref{eq:nondyadic-norm-image}, multiplication by a unit in $1+\pi^\ell S$ of that norm gives an element of $C_v$ of norm $\pi n$ without changing its orbit class modulo $\pi^\ell\omega S$. This proves (i).

Since $\pi u^2-\delta_0B^2\in R^\times$ for all $u$, the coefficient sum is the number of classes $u$ modulo $\pi^\ell$ with $\pi u\equiv A\pmod{\pi^\mu}$. For $\mu=0$ there are $q^\ell$ such classes. For $\mu>0$ there are none if $A\notin\pi R$, and otherwise the condition $u\equiv A/\pi\pmod{\pi^{\mu-1}}$ gives $q^{\ell-\mu+1}$ classes. Thus $\widehat h_\ell(0)\le q^{c+\min(\mu,1)}$.

For $\vartheta\in R/\pi^\ell R$, we have
\[
 \widehat h_\ell(\vartheta)=\sum_{\substack{u\bmod\pi^\ell\\\pi u\equiv A\pmod{\pi^\mu}}}\psi_\ell(\vartheta(\pi u^2-\delta_0B^2)).
\]
By \eqref{eq:restricted-quadratic-bound} with quadratic coefficient $\pi$ and $v(2\pi\vartheta)=1+v(\vartheta)$,
\[
 |\widehat h_\ell(\vartheta)|\le q^{(\ell+1)/2}q^{\min(v(\vartheta),\ell)/2}.
\]
\end{proof}

\subsection{Primitive counts at dyadic places}\label{sec:dyadic-primitive-counts}
At a dyadic place, choose an integral basis $1,\omega$ of $S$, taking $\omega=(0,1)$ in the split case and an Eisenstein generator $\omega$ in the ramified case.

Write
\[
  \pi^\mu x'_v=A+B\omega,\qquad
  t_\omega=\operatorname{Tr}\omega,\qquad
  n_\omega=N(\omega).
\]
Then $C_v$ is given by \eqref{eq:local-coordinate-support} with this choice of $A,B$.

In the unramified field case, $r_{v,1}(\pi^j n)=0$ for $j>0$, since every primitive element is a unit.

\begin{lem}\label{lem:dyadic-local-counts}
Suppose that the residue characteristic is two, $\ell\ge e+1$ and $j=0$.
\begin{enumerate}
\item[\rm (i)] For $n\in R^\times$,
\begin{equation}\label{eq:dyadic-unit-root-count}
 r_{v,1}(n)=q^{-\delta_v}\#\{x\bmod\pi^{\ell+\delta_v}:x\equiv A\pmod{\pi^\mu},\
 x^2+t_\omega Bx+n_\omega B^2\equiv n\pmod{\pi^{\ell+\delta_v}}\}.
\end{equation}

\item[\rm (ii)] The function $h$ is periodic modulo $\pi^{\ell+\delta_v}$, and
\begin{equation}\label{eq:dyadic-unit-bounds}
 \widehat h_{\ell+\delta_v}(0)\ll_{F_v} q^c,\qquad
 \mathrm{FB}_{\ell+\delta_v}(h)\ll_{F_v}q^{\ell/2}.
\end{equation}
\end{enumerate}
\end{lem}

\begin{proof}
Two elements of $C_v$ of norm $n\in R^\times$ lie in the same $K_v^*$-orbit if and only if they are congruent modulo $\pi^\ell S$. Such classes are determined by their first coordinate modulo $\pi^\ell$.

For $x\equiv A\pmod{\pi^\mu}$ set $z_0=x+B\omega$. If $N(z_0)$ is a unit, \eqref{eq:dyadic-norm-image} gives an element of norm $n$ in $z_0(1+\pi^\ell S)$ if and only if $N(z_0)\equiv n\pmod{\pi^{\ell+\delta_v}}$. This congruence is independent of the choice of representative of the class modulo $\pi^\ell$, since two representatives in $S^\times$ differ multiplicatively by $1+\pi^\ell S$. Each scalar class modulo $\pi^\ell$ has $q^{\delta_v}$ lifts modulo $\pi^{\ell+\delta_v}$, giving the factor $q^{-\delta_v}$ in \eqref{eq:dyadic-unit-root-count}.

Summing over unit classes $n$ modulo $\pi^{\ell+\delta_v}$ gives
\[
 \widehat h_{\ell+\delta_v}(0)\le q^{-\delta_v}\#\{x\bmod\pi^{\ell+\delta_v}:x\equiv A\pmod{\pi^\mu}\}=q^c.
\]
Put $P(x)=x^2+t_\omega Bx+n_\omega B^2$. For $\vartheta\in R/\pi^{\ell+\delta_v}R$,
\[
 \widehat h_{\ell+\delta_v}(\vartheta)=q^{-\delta_v}\sum_{\substack{x\bmod\pi^{\ell+\delta_v}\\x\equiv A\pmod{\pi^\mu}\\P(x)\in R^\times}}\psi_{\ell+\delta_v}(\vartheta P(x)).
\]
Decompose the unit condition into classes modulo $\pi$ and apply \eqref{eq:restricted-quadratic-bound} with quadratic coefficient $1$ to each nonempty intersection with $x\equiv A\pmod{\pi^\mu}$. Since $v(2)=e$ and $\delta_v\le e$, we obtain
\[
 |\widehat h_{\ell+\delta_v}(\vartheta)|\ll_{F_v}q^{-\delta_v}q^{(\ell+\delta_v)/2}q^{\min(v(2\vartheta),\ell+\delta_v)/2}
 \ll_{F_v}q^{\ell/2}q^{\min(v(\vartheta),\ell+\delta_v)/2}.
\]
\end{proof}

\begin{lem}\label{lem:dyadic-ramified-counts}
Suppose that the residue characteristic is two, $\ell\ge e+1$, $j>0$, and $E_v/F_v$ is a ramified quadratic field.
\begin{enumerate}
\item[\rm (i)] The count $r_{v,1}(\pi^j n)$ vanishes unless $j=1$ and $B\in R^\times$. For $j=1$ and $B\in R^\times$, it is given by
\begin{equation}\label{eq:dyadic-ramified-root-count}
 r_{v,1}(\pi n)=q^{-\delta_v}\#\left\{\begin{array}{l}
 u\bmod\pi^{\ell+\delta_v}:\pi u\equiv A\pmod{\pi^\mu},\\
 \pi u^2+t_\omega Bu+(n_\omega/\pi)B^2\equiv n\pmod{\pi^{\ell+\delta_v}}
 \end{array}\right\}.
\end{equation}

\item[\rm (ii)] For $j=1$, the function $h$ is periodic modulo $\pi^{\ell+\delta_v}$, and
\begin{equation}\label{eq:dyadic-ramified-bounds}
 \widehat h_{\ell+\delta_v}(0)\ll_{F_v}q^{c+\min(\mu,1)},\qquad
 \mathrm{FB}_{\ell+\delta_v}(h)\ll_{F_v}q^{(\ell+1)/2}.
\end{equation}
\end{enumerate}
\end{lem}

\begin{proof}
As in the nondyadic ramified case, a primitive element of nonunit norm has $j=1$, $x\in\pi R$ and $B\in R^\times$. We may therefore assume these conditions. Writing $x=\pi u$, we obtain
\[
 N(\pi u+B\omega)=\pi P(u),\qquad
 P(u)=\pi u^2+t_\omega Bu+(n_\omega/\pi)B^2.
\]
The minimal polynomial of $\omega$ is Eisenstein, so $t_\omega\in\pi R$ and $n_\omega/\pi\in R^\times$. Hence $P(u)\in R^\times$ for all $u$.

Two elements of norm $\pi n$ have valuation one in $S$ and are in the same $K_v^*$-orbit if and only if their difference belongs to $\pi^\ell\omega S$. Since $\omega S=\pi R+R\omega$ and $y\equiv B\pmod{\pi^\ell}$, this is equivalent to congruence of their $u$ coordinates modulo $\pi^\ell$. Put $z_0=\pi u+B\omega$. By \eqref{eq:dyadic-norm-image}, the class of $z_0$ modulo $\pi^\ell\omega S$ contains an element of norm $\pi n$ if and only if $\pi n/N(z_0)\in N(1+\pi^\ell S)$, or equivalently $P(u)\equiv n\pmod{\pi^{\ell+\delta_v}}$. For $w\in R$,
\[
 P(u+\pi^\ell w)-P(u)
 =2\pi^{\ell+1}uw+\pi^{2\ell+1}w^2+t_\omega B\pi^\ell w
 \in\pi^{\ell+\delta_v}R,
\]
since $\delta_v\le e$, $v(t_\omega)\ge \delta_v$ and $\ell\ge e+1$.
Thus the norm congruence is independent of the choice of representative
modulo $\pi^\ell$. Each admissible class $u$ modulo $\pi^\ell$ has $q^{\delta_v}$
admissible lifts modulo $\pi^{\ell+\delta_v}$, giving \eqref{eq:dyadic-ramified-root-count}.

The coefficient sum is $q^{-\delta_v}$ times the number of classes $u$ modulo $\pi^{\ell+\delta_v}$ satisfying $\pi u\equiv A\pmod{\pi^\mu}$. This number is at most $q^{\ell+\delta_v}$ if $\mu=0$ and $q^{\ell+\delta_v-\mu+1}$ otherwise. Thus $\widehat h_{\ell+\delta_v}(0)\le q^{c+\min(\mu,1)}$.

For $\vartheta\in R/\pi^{\ell+\delta_v}R$,
\[
 \widehat h_{\ell+\delta_v}(\vartheta)=q^{-\delta_v}\sum_{\substack{u\bmod\pi^{\ell+\delta_v}\\\pi u\equiv A\pmod{\pi^\mu}}}\psi_{\ell+\delta_v}(\vartheta P(u)).
\]
Applying \eqref{eq:restricted-quadratic-bound} with quadratic coefficient $\pi$, and using $v(2\pi)=e+1$ and $\delta_v\le e$, yields
\[
 |\widehat h_{\ell+\delta_v}(\vartheta)|\ll_{F_v}q^{(\ell+1)/2}q^{\min(v(\vartheta),\ell+\delta_v)/2}.
\]
\end{proof}

\Needspace{5\baselineskip}
\begin{lem}\label{lem:dyadic-split-counts}
Suppose that the residue characteristic is two, $\ell\ge e+1$, $j>0$ and $E_v$ is split.
\begin{enumerate}
\item[\rm (i)] For $n\in R^\times$, we have
\begin{equation}\label{eq:dyadic-split-count}
 r_{v,1}(\pi^j n)=\begin{cases}
 0,&B\notin R^\times,\\
 2,&B\in R^\times,\ \mu=0,\\
 \mathbbm 1_{\{\pi^j n\equiv A(A+B)\bmod\pi^\mu\}},&B\in R^\times,\ \mu>0.
 \end{cases}
\end{equation}

\item[\rm (ii)] There is a function $g$ with $h=\mathbbm 1_{R^\times}g$. If $\mu>0$ and $h\not\equiv0$, then $g$ is the indicator of a residue class modulo $\pi^a$, where $a=\max(\mu-j,0)$, and
\[
 \widehat g_a(0)=\mathrm{FB}_a(g)=1.
\]
If $\mu=0$ and $B\in R^\times$, then $g=2$ modulo $1$ and $\widehat g_0(0)=\mathrm{FB}_0(g)=2$. If $h\equiv0$, then $g=0$ modulo $1$.
\end{enumerate}
\end{lem}

\begin{proof}
Write $z=x+y\omega=(x,x+y)$. For $j>0$, primitivity implies that exactly one coordinate is a unit. Hence $y\in R^\times$, so $B\in R^\times$. The norm congruence becomes
\[
 x(x+B)\equiv\pi^jn\pmod{\pi^\ell}.
\]
The roots $0$ and $-B$ modulo $\pi$ are distinct and the derivative $2x+B$ is a unit. Each root lifts uniquely modulo $\pi^\ell$ by Hensel's lemma. For $\mu>0$, the condition $x\equiv A\pmod{\pi^\mu}$ selects at most one branch, and a branch with this condition exists exactly when $\pi^jn\equiv A(A+B)\pmod{\pi^\mu}$. This congruence either has no solution in $R^\times$ or defines one residue class modulo $\pi^{\max(\mu-j,0)}$.

For each admissible branch, lift the unit coordinate of $(x,x+B)$ to $u\in R^\times$ and set the other coordinate equal to $\pi^jn/u$. Both coordinates retain their residues modulo $\pi^\ell$, so the resulting element of norm $\pi^jn$ lies in $C_v$. The unit coordinate modulo $\pi^\ell$ determines one $K_v^*$-orbit, as in the proof of Lemma~\ref{lem:nondyadic-split-counts}. For $\mu=0$, both branches are admissible when $B\in R^\times$. This gives (i).

The congruence description and (i) give the decomposition in (ii). Its bounds follow from \eqref{eq:local-indicator-bounds}.
\end{proof}

\begin{lem}\label{lem:dyadic-bounded-ideal}
Suppose that the residue characteristic is two and $\ell<e+1$. Fix a principal $S$-ideal $\mathfrak b=z_0S\subseteq S$ with $v(N(z_0))=j$. Let $h_{\mathfrak b}$ be the zero extension from $R^\times$ to $R$ of
\[
 n\longmapsto \#\bigl(K_v^*\backslash\{z\in C_v:zS=\mathfrak b,\ N(z)=\pi^j n\}\bigr).
\]
\begin{enumerate}
\item[\rm (i)] The function $h_{\mathfrak b}$ is a nonnegative sum of congruence indicators modulo $\pi^{e+1+\delta_v}$, with coefficients and number of terms bounded in terms of $F_v$.
\item[\rm (ii)] We have
\begin{equation}\label{eq:dyadic-bounded-ideal-bounds}
 \widehat{(h_{\mathfrak b})}_{e+1+\delta_v}(0),\ \mathrm{FB}_{e+1+\delta_v}(h_{\mathfrak b})\ll_{F_v}1.
\end{equation}
\end{enumerate}
\end{lem}

\begin{proof}
Put $\ell_0=e+1$. Write the generators of $\mathfrak b$ as $z_0u$ with $u\in S^\times$, and partition
\[
 S^\times=\coprod_i u_i(1+\pi^{\ell_0}S).
\]
For $u,u'$ in the same coset, $z_0u-z_0u'\in\pi^{\ell_0}S\subseteq\pi^\ell S$. Thus $z_0u\in C_v$ if and only if $z_0u'\in C_v$. For a coset with $z_0u_i\in C_v$, the norm image of its generators is
\[
 N(z_0)N(u_i)(1+\pi^{\ell_0+\delta_v}R)
\]
by \eqref{eq:dyadic-norm-image}. Its elements of norm $\pi^jn$ therefore form one $K_v^*(\ell_0)$-orbit when $n\equiv\pi^{-j}N(z_0)N(u_i)\pmod{\pi^{\ell_0+\delta_v}}$, and none otherwise. Since the norm fiber is preserved by $K_v^*(\ell)$ and its elements have nonzero norm, the action is free. Each $K_v^*(\ell)$-orbit contains $I_v(\ell_0)/I_v(\ell)$ orbits under $K_v^*(\ell_0)$. Thus
\[
 h_{\mathfrak b}(n)=\frac{I_v(\ell)}{I_v(\ell_0)}\sum_{i:\,z_0u_i\in C_v}
 \mathbbm 1_{\{n\equiv\pi^{-j}N(z_0)N(u_i)\bmod\pi^{\ell_0+\delta_v}\}}.
\]
All the congruence classes in the sum are unit classes. By \eqref{eq:local-indicator-bounds} and the triangle inequality,
\[
 \mathrm{FB}_{\ell_0+\delta_v}(h_{\mathfrak b})\le\widehat{(h_{\mathfrak b})}_{\ell_0+\delta_v}(0)
 =\frac{I_v(\ell)}{I_v(\ell_0)}\#\{i:z_0u_i\in C_v\}\ll_{F_v}1,
\]
since $I_v(\ell)\le I_v(\ell_0)$ and $[S^\times:1+\pi^{\ell_0}S]\ll_{F_v}1$.
\end{proof}

\begin{lem}\label{lem:dyadic-bounded-depth}
Suppose that the residue characteristic is two and $\ell<e+1$. The function $h$ is periodic modulo $\pi^{e+1+\delta_v}$ and satisfies
\begin{equation}\label{eq:dyadic-bounded-depth-bounds}
 \widehat h_{e+1+\delta_v}(0)\ll_{F_v}1,\qquad
 \mathrm{FB}_{e+1+\delta_v}(h)\ll_{F_v}1.
\end{equation}
\end{lem}

\begin{proof}
Only ideals not contained in $\pi S$ contribute to \eqref{eq:primitive-local-count}. By Lemma~\ref{lem:finite-local-norm-count}, in the split case their exponents are $(0,j)$ or $(j,0)$, with one ideal if $j=0$; in the field case there is at most one ideal. Apply Lemma~\ref{lem:dyadic-bounded-ideal} to these at most two ideals and sum \eqref{eq:dyadic-bounded-ideal-bounds} at modulus $\pi^{e+1+\delta_v}$.
\end{proof}

\subsection{Content layers}\label{sec:content-layers}
Use the basis $1,\omega$ chosen in Subsection~\ref{sec:nondyadic-primitive-counts} or~\ref{sec:dyadic-primitive-counts}, with $A,B$ as in \eqref{eq:local-coordinate-support}. When $\mu=0$, we decompose $C_v$ into the content layers $C_v\cap(\pi^kS\setminus\pi^{k+1}S)$ for $0\le k<c$ and the terminal layer $C_v\cap\pi^cS$. For $n\in R^\times$ define
\begin{equation}\label{eq:nonterminal-layer-count}
 h_k(n)=\#\bigl(K_v^*\backslash\{z\in C_v\cap(\pi^kS\setminus\pi^{k+1}S):N(z)=\pi^jn\}\bigr),\quad 0\le k<c,
\end{equation}
and
\begin{equation}\label{eq:terminal-layer-count}
 h_c(n)=\#\bigl(K_v^*\backslash\{z\in C_v\cap\pi^cS:N(z)=\pi^j n\}\bigr).
\end{equation}
We extend all the $h_k$ by zero on non-units. We also write $h_{v,k}=h_k$ when indicating the place $v$ explicitly. If $c>0$, the layer $k=0$ is the primitive count.

\begin{lem}\label{lem:nondyadic-content-counts}
\begin{enumerate}
\item[\rm (i)] If $\mu>0$, every element of $C_v$ is primitive, so $r_v^*(\pi^j n)=r_{v,1}(\pi^j n)$.
\item[\rm (ii)] Suppose that $\mu=0$. Then
\begin{equation}\label{eq:content-layer-decomposition}
 \mathbbm 1_{R^\times}(n)r_v^*(\pi^j n)=\sum_{k=0}^c h_k(n).
\end{equation}

\item[\rm (iii)] Suppose that $\mu=0$. For $0\le k<c$ and $n\in R^\times$, $h_k(n)=0$ if $2k>j$ or $B\notin\pi^k R$. Otherwise,
\begin{equation}\label{eq:nonterminal-layer-reduction}
 \begin{aligned}
 h_k(n)&=\frac{I_v(c)}{I_v(c-k)}\#\bigl(K_v^*(c-k)\backslash
 \{z_0=x_0+y_0\omega\in S\setminus\pi S:\\
 &\hspace{27mm} y_0\equiv B/\pi^k\pmod{\pi^{c-k}},\ N(z_0)=\pi^{j-2k}n\}\bigr).
 \end{aligned}
\end{equation}
\item[\rm (iv)] For $\mu=0$ and $0\le k<c$, the multiplicity satisfies
\begin{equation}\label{eq:content-layer-multiplicity}
 \frac{I_v(c)}{I_v(c-k)}=q^k\quad(v\nmid2),\qquad
 \frac{I_v(c)}{I_v(c-k)}\asymp_{F_v}q^k\quad(v\mid2).
\end{equation}
\end{enumerate}
\end{lem}

\begin{proof}
(i) For $\mu>0$, we have $\pi^\mu x'_v\in S\setminus\pi S$ by Subsection~\ref{subsection deno}, and $\pi^\mu R+\pi^{\mu+c}S\subseteq\pi S$. Hence $C_v\subseteq S\setminus\pi S$.

(ii) The layers in \eqref{eq:nonterminal-layer-count} and \eqref{eq:terminal-layer-count} are disjoint, cover $C_v$ and are preserved by $K_v^*$.

(iii) Since $v(N(z))\ge 2k$ for $z\in\pi^kS$, only layers with $2k\le j$ contribute. For $k<c$, a nonempty layer also requires $B\in\pi^kR$ by \eqref{eq:local-coordinate-support}. Dividing by $\pi^k$ identifies the norm fiber defining $h_k(n)$ with the primitive norm fiber on the right of \eqref{eq:nonterminal-layer-reduction}, since $z=\pi^k z_0$ with $z_0=x_0+y_0\omega\in S\setminus\pi S$ satisfies
\[
 y_0\equiv B/\pi^k\pmod{\pi^{c-k}},\qquad N(z_0)=\pi^{j-2k}n,
\]
where $x_0\in R$. The reduced primitive count has $\mu=0$ and stabilizer depth $c-k$. The map commutes with multiplication, and the action on the norm fiber is free since the norm is nonzero. Each $K_v^*(c-k)$-orbit thus splits into
\[
 [K_v^*(c-k):K_v^*(c)]=\frac{I_v(c)}{I_v(c-k)}
\]
$K_v^*(c)$-orbits.

(iv) Since $c-k>0$, \eqref{eq:content-layer-multiplicity} follows from Lemma~\ref{lem:sieve-local-indices}(i) and (iii).
\end{proof}

\Needspace{8\baselineskip}
\begin{lem}\label{lem:nonterminal-layer-bounds}
Suppose that $\mu=0$, $0\le k<c$, $2k\le j$ and $B\in\pi^kR$. Write $d_k=c-k$ and $j'=j-2k$, and let $h_k$ be as in \eqref{eq:nonterminal-layer-count}.

For (i)--(iii), assume that $v\nmid 2$, or that $v\mid 2$ and $d_k\ge e+1$.
\begin{enumerate}
\item[\rm (i)] For $j'=0$, the function $h_k$ is periodic modulo $\pi^{d_k+\delta_v}$ and
\begin{equation}\label{eq:nonterminal-quadratic-bounds}
 \widehat{(h_k)}_{d_k+\delta_v}(0)\ll q^c,\qquad
 \mathrm{FB}_{d_k+\delta_v}(h_k)\ll q^{(c+k)/2}.
\end{equation}
\item[\rm (ii)] In the ramified case with $j'=1$, the function $h_k$ is periodic modulo $\pi^{d_k+\delta_v}$ and
\begin{equation}\label{eq:nonterminal-ramified-bounds}
 \widehat{(h_k)}_{d_k+\delta_v}(0)\ll q^c,\qquad
 \mathrm{FB}_{d_k+\delta_v}(h_k)\ll q^{(c+k+1)/2}.
\end{equation}
\item[\rm (iii)] In the split case with $j'>0$, we have $h_k=\mathbbm 1_{R^\times}g_k$, where $g_k$ is constant modulo $1$ and
\begin{equation}\label{eq:nonterminal-split-bounds}
 \widehat{(g_k)}_0(0)=\mathrm{FB}_0(g_k)\ll q^k.
\end{equation}
\item[\rm (iv)] If $v\mid 2$ and $d_k<e+1$, the function $h_k$ is periodic modulo $\pi^{e+1+\delta_v}$ and
\begin{equation}\label{eq:nonterminal-bounded-depth-bounds}
 \widehat{(h_k)}_{e+1+\delta_v}(0),\ \mathrm{FB}_{e+1+\delta_v}(h_k)
 \ll_{F_v} q^k.
\end{equation}
\item[\rm (v)] In the unramified field case with $j'>0$ and in the ramified field case with $j'>1$, the count is zero.
\end{enumerate}
The implied constants are absolute at nondyadic places (where $\delta_v=0$) and depend only on $F_v$ at dyadic places.
\end{lem}

\begin{proof}
By \eqref{eq:nonterminal-layer-reduction} and \eqref{eq:content-layer-multiplicity}, the count is the reduced primitive count with $\mu=0$, conductor and stabilizer depth $d_k$, second coordinate $B/\pi^k$ and norm valuation $j'$, multiplied by $q^k$ at nondyadic places and by a factor $O_{F_v}(q^k)$ at dyadic places.

For (i) and (ii), apply Lemmas~\ref{lem:nondyadic-local-counts} and~\ref{lem:nondyadic-ramified-counts} at nondyadic places, or Lemmas~\ref{lem:dyadic-local-counts} and~\ref{lem:dyadic-ramified-counts} when $v\mid2$ and $d_k\ge e+1$. In either case $h_k$ is periodic modulo $\pi^{d_k+\delta_v}$, and the resulting coefficient and Fourier bounds are
\[
 \begin{aligned}
 \widehat{(h_k)}_{d_k+\delta_v}(0)&\ll q^k q^{d_k}=q^c,\\
 \mathrm{FB}_{d_k+\delta_v}(h_k)&\ll
 \begin{cases}
 q^k q^{d_k/2}=q^{(c+k)/2},&j'=0,\\
 q^k q^{(d_k+1)/2}=q^{(c+k+1)/2},&\text{ramified and }j'=1.
 \end{cases}
 \end{aligned}
\]
For (iii), \eqref{eq:odd-split-count} and \eqref{eq:dyadic-split-count} with $\mu=0$ give a primitive count on $R^\times$ of constant value $0$ or $2$. Hence $g_k$ is constant with value $0$ or $2I_v(c)/I_v(d_k)$, giving \eqref{eq:nonterminal-split-bounds}.

For (iv), apply Lemma~\ref{lem:dyadic-bounded-depth} to the reduced primitive count and multiply its bounds by $I_v(c)/I_v(d_k)\ll_{F_v}q^k$.

For (v), a primitive element in an unramified quadratic field is a unit, and in a ramified quadratic field it has valuation zero or one in $S$. The reduced norm valuation is therefore zero or, in the ramified case, at most one.
\end{proof}

\Needspace{5\baselineskip}
\begin{lem}\label{lem:terminal-content-counts}
Suppose that $\mu=0$. In the ramified case, let $\varpi_E$ be a uniformizer of $S$.
\begin{enumerate}
\item[\rm (i)] The terminal layer $C_v\cap\pi^cS$ is $\pi^cS$ if $B\in\pi^cR$, and empty otherwise, in which case $h_c=0$.
\item[\rm (ii)] If $C_v\cap\pi^cS=\pi^cS$, the contribution of each principal ideal $(z_0)\subseteq\pi^cS$ with $v(N(z_0))=j$ to \eqref{eq:terminal-layer-count} is
\begin{equation}\label{eq:terminal-ideal-contribution}
 I_v(c)\mathbbm 1_{\{\pi^jn\in N(z_0)N(S^\times)\}}.
\end{equation}
There are at most $j+1$ principal ideals $(z_0)\subseteq\pi^cS$ with $v(N(z_0))=j$.

\item[\rm (iii)] Suppose that $C_v\cap\pi^cS=\pi^cS$ and $v\nmid2$. For $n\in R^\times$,
\[
 h_c(n)=\begin{cases}
 I_v(c)\max\{j-2c+1,0\},&E_v\text{ split},\\
 I_v(c)\mathbbm 1_{\{j\ge2c,\ 2\mid j\}},&E_v/F_v\text{ unramified field},\\
 I_v(c)\mathbbm 1_{\{j\ge2c\}}\mathbbm 1_{\{\pi^jn\in N(\varpi_E)^jN(S^\times)\}},&E_v/F_v\text{ ramified}.
 \end{cases}
\]
\end{enumerate}
\end{lem}

\begin{proof}
(i) By \eqref{eq:local-coordinate-support} with $\mu=0$, the intersection $C_v\cap\pi^cS$ is $\pi^cS$ if $B\in\pi^cR$, and is empty otherwise.

(ii) Suppose $C_v\cap\pi^cS=\pi^cS$. For a principal ideal $(z_0)\subseteq\pi^cS$, all its generators $z_0u$, $u\in S^\times$, lie in $C_v$. The generators of norm $\pi^jn$ form a single $S^1$-orbit if $\pi^jn\in N(z_0)N(S^\times)$, and none otherwise. The nonempty orbit splits into $[S^1:K_v^*(c)]=I_v(c)$ orbits under $K_v^*=K_v^*(c)$, proving \eqref{eq:terminal-ideal-contribution}.

By Lemma~\ref{lem:finite-local-norm-count}(i)--(iii), the ideals contained in $\pi^cS$ with norm valuation $j$ are classified as follows: in the split case their exponents are $(i,j-i)$ with $c\le i\le j-c$; in the unramified field case the ideal is $\pi^{j/2}S$ with $2\mid j$ and $j\ge2c$; in the ramified case it is $\varpi_E^jS$ with $j\ge2c$. In particular there are at most $j+1$ such ideals.

(iii) At nondyadic places, in the split and unramified cases $N(S^\times)=R^\times$, so each ideal counted in (ii) contributes $I_v(c)$. In the ramified case the norm image of the generators of $\varpi_E^jS$ is $N(\varpi_E)^jN(S^\times)$. Substitution in \eqref{eq:terminal-ideal-contribution} gives (iii).
\end{proof}

\subsection{Periodic decomposition}\label{sec:periodic-decomposition}
In the following three subsections we use $h_v$, $H_{\mathfrak a}$, $j_v$, $X$ and $a_v^*$ from Subsection~\ref{sec:local-fourier}, with the same assumptions on $C,c_0,\epsilon$ and $\mathfrak a$. In the local arguments at a fixed $v\in\mathcal P$, use the notation $R,S,\pi,q,N,\mu,c,\ell,e,\delta_v$ of Subsection~\ref{sec:local-count-coordinates}, take $j=j_v$, and use the coordinates $A,B$ in \eqref{eq:local-coordinate-support} for the basis chosen at $v$. For $\mu_v=0$, use the functions $h_{v,k}$ in \eqref{eq:nonterminal-layer-count} and \eqref{eq:terminal-layer-count}.

\begin{lem}\label{lem:global-periodic-decomposition}
\begin{enumerate}
\item[\rm (i)]
For each $v\in\mathcal P$ and $n_v\in\OO_{F,v}^\times$, if $\mu_v>0$, we have
\[
 h_v(n_v)=r_{v,1}(\varpi_v^{j_v}n_v).
\]
If $\mu_v=0$, we have
\begin{equation}\label{eq:local-positive-decomposition}
\begin{aligned}
 h_v(n_v)
 ={}&
 \sum_{\substack{0\le k<c_v\\2k\le j_v}}
 h_{v,k}(n_v)\\
 &+\sum_{\substack{
 \text{principal }S\text{-ideals }(z_0)\\
 (z_0)\subseteq C_v\cap\varpi_v^{c_v}S\\
 v(N(z_0))=j_v}}
 I_v(c_v)\mathbbm 1_{\{
 \varpi_v^{j_v}n_v\in N(z_0)N(S^\times)\}}.
\end{aligned}
\end{equation}
After zero extension of each summand to $R$, the decomposition of $h_v$ has $O(j_v+1)$ nonnegative terms, with an absolute implied constant.

\item[\rm (ii)]
The product of the local decompositions in (i) expresses $H_{\mathfrak a}$ as a sum of $O_{F,C,c_0,\epsilon}(X^\epsilon)$ nonnegative product functions.

\item[\rm (iii)]
Each summand in (i) is periodic modulo
$\mathfrak p_v^{a_v^*}$, where $a_v^*$ is given by \eqref{eq:local-period-exponents}. The product of these moduli satisfies \eqref{eq:bad-weight-period-bound}.
\end{enumerate}
\end{lem}

\begin{proof}
Fix $v\in\mathcal P$. By Lemma~\ref{lem:nondyadic-content-counts}(i), for $\mu>0$ the count is primitive. For $\mu=0$, \eqref{eq:content-layer-decomposition} splits the count into layers with $2k\le j$. The terminal layer is the sum of \eqref{eq:terminal-ideal-contribution} over at most $j+1$ ideals by Lemma~\ref{lem:terminal-content-counts}. This gives \eqref{eq:local-positive-decomposition} with $O(j+1)$ nonnegative terms after extension by zero.

Taking the product over $v\in\mathcal P$,
we obtain at most
\[
  C_1^{|\mathcal P|}\prod_{v\in\mathcal P}(j_v+1)
  =C_1^{|\mathcal P|}\tau_F(\mathfrak a)
\]
product terms, for some absolute constant $C_1>1$.
The bound \eqref{eq:local-decomposition-divisor-bound} gives the required number of product terms.

If $n_v,n_v'\in R^\times$ are congruent
modulo $\pi^{a_v^*}$, apply \eqref{eq:nondyadic-norm-image} at depth $\ell+1$ if $v\nmid2$, and \eqref{eq:dyadic-norm-image} at depth $\max\{\ell,e+1\}$ if $v\mid2$. There exists $u\in S^\times$
such that
\[
  N(u)=n_v'/n_v,\qquad
  u\equiv 1\pmod{\pi^\ell S}.
\]
Multiplication by $u$ preserves $C_v$, the content
layers and the principal ideals, and induces a
bijection between the corresponding $K_v^*$-orbits.
Since $a_v^*\ge1$, the zero extensions on non-units are also periodic modulo $\pi^{a_v^*}$.

The product bound is \eqref{eq:bad-weight-period-bound}.
\end{proof}

\Needspace{9\baselineskip}
\subsection{Local Fourier bounds}\label{sec:local-appendix-fourier-bounds}
\begin{lem}\label{lem:local-signed-fourier}
For each $v\in\mathcal P$, the following hold:
\begin{enumerate}
\item[\rm (i)] The local function $h_v$ in \eqref{eq:bad-weight-local-factor} has a signed decomposition
\begin{equation}\label{eq:local-signed-fourier-decomposition}
 h_v(n_v)=\sum_i\varepsilon_{i,v}h_{i,v}(n_v),\qquad
 \varepsilon_{i,v}\in\{1,-1\},
\end{equation}
with $O(j_v+1)$ terms and an absolute implied constant. Each $h_{i,v}$ is a function modulo $\mathfrak p_v^{a_{i,v}}$ with $0\le a_{i,v}\le a_v^*$ in \eqref{eq:local-period-exponents}. For $\mu_v=0$, each term comes from a layer $0\le k_{i,v}\le c_v$ with $2k_{i,v}\le j_v$, with $k_{i,v}=c_v$ for the terminal layer. 
\item[\rm (ii)] For the terms in (i), we have
\begin{equation}\label{eq:local-signed-fourier-bound}
 \mathrm{FB}_{a_{i,v}}(h_{i,v})\ll q_v^{\mathbbm 1_{\{v\mid\mathfrak d_{E/F}\}}/2}
 \begin{cases}
 q_v^{\ell_v/2},&\mu_v>0,\\
 q_v^{(c_v+k_{i,v})/2},&\mu_v=0.
 \end{cases}
\end{equation}
The implied constants are absolute at nondyadic places and depend only on $F_v$ at dyadic places.
\end{enumerate}
\end{lem}

\begin{proof}
For a congruence indicator $g=\mathbbm 1_{\{n\equiv b\bmod\pi^a\}}$, we have $\mathrm{FB}_a(g)=1$ by \eqref{eq:local-indicator-bounds}. If an isolated unit condition occurs, we use
\begin{equation}\label{eq:local-unit-decomposition}
 \mathbbm 1_{R^\times}=1-\mathbbm 1_{\pi R},\qquad
 \mathrm{FB}_0(1)=\mathrm{FB}_1(\mathbbm 1_{\pi R})=1.
\end{equation}
A congruence branch of positive depth already satisfies the unit condition or has zero intersection with $R^\times$; thus only the constant branches need this decomposition.

\medskip\noindent\textit{The case $\mu>0$.}
By Lemma~\ref{lem:global-periodic-decomposition}(i), $h_v$ is the zero extension of the primitive count. If $v\nmid2$ or if $v\mid2$ and $\ell\ge e+1$, then \eqref{eq:nondyadic-unit-bounds}, \eqref{eq:nondyadic-ramified-bounds}, \eqref{eq:dyadic-unit-bounds} and \eqref{eq:dyadic-ramified-bounds} give, at modulus $\pi^{\ell+\delta_v}$,
\[
 \mathrm{FB}_{\ell+\delta_v}(h_v)\ll
 \begin{cases}
 q^{\ell/2},&j=0,\\
 q^{(\ell+1)/2},&\text{ramified and }j=1.
 \end{cases}
\]
In the same depth range, if the algebra is split and $j>0$, Lemmas~\ref{lem:nondyadic-split-counts}(ii) and~\ref{lem:dyadic-split-counts}(ii) give an indicator $g$ at modulus $\pi^a$, $a=\max(\mu-j,0)$, with $\mathrm{FB}_a(g)=1$ if the count is nonzero. For $a=0$, use \eqref{eq:local-unit-decomposition} to express the zero extension at moduli $1$ and $\pi$. The other field counts with $j>0$ vanish. At dyadic places with $\ell<e+1$, use \eqref{eq:dyadic-bounded-depth-bounds} at modulus $\pi^{e+1+\delta_v}$ to obtain $\mathrm{FB}_{e+1+\delta_v}(h_v)\ll_{F_v}1$.

\medskip\noindent\textit{Nonterminal layers ($\mu=0$).}
For $0\le k<c$, by Lemma~\ref{lem:nondyadic-content-counts}(iii), restrict to $2k\le j$ and $B\in\pi^kR$. Write $d_k=c-k$ and $j'=j-2k$. At nondyadic places, and at dyadic places with $d_k\ge e+1$, \eqref{eq:nonterminal-quadratic-bounds} and \eqref{eq:nonterminal-ramified-bounds} give
\[
 \mathrm{FB}_{d_k+\delta_v}(h_{v,k})\ll
 \begin{cases}
 q^{(c+k)/2},&j'=0,\\
 q^{(c+k+1)/2},&\text{ramified and }j'=1.
 \end{cases}
\]
In the same depth range, if the algebra is split and $j'>0$, \eqref{eq:nonterminal-split-bounds} gives $h_{v,k}=\mathbbm 1_{R^\times}g_k$ with $g_k$ constant and $\mathrm{FB}_0(g_k)\ll q^k$. By \eqref{eq:local-unit-decomposition}, this is a difference of two terms at moduli $1$ and $\pi$, each with Fourier bound $O(q^k)$. The remaining field counts vanish by Lemma~\ref{lem:nonterminal-layer-bounds}(v).
At dyadic places with $d_k<e+1$, \eqref{eq:nonterminal-bounded-depth-bounds} gives $\mathrm{FB}_{e+1+\delta_v}(h_{v,k})\ll_{F_v}q^k$. In both cases $q^k\le q^{(c+k)/2}$.

\medskip\noindent\textit{The terminal layer ($\mu=0$).}
For the terminal layer $h_{v,c}$, we may assume $C_v\cap\pi^cS=\pi^cS$ and $j\ge 2c$ by Lemma~\ref{lem:terminal-content-counts}. For each ideal $(z_0)$ with $v(N(z_0))=j$, use \eqref{eq:terminal-ideal-contribution} and $I_v(c)\ll q^c$ by Lemma~\ref{lem:sieve-local-indices}, with constants depending only on $F_v$ at dyadic places.
At a nondyadic split or unramified place, the norm condition is $n_v\in R^\times$. By \eqref{eq:local-unit-decomposition} we get two terms modulo $1$ and $\pi$, with Fourier bounds $\mathrm{FB}_0(I_v(c))=I_v(c)$ and $\mathrm{FB}_1(I_v(c)\mathbbm 1_{\pi R})=I_v(c)$.
At a nondyadic ramified place, its indicator is
of the form
\[
  \frac12\bigl(\mathbbm 1_{R^\times}
  +\chi_v(b)\chi_v(n_v)\bigr),
  \qquad b=\pi^{-j}N(z_0),
\]
where $\chi_v$ is the quadratic character modulo
$\pi$, extended by zero on $\pi R$.
For the zero-extended quadratic character $\chi_v$ modulo $\pi$, the quadratic Gauss sum has absolute value $q^{1/2}$ at nonzero frequencies and is zero at frequency zero. Hence $\mathrm{FB}_1(\chi_v)=q^{1/2}$. Together with \eqref{eq:local-unit-decomposition}, this gives a signed decomposition of the norm indicator at moduli $1,\pi,\pi$ with sum of Fourier bounds $O(q^{1/2})$. Multiplication by $I_v(c)$ gives a bound $O(q^{c+1/2})$ for the sum.

At dyadic places, let $g$ denote the norm indicator in \eqref{eq:terminal-ideal-contribution}. We may take it modulo $\pi^{e+1+\delta_v}$ by \eqref{eq:dyadic-norm-image}. Since the number of unit classes modulo $\pi^{e+1+\delta_v}$ is bounded in terms of $F_v$, we have
\[
 \mathrm{FB}_{e+1+\delta_v}(g)\le\widehat g_{e+1+\delta_v}(0)\ll_{F_v}1.
\]
Multiplication by $I_v(c)$ gives $\mathrm{FB}_{e+1+\delta_v}(I_v(c)g)\ll_{F_v}q^c$.

Absorb all scalar multiplicities into the local functions. Each term of Lemma~\ref{lem:global-periodic-decomposition}(i) contributes at most three signed terms, since an isolated unit condition contributes at most two and a nondyadic ramified norm condition at most three. Thus the total number is $O(j+1)$ with an absolute constant. The nonzero layer terms have $2k\le j$. All the displayed modulus exponents are at most $a_v^*$ in \eqref{eq:local-period-exponents}, and the preceding estimates give \eqref{eq:local-signed-fourier-bound}.
\end{proof}

\subsection{Local progression majorants}\label{sec:progression-majorants}
\begin{lem}\label{lem:local-progression-majorant}
For every $v\in\mathcal P$, there exists a function
\begin{equation}\label{eq:local-progression-majorant}
 \widetilde h_v(n_v)=\sum_r d_{r,v}
 \mathbbm 1_{\{n_v\equiv b_{r,v}\bmod\mathfrak p_v^{a_{r,v}}\}},\qquad d_{r,v}\ge0,
\end{equation}
such that $h_v(n_v)\le\widetilde h_v(n_v)$ for every $n_v\in\OO_{F,v}$ and:
\begin{enumerate}
\item[\rm (i)] $0\le a_{r,v}\le a_v^*$, with $a_v^*$ as in \eqref{eq:local-period-exponents}.
\item[\rm (ii)]
\begin{equation}\label{eq:local-progression-coefficients}
 \sum_r d_{r,v}\ll (j_v+1)
 \begin{cases}
 q_v^{c_v+1},&v\mid\mathfrak d_{E/F},\ \mu_v>0,\\
 q_v^{c_v},&\text{otherwise},
 \end{cases}
\end{equation}
with absolute implied constants at nondyadic places and constants depending only on $F_v$ at dyadic places. 
\item[\rm (iii)]
\begin{equation}\label{eq:local-progression-average}
 \int_{\OO_{F,v}}\widetilde h_v(n)\,dn\le\frac{2q_v}{q_v-1}\int_{\OO_{F,v}} h_v(n)\,dn.
\end{equation}
\end{enumerate}
\end{lem}

\begin{proof}
By Lemmas~\ref{lem:nondyadic-local-counts}--\ref{lem:nondyadic-ramified-counts}, \ref{lem:dyadic-local-counts}--\ref{lem:dyadic-bounded-depth} and \ref{lem:nonterminal-layer-bounds}, the primitive counts and nonterminal layers are nonnegative sums of congruence indicators at their respective moduli, possibly multiplied by $\mathbbm 1_{R^\times}$. For a term
\[
 d\,\mathbbm 1_{\{n\equiv b\bmod\pi^a\}}\mathbbm 1_{R^\times}(n),
\]
with $a>0$, retain the congruence indicator when $b\in R^\times$ and discard the term otherwise. When $a=0$, replace the term by the constant $d$. Expand each periodic count at its specified modulus as in \eqref{eq:local-coefficient-sum}.

\medskip\noindent\textit{The case $\mu>0$.}
By Lemma~\ref{lem:global-periodic-decomposition}(i), $h_v$ is the zero extension of the primitive count. If $v\nmid2$ or if $v\mid2$ and $\ell\ge e+1$, then \eqref{eq:nondyadic-unit-bounds}, \eqref{eq:nondyadic-ramified-bounds}, \eqref{eq:dyadic-unit-bounds} and \eqref{eq:dyadic-ramified-bounds} give, at modulus $\pi^{\ell+\delta_v}$,
\[
 \widehat{(h_v)}_{\ell+\delta_v}(0)\ll
 \begin{cases}
 q^c,&j=0,\\
 q^{c+1},&\text{ramified and }j=1.
 \end{cases}
\]
In the same depth range, if the algebra is split and $j>0$, Lemmas~\ref{lem:nondyadic-split-counts}(ii) and~\ref{lem:dyadic-split-counts}(ii) give an indicator at modulus $\pi^{\max(\mu-j,0)}$ before the unit condition, with coefficient sum at most one. The remaining field counts vanish. At dyadic places with $\ell<e+1$, use \eqref{eq:dyadic-bounded-depth-bounds} to obtain $\widehat{(h_v)}_{e+1+\delta_v}(0)\ll_{F_v}1$.

\medskip\noindent\textit{Nonterminal layers ($\mu=0$).}
Consider the nonzero layers with $0\le k<c$, $2k\le j$ and $B\in\pi^kR$. Write $d_k=c-k$ and $j'=j-2k$. At nondyadic places and at dyadic places with $d_k\ge e+1$, \eqref{eq:nonterminal-quadratic-bounds} and \eqref{eq:nonterminal-ramified-bounds} give $\widehat{(h_{v,k})}_{d_k+\delta_v}(0)\ll q^c$ at modulus $\pi^{d_k+\delta_v}$ for $j'=0$ and for the ramified case $j'=1$. In the same depth range, if the algebra is split and $j'>0$, the constant $g_k$ before the unit condition has coefficient sum $\widehat{(g_k)}_0(0)\ll q^k$ by \eqref{eq:nonterminal-split-bounds}. At dyadic places with $d_k<e+1$, \eqref{eq:nonterminal-bounded-depth-bounds} gives $\widehat{(h_{v,k})}_{e+1+\delta_v}(0)\ll_{F_v}q^k$ at modulus $\pi^{e+1+\delta_v}$. Since $k<c$, both of the latter bounds are $O(q^c)$, with constants depending on $F_v$ at dyadic places.

\medskip\noindent\textit{The terminal layer ($\mu=0$).}
By Lemma~\ref{lem:terminal-content-counts}, the terminal layer contributes only if $C_v\cap\pi^cS=\pi^cS$ and $j\ge2c$. At a nondyadic place replace each terminal term \eqref{eq:terminal-ideal-contribution} by the constant $I_v(c)$, with coefficient sum $I_v(c)\ll q^c$ by Lemma~\ref{lem:sieve-local-indices}. At a dyadic place retain the norm indicator $g$ in \eqref{eq:terminal-ideal-contribution}, which is periodic modulo $\pi^{e+1+\delta_v}$ by \eqref{eq:dyadic-norm-image}. Expanding it at this modulus gives $O_{F_v}(1)$ congruence indicators, and
\[
 \widehat{(I_v(c)g)}_{e+1+\delta_v}(0)\ll_{F_v}I_v(c)\ll_{F_v}q^c.
\]

All retained modulus exponents are at most $a_v^*$ by \eqref{eq:local-period-exponents}, proving (i).

By Lemma~\ref{lem:global-periodic-decomposition}, there are $O(j+1)$ primitive, nonterminal-layer and terminal-ideal contributions. Summing their coefficient bounds at their respective moduli yields \eqref{eq:local-progression-coefficients}, with absolute constants at nondyadic places and constants depending only on $F_v$ at dyadic places.

The average of a congruence indicator modulo $\pi^a$ is $q^{-a}$. Replacing an isolated unit indicator by one increases its average by a factor of $q/(q-1)$. At a nondyadic split or unramified place, the norm indicator in \eqref{eq:terminal-ideal-contribution} is the unit indicator. At a nondyadic ramified place, the set
\[
 \pi^{-j}N(z_0)N(S^\times)
\]
has additive measure $(1-q^{-1})/2$, so replacing its indicator by one increases the average by a factor of $2q/(q-1)$. All other terms are unchanged or zero. Hence
\[
 \int_R\widetilde h_v(n)\,dn\le\frac{2q}{q-1}\int_R h_v(n)\,dn.
\]
\end{proof}

\raggedbottom

\end{document}